\documentclass[11pt,a4paper,oneside]{amsart}
\usepackage[latin1]{inputenc}
\usepackage{amsmath,amsthm,amsfonts,amssymb,bm,cite}
\usepackage{mathrsfs}
\usepackage{color}
\usepackage[dvipsnames]{xcolor}
\DeclareRobustCommand{\revblue}{\color{black}}
\DeclareRobustCommand{\revblack}{\color{black}}
\DeclareRobustCommand{\origblue}{\color{black}\let\revblack\revblue}
\usepackage{amssymb}
\usepackage{graphicx}
\usepackage{comment}
\usepackage{subfigure}
\usepackage{ragged2e}
\usepackage[normalem]{ulem}
\usepackage[top=1.05in, bottom=1.05in, left=1.1in, right=1.1in]{geometry}
\usepackage[pdftex, unicode=true,
            colorlinks,
            linkcolor=red,
            anchorcolor=blue,
            citecolor=green
            ]{hyperref}
\hypersetup{hidelinks}
\allowdisplaybreaks

\usepackage{titlesec}
\titleformat{\section}{\vskip5pt\large\bfseries}{\thesection.}{0.5em}{\centering\vspace{3pt}}
\titleformat{\subsection}{\vskip5pt\normalsize\bfseries}{\thesubsection.}{0.5em}{}
\newtheorem{thm}{Theorem}[section]
\newtheorem{lem}[thm]{Lemma}

\newtheorem{prop}[thm]{Proposition}

\newtheorem{example}[thm]{Example}

\def \d{{\rm d}}
\def \M{{\bf M}}
\def \A{{\bf A}}
\def \K{{\bf K}}
\def \x{{\bf x}}
\def \v{{\bf v}}
\def \y{{\bf y}}
\def \z{{\bf z}}
\def \p{{\bf p}}
\def \w{{\bf w}}

\def \g{{\bf g}}
\def \u{{\bf u}}
\def \D{{\bf D}}

\def \B{{\bf B}}

\def \EE{\boldsymbol{\mathcal E}}
\def \FF{\boldsymbol{\mathcal F}}

\def \q{{\bf q}}
\def \e{{\bf e}}
\def \etaa{{\boldsymbol \eta}}
\def \xii{{\boldsymbol \xi}}
\def \va{{\boldsymbol \vartheta}}
\newcommand{\bs}{\boldsymbol }

\newcommand{\bD}{\mathbb{D}}

\begin{document}
%\begin{frontmatter}

\title[]%[ALE-FEM for a Stokes/wave moving interface problem]
{Convergence of ALE interface tracking \revblue{}methods\revblack{} for fluid-structure interaction with a moving interface}
%{Optimal convergence of an arbitrary Lagrangian-Eulerian finite element method for fluid-structure interactions}

\author[]{Buyang Li$^\dag$ \and\, Qiqi Rao$^\dag$ \and\, Pengtao Sun$^{\ddag}$}
\date{}

%\thanks{$^\ast$ Corresponding author.}
\thanks{$^\dag$Department of Applied Mathematics, The Hong Kong Polytechnic University, Hong
Kong. Email address: buyang.li@polyu.edu.hk, qi-qi.rao@connect.polyu.hk (Buyang Li and Qiqi Rao)}
\thanks{$^\ddag$Department of Mathematical Sciences, University of Nevada Las Vegas, 4505 Maryland Parkway, Las Vegas, Nevada 89154,
USA. Email address: pengtao.sun@unlv.edu (Pengtao Sun)}

\begin{abstract}
The convergence of arbitrary Lagrangian-Eulerian (ALE) finite
element methods for fluid-structure interaction (FSI) problems with
a solution-driven moving interface is studied in this paper. In
addition to the finite element approximation errors, the geometric
approximation errors due to the unknown interface motion and mesh
{\revblue{}\origblue{}evolution\revblack{}} are considered as well within the ALE frame. By adding an
initial correction term to the numerical scheme, the optimal
convergence rates of fluid velocity, structural displacement and ALE
mesh motion in $L^{\infty}(0,T;H^{1}) $ norm, as well as of pressure
in $ L^{\infty}(0,T;L^{2}) $ norm, are proved for a fully discrete,
monolithic {\revblue{}\origblue{}$P_k$--$P_{k-1}$--$P_k$\revblack{}} finite element method
{\revblue{}\origblue{}with $k\ge2$\revblack{}} which tracks the unknown moving
interface using the ALE approach. Numerical experiments
in {\revblue{}\origblue{}two dimensions\revblack{}} are presented to support the theoretical error analysis.\\


\end{abstract}

%\begin{keyword}
%Stokes/parabolic interface problem \sep arbitrary
%Lagrangian-Eulerian (ALE) mapping \sep $H^1$-projection \sep mixed
%finite element \sep optimal error estimates \sep stability analysis.
%\end{keyword}
%\end{frontmatter}

\setlength\abovedisplayskip{3.5pt}
\setlength\belowdisplayskip{3.5pt}
\renewcommand{\baselinestretch}{1.0}


\maketitle

\vspace{-20pt}

\section{Introduction}
In this paper, we consider the problem of interactions between the
free viscous fluid flow and a deformable elastic structure, which
gives rise to a rich variety of physical phenomena with applications
in many fields of science and engineering, such as the vibration of
rotating turbine blades impacted by the fluid flow, the response of
bridges and tall buildings to winds, the floating parachute wafted
by the air current, \revblue{}and\revblack{} the blood flow through arteries that are made up
of a deformable {\revblue{}\origblue{}hyperelastic medium.\revblack{}}
These problems are often referred to as fluid-structure interactions (FSI);
see \cite{Wang;Sun2016,Takizawa2011b,Chakrabarti2005,Dowell2001,Seo2013,Loon2005,Turek.S;Hron.J2010a,Turek.S;Hron.J2006a}. %Bazilevs.Y;Takizawa.K;Tezduyar.T2013a,Dowell2001,Morand.H;Ohayon.R1995a,Chakrabarti2005}).
The incompressible Navier--Stokes equations, defined in Eulerian
coordinates, are frequently used to describe fluid motion. To define
the structural motion, the linear elasticity model or
neo-Hookean-type material models in Lagrangian coordinates are employed; see \cite{Li;Borja;Regueiro2004}. Generally, FSI
problems involve the coupling of motion and stress. Current major numerical
approaches to solve FSI problems are distinguished by their methods
of handling the interface conditions along the moving interface and
by their strategies for managing the mesh in the fluid region.

Due to their {superior} accuracy {and convenience for implementation}, body-fitted mesh methods have
become a reliable numerical approach for solving unsteady moving
domain/interface problems including FSI, provided that the moving
mesh -- which adapts to the moving boundary/interface over time --
can be efficiently generated. In this context, the arbitrary
Lagrangian--Eulerian (ALE) method
\cite{Hirth.C;Amsden.A;Cook.J1974a,
Hughes.T;Liu.W;Zimmermann.T1981a, Huerta.A;Liu.W1988a,
Nitikitpaiboon.C;Bathe.K1993a, 2010a} has emerged as the most
popular one among body-fitted mesh methods due to its high
feasibility and fidelity, where the mesh at the interface is
continuously adjusted to be shared by both the fluid and structure,
thereby naturally satisfying the interface conditions of FSI within
a finite element space tailored to the interface.
%as sketched in (\ref{eq:stokes2-1}) and (\ref{eq:stokes2-2}).

The convergence of ALE-based finite element methods (ALE-FEM) for
time-dependent partial differential equations (PDEs) in evolving
domains has been studied in many articles. When the velocity of the
moving boundary/interface {is} prescribed, stability analysis of
ALE-FEM for parabolic equations was provided in
\cite{Formaggia1999}, optimal-order error estimates in $ L^{2}(0,T;
H^{1}) $ norm were given in \cite{Gastaldi2001}, and optimal-order
error estimates in $ L^{\infty}(0,T; L^{2}) $ norm were established
in \cite{gawlik2015unified,Li-Xia-Yang-2023}.
%These results were established for high-order curved evolving mesh. The optimal-order error estimates in $ L^{\infty}(0,T;L^{2}) $ norm, with flat evolving simplices in the interior and curved simplices exclusively on the boundary, were proved in \cite{Li-Xia-Yang-2023} utilizing the standard iso-parametric element in \cite{lenoir1986optimal}.
We also refer to \cite{Elliott-Ranner-2021} and \cite{Edelmann-2022} for a unified framework of ALE evolving FEMs and an ALE method with harmonically evolving mesh, respectively. For the Stokes equations, suboptimal convergence rates in $ L^{\infty}(0,T;H^{1}) $ and $ L^{\infty}(0,T;L^{2}) $ were given in \cite{Martin2009}, and optimal convergence rate in $ L^{\infty}(0,T;L^2) $ was established in \cite{rao2023convergence} recently.

However, {\revblue{}\origblue{}very little\revblack{} work has been done} when the moving
boundary/interface is driven by the solutions of PDEs in the domain.
This is the case of FSI problems and many other related free
boundary/interface problems, as well as shape optimization problems
and surface evolution under geometric curvature flows. Optimal-order
convergence in $ L^{\infty}(0,T;H^{1}) $ of evolving FEM for surface
evolution under geometric curvature flows {\revblue{}\origblue{}was\revblack{}} established in
\cite{KLL-2019,kovacs2021convergent,hu2022evolving,elliott2022numerical}
by utilizing a matrix-vector framework introduced in
\cite{KLLP-2017} for analyzing the errors in approximating
surface-driven surface evolution problems. For discussions on the
convergence of finite element methods for curve evolution, readers
are referred to articles
\cite{dziuk1994convergence,m2017approximations,pozzi2023convergence,barrett2017numerical,ye2021convergence}.
Besides, optimal-order convergence in $ L^{\infty}(0,T;H^{1}) $ of
an ALE-FEM for boundary evolution under a gradient flow arising from
shape optimization problems was obtained in \cite{Gong-Li-Rao}, and
optimal-order convergence in $ L^{\infty}(0,T;H^{1}) $ of an ALE-FEM
for the sharp interface model of two-phase Navier-Stokes equations
was established in \cite{limaqiu2024}.

%
%In the past few decades, ALE-based finite element methods (ALE-FEM)
%have been proposed and analyzed for parabolic equations in a moving
%domain \cite{Gastaldi2001,Formaggia1999} with optimal-order error
%estimates in $H^1$ norm, for Stokes equations in moving domains
%\cite{Martin2009} with suboptimal convergence rate in $H^1$ and
%$L^2$ norms.
%However, an optimal-order convergence
%in $L^2$ norm has not been proved because the discrete ALE mapping
%is not involved in the classical $H^1$ projection.
%Recently, the errors of semi- or fully discrete ALE-FEMs for an FSI problem were analyzed in  \cite{LeeXu2016,LeeXu2016a} without considering the approximation errors of the ALE mesh motion and interface motion.
%%and the optimal error estimate in
%%$L^2$-norm is not obtained due to the absence of the
%%$H^1$-projection technique in their error analyses. {\color{red} Add
%%more literatures about the recent progress on theoretical analyses
%%of ALE-FEM for interface problems.}
%Hence, error analysis of ALE-FEMs for the FSI problems, by considering the approximation errors of ALE mesh motion and interface motion, is still missing.

Recently,
%the error analyses of splitting schemes and loosely coupled schemes for FSI problems on fixed domain were given in \cite{fernandez2016convergence} and \cite{burman2022fully}, respectively.
the errors of semi- or fully discrete ALE-FEMs for FSI problems were
analyzed in \cite{LeeXu2016,LeeXu2016a} without considering the
errors in approximating the interface motion. To the best of our
knowledge, the only proof of convergence of ALE-FEMs for FSI
problems with a moving interface was given in
\cite{legendre2008convergence} for rigid structures which can be
modeled by ordinary differential equations instead of PDEs.
{\revblue{}\origblue{}The rigid-body problem still requires sufficiently
small ALE geometric errors in $W^{1,\infty}$. The\revblack{} finite-dimensional
translation and rotation \revblue{}parameters control these errors through the
corresponding ALE construction, without a displacement inverse
estimate. For the two-dimensional rigid-body ALE construction in
\cite{legendre2008convergence}, this geometric step does not exclude
$k=1$ with an inf-sup stable velocity--pressure pair, such as the MINI
element. For a general elastic interface, however, an
$O(h)$ displacement error in $H^1$ need not give a small
interface-gradient error in $L^\infty$. Thus the rigid-body
geometric estimates cannot be used directly to close the geometric
induction for the elastic $k=1$ case on the basis
of first-order $H^1$ error estimates alone\revblack{}.} Consequently, a
comprehensive error analysis of ALE-FEMs for FSI problems that
addresses the errors in approximating the interface motion, with
elastic structures which need to be modeled by PDEs instead of ODEs,
is still lacking.

The objective of this paper is to establish the optimal-order
convergence in $L^\infty(0,T;H^1)$ of a monolithic fully discrete
ALE-FEM with evolving mesh for a dynamic FSI problem with an unknown
interface evolution driven by the solution of FSI problem. In
particular, the errors of fluid velocity and structural displacement
in $ L^{\infty}(0,T;H^{1}) $ norm and the error of pressure in
$L^{\infty}(0,T;L^{2}) $ norm are proved to be $ O (\tau + h^k) $
{with $ \tau $ being the temporal step size and $ h $ the mesh size}
for a semi-implicit Euler scheme with a high-order evolving mesh
ALE-FEM described in \cite{Elliott-Ranner-2021}, using a mixed
finite element method with $ P_k $--$ P_{k-1}$--\revblue{}$P_k\ {
\origblue{}(k\ge2)} $\revblack{} elements for velocity, pressure and structural
displacement, respectively. This is achieved by designing an initial
correction that improves the order of convergence in the error
analysis of the developed ALE-FEM for the presented FSI problem,
utilizing the matrix-vector formulation techniques developed in
\cite{KLLP-2017} for analyzing the errors in approximating
solution-driven interface evolution in the FSI problem, as well as a
mathematical induction which guarantees that the errors in
approximating the evolving domain (including the unknown interface)
will be uniformly bounded and sufficiently small when $ \tau $ and $
h $ are small enough and $ \tau = o (h^\frac{d}{2}) $.

{\origblue{}The structure of this paper is organized as follows: we present a
FSI model and its original weak form in Section 2. Then,
we define the ALE mapping, ALE-based weak formulation of the FSI
problem, as well as the fully discrete ALE-FEM in Section 3. We prove the consistency estimates of the scheme in Section 4. Some preliminary lemmas and the stability estimates are {\revblue{}\origblue{}presented\revblack{}} in Section 5. In Section 6, we conduct a rigorous proof for the stability.
%We conduct a rigorous optimal error analysis for the developed fully
%discrete scheme in Section 4.
Numerical experiments are carried out
in Section 7 to validate the theoretical results. Finally, the
concluding remarks and future work are given in Section 8.}

\section{Model description}
\label{section:model} 
\begin{figure}[htbp]
    \centering
\includegraphics[height=6cm]{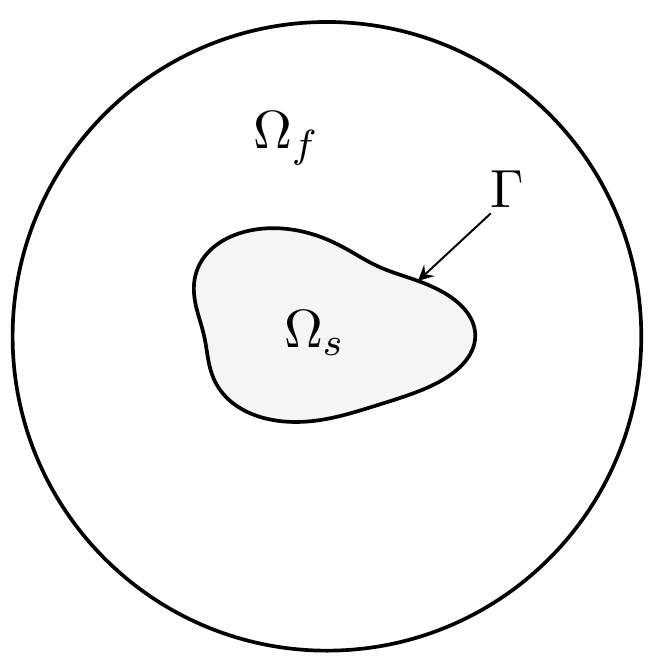}
\caption{Domain of fluid and structure\revblue{}. {\origblue{}A
smooth structural inclusion labeled as $\Omega_s$ is surrounded by
the fluid labeled as $\Omega_f$ inside a circular outer}
{\origblue{}boundary; and the closed fluid--structure interface
$\Gamma=\partial\Omega_s$.}\revblack{}}
    \label{fig:domain}
%\par\smallskip
%{\small\justifying\noindent \textbf{Alt text:} An
%irregular solid inclusion labeled as $\Omega_s$ is surrounded by the
%fluid labeled as $\Omega_f$ inside a circular outer boundary. An
%arrow points to the closed fluid--solid interface $\Gamma$.
%\par}
\end{figure}

We consider the motion of a viscous fluid and
an elastic structure in a bounded domain $\Omega
(t)\subset\mathbb{R}^d\ (d=2,3)$ separated by a smooth interface
$\Gamma(t)$ which is the common boundary of the fluid domain
$\Omega_f(t)$ and structural domain $\Omega_s(t)$ at every time
$t\in[0,T]$, i.e., $ \Omega (t)=\Omega_f(t)\cup\Gamma(t)\cup
\Omega_s(t),\ \Omega_f(t)\cap \Omega_s(t) = \emptyset,\
\overline\Omega_f(t)\cap \overline\Omega_s(t) = \Gamma(t)$. Hence,
the interface $\Gamma(t)$ moves along with the fluid and structure,
as shown in Figure \ref{fig:domain}. {\revblue{}\origblue{}We consider the
case of immersed structure: $\Omega_f(t)$ is connected, and
$\Gamma(t)=\partial\Omega_s(t)$ is a closed interface disjoint from
the outer boundary $\partial\Omega(t)$ for all $t\in[0,T]$.\revblack{}}
%which moves with a given velocity field $w(\cdot,t)$ defined on $\Omega$.
%\begin{figure}[hbt]
%\begin{center}
% \includegraphics[height=3cm]{immersed.png}
% \hspace{1cm}
% \includegraphics[height=3cm]{ddm.png}
%\end{center}
%\caption{Two schematic domain decompositions divided by the
%interface $\Gamma(t)$: (1) the immersed case (left); (2) the
%back-to-back case (right).}\label{fig:domain}
%\end{figure}
For example, we are interested in the coupling between the
incompressible fluid and the elastic material, where the fluid
motion is defined in the current/Eulerian description, while the
structure motion is defined in the initial/Lagrangian description.
%We assume that, at every time $t\in[0,T]$, the domain $\Omega$ is
%separated by the interface $\Gamma(t)$ into two subdomains
%$\Omega_i(t)\subset \Omega$, $i=1,2$, occupied by fluid and
%structure, respectively, with the following relations:
%$$
%\Omega=\Omega_1(t)\cup\Gamma(t)\cup \Omega_2(t),\quad
%\Omega_1(t)\cap \Omega_2(t) = \emptyset,\quad
%\overline\Omega_1(t)\cap \overline\Omega_2(t) = \Gamma(t) .
%$$
%%The subdomains $\Omega_1(t)$ and $ \Omega_2(t)$ represent the regions occupied by a viscous fluid and an elastic structure, respectively.

{\revblue{}\origblue{}We use $\nabla$ for spatial derivatives with respect to
the Eulerian coordinates in the fluid subdomain. We use
$\widehat\nabla$ for derivatives with respect to reference
coordinates, namely the Lagrangian coordinates in $\Omega_s(0)$ and
the initial fluid coordinates in $\Omega_f(0)$, including derivatives
of the ALE map $X_f$. The same convention applies to the
corresponding discrete subdomains.\revblack{}}

{ The motion map
$X(x,t):\Omega_s(0) \times \mathbb{R}^+\rightarrow \mathbb{R}^{d}$ of the structural domain with $ \Omega_s (t) = X (\Omega_s (0), t) $} is generated by the
structural displacement {$u (x,t) : \Omega_s(0) \times \mathbb{R}^+\rightarrow \mathbb{R}^{d}$}, and is defined as
$$
X(x,t)=x+u(x,t),\quad
\mbox{for}\,\,\, x\in \Omega_s(0).
$$
The corresponding
deformation gradient tensor and its Jacobian are defined as
\revblue{}$F(x,t)={\origblue{}\widehat\nabla} X(x,t)$\revblack{} and $J(x,t)=\det(F(x,t))$, respectively, for
$x\in\Omega_s(0)$. The fluid and structure motions are governed by
a coupled system of partial differential equations (PDEs) as shown
below.

The fluid motion is described by the following incompressible
Navier--Stokes equations with respect to its velocity
{$v :\bigcup_{t\in (0,T]} \Omega_f(t)\times \{t\}\rightarrow\mathbb{R}^d$ and pressure
$p:\bigcup_{t\in (0,T]} \Omega_f(t)\times \{t\}\rightarrow\mathbb{R}$} for $t\in[0,T]$,
    \begin{subequations}\label{FSPSI_model_f}
    \begin{align}
    %\left\{ \begin{aligned}
    \revblue{}\rho_f\Big(\dfrac{\partial v}{\partial t} + v\cdot\nabla v\Big) - \nabla\cdot \sigma_f\revblack{} &\revblue{}=\rho_f
    g_f,\revblack{}
    &&\revblue{}\text{in}\ \bigcup_{t\in (0,T]} \Omega_f(t)\times \{t\}, \label{FSPSI_model_f_a}\revblack{}\\
    \revblue{}\nabla\cdot v\revblack{}&\revblue{}=0,\revblack{} &&\revblue{}\text{in}\ \bigcup_{t\in (0,T]} \Omega_f(t)\times \{t\},\revblack{} \\
    %v&=0 && \text{on}\ \bigcup_{t\in (0,T]}[\partial\Omega_1(t)\backslash\Gamma(t)]_D\times \{t\} \\
    {\revblue{}\origblue{}v\revblack{}} &{\revblue{}\origblue{}= 0\revblack{}}\revblue{},\revblack{} && {\revblue{}\origblue{}\text{on}\ \bigcup_{t\in [0,T]}(\partial \Omega_f (t)\backslash \Gamma (t))\times \{t\}\revblack{}}\revblue{},\revblack{} \\
    {\revblue{}\origblue{}v(\cdot,0)\revblack{}}&\revblue{}=v_0,\revblack{} &&\revblue{}\text{in}\ \Omega_f(0),\revblack{}
    %\end{aligned}\right.
    \end{align}
    \end{subequations}
where $\sigma_f$ is the stress tensor of fluid, defined by
    \begin{align} \label{constitution-1}
    \sigma_f&= -p I+2\mu_f\bD( v)
    \quad\mbox{with}\quad \bD(v):=\frac12(\nabla v+\left(\nabla v\right)^\top),
    \end{align}
with $\rho_f$ and $\mu_f$ being the density and viscosity of fluid,
respectively. {\revblue{}\origblue{}The homogeneous velocity condition on the outer boundary $\partial\Omega_f(t)\setminus\Gamma(t)$ in \eqref{FSPSI_model_f} is chosen for simplicity of presentation; under the Neumann boundary condition we expect that the proof can also be carried out in a similar way.\revblack{}}

The motion of elastic structure is described by the following linear
elasticity equations with respect to its displacement
$u$,% for $t\in[0,T]$,
    \begin{subequations}\label{FSPSI_model_s}
    \begin{align}
   % \left\{ \begin{aligned}
    \revblue{}\rho_s\dfrac{\partial^2 u}{\partial t^2} - {\origblue{}\widehat\nabla}\cdot \sigma_s\revblack{} &\revblue{}= \rho_s
    g_s,\revblack{}
    &&\revblue{}\text{in}\ \bigcup_{t\in (0,T]} \Omega_s(0)\times \{t\},\label{FSPSI_model_s_a}\revblack{} \\
    %\phi&=0 && \text{on}\ \bigcup_{t\in (0,T]}[\partial\Omega_2(0)\backslash\Gamma(0)]_D\times \{t\} \\
     %\sigma_2 \hat n&= 0, && \text{on}\ \bigcup_{t\in (0,T]}[\partial\Omega_2(0)\backslash\Gamma(0)]_N\times \{t\}, \\
     {\revblue{}\origblue{}u(\cdot,0)\revblack{}}&\revblue{}=0,\revblack{} &&\revblue{}\text{in}\ \Omega_s(0),\revblack{}\\
 {\revblue{}\origblue{}\frac{\partial u}{\partial t}(\cdot,0)\revblack{}}&\revblue{}=w_{0},\revblack{} && \revblue{}\text{in}\
\Omega_s(0), \label{FSPSI_model_s_3d}\revblack{}
     %\end{aligned}\right.
    \end{align}
    \end{subequations}
where $ w_0 $ agrees with $ v_0 $ on the initial interface $ \Gamma
(0) $, $\sigma_s$ is the stress tensor of elastic structure, defined
by
\begin{align} \revblue{}\label{constitution-2}
\sigma_s\revblack{}&\revblue{}=2\mu_s\epsilon(u)+\lambda_s{\origblue{}(\widehat\nabla\cdot u)}I
    \quad\mbox{with}\quad
    \epsilon(u):=\frac12({\origblue{}\widehat\nabla} u+({\origblue{}\widehat\nabla} u)^\top),\revblack{}
\end{align}
with $\rho_s$, $\mu_s$ and $\lambda_s$ being the density, shear
modulus, and Lam\'e constant of the elastic structure, respectively.
%$\hat n$ denotes the unit normal vector on $\partial\Omega_2(0)$ including $\Gamma(0)$.

The fluid and elastic structure are coupled through the interface,
satisfying the following interface conditions:
\begin{subequations}\label{FSPSI_model_i}
    \begin{align}
    %\left\{ \begin{aligned}
    v \circ X &= \partial_t  u
    &&\text{on}\,\,\, \Gamma(0)\times [0,T],\label{FSPSI_model_i_a} \\
    %\phi&=0 && \text{on}\ \bigcup_{t\in (0,T]}[\partial\Omega_2(0)\backslash\Gamma(0)]_D\times \{t\} \\
    J (\sigma_f\circ X) F^{-\top} \hat n &=\sigma_s \hat n &&\text{on}\,\,\, \Gamma(0)\times [0,T],\label{FSPSI_model_i_b}
    %\end{aligned}\right.
    \end{align}
    \end{subequations}
where $\hat n$ denotes the unit normal vector on $\Gamma(0)$.

Due to the Piola transformation \cite[\textsection 2.3, Definition 2
and Lemma 2]{richter2010finite}, the following relations hold:
\begin{align} \label{ic-1}
\int_{\Gamma(t)} \sigma_f n \cdot \eta
=\int_{\Gamma(t)}  n \cdot \sigma_f \eta
=\int_{\Gamma(0)}  \hat n \cdot JF^{-1}(\sigma_f\circ X) (\eta\circ X)
&=\int_{\Gamma(0)}  J(\sigma_f\circ X) F^{-\top}\hat n \cdot  (\eta\circ X) \\
&= \int_{\Gamma(0)}  \sigma_s \hat n \cdot  (\eta\circ X) .\notag
\end{align}
This guarantees that, by testing \eqref{FSPSI_model_f_a} with
$\eta\in H^1(\Omega_f (t))^d$ \revblue{}satisfying
$\eta=0$ on $\partial\Omega_f(t)\setminus\Gamma(t)$\revblack{} and testing
\eqref{FSPSI_model_s_a}
with $\xi\in H^1(\Omega_s (0))^d$, the interface terms from
integration by parts are cancelled under the compatibility condition
$\xi=\eta\circ X$ on $\Gamma(0)$.

Accordingly, the solutions of
\eqref{FSPSI_model_f}--\eqref{FSPSI_model_i} satisfy the following
weak formulation for $t\in(0,T]$: Find $v, u$
and $p$ satisfying
\eqref{FSPSI_model_i_a} such that
    \begin{align}\revblue{}\label{weak-form}\revblack{}
    &\revblue{}\int_{\Omega_f(t)} \rho_f\Big(\dfrac{\partial v}{\partial t} + v\cdot\nabla v\Big)\cdot\eta
    + \int_{\Omega_f(t)} \Big( 2\mu_f \bD(v):\bD(\eta) - p \nabla\cdot\eta \Big)
    + \int_{\Omega_f(t)} \nabla\cdot v q\revblack{}\\
    &\revblue{}\quad\,
    + \int_{\Omega_s(0)} \rho_s \dfrac{\partial^2 u}{\partial t^2} \cdot\xi
    + \int_{\Omega_s(0)} {\origblue{}\Big(2\mu_s\epsilon(u):\epsilon(\xi)+\lambda_s(\widehat\nabla\cdot u)(\widehat\nabla\cdot \xi)\Big)} \notag\revblack{}\\
    &\revblue{}=\int_{\Omega_f(t)} \rho_fg_f\cdot\eta + \int_{\Omega_s(0)}
    \rho_sg_s\cdot\xi, \notag\revblack{}
    \end{align}
    \revblue{}for every $ \eta\in H^1(\Omega_f (t))^d$, $\xi\in H^1(\Omega_s (0))^d$, $q\in L^2(\Omega_f(t))$,
    where $\eta=0$ on $\partial\Omega_f(t)\setminus\Gamma(t)$ and
    $\xi=\eta\circ X$ on $\Gamma(0)$.\revblack{}

Note that the first interface condition, \eqref{FSPSI_model_i_a},
says that the fluid and structure moves with the same velocity on
the interface. Thus the interface moves with the same velocity as
well. If we use the same notation of the flow map for the elastic
structure to denote the flow map for the interface by
$X(\cdot,t):\Gamma(0)\rightarrow \Gamma(t)$, then
    \begin{align}\label{interface-velocity}
    &\partial_tX = v\circ X \quad\mbox{on}\,\,\,\Gamma(0) \times (0,T] .
    \end{align}
This equation determines the location of the interface {\revblue{}\origblue{}$\Gamma(t)=X(\Gamma(0),t)$\revblack{}} and consequently determines the fluid region $\Omega_f(t)$.

\section{ALE mapping and ALE weak formulation for fully-discrete scheme}\label{ALE_definition}
Assume that the solution $ u $ is smooth. We introduce a velocity field denoted by $w(X(x,t),t)$
that serves as a piecewise smooth extension of the structure's
velocity, $
\partial_{t} u\circ X^{-1}$, from $\Omega_s(t)$ to $\Omega (t)$. This extension
is achieved by defining $w$ as a harmonic function within
$\Omega_f(t)$ while $w\circ X=\partial_t u$ in
$\Omega_s(0)$, and subject to the following boundary conditions:
\begin{align}\label{wvelocity}
- \Delta w = 0 \; \; \text{in}\; \; \Omega_{f}(t),\; \; \; \; w =
0\; \; \text{on}\; \; \partial \Omega_{f}(t)\backslash \Gamma (t),
\; \; w =v \; \; \text{on}\; \; \Gamma (t).
\end{align}
Thus $w$ is smooth in both subdomains $\Omega_f(t)$ and
$\Omega_s(t)$\revblue{}. Here $w_0$\revblack{} denotes the initial \revblue{}structural velocity in
\eqref{FSPSI_model_s_3d}, and $w(\cdot,0)$ is its piecewise smooth
extension defined above\revblack{}.
%i.e., smooth in both subdomains $\Omega_1(t)$ and $\Omega_2(t)$. The finite element approximation of $w$ is used to generate an evolving mesh that fits the motion of the interface.
%For example, we can extend $v$ from the interface $\Gamma(t)$ to harmonic functions in the fluid region $\Omega_1(t)$ and the structure region $\Omega_2(t)$, respectively, and use the corresponding discrete harmonic finite element extensions to generate an evolving mesh that fits the motion of the interface. We
We denote the piecewise smooth diffeomorphic flow map, generated by
the piecewise smooth vector field $w$, as $X(\cdot, t): \Omega (0)
\rightarrow \Omega (t)$ that is defined by
\begin{equation}
\partial_tX(x,t)=w(X(x,t),t),\qquad
\revblue{}X(x,0)=x,\revblack{}
\quad\mbox{for }x\in\Omega(0).
\end{equation}
with $\Omega_i(t)=X(\Omega_i(0), t)$ for $i=f,s$ and \revblue{}$\Gamma(t)=X(\Gamma(0),t)$.
{\origblue{}We write $X_f(\cdot,t)=X(\cdot,t)|_{\Omega_f(0)}$ for the fluid ALE map.}\revblack{}
%The corresponding deformation gradient tensor and its Jacobian are defined as $F_X(x,t)=\nabla X(x,t)$ and $J_X(x,t)=\det(F_X(x,t))$, respectively, for $x\in\Omega(0)$.

Let $\Omega_h(0)$ be a triangulated domain approximating $ \Omega
(0) $, with possibly curved isoparametric mesh fitting the smooth
interface $\Gamma(0)$, where the subscript $h$ denotes the mesh
size. {The specific definition of such a possibly curved
isoparametric mesh fitting the smooth interface $\Gamma(0)$ can be
found in \cite{lenoir1986optimal}.} Therefore,
$\Omega_h(0)=\Omega_{f,h}(0)\cup\Gamma_h(0)\cup\Omega_{s,h}(0)$,
where each $\Omega_{i,h}(0)$, $ i = f,s $,  is a triangulated
high-order isoparametric finite element domain that serves as an
approximation of $\Omega_i(0)$ for $i=f,s$. The set of simplices in
the triangulation/partition at $t=0$ is denoted by $\mathscr{K}(0) =
\mathscr{K}_f (0) \cup \mathscr{K}_s (0)$, where $ \mathscr{K}_i (0)
$, $ i = f,s $, is the triangulation/partition of $ \Omega_{i,h}(0)
$ for $ i = f,s $. {\revblue{}\origblue{}For the Lagrangian formulation of
the structural equation, we write $\Omega_{s,h}=\Omega_{s,h}(0)$.\revblack{}}

\subsection{ALE mapping and weak formulation}
\label{section:ALE-map-WF}

In this subsection, we introduce a
weak formulation based on numerically computed ALE mapping $
X_{f,h}(\cdot,t)\in S_{h}^{k}(\Omega_{f,h}(0)) $ and ALE
mesh velocity $w_h(\cdot,t)$.

We denote by $\mathscr{K}_f(t)$ the set of potentially curved
simplices at time $t$, which results from the initial simplices
under the ALE mapping, i.e.,
$\mathscr{K}_f(t)=\{X_{f,h}(K,t):K\in\mathscr{K}_f(0)\}$. Furthermore, we
designate $\Omega_{f,h}(t)$ as the finite element domain determined by
$\mathscr{K}_f(t)$. Let $ \hat{K} $ denote the reference simplex. For each $ K \in \mathscr{K}_f (t) $, there is a $ k $-th order {\revblue{}\origblue{}vector-valued polynomial map\revblack{}} $ F_K : \hat{K} \to K $ that maps $ \hat{K} $ onto $ K $. The spaces of vector-valued and scalar-valued finite element
functions in $\Omega_{f,h}(t)$ are represented as:
\begin{align*}
     \revblue{}S_h^k(\Omega_{f,h}(t))\revblack{} &\revblue{}:=\{\eta_h\in C^0(\Omega_{f,h}(t))^d: \eta_h \circ F_K\in {\mathbb P}^k(\hat K)^d \,\,\mbox{for all}\,\,  K\in\mathscr{K}_f(t)\} ,\revblack{}\\
     \revblue{}Q_h^r(\Omega_{f,h}(t))\revblack{} &\revblue{}:= \{q_h \in C^0 (\Omega_{f,h}(t)): q_{h} \circ F_K \in {\mathbb P}^{r}(\hat K) \,\,\mbox{for all}\,\,  K\in\mathscr{K}_f(t) \},\quad r\in\{k-1,k\}.\revblack{}
\end{align*}
where \revblue{}${\mathbb P}^r(\hat K)$\revblack{} denotes the space of polynomials on
\revblue{}$\hat K$ of degree at most $r$\revblack{}.

The subspace of $ S_h^k (\Omega_{f,h}(t)) $ incorporating zero boundary condition on $ \partial \Omega_{f,h} (t)  $ is denoted as $\mathring S_h^k(\Omega_{f,h}(t))$, {and the subspace of $ S_h^k (\Omega_{f,h}(t)) $ incorporating zero boundary condition on $ \partial \Omega_{f,h} (t) \setminus \Gamma_h (t) $ is denoted as $\dot S_h^k(\Omega_{f,h}(t))$.}
Similarly, the space of vector-valued finite element functions in
$\Omega_{s,h}$ is denoted as $ S_h^k(\Omega_{s,h})$, while its subspace with zero boundary condition is
designated as $\mathring S_h^k(\Omega_{s,h})$. Finally, approximate
interface and subdomain can be expressed as follows:
$$\revblue{}\Gamma_{h}(t) = X_{f,h}(\Gamma_{h}(0),t), \; \; \Omega_{f,h}(t)=X_{f,h}(\Omega_{f,h}(0),t) \quad\mbox{for}\,\,\, t\in[0,T] .\revblack{} $$

There exists \revblue{}an {\origblue{}orientation-preserving
bi-Lipschitz}\revblack{} mapping
$\Phi_h^0:\Omega_h(0)\to\Omega(0)$ that maps
$\Gamma_h(0)$ to $\Gamma(0)$; see
\cite[Section 5.1]{lenoir1986optimal}.
\revblue{}This lift fixes every degree-$k$
Lagrange node of the initial isoparametric mesh, i.e.,
$\Phi_h^0(a)=a$ for every degree-$k$ Lagrange node
$a$ of $\mathscr K(0)$.\revblack{}
\revblue{}Since $F_K\in\mathbb P^k(\hat K)^d$, this nodal
property implies
\[
I_h^*(0)\mathrm{id}=\mathrm{id}
\quad\text{on }\Omega_{f,h}(0).
\]
\revblack{}
It satisfies the following estimate:
\begin{align}\label{phih0id}
    \| \Phi_h^0 - \text{id} \|_{L^{\infty}(\Omega_{h}(0))} + h\| \Phi_h^0 - \text{id} \|_{W^{1,\infty}(\Omega_{h}(0))} \le C h^{k+1}.
\end{align}
By using the map $\Phi_h^0$, we define the interpolation operator $I_h^*(0):C^0(\Omega_f(0))\rightarrow S_h^k(\Omega_{f,h}(0))$ as follows:
$$
\revblue{}I_h^*(0)\varphi = I_{\hat K}(\varphi\circ\Phi_{h}^0 \circ F_K) \circ F_K^{-1}
\quad\forall\, K\in \mathscr{K}_f(0) ,\revblack{}
$$
where $I_{\hat K}$ denotes the standard Lagrange interpolation
operator \revblue{}in\revblack{} the flat simplex $\hat K$. The interpolation has the
following standard approximation property:

\begin{align}\revblue{}\label{initial_interpolation}\revblack{}
    &\revblue{}\| I_h^* (0)\varphi - \varphi \circ\Phi_h^0 \|_{L^{2}(\Omega_{f,h}(0))} + h \| \nabla ({\origblue{}I_h^*(0)} \varphi - \varphi\circ\Phi_h^0 ) \|_{L^{2}(\Omega_{f,h}(0))} \le C h^{k+1}\|\varphi\|_{H^{k+1}(\Omega_f(0))},\revblack{}
\end{align}
for any function \revblue{}${\origblue{}\varphi \in H^{k+1}(\Omega_f(0))}$\revblack{}.

The ALE mapping $X_{f,h}(\cdot,t)$ is chosen to be the flow map generated by a mesh velocity $w_h(\cdot,t)$:
\begin{align}\label{ALE-Xh}
\partial_t X_{f,h}=w_h\circ X_{f,h}\quad\mbox{in}\,\,\,\Omega_{f,h}(0)\times(0,T],
\end{align}
where $w_h$ is a discrete harmonic finite element function in the
numerically computed subdomain $\Omega_{f,h}(t)$ with boundary
condition matching the discrete velocity of the
fluid/structure, $v_h=\partial_t u_h\circ X_{f,h}^{-1}$, on
the numerically computed interface $\Gamma_h(t)$, i.e.,
\begin{align}\label{ALE-wh}
\begin{aligned}
\int_{\Omega_{f,h}(t)} \nabla w_h : \nabla\chi_h &= 0, &\forall\,\chi_h\in \mathring S_h^k(\Omega_{f,h}(t)), \\
w_h&=v_h,&\mbox{on}\,\,\,\Gamma_h(t), \\
w_h&=0,&\mbox{on}\,\,\,\partial\Omega_{f,h}(t)\backslash \Gamma_h (t).
\end{aligned}
\end{align}
\revblue{}For any function $\psi:\bigcup_{t\in[0,T]}
\Omega_{f,h}(t)\times\{t\} \rightarrow\mathbb{R}$, we define its\revblack{}
discrete material derivative \revblue{}$\partial_{t,h}^{\bullet}$\revblack{} using the
numerical ALE mapping \revblue{}$X_{f,h}(\cdot,t)$ by\revblack{}
%\begin{eqnarray}%{\label{ale:dev}}
%\partial_{t,*}^\bullet \psi (x,t) = \frac{\d}{\d t} \psi (X_h^*(\hat x,t),t) \quad\mbox{at}\,\,\, x=X_h^*(\hat x,t)\in \Omega_{1,h}^*(t) \; \; \text{for}\; \; \hat{x} \in \Omega_{1,h}^{*}(0) .
%\end{eqnarray}
%$$
%\Downarrow
%$$
\begin{align*}
    \partial_{t,h}^\bullet \psi (x,t)
= \frac{\d}{\d t} \psi (X_{f,h}(\xi,t),t) \quad\mbox{at}\,\,\,
x=X_{f,h}(\xi,t)\in \Omega_{f,h}(t) \; \; \text{for}\; \; \xi \in
\Omega_{f,h}(0) .
\end{align*}

We define the FEM
weak formulation based on the ALE mapping and the corresponding
evolving mesh as follows: Find \revblue{}$v_h\in \dot S_h^k(\Omega_{f,h}(t))$\revblack{},
$p_h\in Q_h^{k-1}(\Omega_{f,h}(t))$ and $u_h\in
S_h^k(\Omega_{s,h})$ such that $\partial_t u_h = v_h \circ X_{f,h}$ on $\Gamma_h(0)$ and
\begin{align}\revblue{}\label{weak-form-3}\revblack{}
    &\revblue{}\int_{\Omega_{f,h}(t)} \rho_f\Big(\partial_{t,h}^\bullet v_h + (v_h-w_h)\cdot\nabla v_h\Big)\cdot\eta_h
    + \int_{\Omega_{f,h}(t)} \Big( 2\mu_f \bD(v_h):\bD(\eta_h) - p_h \nabla\cdot\eta_h \Big)\revblack{}  \\
    & \revblue{}+ \int_{\Omega_{f,h}(t)}q_h \nabla \cdot v_{h}
    +  \int_{\Omega_{s,h}} \rho_s \dfrac{\partial^2 u_h}{\partial t^2} \cdot\xi_h
    + \int_{\Omega_{s,h}}{\origblue{}\Bigl(} 2\mu_s\epsilon(u_h):\epsilon(\xi_h)+\lambda_s({\origblue{}\widehat\nabla}\cdot u_h) ({\origblue{}\widehat\nabla}\cdot \xi_h){\origblue{}\Bigr)} \notag\revblack{}\\
    \revblue{}=\revblack{}&\revblue{}\int_{\Omega_{f,h}(t)} \rho_fg_f\cdot\eta_h + \int_{\Omega_{s,h}}
    \rho_sg_s\cdot\xi_h,
    \qquad\forall\, t\in(0,T] ,\notag\revblack{}
\end{align}
for test functions \revblue{}$\eta_h\in {\origblue{}\dot S_h^k}(\Omega_{f,h}(t))$\revblack{}, $q_h\in
Q_h^{k-1}(\Omega_{f,h}(t))$ and $\xi_h\in S_h^k(\Omega_{s,h})$
satisfying the condition $\eta_h\circ
X_{f,h}(\cdot,t)=\xi_h$ on $\Gamma_h (0)$. { Note that equations \eqref{ALE-Xh}, \eqref{ALE-wh} and \eqref{weak-form-3} are coupled.}

{\revblue{}\origblue{}Since $u(\cdot,0)=0$, the interface condition \eqref{FSPSI_model_i_b} at $t=0$ gives $\sigma_f(\cdot,0)n=0$ on $\Gamma(0)$. Its normal component determines the boundary value of $p(\cdot,0)$ on $\Gamma(0)$ used below, while its tangential component, $(2\mu_f\bD(v_0)n)_\tau=0$ on $\Gamma(0)$, is a compatibility condition on the initial velocity $v_0$ (it is satisfied by $v_0=0$ in Section~7). Both follow from the continuity of the exact solution at $t=0$ assumed in Theorem~\ref{main_theorem}.\revblack{}}
Taking the divergence of equation \eqref{FSPSI_model_f_a}, we derive
the pressure equation at time $ t = 0 $, which is expressed as:
%\begin{subequations}
\begin{align}\revblue{}\label{eq_pressure_initial}
    - \Delta p(\cdot,0) = \rho_f \nabla v_0: \nabla v_0^{\top} - \rho_{f} \nabla \cdot g_{f},  \quad\text{in}\revblack{} & \revblue{}\; \; \Omega_{f}(0),\revblack{} \\
    {\revblue{}\origblue{}\partial_n p(\cdot,0) = (\mu_f\Delta v_0+\rho_f g_f(\cdot,0))\cdot n\revblack{}} \revblue{}\; \; \text{on}\revblack{} & \revblue{}\; \; \partial\Omega_f(0)\backslash\Gamma(0), \notag\revblack{} \\
    \revblue{}p(\cdot,0)  = 2 \mu_{f} n^{\top} \mathbb D (v_0)  n
     \; \; \text{on}\revblack{} & \revblue{}\; \;
    \Gamma(0). \notag\revblack{}
    %{\color{red}\text{ Question: I see we choose a zero initial condition for
    %the structural displacement in (3c),}\notag}\\
    %{\color{red}\text{then the above
    %boundary condition doesn't need to be added here, is it right?}\notag}\\
    %{\color{red}\text{Otherwise, the correction term }
    %\vartheta (\eta_{h}) \text{ needs to be changed below.}\notag}
\end{align}
%\end{subequations}
To solve this elliptic equation, we can employ standard finite element methods of order $k-1$ and $k$. The solutions obtained through these methods are represented as $\bar{p}_{h}(\cdot,0)\in
Q_{h}^{k-1}(\Omega_{f,h}(0))$ and $\hat{p}_{h}(\cdot,0) \in
Q_{h}^{k}(\Omega_{f,h}(0))$, respectively. Utilizing the standard
error estimates for the elliptic equation, we have the following
inequalities (this was proved in \cite{lenoir1986optimal} for the isoparametric FEM in curved domains):
\begin{subequations}\label{error_estimate_initial_pressure}
\begin{align}
    &\| \bar{p}_{h}(\cdot,0) - p(\cdot,0) \circ\Phi_h^0 \|_{L^{2}(\Omega_{f,h}(0))} + h \| \nabla (\bar{p}_{h}(\cdot,0) - p(\cdot,0)\circ\Phi_h^0 ) \|_{L^{2}(\Omega_{f,h}(0))} \le C h^{k},\\
    &\| \hat{p}_{h}(\cdot,0) - p(\cdot,0)\circ\Phi_h^0 \|_{L^{2}(\Omega_{f,h}(0))} + h \| \nabla (\hat{p}_{h}(\cdot,0) - p(\cdot,0)\circ\Phi_h^0) \|_{L^{2}(\Omega_{f,h}(0))} \le C h^{k+1}.
\end{align}
\end{subequations}

{\revblue{}\origblue{}To obtain optimal-order error estimates, we introduce a single\revblack{} time-independent correction \revblue{}as in \cite{kovacs2021convergent,hu2022evolving}. The modified\revblack{} spatially semi-discrete scheme \revblue{}is\revblack{}}
    \begin{align}\revblue{}\label{weak_form_modified}\revblack{}
    &\revblue{}\int_{\Omega_{f,h}(t)} \rho_f\Big(\partial_{t,h}^\bullet v_h + (v_h-w_h)\cdot\nabla v_h\Big)\cdot\eta_h
    + \int_{\Omega_{f,h}(t)} \Big( 2\mu_f \bD(v_h):\bD(\eta_h) - p_h \nabla\cdot\eta_h \Big)\revblack{} \\
    & \revblue{}+ \int_{\Omega_{f,h}(t)}q_h \nabla \cdot v_{h}
    +  \int_{\Omega_{s,h}} \rho_s \dfrac{\partial^2 u_h}{\partial t^2} \cdot\xi_h
    + \int_{\Omega_{s,h}}{\origblue{}\Bigl(} 2\mu_s\epsilon(u_h):\epsilon(\xi_h)+\lambda_s({\origblue{}\widehat\nabla}\cdot u_h) ({\origblue{}\widehat\nabla}\cdot \xi_h){\origblue{}\Bigr)} \notag\revblack{}\\
        \revblue{}=\revblack{} & \revblue{}\int_{\Omega_{f,h}(t)} \rho_fg_f\cdot\eta_h + \int_{\Omega_{s,h}} \rho_sg_s\cdot\xi_h + \vartheta_f (\eta_{h})
    \qquad\forall\, t\in(0,T] ,\notag\revblack{}
    \end{align}
for test functions \revblue{}$\eta_h\in {\origblue{}\dot S_h^k}(\Omega_{f,h}(t))$\revblack{}, $q_h\in
Q_h^{k-1}(\Omega_{f,h}(t))$ and $\xi_h\in S_h^k(\Omega_{s,h})$
satisfying the condition $\eta_h\circ
X_{f,h}(\cdot,t)=\xi_h$ on $\Gamma_h(0)$, where the correction
term $ \vartheta_f (\eta_{h}) $ is defined as
%\begin{subequations}
\begin{align}\label{correction_term}
    \vartheta_f (\eta_{h}) := & \int_{\Omega_{f,h}(0)}\Big( 2\mu_f \mathbb D (I_{h}^*(0)v_0):\mathbb D (\eta_h \circ X_{f,h}(\cdot,t)) - \bar{p}_{h}(\cdot,0) \nabla \cdot (\eta_{h}\circ X_{f,h}(\cdot,t)) \Big) \\
    & + \int_{\Omega_{f,h}(0)}(\mu_f I_{h}^*(0)\Delta v_0 - \nabla \hat{p}_{h}(\cdot,0)) \cdot (\eta_h\circ X_{f,h}(\cdot,t)).\notag
    %\vartheta_s (\xi_h) := & \int_{\Omega_{s,h}}\Big(2 \mu_s \epsilon (I_h^* u_0):\epsilon(\xi_h) + \lambda_s (\nabla \cdot I_h^* u_0)(\nabla \cdot \xi_h ) + (I_h^* \nabla \cdot\sigma_s (\cdot, 0))\cdot \xi_h\Big).
\end{align}
%\end{subequations}
Note that $ \vartheta_f (\eta_{h}) $ solely relies on the nodal values of $ \eta_{h} $ without additional dependence on time $ t $.
{\origblue{}We \revblue{}next establish its discrete $H^{-1}$ estimate.  Let
$\hat\eta_h=\eta_h\circ X_{f,h}(\cdot,t)$ and let
$\hat\eta_h^\ell=\hat\eta_h\circ(\Phi_h^0)^{-1}$ be its lift to
$\Omega_f(0)$. Then $\hat\eta_h\in \dot S_h^k(\Omega_{f,h}(0))$, and
$\hat\eta_h^\ell$ vanishes on the outer boundary. Since
$u(\cdot,0)=0$, the structural stress vanishes at $t=0$, and the
interface traction condition gives $\sigma_f(\cdot,0)n=0$ on
$\Gamma(0)$. Integration by parts therefore gives\revblack{}
\begin{align}\revblue{}\label{identit-t=0}
     \int_{\Omega_f(0)} \big( 2\mu_f \bD(v_0):\bD(\hat\eta_h^\ell) - p \nabla\cdot \hat\eta_h^\ell \big)
    + \int_{\Omega_f (0)} (\mu_f \Delta v_0 - \nabla p) \cdot \hat\eta_h^\ell = 0 .\revblack{}
\end{align}
\revblue{}Adding and subtracting the corresponding pullbacks of $v_0$ and
$p(\cdot,0)$, we decompose the correction term as\revblack{}
\begin{align}\revblue{}\label{va_consistency_error_1}\revblack{}
    &\revblue{}\vartheta_f (\eta_{h})\revblack{}  \\
    \revblue{}=\revblack{} &  \revblue{}\int_{\Omega_{f,h}(0)}\Bigl( 2\mu_f \big(\mathbb D (I_{h}^{*}(0)v_0) - \mathbb D (v_0\circ \Phi_h^0)\big):\mathbb D (\hat{\eta}_h ) + (p\circ \Phi_h^0 - \bar{p}_{h}) \nabla \cdot \hat{\eta}_{h}\Bigr) \notag\revblack{}\\
    &\revblue{}+ \int_{\Omega_{f,h} (0)} \mu_f \big(I_h^*(0) \Delta v_0 - (\Delta v_0)\circ \Phi_h^0\big)\cdot \hat{\eta}_h - \int_{\Omega_{f,h}(0)} \big(\nabla \hat{p}_{h} - (\nabla p) \circ \Phi_h^0\big) \cdot \hat{\eta}_h \notag\revblack{}\\
    &\revblue{}+ \int_{\Omega_{f,h}(0)}\Bigl( 2\mu_f \mathbb D (v_0\circ \Phi_h^0):\mathbb D (\hat{\eta}_h ) - p \circ \Phi_h^0 \nabla \cdot \hat{\eta}_{h}\Bigr) \notag\revblack{}\\
    &\revblue{}+ \int_{\Omega_{f,h}(0)}\big(\mu_f (\Delta v_0)\circ \Phi_h^0 - (\nabla p)\circ \Phi_h^0\big) \cdot \hat{\eta}_h . \notag\revblack{}
\end{align}
\revblue{}The first four integrals are bounded by
$Ch^k\|\hat\eta_h\|_{H^1(\Omega_{f,h}(0))}$: the first two by
\eqref{initial_interpolation} and
\eqref{error_estimate_initial_pressure}, the third by the $O(h^k)$ interpolation error of $\Delta v_0\in W^{k,\infty}(\Omega_f(0))^d$ (this uses $v_0\in W^{k+2,\infty}$), and the fourth by \eqref{error_estimate_initial_pressure} together with the chain rule and \eqref{phih0id}. Since
$\hat\eta_h\circ(\Phi_h^0)^{-1}$ vanishes on the outer boundary,
\eqref{identit-t=0} applies to it, and the domain-perturbation estimate
\cite[Lemma~8.1]{KLLP-2017} bounds the last two integrals by the same
quantity. Hence $\|\va_f\|_{*,-1}\le Ch^k$, where the discrete $H^{-1}$ norm $\|\cdot\|_{*,-1}$ is defined in Section~\ref{section:stability}.\revblack{}}

%When $ \eta_{h} \in S_{h}^{k}(\Omega_{1,h}(t)) $, it is known that $ \eta_h \circ X_h (\cdot,t) \in S_{h}^{k}(\Omega_{1,h}(0)) $. We can derive the following estimate for the correction term:
%\begin{align*}
%    \vartheta_1 (\eta_{h}) \le C h^{k}  \| \eta_{h} \circ X_{h}(\cdot,t) \|_{H^{1}(\Omega_{1,h}(0))} \le C h^{k} \| \nabla X_{h}(\cdot,t)^{-1} \|_{L^{\infty}(\Omega_{1,h}(t))}^{1+d/2}  \| \eta_{h} \|_{H^{1}(\Omega_{1,h}(t))} .
%\end{align*}
%Combining the above estimates, we can obtain the estimates of $ \vartheta_1 (\eta_h) $ and $ \vartheta_2 (\xi_h) $ as follows:
%\begin{align}\label{estimate_correction_term_negative}
%    \vartheta_1 (\eta_h) \le C h^k \| \eta_h \|_{H^{1}(\Omega_{1,h}(t))}, \quad \vartheta_2 (\xi_h) \le C h^k \| \xi_h \|_{H^{1}(\Omega_{2,h}(0))}.
%\end{align}

It \revblue{}is\revblack{} worth emphasizing that the ALE mapping $X_{f,h}(\cdot,t)$ is
contingent upon the velocity field $w_h$, and this velocity field is
dependent on the numerical solution $v_h$ on $\Gamma_h(t)$.
Consequently, the dynamic evolution of the mesh, as determined by
equations \eqref{ALE-Xh}--\eqref{ALE-wh}, is intricately coupled
with the finite element solutions of \eqref{weak_form_modified}.

\subsection{Fully-discrete scheme}\label{section:fully-discrete}
We proceed to fully discretize the spatially semi-discrete weak formulation \eqref{weak_form_modified} by employing the semi-implicit Euler scheme for temporal discretization. Throughout this study, the superscript $ n $ \revblue{}denotes\revblack{} the time level $ t_n $. % we denote time levels as $ t_{n-1} $ and $ t_{n} $ with superscripts $ n - 1 $ and $ n $, respectively.
%Specifically, within the structural domain, we exclusively reference $ \Omega_{2,h}(0) $, which we henceforth denote simply as $ \Omega_{2,h} $.

We denote by $X_{f,h}^n:\Omega_{f,h}(0)\rightarrow\mathbb{R}^d$ the flow map which determines the fluid region $\Omega_{f,h}^n=X_{f,h}^n(\Omega_{f,h}(0))$ at time $t_n$, and denote by $\mathscr{K}_f^n=\{X_{f,h}^n(K):K\in\mathscr{K}_f(0)\}$ the triangulation of $\Omega_{f,h}^n$. For each $ K \in \mathscr{K}_f^n$, there is a unique {\revblue{}\origblue{}vector-valued polynomial map\revblack{}} of degree $\le k$, denoted by $ F_K : \hat{K} \to K $, which maps the flat reference simplex $ \hat{K} $ one-to-one and onto $ K $. The spaces of vector-valued and scalar-valued finite element
functions in $\Omega_{f,h}^n$ are represented as:
\begin{align*}
     S_h^k(\Omega_{f,h}^n) &:=\{\eta_h\in C^0(\Omega_{f,h}^n)^d: \eta_h \circ F_K\in {\mathbb P}^k(\hat K)^d \,\,\mbox{for all}\,\,  K\in\mathscr{K}_f^n\} ,\\
     Q_h^{k-1}(\Omega_{f,h}^n) &:= \{q_h \in C^0 (\Omega_{f,h}^n): q_{h} \circ F_K \in {\mathbb P}^{k-1}(\hat K) \,\,\mbox{for all}\,\,  K\in\mathscr{K}_f^n \}.
\end{align*}
We define the pull back operator $ P_h^{m,n}:C^0(\Omega_{f,h}^m) \to C^0 (\Omega_{f,h}^n) $ as follows:
\begin{align}\label{pull_back_ope}
    P_h^{m,n}\chi_h^m = \chi_h^m \circ X_{f,h}^m \circ (X_{f,h}^n)^{-1} \quad\mbox{for}\,\,\, \chi_h^m \in C^0 (\Omega_{f,h}^m).
\end{align}

Let $ \dot u_{h}^{n} $ represent the numerical approximation of $
\partial_t u (\cdot, t_n) $.
{\revblue{}\origblue{}We initialize $\dot u_h^0$ by the nodal finite element
interpolant of $w_0$ in $\Omega_{s,h}$, i.e., $\dot u^0_h=I^*_{s,h}w_0$ (see the definition of $I^*_{s,h}$ in Section \ref{section:convergence}). We set $u_h^0=0$,
$X_{f,h}^0=\mathrm{id}$ and $v_h^0=I_h^*(0)v_0$. Since $w_0=v_0$ on $\Gamma(0)$, the traces of $\dot u_h^0$ and $v_h^0\circ X_{f,h}^0=v_h^0$ on $\Gamma_h^0$ coincide, so the interface constraint imposed on the trial functions below also holds at $n=0$.
For the error analysis, we assume that the initial velocity
interpolant satisfies the discrete compatibility condition\revblack{}
\[
\revblue{}\int_{\Omega_{f,h}^0}q_h\nabla\cdot I_h^*(0)v_0=0
\qquad\forall q_h\in Q_h^{k-1}(\Omega_{f,h}^0).\revblack{}
\]
\revblue{}This holds in particular for $v_0=0$. The discretization of
initial velocities that do not satisfy this condition is not
considered here.\revblack{}} The fully-discrete scheme
is formulated as follows: Given $ X_{f,h}^{n-1} \in
S_{h}^{k}(\Omega_{f,h}^0) $, \revblue{}$ v_h^{n-1} \in {\origblue{}\dot S}_h^k
(\Omega_{f,h}^{n-1}) $\revblack{}, $ \dot u_h^{n-1} \in S_{h}^{k}(\Omega_{s,h})
$, and $ u_h^{n-1} \in S_{h}^{k}(\Omega_{s,h}) $, seek \revblue{}$ w_h^{n-1}
\in {\origblue{}\dot S}_{h}^{k}(\Omega_{f,h}^{n-1}) $\revblack{}, $ X_{f,h}^{n} \in
S_{h}^{k}(\Omega_{f,h}^0) $, \revblue{}$ v_{h}^{n} \in {\origblue{}\dot S}_{h}^{k}(\Omega_{f,h}^{n}) $\revblack{}, $ p_h^n \in Q_h^{k-1}(\Omega_{f,h}^n)
$, \revblue{}$ \dot u_{h}^{n} \in S_{h}^{k}({\origblue{}\Omega_{s,h}}) $, and
$ u_{h}^{n} \in S_{h}^{k}({\origblue{}\Omega_{s,h}}) $\revblack{} satisfying $
\dot u_{h}^{n}=v_h^n\circ X_{f,h}^{n} $ on \revblue{}$
\Gamma_h^{\origblue{}0} $\revblack{} and the following equations:

\begin{subequations}\label{fully_scheme}
\begin{align}
    &\revblue{}\int_{\Omega_{f,h}^{n-1}} \nabla w_{h}^{n-1} : \nabla \chi_h =  0,\; \; w_{h}^{n-1} =  v_{h}^{n-1}\; \;\text{on} \; \; \Gamma_{h}^{n-1} ,\; \;w_{h}^{n-1} =  0 \; \; \text{on} \; \; \partial \Omega_{f,h}^{n-1}\backslash \Gamma_h^{n-1} ,\label{fully_scheme_a}\revblack{}\\[5pt]
    &\revblue{}\frac{X_{f,h}^{n} -  X_{f,h}^{n-1}}{\tau} = w_{h}^{n-1}\circ X_{f,h}^{n-1},\label{fully_scheme_b}\revblack{}\\[5pt]
    & \revblue{}\int_{\Omega_{f,h}^{n}}\rho_f \Big(\frac{v_{h}^{n} - P_h^{n-1,n}v_{h}^{n-1}}{\tau} + P_h^{n-1,n}(v_{h}^{n-1} - w_{h}^{n-1}) \cdot \nabla v_{h}^{n}\Big) \cdot \eta_h \label{fully_scheme_c}\revblack{} \\
      &\revblue{}\quad\,  + \int_{\Omega_{f,h}^{n}} 2\mu_f \mathbb{D}(v_{h}^{n}):\mathbb{D}(\eta_h) + \int_{\Omega_{f,h}^{n}}{\origblue{}\Bigl(} q_{h} \nabla \cdot v_{h}^{n} - p_{h}^{n} \nabla \cdot \eta_h{\origblue{}\Bigr)} \notag\revblack{}\\
      &\revblue{}\quad\, + \int_{\Omega_{s,h}}{\origblue{}\Bigl(} \rho_s \frac{\dot u_{h}^{n} - \dot u_{h}^{n-1}}{\tau} \cdot \xi_h + 2\mu_s \epsilon (u_{h}^{n}) : \epsilon (\xi_h) + \lambda_s ({\origblue{}\widehat\nabla} \cdot u_{h}^{n}) ({\origblue{}\widehat\nabla} \cdot \xi_h){\origblue{}\Bigr)} \notag\revblack{}\\
    &\revblue{}= \int_{\Omega_{f,h}^{n}}\rho_f g_f^{n} \cdot \eta_h + \int_{\Omega_{s,h}} \rho_s g_{s}^{n} \cdot \xi_h + \vartheta_f (\eta_h), \notag\revblack{}\\[5pt]
    & \revblue{}\frac{u_{h}^{n} - u_{h}^{n-1}}{\tau} = \dot u_{h}^{n}, \label{fully_scheme_d}\revblack{}
\end{align}
\end{subequations}
for any test functions $ \chi_h \in \mathring S_{h}^{k}(\Omega_{f,h}^{n-1}), q_h \in Q_{h}^{k-1} (\Omega_{f,h}^{n}), \eta_h \in \dot S_{h}^{k}(\Omega_{f,h}^{n}) $ and $ \xi_h \in S_{h}^{k}(\Omega_{s,h}) $ that satisfy condition $ \eta_h \circ X_{f,h}^{n} = \xi_h $ on the interface $ \Gamma_h^{0} $. The flow map $ X_{f,h}^{n} $ can be solved from the first two equations \eqref{fully_scheme_a} and \eqref{fully_scheme_b}. Then the domain $ \Omega_{f,h}^{n} $ is defined as $ X_{f,h}^{n}(\Omega_{f,h}^{0}) $. And from equations \eqref{fully_scheme_c} and \eqref{fully_scheme_d}, we can finally obtain $ v_{h}^{n}, p_{h}^{n} ,\dot u_{h}^{n}$ and $ u_{h}^{n} $.

\subsection{Convergence of the ALE evolving FEM}
\label{section:convergence}

We are now ready to present the main result of this article, which demonstrates the convergence of the ALE evolving FEM for the studied problem \eqref{FSPSI_model_f}--\eqref{interface-velocity}, as shown in Theorem \ref{main_theorem}.
% \iffalse
% The proof of Theorem \ref{main_theorem} is based on energy
% estimates. The choice of test functions in energy estimates is the
% same to the standard problem in fixed domain. However, there are
% numerous details in the estimations to deal with terms related to
% domain evolution, which does not significantly affect the framework
% of the proof, but makes the proof very complicated. Hence, in order
% to make the proof clearer, in the energy estimate we focus on how to
% choose the test functions in the equations and get the results
% directly. The details of these procedures will be put in Appendix.
% \fi
\revblue{}Before stating the theorem, we fix the interpolation notation used in
its statement. Set\revblack{}
\[
\revblue{}X_{f,h}^*(\cdot,t)=I_h^*(0)X_f(\cdot,t),\qquad
\Omega_{f,h}^*(t)=X_{f,h}^*(\Omega_{f,h}(0),t),\revblack{}
\]
\revblue{}and define\revblack{}
\[
\revblue{}\Phi_{f,h}^*(\cdot,t)
=X_f(\cdot,t)\circ\Phi_h^0\circ
\bigl(X_{f,h}^*(\cdot,t)\bigr)^{-1}.\revblack{}
\]
\revblue{}Since $X_f(\cdot,0)=\mathrm{id}$ and
$I_h^*(0)\mathrm{id}=\mathrm{id}$, it follows that
\[
X_{f,h}^{*,0}=\mathrm{id}=X_{f,h}^0,
\qquad
\Omega_{f,h}^*(0)=\Omega_{f,h}(0).
\]
\revblack{}
\revblue{}For $r\in\{k-1,k\}$, let $I_{f,h}^r(t)$ denote the isoparametric
Lagrange interpolant of degree $r$ on $\Omega_{f,h}^*(t)$. For
$K(t)=X_{f,h}^*(K,t)$, set
$F_{K(t)}=X_{f,h}^*(\cdot,t)\circ F_K$. The interpolant is defined by\revblack{}
\[
\revblue{}\left.I_{f,h}^r(t)z\right|_{K(t)}
=
\left[
 I_{\hat K}^r
 \bigl(z\circ\Phi_{f,h}^*(\cdot,t)\circ F_{K(t)}\bigr)
\right]\circ F_{K(t)}^{-1}.\revblack{}
\]
\revblue{}Here $I_{\hat K}^r$ is the standard degree-$r$ Lagrange interpolant
on $\hat K$. The interpolation is applied componentwise to vector fields. We write
$I_h^*(t)=I_{f,h}^k(t)$ and
$I_{p,h}^*(t)=I_{f,h}^{k-1}(t)$. On the fixed structural mesh, define
$I_{s,h}^*:C^0(\Omega_s(0))^d\to S_h^k(\Omega_{s,h})$ by\revblack{}
\[
\revblue{}\left.I_{s,h}^*z\right|_K
=
\left[
 I_{\hat K}^k
 \bigl(z\circ\Phi_h^0\circ F_K\bigr)
\right]\circ F_K^{-1},
\qquad K\in\mathscr K_s(0).\revblack{}
\]
\revblue{}We then set\revblack{}
\[
\revblue{}\begin{aligned}
v_h^*(\cdot,t)&=I_h^*(t)v(\cdot,t),&
w_h^*(\cdot,t)&=I_h^*(t)w(\cdot,t),\\
p_h^*(\cdot,t)&=I_{p,h}^*(t)p(\cdot,t),&
u_h^*(\cdot,t)&=I_{s,h}^*u(\cdot,t),
\end{aligned}\revblack{}
\]
\revblue{}and use the superscript $n$ to denote evaluation at $t_n$. For example,
$X_{f,h}^{*,n}=X_{f,h}^*(\cdot,t_n)$ and
$v_h^{*,n}=v_h^*(\cdot,t_n)$.\revblack{}

\begin{thm}\label{main_theorem}
    \origblue{}{\revblue{}\origblue{}For the immersed configuration described in
    Section~\ref{section:model}, let $d\in\{2,3\}$ and $k\ge2$.
    Assume\revblack{} the \revblue{}discretely divergence-free initialization specified
    in Section~\ref{section:fully-discrete}, and that the interface conditions \eqref{FSPSI_model_i} hold at $t=0$; since $u(\cdot,0)=0$, the latter means $\sigma_f(\cdot,0)n=0$ on $\Gamma(0)$, a compatibility condition on $v_0$ and $p(\cdot,0)$ used in \eqref{eq_pressure_initial} and \eqref{identit-t=0}.}
    {\revblue{}\origblue{}Assume that $\partial\Omega(0)$ and $\Gamma(0)$ are of class $C^{k+2}$ and that the initial triangulations form a shape-regular, quasi-uniform family of degree-$k$ isoparametric meshes constructed as in \cite{lenoir1986optimal}.
    Suppose that an exact solution exists on $[0,T]$ with\revblack{}
    \begin{align*}
    \revblue{}v\circ X_f\revblack{}&\revblue{}\in C^3(\revblack{}[\revblue{}0,T\revblack{}]\revblue{};W^{k+1,\infty}(\Omega_f(0))^d),\revblack{}\\
    \revblue{}p\circ X_f\revblack{}&\revblue{}\in C^2(\revblack{}[\revblue{}0,T\revblack{}]\revblue{};W^{k+1,\infty}(\Omega_f(0))),\revblack{}\\
    \revblue{}u\revblack{}&\revblue{}\in C^4(\revblack{}[\revblue{}0,T\revblack{}]\revblue{};W^{k+1,\infty}(\Omega_s(0))^d),\revblack{}\\
    \revblue{}X_f\revblack{}&\revblue{}\in C^3(\revblack{}[\revblue{}0,T\revblack{}]\revblue{};W^{k+1,\infty}(\Omega_f(0))^d),\revblack{}
    \end{align*}
    \revblue{}and $v_0\in W^{k+2,\infty}(\Omega_f(0))^d$. The compositions with $X_f$ are taken at each time. Since $w\circ X_f=\partial_tX_f$, these assumptions also give $w\circ X_f\in C^2([0,T];W^{k+1,\infty}(\Omega_f(0))^d)$.
    Assume that $X_f(\cdot,t)$ is an orientation-preserving, uniformly bi-Lipschitz diffeomorphism fixing the outer boundary, with inverse
    $X_f(\cdot,t)^{-1}:\Omega_f(t)\to\Omega_f(0)$ and\revblack{}
    \[
    \revblue{}\sup_{t\in[0,T]}\|X_f(\cdot,t)^{-1}\|_{W^{k+1,\infty}(\Omega_f(t))}\le C,
    \qquad \det\widehat\nabla X_f(x,t)\ge c>0.\revblack{}
    \]
    \revblue{}The constants in these bounds are uniform on $[0,T]$. Assume also that the body forces admit extensions\revblack{}
    \[
    \revblue{}g_f\in C^2(\revblack{}[\revblue{}0,T\revblack{}]\revblue{};W^{3,\infty}(U_f)^d),
    \qquad g_s\in C^2(\revblack{}[\revblue{}0,T\revblack{}]\revblue{};W^{1,\infty}(U_s)^d),\revblack{}
    \]
    \revblue{}where $U_f$ is a fixed open neighborhood of $\bigcup_{t\in[0,T]}\overline{\Omega_f(t)}$ and $U_s$ is a fixed open neighborhood of $\overline{\Omega_s(0)}$.\revblack{}}
    % , satisfying the following estimates uniformly for $t\in[0,T]: $
    % \begin{align}\label{bd-X-Xinv}
    % \max_{t\in[0,T]} (\| X_{f}(\cdot,t) \|_{W^{k+1,\infty}(\Omega_{f}(0))} + \| X_{f}(\cdot,t)^{-1}\|_{W^{k+1,\infty}(\Omega_{f}(t))}) \le C .
    % \end{align}
Then there exist positive constants $h_0$ and $C_0$ {\origblue{}(depending on \revblue{}$T$, the physical coefficients, the stated geometry and regularity bounds, and the initial mesh regularity, but not on $h$ or $\tau$)\revblack{}} such that the following error estimate holds when $ \tau = o (h^{\frac{d}{2}}) $ and $h\le h_0${\rm:}
    \begin{align}\label{main_result}
        & \max_{1\le n\le [T/\tau]}
        \big( \| X_{f,h}^n - X_{f,h}^{*,n} \|_{H^{1} (\Omega_{f,h}^0)} + \| u_{h}^n -u_{h}^{*,n} \|_{H^{1}(\Omega_{s,h})} \notag\\
        &\hspace{50pt} + \| v_{h}^n \circ X_{f,h}^n - v_{h}^{*,n}\circ X_{f,h}^{*,n} \|_{H^{1}(\Omega_{f,h}^0)}  \\
        &\hspace{50pt} + \| p_{h}^n\circ X_{f,h}^n - p_{h}^{*,n}\circ X_{f,h}^{*,n} \|_{L^{2}(\Omega_{f,h}^0)} + \| w_{h}^{n}\circ X_{f,h}^{n} - w_{h}^{*,n}\circ X_{f,h}^{*,n} \|_{H^{1}(\Omega_{f,h}^0)} \big) \notag\\
        & \le C_0(\tau + h^{k}).\notag
    \end{align}
\end{thm}

{\revblue{}\origblue{}These are sufficient regularity assumptions for the analysis on $[0,T]$. No additional smallness condition is imposed on the initial data or body forces. The smallness conditions concern $h$ and $\tau$, with thresholds depending on the stated bounds.}

{\revblue{}\origblue{}The triangle inequality and isoparametric interpolation
give the same $C(\tau+h^k)$ bound in \eqref{main_result} for the
exact quantities. Here
$X_f(\cdot,t_n)$ and $u(\cdot,t_n)$ are composed with $\Phi_h^0$,
and $v(\cdot,t_n)$, $p(\cdot,t_n)$ and $w(\cdot,t_n)$ with
$X_f(\cdot,t_n)\circ\Phi_h^0$, so all norms remain on the initial
discrete domains. The added interpolation errors are $O(h^k)$
in $H^1$ for the degree-$k$ variables and in $L^2$ for the
pressure interpolant of degree $k-1$, uniformly in $n$.\revblack{}}

The rest of this paper is devoted to the proof of Theorem \ref{main_theorem}, which consists of the consistency estimates and the stability estimates presented in \revblue{}Section \ref{section:consistency} and in Sections {\origblue{}\ref{section:stability}--\ref{section:proof-prop}}\revblack{}, respectively.

\section{Consistency estimates}\label{section:consistency}

\subsection{Interpolated ALE mapping and interpolated evolving mesh}

We \revblue{}recall\revblack{} the interpolated ALE mapping
\revblue{}$X_{f,h}^*(\cdot,t)=I_h^*(0){\origblue{}X_f}(\cdot,t)$\revblack{} to be the piecewise polynomial
interpolation of the piecewise smooth mapping \revblue{}${\origblue{}X_f}(\cdot,t):\Omega_f
(0)\rightarrow\Omega_f (t)$\revblack{}. Then we define the
interpolated interface and subdomains as,
$$
\Gamma_h^*(t) = X_{f,h}^*(\Gamma_{h}(0),t)
 \,\,\,\mbox{and}\,\,\,
\Omega_{f,h}^*(t)=X_{f,h}^*(\Omega_{f,h}(0),t) \quad\mbox{for}\,\,\,
 t\in[0,T].
$$

\begin{figure}[htp]
    \centering
    \subfigure[{\origblue{}Interpolated mesh}]{\resizebox{0.48\textwidth}{!}{\includegraphics[height=3cm]{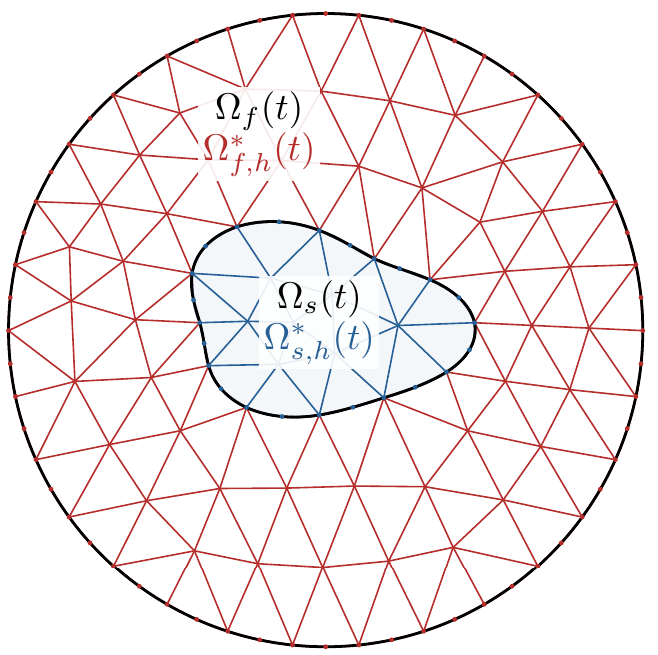}}}
\hspace{.2cm}
    \subfigure[{\origblue{}Computed mesh}]{\resizebox{0.48\textwidth}{!}{\includegraphics[height=3cm]{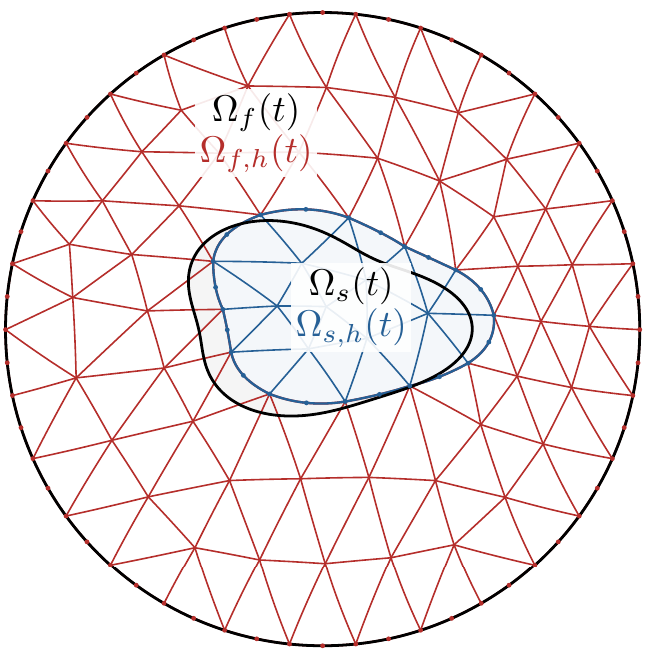}}}
\caption{{\revblue{}\origblue{}Exact, interpolated,\revblack{} and
\revblue{}computed fluid and structural subdomains and corresponding
triangular meshes: red for the fluid\revblack{} mesh\revblue{}, blue
for the structural mesh, with the exact boundaries shown in black.
(a): boundary nodes lie on the exact curves; (b): the computed
interface is displaced away} {\revblue{}\origblue{}from the exact
interface, while the outer boundary remains fixed.\revblack{}
}}\label{figure_dif}
%\par\smallskip
%{\small\justifying\noindent \textbf{Alt text:} Two
%panels compare interpolated and computed triangular meshes with the
%exact boundaries shown in black. Fluid elements are red and
%structural elements are blue. In the left panel, boundary nodes lie
%on the exact curves. In the right panel, the computed interface is
%displaced away from the exact interface, while the outer boundary
%remains fixed.
%\par}
\end{figure}

%{\color{red}Figure \ref{figure_dif} is not consistent with Figure \ref{fig:domain}. No solid is inside the fluid domain in Figure \ref{figure_dif}. We had better use the same domain in Figure \ref{figure_dif} as Figure \ref{fig:domain}.}
{\revblue{}\origblue{}Figure \ref{figure_dif} compares the exact and
approximate fluid and structural subdomains, where the black curves
delimit the fluid subdomain $\Omega_f(t)$ and the structural
subdomain $\Omega_s(t)$ with corresponding meshes shown in red for
the fluid and in blue for the structure as $\Omega_{i,h}^*(t)$ on
the left panel and $\Omega_{i,h}(t)$ on the right panel for $i=f,s$.
For visualization only, the structural\revblack{} mesh in Figure\revblue{}~\revblack{}\ref{figure_dif}(b)
\revblue{}is fitted to the computed fluid interface so that the two displayed
meshes fill the entire $\Omega$. This auxiliary mesh is not used in the
fully discrete scheme, whose structural equations are posed on the fixed
Lagrangian mesh $\Omega_{s,h}$.\revblack{} %In (a), boundary nodes lie on the exact curves.
%In (b), the interface is displaced, while the outer boundary remains fixed.
}

Correspondingly, we denote by $\mathscr{K}_f^*(t)$ the set of possibly
curved simplices at time $t$ as the image of the initial simplices
under the interpolated ALE mapping, i.e.,
$\mathscr{K}_f^*(t)=\{X_{f,h}^*(K,t):K\in\mathscr{K}_f(0)\}$, and denote by $\Omega_{f,h}^*(t)$ the triangulated high-order isoparametric finite element domain with mesh determined by $\mathscr{K}_f^*(t)$. For each $ K \in \mathscr{K}_f^* (t) $, there is a {\revblue{}\origblue{}vector-valued polynomial map\revblack{}} $ F_K : \hat{K} \to K $ of degree $\le k$ mapping $ \hat{K} $ onto $ K $.
The space of vector-valued finite element functions in
$\Omega_{f,h}^*(t)$ is denoted by
$$ \revblue{}S_h^k(\Omega_{f,h}^*(t)) =\{\eta_h\in C^0(\Omega_{f,h}^*(t))^{d}: \eta_h \circ F_K\in{\mathbb P}^k(\hat K)^d\,\,\mbox{for all}\,\,K\in\mathscr{K}_f^*(t)\},\revblack{}
$$
and its subspace with zero boundary condition on \revblue{}$ \partial \Omega_{f,h}^* (t) $\revblack{} is denoted by
$\mathring S_h^k(\Omega_{f,h}^*(t))$, { and its subspace with zero boundary condition on $ \partial \Omega_{f,h}^* (t)\backslash \Gamma_h^* (t) $ is denoted by $ \dot S_h^k(\Omega_{f,h}^*(t)) $.

For a simplex $K\in\mathscr{K}_f(0)$, since $X_{f,h}^*(\cdot,t)$ maps $K$ to \revblue{}$X_{f,h}^*(K,t) \in \mathscr{K}_f^*(t)$\revblack{} and $X_{f,h}^*(\cdot,t)\circ F_K$ is a {\revblue{}\origblue{}vector-valued polynomial map\revblack{}} of degree $\le k$, it follows that $F_{X_{f,h}^*(K,t)} = X_{f,h}^*(\cdot,t) \circ F_K $. This implies that $\eta_h\circ F_{X_{f,h}^*(K,t)} = \eta_h\circ X_{f,h}^*(\cdot,t)\circ F_K$ and therefore the following property holds:
$$
\eta_h\in S_h^k(\Omega_{f,h}^*(t))\,\,\,\mbox{if and only if}\,\,\,\eta_h\circ X_{f,h}^*(\cdot,t)\in S_h^k(\Omega_{f,h}^*(0)).
$$
}
%{\color{red}The notation here is different from the notation in Section \ref{section:ALE-map-WF}, where we define $\dot S_h^k(\Omega_{f,h}(t))$ to be the subspace with zero boundary condition on $ \partial \Omega_{f,h} (t) \backslash \Gamma_h (t) $ instead of $ \partial \Omega_{f,h} (t) $.}
%In the fluid-structure interaction problem, we will always use the vector-valued finite element space $ S_{h}^{k}(\Omega_{h}^{*}(t))^{d} $. When there is no confusion arise in the context, we omit the superscript $ d $ and the vector-valued space $ S_{h}^{k}(\Omega_{h}^{*}(t)) $ is also denoted by $ S_{h}^{k}(\Omega_{h}^{*}(t)) $.
When utilizing the Taylor--Hood finite element method to solve fluid equations, we
also use the following scalar-valued finite element space for
pressure:
$$
Q_h^{k-1}(\Omega_{f,h}^*(t)) =\{q_h\in C^0(\Omega_{f,h}^*(t)): q_h \circ F_K\in{\mathbb P}^{k-1}(\hat K)\,\,\mbox{for all}\,\, K\in\mathscr{K}_f^*(t)\}.
$$

{
In accordance with the mapping $ \Phi_{h}^{0} $ defined above \eqref{phih0id}, \revblue{}recall the\revblack{} Lipschitz continuous mapping $\Phi_{f,h}^*(\cdot,t):\Omega_{f,h}^*(t)\rightarrow\Omega_f(t)$ that maps $\Gamma_h^*(t)$ to $\Gamma(t)$, given by
\begin{align}\revblue{}\label{lift_relation}
    \Phi_{f,h}^{*}(\cdot,t) := {\origblue{}X_f}(\cdot,t)\circ \Phi_{h}^{0}(\cdot)\circ X_{f,h}^{*}(\cdot,t)^{-1}\quad \text{in}\quad \Omega_{f,h}^{*}(t).\revblack{}
\end{align}
The \revblue{}degree-$k$ fluid\revblack{} interpolation operator $I_h^*(t):C^0(\Omega_f(t))\rightarrow S_h^k(\Omega_{f,h}^*(t))$ \revblue{}can equivalently be written\revblack{} as
$$
I_h^*(t)u
= I_{\hat K}(u\circ\Phi_{f,h}^*(\cdot,t) \circ F_{K(t)}) \circ F_{K(t)}^{-1}
\quad\forall\, K(t)\in \mathscr{K}_f^*(t) .
$$
This definition also shows that
$$
\revblue{}(I_h^*(t)u) \circ X_{f,h}^*(\cdot,t)
= I_h^*(0)(u\circ {\origblue{}X_f}(\cdot,t)) .\revblack{}
$$
For the simplicity of notation, we often denote by $I_h^*v$ the abbreviation of $I_h^*(t)v(\cdot,t)$ for a function $v(\cdot,t)\in C^0 (\Omega_f (t))$ when there is no confusion arisen in the context.}
%The interpolation operator $I_h^*(t) : C^0 (\Omega_f (t)) \to S_h^k (\Omega_{f,h} (t))$ can be defined as
%$$
%(I_h^*(t) f)\circ X_{f,h}^*(\cdot,t)= I_h^*(0) (f\circ X_{f,h}^*(\cdot,t)) .
%$$
Since the {\revblue{}\origblue{}fluid velocity\revblack{} $v$ and \revblue{}mesh velocity\revblack{} $w$} match on the
interface $\Gamma(t)$, it follows that their interpolations $I_h^*(t)v$
and \revblue{}$I_h^*(t)w$\revblack{} match on the interpolated interface $\Gamma_h^*(t)$.
\begin{comment}
We define the ALE mapping $X_h(\cdot,t):\Omega_h\rightarrow\Omega_h$
to be a finite element approximation of the piecewise smooth mapping
$X(\cdot,t):\Omega\rightarrow\Omega$ under boundary condition
$X_h(\cdot,t)=\phi_h(\cdot,t)$ on $\Gamma(0)$, and define
$\Omega_{i,h}(t)=X_h(\Omega_{i,h}(0)) $ for $i=1,2$ and $t\in[0,T]$.
Correspondingly, we denote by $\mathscr{K}(t)$ the set of simplices
at time $t$ as the image of the initial simplices under the ALE
mapping, i.e., $\mathscr{K}(t)=\{X_h(K,t):K\in\mathscr{K}(0)\}$, and
denote by $\Omega_h(t)$ the triangulated polygonal domain with mesh
determined by $\mathscr{K}(t)$. The space of vector-valued finite
element functions in $\Omega_h(t)$ is denoted by
$$ S_h^k(\Omega_h(t)) =\{\eta_h\in H^1(\Omega_h(t))^d: \eta_h|_{K}\,\,\mbox{is a polynomial of degree $k$ for every}\,\, K\in\mathscr{K}(t)\} , $$ and its subspace with zero boundary condition is denoted by $\mathring S_h^k(\Omega_h(t))$.
Similarly, the space of vector-valued finite element functions in
$\Omega_{i,h}(t)$ is denoted by $ S_h^k(\Omega_{i,h}(t))$, and its
subspace with zero boundary condition is denoted by $\mathring
S_h^k(\Omega_{i,h}(t))$.
\end{comment}

If we denote by $w_h^*(\cdot,t)=I_h^*(t)w(\cdot,t)$ the interpolated
mesh velocity in the interpolated fluid region $\Omega_{f,h}^*(t)$,
then the following relation holds:
\begin{align*}
    \partial_tX_{f,h}^*(x,t)&=w_h^*(X_{f,h}^*(x,t),t)\quad\mbox{for}\,\,\,
x\in \Omega_{f,h}(0) \supset \Gamma_h(0) .
\end{align*}
{ This is because, at each node of the initial mesh $
\Omega_{f,h}(0) $, the values of $ \partial_t X_{f,h}^* $ and $
w_h^* \circ X_{f,h}^* $ coincide with the exact values of $
\partial_t X_f $ and $ w \circ X_f $, respectively. Consequently, $
\partial_t X_{f,h}^* $ and $ w_h^* \circ X_{f,h}^* $ are equal at
all finite element nodes as they are both finite element functions
\revblue{}in\revblack{} $\Omega_{f,h}(0)$. Due to the finite-dimensional nature of the
finite element function space, if two piecewise polynomial functions
agree at all nodes, they are identical throughout the domain. Hence,
we conclude that $ \partial_t X_{f,h}^* = w_h^* \circ X_{f,h}^* $
holds pointwise in $ \Omega_{f,h}(0) $.}

Based on the interpolated ALE mapping $X_{f,h}^*(\cdot,t)$ and the
interpolated mesh velocity $w_h^*$, we define the ALE time
derivative of a function $\psi:\bigcup_{t\in[0,T]}
\Omega^*_{f,h}(t)\times\{t\} \rightarrow\mathbb{R}$ as
%\begin{eqnarray}%{\label{ale:dev}}
%\partial_{t,*}^\bullet \psi (x,t) = \frac{\d}{\d t} \psi (X_h^*(\hat x,t),t) \quad\mbox{at}\,\,\, x=X_h^*(\hat x,t)\in \Omega_{1,h}^*(t) \; \; \text{for}\; \; \hat{x} \in \Omega_{1,h}^{*}(0) .
%\end{eqnarray}
%$$
%\Downarrow
%$$
\begin{eqnarray}{\label{ale:dev}}
\partial_{t,*}^\bullet \psi (x^*,t)
= \frac{\d}{\d t} \psi (X_{f,h}^*(\xi,t),t) \quad\mbox{at}\,\,\,
x^*=X_{f,h}^*(\xi,t)\in \Omega_{f,h}^*(t) \; \; \text{for}\; \; \xi \in
\Omega_{f,h}(0) .
\end{eqnarray}
 Hence, by applying the chain rule of partial differentiation, one
obtains %$$\partial_{t,*}^\bullet \psi (x,t) = \partial_t\psi(x,t) +
%w_h^*(x,t) \cdot\nabla \psi(x,t) \quad \mbox{for}\,\,\, x\in
%\Omega_{1,h}^*(t) . $$ {\color{red}
%$$
%\Downarrow
%$$
$$\partial_{t,*}^\bullet \psi (x^*,t) = \partial_t\psi(x^*,t) +
w_h^*(x^*,t) \cdot\nabla \psi(x^*,t) \quad \mbox{for}\,\,\, x^*\in
\Omega_{f,h}^*(t) . $$

The finite element nodes of $\Omega_{f,h}^*(t)$ are denoted as $\{\zeta_{f,i}^*(t)\}_{i=1}^{N_{f}}$, and we define the vector $\x_{f}^{*}(t)$ to collect all these nodes as follows:
\begin{align*}
    \x_{f}^{*}(t) = (\zeta_{f,1}^{*}(t), \cdots , \zeta_{f,N_f}^{*}(t)).
\end{align*}
In the vector-valued space $S_{h}^{k}(\Omega_{f,h}^{*}(t))$, the
corresponding finite element basis functions are represented as $
\phi_{f,i}[\x_{f}^{*}(t)] $ for $ 1 \le i \le dN_{f} $. Since $
\phi_{f,i} [\x_{f}^{*}(t)](X_{f,h}^*(\cdot,t)) =
\phi_{f,i}[\x_{f}^*(0)](\cdot) $, these basis functions exhibit a
transport property, which can be expressed as:
\begin{align}\revblue{}\label{transport_property_interpolated}
    \partial_{t,*}^{\bullet} \phi_{f,i}[\x_{f}^{*}(t)] = 0, \quad \text{for}\quad {\origblue{}1} \le i \le d N_{f}.\revblack{}
\end{align}

\iffalse
There exist smooth extensions of $v$ and $u$ from $\Omega_f(t)$ and
$\Omega_s(0)$ to $\mathbb{R}^d$, respectively. To simplify our
notations, we shall continue to refer to these extended functions as
$v$ and $u$ in $\mathbb{R}^d$. We establish the following
standard approximation properties for the Lagrangian interpolation (see \cite{brenner2007mathematical}):
%in $\Omega_{1,h}^*(t)$ and $\Omega_{2,h}$:
\begin{subequations}
\begin{align}
&\| v - I_h^* v\|_{L^\infty(\Omega_{f,h}^*(t))} + h \| v - I_h^* v\|_{W^{1,\infty}(\Omega_{f,h}^*(t))} \le Ch^{k+1} , \label{interpolation_error}\\
&\| u - I_h^* u\|_{L^\infty(\Omega_{s,h})} + h \| u - I_h^*
u\|_{W^{1,\infty}(\Omega_{s,h})} \le Ch^{k+1}
.\label{interpolation_error1}
\end{align}
\end{subequations}
\fi
%{\color{red}A same question asked before: no factor ``$\ln h$''
%existing on the right hand side of (\ref{interpolation_error}) and
%(\ref{interpolation_error1}) due to the usage of $L^\infty$-norm?
%Refer to \cite[(2.12),(2.13)]{Martin2009} for more info therein.}

\subsection{Weak formulation on the interpolated evolving mesh}
Utilizing the relation \eqref{lift_relation}, we can demonstrate that for $1 \le i \le d N_f$, it holds that:
\begin{align}\label{transport_property_exact_inte}
    \partial_{t}^{\bullet}\big(\phi_{f,i}[\x_f^{*} (t)] \circ (\Phi_{f,h}^{*})^{-1}\big)
    &= \partial_{t}\big(\phi_{f,i}[\x_f^{*} (t)] \circ (\Phi_{f,h}^{*})^{-1}\circ X (\cdot,t)\big) \notag\\
    &= \partial_{t} \big(\phi_{f,i}[\x_f^{*} (t)] \circ X_{f,h}^{*}(\cdot,t) \circ (\Phi_{h}^{0})^{-1}\big) \notag\\
    &= \partial_{t} \big(\phi_{f,i}[\x_f^{*} (0)]  \circ (\Phi_{h}^{0})^{-1}\big) = 0.
\end{align}
{{\revblue{}\origblue{}The assumptions of Theorem \ref{main_theorem} give the uniform spatial bounds\revblack{}}
\begin{align}
{\revblue{}\origblue{}\max_{t\in[0,T]}(\| X_f(\cdot,t)\|_{ W^{k+1,\infty}(\Omega_f(0))} +\| X_f(\cdot,t)^{-1}\|_{ W^{k+1,\infty}(\Omega_f(t))})\le C .\revblack{}}
\end{align}
Under this condition, the interpolated flow map $X_{f,h}^*(\cdot,t):\Omega_{f,h}^*(0)\rightarrow\Omega_{f,h}^*(t)$ satisfies the following estimate (piecewise on each simplex $K \in \mathscr{K}_f^* (0)$):
\begin{align}\label{bd-Xh}
\max_{t\in[0,T]} \max_{K \in \mathscr{K}_{f}^{*}(0)}
\| X_{f,h}^*(\cdot,t) \|_{W^{k+1,\infty}(K)}
+ \max_{t\in[0,T]} \max_{K \in \mathscr{K}_{f}^{*}(t)} \| X_{f,h}^*(\cdot,t)^{-1}\|_{W^{k+1,\infty}(K)} \le C .
\end{align}
{\revblue{}\origblue{}The isoparametric interpolation estimates and the bounds for the initial lift in \cite[Theorem~1 and Section~5.2]{lenoir1986optimal} give\revblack{}}
%{\noindent\color{red}Question: no factor ``$\ln h$'' existing on the right hand side of (\ref{error-Xh}) due to the usage of $L^\infty$-norm? Refer to \cite[(2.12),(2.13)]{Martin2009} for more info therein.}
\begin{align}\revblue{}\label{error-Xh}\revblack{}
&\revblue{}\; {\origblue{}\max_{t\in[0,T]}\max_{K \in \mathscr{K}_f^* (0)}\Bigl(\|X_{f,h}^*(\cdot,t)-X_f(\cdot,t)\circ \Phi_h^0\|_{L^{\infty}(K)}} \notag\revblack{}\\
&\revblue{}\qquad\qquad {\origblue{}+h\|X_{f,h}^*(\cdot,t)-X_f(\cdot,t)\circ \Phi_h^0\|_{W^{1,\infty}(K)}\Bigr)}\revblack{} \\
 % = &\; \max_{t\in[0,T]}\max_{K \in \mathscr{K}_f^* (0)}
 % \|I_h^* (X(\cdot,t) \circ \Phi_h^0)- X(\cdot,t)\circ \Phi_h^0\|_{L^{\infty}(K)}\notag \\
 \revblue{}\le\revblack{} &\revblue{}\; {\origblue{}C h^{k+1}\max_{t\in[0,T]}\max_{K \in \mathscr{K}_{f}^{*}(0)}\|X_f(\cdot,t)\circ \Phi_h^0\|_{W^{k+1,\infty}(K)}\le Ch^{k+1}} . \notag\revblack{}
\end{align}
{\revblue{}\origblue{}Stability of Lagrange interpolation on the reference simplex, the scaled derivative bounds for the initial element maps, and the chain rule prove the first bound in \eqref{bd-Xh}, namely\revblack{}}
\begin{align}\label{Wkinf-Xh*}
\max\limits_{t\in[0,T]}\max\limits_{K \in \mathscr{K}_{f}^{*}(0)}
\| X_{f,h}^*(\cdot,t) \|_{W^{k+1,\infty}(K)} \le C .
\end{align}
{\revblue{}\origblue{}By \eqref{error-Xh}, $X_{f,h}^*(\cdot,t)$ is an $O(h^k)$ perturbation of $X_f(\cdot,t)\circ\Phi_h^0$ in\revblack{} $W^{1,\infty}$\revblue{}. The latter map is uniformly bi-Lipschitz. Since $\Phi_h^0$ maps the initial discrete domain to the fixed smooth domain $\Omega_f(0)$ with uniform bi-Lipschitz bounds, any two points in the discrete domain can be joined by a path of length at most $C$ times their distance. Integrating the gradient of the interpolation error along such a path gives\revblack{}
\[
\revblue{}|X_{f,h}^*(x,t)-X_{f,h}^*(y,t)|\ge(c-Ch^k)|x-y|,
\qquad x,y\in\Omega_{f,h}(0).\revblack{}
\]
\revblue{}Thus, for sufficiently small $h$, the interpolated map is also uniformly bi-Lipschitz, and differentiation of its inverse gives the piecewise bounds in \eqref{bd-Xh}.
For $K_0\in\mathscr K_f(0)$ and $K(t)=X_{f,h}^*(K_0,t)$, the element map is $F_{K(t)}=X_{f,h}^*(\cdot,t)\circ F_{K_0}$. The initial mesh bounds and \eqref{bd-Xh} give\revblack{}
\[
\revblue{}\|\nabla_{\hat x}F_{K(t)}\|_{L^\infty(\hat K)}\le Ch,
\qquad
\|(\nabla_{\hat x}F_{K(t)})^{-1}\|_{L^\infty(\hat K)}\le Ch^{-1},
\qquad \operatorname{diam}K(t)\asymp h.\revblack{}
\]
\revblue{}Consequently, the interpolated meshes remain shape-regular and quasi-uniform, with constants independent of $h$ and $t\in[0,T]$.\revblack{}}

By employing \eqref{bd-Xh}, we can show the following estimates for the lift map $\Phi_{f,h}^*(\cdot,t):\Omega_{f,h}^*(t)\rightarrow\Omega_f(t)$ defined in \eqref{lift_relation}:
%{\noindent\color{red}The same question asked before: no factor
%``$\ln h$'' existing on the right hand side of
%(\ref{estimate_map_mesh_exact}) due to the usage of $L^\infty$-norm?
%Refer to \cite[(2.12),(2.13)]{Martin2009} for more info therein.}
\begin{subequations}\label{estimate_map_mesh_exact}
\begin{align}
\| \Phi_{f,h}^*(\cdot,t) - {\rm id} \|_{L^\infty(\Omega_{f,h}^*(t))} + h \| \Phi_{f,h}^*(\cdot,t) - {\rm id} \|_{W^{1,\infty}(\Omega_{f,h}^*(t))}
&\le Ch^{k+1} ,\\
\| \Phi_{h}^0 - {\rm id} \|_{L^\infty(\Omega_{s,h})} + h \| \Phi_{h}^0 - {\rm id} \|_{W^{1,\infty}(\Omega_{s,h})}
&\le Ch^{k+1}.
\end{align}
\end{subequations}
Moreover, the following approximation properties and inverse inequality hold:

$\bullet$ Approximation properties. The following estimates hold for $v\in W^{k+1,\infty}(\Omega_f(t))$:
\begin{subequations}\label{approx-prop}
\begin{align}
\|v\circ\Phi^*_{f,h}(\cdot,t) - I_h^*(t)v \|_{L^\infty(\Omega_{f,h}^*(t))}
&\le Ch^{k+1}\|v\|_{W^{k+1,\infty}(\Omega_f(t))} \\
\|v\circ\Phi^*_{f,h}(\cdot,t) - I_h^*(t)v \|_{W^{1,\infty}(\Omega_{f,h}^*(t))}
&\le Ch^{k}\|v\|_{W^{k+1,\infty}(\Omega_f(t))} .
\end{align}
\end{subequations}

$\bullet$ Inverse inequality. The following inequality holds for  $v_h\in S_h^k(\Omega_{f,h}^*(t))$:
\begin{align*}
\revblue{}\|v_h\|_{W^{j,p}(\Omega_{f,h}^*(t))}\revblack{}
&\revblue{}\le Ch^{i-j+\frac{d}{p}-\frac{d}{q}}
\|v_h\|_{W^{i,q}(\Omega_{f,h}^*(t))} \quad\mbox{for}\,\,\, 0\le i\le j\le 1\,\,\,\mbox{and}\,\,\, 1\le q\le p\le\infty.\revblack{}
\end{align*}
Both properties can be proved by utilizing \eqref{bd-Xh} and \eqref{estimate_map_mesh_exact}, and the quasi-uniformity of the triangulation of $\Omega_{f,h}(0)$. For example, since $(I_h^*(t)v) \circ X_{f,h}^*(\cdot,t) = I_h^*(0)(v \circ X_{f}(\cdot,t))$, it follows that
\begin{align}
\revblue{}\| v\circ\Phi_{f,h}^* - I_h^*(t)v\|_{L^\infty(\Omega_{f,h}^*(t))}
    =\revblack{} &\revblue{}\; \| v\circ {\origblue{}X_f}(\cdot,t)\circ \Phi_h^0 - I_h^*(0)(v\circ {\origblue{}X_f}(\cdot,t))\|_{L^\infty(\Omega_{f,h}^*(0))} \notag\revblack{}\\
    \revblue{}\le\revblack{} &\revblue{}\; C\max_{K \in \mathscr{K}_f^* (0) }\| v\circ {\origblue{}X_f}(\cdot,t)  \|_{W^{k+1,\infty}(K)} h^{k+1} \notag\revblack{} \\
    \revblue{}\le\revblack{} &\revblue{}\; C\| v\|_{W^{k+1,\infty}(\Omega_f(t))} h^{k+1} . \notag\revblack{}
\end{align}
Moreover, \eqref{bd-Xh} guarantees that
$\|v_h\|_{W^{i,p}(\Omega_{f,h}^*(t))} \sim \|v_h\circ
X_{f,h}^*(\cdot,t)\|_{W^{i,p}(\Omega_{f,h}^*(0))}$ for $i=0,1$ and
$1\le p\le \infty$, and therefore the inverse inequality \revblue{}in\revblack{}
$\Omega_{f,h}^*(0)$ implies the inverse inequality \revblue{}in\revblack{}
$\Omega_{f,h}^*(t)$.

}

% {By using \eqref{estimate_map_mesh_exact} and \eqref{bd-Xh}, we have the following interpolation errors:
% \begin{align}
% \| v\circ\Phi_{f,h}^* - I_h^*(v\circ\Phi_{f,h}^*)\|_{L^\infty(\Omega_{f,h}^* (t))}
% + h \| v\circ\Phi_{f,h}^* - I_h^*(v\circ\Phi_{f,h}^*) \|_{W^{1,\infty}(\Omega_{f,h}^*(t))} \le C\| v \|_{W^{k+1,\infty}(\Omega_{f}(t))} h^{k+1} ,
% \end{align}
% for any smooth function $ v $ defined on $ \Omega_f (t) $.
% In fact, \eqref{approx-prop} follows from \eqref{bd-Xh} and the quasi-uniformity of the triangulation of $\Omega_{f,h}(0)$, and the following argument: since $(I_h^*u) \circ X_{f,h}^*(\cdot,t) = I_h^*(u \circ X_{f,h}^*(\cdot,t))$ (by the definition of the finite element space on $\Omega_{f,h}^*(t)$ through pull-back to a flat reference triangle), it follows that
% \begin{align}
% &\;\| v\circ\Phi_{f,h}^* - I_h^*(v\circ\Phi_{f,h}^*)\|_{L^\infty(\Omega_{f,h}^*(t))}  \\
%   = &\; \| v\circ\Phi_{f,h}^*\circ X_{f,h}^* - I_h^*(v \circ\Phi_{f,h}^*\circ X_{f,h}^*)\|_{L^\infty(\Omega_{f,h}^*(0))} \notag\\
%   \le &\; C\max_{K \in \mathscr{K}_f^* (0) }\| v\circ X \circ \Phi_h^0 \|_{W^{k+1,\infty}(K)} h^{k+1} \notag \\
%   \le &\; C\| v\|_{W^{k+1,\infty}(\Omega_f(t))} h^{k+1} . \notag
% \end{align}
% }

Consider the finite element functions \revblue{}$\eta_h\in
\dot S_h^k(\Omega_{f,h}^*(t))$\revblack{} and $\xi_h\in S_h^k(\Omega_{s,h})$
which agree on the interface $\Gamma_h^*(t)$ in the sense that
$\xi_h = \eta_h \circ X_{f,h}^{*}$ on $\Gamma_h (0)$ (according to the definition, $\eta_h \circ X_{f,h}^{*}\in S_h^k(\Omega_{f,h}^*(0))$ for $\eta_h\in
S_h^k(\Omega_{f,h}^*(t))$).
We define $\eta_h^l = \eta_{h}\circ (\Phi_{f,h}^{*})^{-1}$ and $\xi_h^l =\xi_{h}\circ (\Phi_{h}^{0})^{-1}$ as the lift of $\eta_h$ and $\xi_h$ from $\Omega_{f,h}^* (t)$ to $\Omega_f (t)$ and $\Omega_{s,h}$ to $\Omega_s$, respectively.
%{\color{red}(Please use the notations $\eta_h^l= \eta_{h}\circ (\Phi_{f,h}^{*})^{-1}$, $\xi_h^l=\xi_{h}\circ (\Phi_{h}^{0})^{-1}$ and $ q^l = q_{h}\circ (\Phi_{f,h}^{*})^{-1} $ throughout, and mention that these are lift of $\eta_h$, $\xi_h$ and $q_{h}$ from $\Omega_{f,h}^*(t)$ to $\Omega_{f,h}^*(0)$, instead of using the notations $\eta$ and $\xi$. This could let the referees see the relations between $\eta_h^l$ and  $\xi_h^l$ to $\eta_h$ and $\xi_h$, respectively, even if they overlook the definition here.)}
These functions maintain agreement along the interface $\Gamma(t)$. Specifically, we have:
$$
\xi_h^l = \eta_h \circ X_{f,h}^* \circ (\Phi_h^0)^{-1} = \eta_h^l \circ \Phi_{f,h}^{*} \circ X_{f,h}^{*}
\circ (\Phi_{h}^{0})^{-1} = \eta_h^l \circ X \,\,\, \text{on}\,\,\, \Gamma(0).
$$
As a result, the weak formulation in \eqref{weak-form} remains valid
when employing $\eta_h^l$ and $\xi_h^l$ as test functions. Similarly, for
$q_{h} \in Q_{h}^{k-1}(\Omega_{f,h}^{*}(t))$, we define $ q_h^l =
q_{h}\circ (\Phi_{f,h}^{*})^{-1} $ as a function in $ \Omega_{f}(t) $.

In order to deform the integrations in the weak formulation from
$\Omega_f(t)$ and $\Omega_s(0)$ to $\Omega_{f,h}^*(t)$ and
$\Omega_{s,h}$, respectively, we utilize the following type of
estimates for the error caused by domain perturbation (see a proof in \cite[Lemma 8.1]{KLLP-2017}):
%{\color{red}(need some citations here to support the following inequalities:)}
\begin{align*}
\Big| \int_{\Omega_{f,h}^*(t)} \rho_f\Big(\dfrac{\partial v}{\partial t} + v\cdot\nabla v\Big) \circ\Phi_{f,h}^* \cdot \eta_h^l  \circ\Phi_{f,h}^*
-\int_{\Omega_f(t)} \rho_f\Big(\dfrac{\partial v}{\partial t} + v\cdot\nabla v\Big)\cdot\eta_h^l \Big|
%&\le Ch^k \| \eta  \circ\Phi_h^* \|_{L^2(\Omega_h^*(t))} \\
&\le Ch^k \| \eta_h \|_{L^2(\Omega_{f,h}^*(t))} .
\end{align*}
{\revblue{}\origblue{}The interpolation and ALE derivatives satisfy
$\partial_{t,*}^{\bullet}(I_h^*(t)v)=I_h^*(t)(\partial_t^{\bullet}v)$,
where $\partial_t^{\bullet}v=\partial_t v+w\cdot\nabla v$ in
$\Omega_f(t)$. Indeed, the defining pullback identity and the time
independence of $I_h^*(0)$ give\revblack{}
\[
\revblue{}\begin{aligned}
\bigl[\partial_{t,*}^{\bullet}(I_h^*(t)v)\bigr]\circ X_{f,h}^*
&=\partial_t\bigl[I_h^*(0)(v\circ X_f)\bigr]\\
&=I_h^*(0)\bigl[(\partial_t^{\bullet}v)\circ X_f\bigr]\\
&=\bigl[I_h^*(t)(\partial_t^{\bullet}v)\bigr]\circ X_{f,h}^*.
\end{aligned}\revblack{}
\]
\revblue{}The claim follows from the invertibility of $X_{f,h}^*(\cdot,t)$.
Repeating the argument gives the corresponding identities for higher ALE time derivatives.
Using this identity, the triangle inequality, and the interpolation estimates, we obtain, with $v_h^*=I_h^*v$,\revblack{}}
\begin{subequations}\label{defect-discuss}
\begin{align}
&\revblue{}\Big| \int_{\Omega_{f,h}^*(t)} \rho_f\Big({\origblue{}\partial_{t,*}^{\bullet} v_h^* + (v_h^*-w_h^*)\cdot\nabla v_h^*}\Big) \cdot \eta_h
-\int_{\Omega_f(t)} \rho_f\Big({\origblue{}\partial_{t}^{\bullet} v + (v-w)\cdot\nabla v}\Big)\cdot\eta_h^l \Big| \notag\revblack{}\\
&\revblue{}\quad\le Ch^k \| \eta_h \|_{L^2(\Omega_{f,h}^*(t))}.\revblack{}
\end{align}
Similarly, \revblue{}set $p_h^*=I_{p,h}^*(t)p$ and
$u_h^*=I_{s,h}^*u$. Recall that $w_h^*=I_h^*(t)w$. Then\revblack{}
\begin{align}
&\Big| \int_{\Omega_{f,h}^*(t)} \Big( 2\mu_f \bD(v_h^*):\bD(\eta_h) - p_h^* \nabla\cdot\eta_h \Big)
- \int_{\Omega_f(t)} \Big( 2\mu_f \bD(v):\bD(\eta_h^l) - p \nabla\cdot\eta_h^l \Big)  \Big| \\
&\hspace{250pt}\le Ch^k \| \eta_h \|_{H^1(\Omega_{f,h}^*(t))} , \notag \\
& \Big|\int_{\Omega_{f,h}^{*}(t)}q_{h} \nabla \cdot v_{h}^{*} - \int_{\Omega_{f}(t)}q_h^l \nabla \cdot v  \Big| \le C h^{k}\| q_{h} \|_{L^{2}(\Omega_{f,h}^{*}(t))}, \\
&\Big| \int_{\Omega_{s,h}} \rho_s \dfrac{\partial^2 u_h^*}{\partial t^2} \cdot\xi_h
-\int_{\Omega_{s}(0)} \rho_s \dfrac{\partial^2 u}{\partial t^2} \cdot\xi_h^l    \Big|
\le Ch^k \| \xi_h \|_{L^2(\Omega_{s,h})} ,
\end{align}
\begin{align}
&\revblue{}\Big| \int_{\Omega_{s,h}}{\origblue{}\Bigl(} 2\mu_s\epsilon(u_h^*):\epsilon(\xi_h)+\lambda_s({\origblue{}\widehat\nabla}\cdot u_h^*) ({\origblue{}\widehat\nabla}\cdot \xi_h){\origblue{}\Bigr)}\revblack{} \\
&\revblue{}\quad-\int_{\Omega_{s}(0)}{\origblue{}\Bigl(} 2\mu_s\epsilon(u):\epsilon(\xi_h^l)+\lambda_s({\origblue{}\widehat\nabla}\cdot u) ({\origblue{}\widehat\nabla}\cdot \xi_h^l){\origblue{}\Bigr)}  \Big|
 \le Ch^k \| \xi_h \|_{H^1(\Omega_{s,h})}. \notag\revblack{}
\end{align}
\end{subequations}
Therefore, the weak formulation in \eqref{weak-form} can be rewritten as
\begin{align}\revblue{}\label{weak-form-2}\revblack{}
    &\revblue{}\int_{\Omega_{f,h}^*(t)} \rho_f\Big(\partial_{t,*}^\bullet v_h^* + (v_h^* - w_h^*)\cdot\nabla v_h^*\Big)\cdot\eta_h
     + \int_{\Omega_{f,h}^*(t)} \Big( 2\mu_f \bD(v_h^*):\bD(\eta_h) - p_h^* \nabla\cdot\eta_h \Big)\revblack{} \\
    &\revblue{}+\int_{\Omega_{f,h}^{*}(t)} q_{h} \nabla \cdot v_{h}^{*}
    +  \int_{\Omega_{s,h}} \rho_s \dfrac{\partial^2 u_h^*}{\partial t^2} \cdot\xi_h
    + \int_{\Omega_{s,h}}{\origblue{}\Bigl(} 2\mu_s\epsilon(u_h^*):\epsilon(\xi_h)+\lambda_s({\origblue{}\widehat\nabla}\cdot u_h^*) ({\origblue{}\widehat\nabla}\cdot \xi_h){\origblue{}\Bigr)} \notag\revblack{}\\
    \revblue{}=\revblack{} & \revblue{}\int_{\Omega_{f,h}^*(t)} \rho_fg_f\cdot\eta_h + \int_{\Omega_{s,h}} \rho_sg_s\cdot\xi_h
    + \mathcal{E}_1(t,\eta_h)  + \mathcal{E}_2(t,\xi_h) + \mathcal E_{3}(t,q_{h}) ,
    \qquad\forall\, t\in(0,T] ,\notag\revblack{}
\end{align}
{ where the consistency errors $ \mathcal{E}_1(t,\eta_h) $, $\mathcal{E}_2(t,\xi_h) $ and $
\mathcal E_{3}(t,q_{h}) $ are defined as follows:
\begin{align}\revblue{}\label{def_consistency_errors}
    \mathcal{E}_1 (t, \eta_h): =\revblack{} &\revblue{}\; \int_{\Omega_{f,h}^*(t)} \rho_f\big(\partial_{t,*}^\bullet v_h^* + (v_h^* - w_h^*)\cdot\nabla v_h^*\big)\cdot\eta_h\revblack{} \\
    &\revblue{}\;+ \int_{\Omega_{f,h}^*(t)} \big( 2\mu_f \bD(v_h^*):\bD(\eta_h) - p_h^* \nabla\cdot\eta_h \big)\notag\revblack{} \\
    &\revblue{}\; - \int_{\Omega_f(t)} \rho_f\big(\partial_{t}^{\bullet} v + (v - w)\cdot\nabla v\big)\cdot\eta_h^l
    - \int_{\Omega_f(t)} \big( 2\mu_f \bD(v):\bD(\eta_h^l) - p \nabla\cdot\eta_h^l \big) \notag\revblack{} \\
    &\revblue{}\; - \int_{\Omega_{f,h}^*(t)} \rho_fg_f\cdot\eta_h + \int_{\Omega_{f}(t)} \rho_fg_f\cdot\eta_h^l , \notag\revblack{} \\
    \revblue{}\mathcal{E}_2 (t, \xi_h) :=\revblack{} &\revblue{}\; \int_{\Omega_{s,h}} \rho_s \dfrac{\partial^2 u_h^*}{\partial t^2} \cdot\xi_h
    + \int_{\Omega_{s,h}}\revblack{} [\revblue{}2\mu_s\epsilon(u_h^*):\epsilon(\xi_h)+\lambda_s({\origblue{}\widehat\nabla}\cdot u_h^*) ({\origblue{}\widehat\nabla}\cdot \xi_h)\revblack{}]  \revblue{}\notag\revblack{}\\
                                &\revblue{}\; - \int_{\Omega_s(0)} \rho_s \dfrac{\partial^2 u}{\partial t^2} \cdot\xi_h^l
    - \int_{\Omega_s(0)}\revblack{} [\revblue{}2\mu_s\epsilon(u):\epsilon(\xi_h^l)+\lambda_s({\origblue{}\widehat\nabla}\cdot u) ({\origblue{}\widehat\nabla}\cdot \xi_h^l)\revblack{} ]
    \revblue{}\notag\revblack{}\\
    &\revblue{}\; - \int_{\Omega_{s,h}} \rho_sg_s\cdot\xi_h + \int_{\Omega_{s} (0)} \rho_sg_s\cdot\xi_h^l \notag\revblack{} \\
    \revblue{}\mathcal{E}_3 (t, q_h) :=\revblack{} &\revblue{}\; \int_{\Omega_{f,h}^{*}(t)} q_{h} \nabla \cdot v_{h}^{*} - \int_{\Omega_{f}(t)} q_h^l \nabla \cdot v .\notag\revblack{}
\end{align}
Similarly to \eqref{weak-form-2}, we use the weak formulation of \eqref{wvelocity} and replace $ w $ by the interpolation $ w_h^* $ with a \revblue{}remainder of order\revblack{} $ O (h^k) $. Thus,
\begin{align}\label{wint_wEE4}
    2\mu_f\int_{\Omega_{f,h}^*(t)} \nabla w_h^* : \nabla \chi_h = \mathcal{E}_4 (t, \chi_h), \quad \forall \chi_h \in \mathring S_{h}^{k}(\Omega_{f,h}^{*}(t)).
\end{align}
%{\color{red}(please use a different notation of the forcing term throughout this paper, such as using $g_f$ and $g_s$, in order to avoid using such notations as $f_f$...)}
For the defect term $ \mathcal{E}_4 (t, \chi_h) $, we can rewrite it as follows by subtracting the weak form of the equation \eqref{wvelocity} from \eqref{wint_wEE4}
\begin{align}
    \mathcal{E}_4 (t, \chi_h) = 2\mu_f\int_{\Omega_{f,h}^*(t)} \nabla w_h^* : \nabla \chi_h - 2\mu_f\int_{\Omega_f (t)} \nabla w : \nabla \chi_h^l
\end{align}
with $ \chi_h^l = \chi_h \circ (\Phi_{f,h}^{*})^{-1} $.
}
From the discussions in \eqref{defect-discuss} we can conclude the following estimates:
\begin{subequations}\label{consistency_error_1_2}
    \begin{align}
    &\revblue{}|\mathcal{E}_1(t,\eta_h)| \le Ch^k \| \eta_h \|_{H^1(\Omega_{f,h}^*(t))}
    \quad\mbox{and}\quad |\mathcal{E}_2(t,\xi_h)| \le Ch^k \| \xi_h \|_{H^1(\Omega_{s,h})} ,\revblack{}\\
    & \revblue{}|\mathcal E_{3}(t,q_{h})| \le C h^{k}\| q_{h} \|_{L^{2}(\Omega_{f,h}^{*}(t))}\quad\,\,\mbox{and}\quad | \mathcal{E}_4 (t,\chi_h) |\le C h^k \| {\origblue{}\chi_h} \|_{H^{1}(\Omega_{f,h}^{*}(t))} , \label{consistency_error_4}\revblack{}
    \end{align}
\end{subequations}
which are considered as the consistency errors of the
numerical scheme.

{\revblue{}\origblue{}To derive $L^{\infty}(0,T;H^1)$ stability estimates for
the coupled fluid and structural variables subject to the interface
conditions \eqref{FSPSI_model_i}, the error analysis uses
time-differentiated equations. We therefore also need estimates for
the time derivatives of the consistency errors. For these estimates,
we use the following transport formula.\revblack{}
\begin{lem}\label{transport_theorem_f}
    \revblue{}If the domain $ \Omega (t) $ moves with velocity $ w \in W^{1,\infty}(\Omega (t))$, then we have\revblack{}
    \begin{align*}
        \revblue{}\frac{\d }{\d t}\int_{\Omega (t)} f = \int_{\Omega (t)}\Bigl( \partial_{t}^{\bullet}f + f \nabla \cdot w\Bigr),\revblack{}
    \end{align*}
    \revblue{}where the material derivative $ \partial_{t}^{\bullet} f = \partial_{t} f + \nabla f \cdot w $.\revblack{}
\end{lem}

\revblue{}The material derivative and the gradient satisfy the commutation identity\revblack{}
\begin{align}\revblue{}\label{commutation_material_gradient}
    \partial_{t}^{\bullet}\nabla v = \nabla \partial_{t}^{\bullet} v - \nabla v \nabla w.\revblack{}
\end{align}
}

%Under the conditions
% By using the properties \eqref{transport_property_interpolated} and \eqref{transport_property_exact_inte}, we can deduce that the functions $ \eta_h $, $ q_h $, $ \eta_h^l $ and $ q_h^l $ satisfy the similar properties:
For any \revblue{}$\eta_h\in \dot S_h^k(\Omega_{f,h}^*(t))$, $\xi_h\in S_h^k({\origblue{}\Omega_{s,h}})$,\revblack{} $q_h\in Q_{h}^{k-1}(\Omega_{f,h}^{*}(t))$ {\revblue{}\origblue{}and $\chi_h\in\mathring S_h^k(\Omega_{f,h}^*(t))$\revblack{}}, we can extend these functions to \revblue{}a neighborhood of $t$\revblack{}, say $[t-\epsilon,t+\epsilon]$, \revblue{}subject to\revblack{} the following conditions:
\begin{subequations}\label{trans_property_vetaq}
\begin{align}
    \revblue{}\partial_{t,*}^{\bullet} \eta_h = 0, \quad
    {\origblue{}\partial_{t} \xi_h = 0}, \quad \partial_{t,*}^\bullet q_h = 0, \quad {\origblue{}\partial_{t,*}^\bullet \chi_h = 0,}\revblack{}
\end{align}
which also imply the following results for the lifted finite element functions $\eta_h^l = \eta_{h}\circ (\Phi_{f,h}^{*})^{-1}$, $\xi_h^l =\xi_{h}\circ (\Phi_{h}^{0})^{-1}$\revblue{},\revblack{} $q_h^l = q_{h}\circ (\Phi_{f,h}^{*})^{-1}$ {\revblue{}\origblue{}and $\chi_h^l=\chi_h\circ(\Phi_{f,h}^*)^{-1}$\revblack{}}\revblue{}:\revblack{}
\begin{align}
    \revblue{}\partial_t^\bullet \eta_h^l = 0, \quad
    {\origblue{}\partial_t \xi_h^l = 0}, \quad
    \partial_t^\bullet q_h^l = 0 , \quad {\origblue{}\partial_t^\bullet \chi_h^l = 0 .}\revblack{}
\end{align}
\end{subequations}
Under conditions \eqref{trans_property_vetaq}, by considering the time derivatives of the expressions of these consistency errors, we can obtain similar estimates:
\begin{subequations}\label{derivative-consistency_estimates}
 \begin{align}
    &\revblue{}\Big|\frac{\d }{\d t} \mathcal{E}_1(t,\eta_h)\Big| \le Ch^k \| \eta_h \|_{H^1(\Omega_{f,h}^*(t))}
    \quad\,\,\mbox{and}\quad \Big|\frac{\d }{\d t}\mathcal{E}_2(t,\xi_h)\Big| \le Ch^k \| \xi_h \|_{H^1(\Omega_{s,h})} ,\revblack{}\\
    &\revblue{}\Big|\frac{\d^{2} }{\d t^2} \mathcal{E}_1(t,\eta_h)\Big| \le Ch^k \| \eta_h \|_{H^1(\Omega_{f,h}^*(t))}
    \quad\mbox{and}\quad \Big|\frac{\d^2 }{\d t^2}\mathcal{E}_2(t,\xi_h)\Big| \le Ch^k \| \xi_h \|_{H^1(\Omega_{s,h})} ,\revblack{}\\
    & \revblue{}\Big|\frac{\d }{\d t}\mathcal E_{3}(t,q_{h})\Big| \le C h^{k}\| q_{h} \|_{L^{2}(\Omega_{f,h}^{*}(t))} \quad\mbox{and}\quad \Big|\frac{\d^2 }{\d t^2}\mathcal{E}_3(t,q_h)\Big| \le Ch^k \| q_{h} \|_{L^{2}(\Omega_{f,h}^{*}(t))} . \label{est_dt_E3}\revblack{} \\
    & {\revblue{}\origblue{}\Big|\frac{\d }{\d t}\mathcal E_{4}(t,\chi_{h})\Big| \le C h^{k}\| \chi_{h} \|_{H^{1}(\Omega_{f,h}^{*}(t))} . \label{est_dt_E4}\revblack{}}
\end{align}
\end{subequations}
{We provide the proof of \eqref{est_dt_E3} as an example.
{\revblue{}\origblue{}Using the transport formula in Lemma \ref{transport_theorem_f}
and the commutation identity \eqref{commutation_material_gradient},
together with \eqref{trans_property_vetaq}, we obtain\revblack{}}
\begin{align*}
    \frac{\d }{\d t}\mathcal E_{3}(t,q_{h}) =&\; \int_{\Omega_{f,h}^{*}(t)} q_{h} \big(\nabla  \cdot\partial_{t,*}^{\bullet} v_{h}^{*} - \nabla v_h^* : (\nabla w_h^*)^{\top} + \nabla \cdot v_h^* \nabla \cdot w_h^*\big) \\
    &\; - \int_{\Omega_{f}(t)} q_h^l \big(\nabla  \cdot\partial_{t}^{\bullet} v - \nabla v : (\nabla w)^{\top} + \nabla \cdot v \nabla \cdot w\big)  .\notag
\end{align*}
Then the {\revblue{}\origblue{}estimate\revblack{}} \eqref{est_dt_E3} follows by
applying a similar argument as in \cite[Lemma 8.1]{KLLP-2017}.
{\revblue{}\origblue{}The estimate \eqref{est_dt_E4} follows in the same way from \eqref{wint_wEE4}: differentiating the two integrals in the expression of $\mathcal E_4(t,\chi_h)$ with the transport formula and \eqref{commutation_material_gradient}, under $\partial^\bullet_{t,*}\chi_h=0$, produces integrands of the same type as for the viscous part of $\mathcal E_1$, which are bounded by $Ch^k\|\chi_h\|_{H^1(\Omega_{f,h}^*(t))}$ by the argument of \cite[Lemma 8.1]{KLLP-2017}. This is the bound used for $\delta_\tau\EE_4^n$ in Proposition~\ref{lem_consistency_error}.}

{\revblue{}\origblue{}The time-differentiated stability argument also
requires initial $L^2$ error estimates for the fluid velocity
derivative and the structural acceleration. The $H^1$ test-function
bounds in \eqref{consistency_error_1_2} yield only an $O(h^{k-1})$
bound against the $L^2$ norm of the test function by an inverse
inequality. To obtain an $O(h^k)$ bound for the corrected initial
fluid residual, we combine $\vartheta_f(\eta_h)$ and $\mathcal
E_1(0,\eta_h)$, keeping the pressure-difference term separate.}
{\revblue{}\origblue{}At\revblack{} $t=0$, \revblue{}we have $v_h^*=I_h^*(0)v_0$\revblack{} and
\revblue{}$\Omega_{f,h}(0)=\Omega_{f,h}^*(0)$. For any $\eta_h\in\dot
S_h^k(\Omega_{f,h}(0))$, the definition of $\mathcal E_1$ in
\eqref{def_consistency_errors}, \eqref{correction_term}, and
\eqref{identit-t=0} gives\revblack{}
\begin{align}
&\revblue{}\vartheta_f(\eta_h)-\mathcal E_1(0,\eta_h)
+\int_{\Omega_{f,h}(0)}(\bar p_h-p_h^*)\nabla\cdot\eta_h\notag\revblack{}\\
&\revblue{}\quad=\int_{\Omega_{f,h}(0)} \Big[\mu_f I_h^*(0)\Delta
v_0-\nabla\hat p_h -\rho_f\big(\partial_{t,*}^{\bullet}v_h^*
+(v_h^*-w_h^*)\cdot\nabla
v_h^*-g_f\big)\Big]\cdot\eta_h.\label{initial_identity}\revblack{}
\end{align}
\revblue{}Here and below in this argument, all time-dependent functions are
evaluated at $t=0$. By using the following
initial momentum equation\revblack{}
\[
\revblue{}\rho_f\big(\partial_t^{\bullet}v+(v_0-w)\cdot\nabla v_0-g_f\big)
=\mu_f\Delta v_0-\nabla p,\revblack{}
\]
\revblue{}we can compare the coefficient of $\eta_h$ in (\ref{initial_identity})
with the above identity composed with $\Phi_h^0$.

Since $v_0\in W^{k+2,\infty}(\Omega_f(0))^d$,\revblack{} the \revblue{}interpolation of
$\Delta v_0\in W^{k,\infty}(\Omega_f(0))^d$ gives\revblack{}
\[
\revblue{}\|I_h^*(0)\Delta v_0-(\Delta v_0)\circ\Phi_h^0\|_{L^2(\Omega_{f,h}(0))}
\le Ch^k.\revblack{}
\]
\revblue{}Applying the initial pressure estimate
\eqref{error_estimate_initial_pressure}, the chain rule, and
\eqref{phih0id}, we obtain\revblack{}
\begin{align*}
\revblue{}\|\nabla\hat p_h-(\nabla p)\circ\Phi_h^0\|_{L^2(\Omega_{f,h}(0))}\revblack{}
&\revblue{}\le \|\nabla(\hat p_h-p\circ\Phi_h^0)\|_{L^2(\Omega_{f,h}(0))}
+Ch^k\revblack{}\\
&\revblue{}\le Ch^k.\revblack{}
\end{align*}
\revblue{}The ALE interpolation identity that is used to prove
\eqref{defect-discuss} gives
$\partial_{t,*}^{\bullet}v_h^*=I_h^*(0)(\partial_t^{\bullet}v)$ at
$t=0$, so its $L^2$ error relative to
$(\partial_t^{\bullet}v)\circ\Phi_h^0$ is $O(h^{k+1})$. The
interpolation of $v_0$\revblack{} and \revblue{}$w$, together with
$\|\nabla\Phi_h^0-I\|_{L^\infty}\le Ch^k$, bounds the difference
between $(v_h^*-w_h^*)\cdot\nabla v_h^*$ and $((v_0-w)\cdot\nabla
v_0)\circ\Phi_h^0$ by $Ch^k$ in $L^2$. Finally, \eqref{phih0id} and
the $W^{1,\infty}$ bound on the extension of $g_f$ give
$\|g_f-g_f\circ\Phi_h^0\|_{L^2(\Omega_{f,h}(0))}\le Ch^{k+1}$. Thus
the coefficient of $\eta_h$ in (\ref{initial_identity}) has $L^2$
norm at most $Ch^k$, and the Cauchy--Schwarz inequality proves\revblack{}
\begin{align}\revblue{}\label{eta_correction_xii_estimatel2}
     \Big|\vartheta_f (\eta_h) - \mathcal{E}_1 (0,\eta_h)
     + \int_{\Omega_{f,h}(0)} ( \bar{p}_h - p_{h}^{*}) \nabla \cdot \eta_{h}\Big|
     \le C h^{k}\|\eta_h\|_{L^{2}(\Omega_{f,h}(0))}.\revblack{}
\end{align}
\revblue{}The pressure-difference term is retained separately when applying
\eqref{eta_correction_xii_estimatel2}\revblack{} in \eqref{est_delev1_thafe1}.}

Since $ u (\cdot, 0) = 0 $, we also have
\begin{align}\revblue{}\label{est_E20}
    \mathcal{E}_2 (0, \xi_h) =\revblack{} &\revblue{}\;\Big(\int_{\Omega_{s,h}} \rho_s \dfrac{\partial^2 u_h^*}{\partial t^2} \cdot\xi_h
    - \int_{\Omega_{s,h}} \rho_sg_s\cdot\xi_h - \int_{\Omega_s(0)} \rho_s \dfrac{\partial^2 u}{\partial t^2} \cdot\xi_h^l
     + \int_{\Omega_{s} (0)} \rho_sg_s\cdot\xi_h^l\Big)\Big|_{t=0}\revblack{} \\
    \revblue{}\le\revblack{} &\revblue{}\; C h^k \| \xi_h \|_{L^{2} (\Omega_{s,h})}.  \notag\revblack{}
\end{align}
}

\section{Stability estimates}\label{section:stability}

The error estimates involve a comparison between \eqref{fully_scheme}
and \eqref{weak-form-2}, which are weak formulations defined in
different domains. Consequently, the error analysis generally fits
within the framework of evolving finite element methods for
nonlinear PDEs on evolving meshes. In this context, the techniques
and methods developed in references such as \cite{Gong-Li-Rao,
Elliott-Ranner-2021, KLL-2019, KLLP-2017} can be effectively
employed for establishing error estimates.

Throughout this paper, we use the symbol $C$ to represent a generic
positive constant. {\revblue{}\origblue{}Unless stated otherwise, it may depend
on\revblack{} $d$, \revblue{}$k$\revblack{}, \revblue{}$T$, the physical coefficients,\revblack{} and the \revblue{}geometry,
regularity, and initial mesh bounds in Theorem~\ref{main_theorem},
but is independent of\revblack{} $h$\revblue{}, $\tau$, and the time level.\revblack{}}

\subsection{Matrix-vector form of the weak formulations and consistency errors}
It is convenient to represent the weak formulations \eqref{weak-form-2}, \eqref{fully_scheme} in matrix-vector form. Let \revblue{}$ \{\zeta_{f,i}^n\}_{i=1}^{{\origblue{}N_f}} $\revblack{} represent the finite element nodes of $ \Omega_{f,h}^n $. Define the vector $ \x_{f}^n:= (\zeta_{f,1}^n, \cdots , \zeta_{f,N_f}^n)$ as the collection of all finite element nodes within $ \Omega_{f,h}^n $.
%\begin{align*}
%    \x_{1}^n = .
%\end{align*}
The finite element basis functions of the vector-valued space $ S_{h}^{k}(\Omega_{f,h}^n) $ are denoted as $ \phi_{f,i}[\x_{f}^n] $ for $ 1 \le i \le dN_{f} $. %The corresponding finite element basis functions of the vector-valued space $ S_{h}^{k}(\Omega_{1,h}^n) $ are denoted as $ \phi_{1,i}[\x_{1}^n] $ for $ 1 \le i \le dN_{1} $. %Similarly to \eqref{transport_property_interpolated}, we can establish the following property:
%\begin{align}\label{transport_property}
%    \partial_{t,h}^{\bullet} \phi_{1,i}[\x_{1}(t)] = 0, \quad \text{for}\quad 1 \le i \le d N_{1}.
%\end{align}

By utilizing basis functions, the numerical solution $ v_{h}^{n} $ can be represented as a vector \revblue{}$ \v^{n} = ({\origblue{}v_1^n}, \cdots , v_{dN_{f}}^{n}) $\revblack{}, where each component $ v_{i}^{n} \in \mathbb R $ is defined by:
\begin{align*}
    \revblue{}v_{h}^{n} = \sum_{i=1}^{{\origblue{}dN_f}}v_{i}^{n}\phi_{f,i}[\x_{f}^n].\revblack{} %\quad \text{for}\quad v_{i}^{n} \in \mathbb R.
\end{align*}
The vector representation of $
X_{f,h}^n $ corresponds to $ \x_{f}^n $. We
introduce domain-dependent mass matrix $ \M_f (\x_{f}^n) $, the
stiffness matrix $ \A_f (\x_{f}^n) $, and the matrices $ \A_{f}^{\rm D} (\x_{f}^n) $ and $\K_f (\x_f^n)$ in
$ \Omega_{f,h}^n $ as follows:
\begin{align*}
    \M_f (\x_{f}^n)|_{ij} & := \rho_f\int_{\Omega_{f,h}^n}\phi_{f,i}[\x_{f}^n]\cdot\phi_{f,j}[\x_{f}^n] \; \; \text{for}\; \; 1 \le i,j \le d N_{f},\\
    \A_f (\x_{f}^n)|_{ij} & := 2 \mu_f\int_{\Omega_{f,h}^n}\nabla \phi_{f,i}[\x_{f}^n]: \nabla \phi_{f,j}[\x_{f}^n]\; \; \text{for}\; \; 1 \le i,j \le d N_{f},\\% \; \; \text{for} \; \; \phi_{1,i}[\x_{1}(t)],\phi_{1,j}[\x_{1}(t)] \in \mathring S_{h}^{k}(\Omega_{1,h}(t)), \\
    \A_{f}^{\rm D} (\x_{f}^n)|_{ij} & := 2 \mu_f \int_{\Omega_{f,h}^n} \mathbb D ( \phi_{f,i}[\x_{f}^n]): \mathbb D ( \phi_{f,j}[\x_{f}^n]) \; \; \text{for}\; \; 1 \le i,j \le d N_{f}, \\
    \K_f (\x_f^n)|_{ij} & := \M_f (\x_{f}^n)|_{ij} + \A_f (\x_{f}^n)|_{ij}\; \; \text{for}\; \; 1 \le i,j \le d N_{f}.
\end{align*}
The above matrices associated with the finite element spaces $ S_{h}^{k}(\Omega_{f,h}^n) $ and $ Q_{h}^{k-1}(\Omega_{f,h}^n) $ are distinct. However, for the sake of simplicity, we will use the same notations unless ambiguity arises within the context.
 %With that in mind, for a function $ \eta_{h} \in S_{h}^{k}(\Omega_{1,h}(t)) $ represented as the vector $ {\bs \eta} $, the following equalities hold:
%\begin{align*}
%    {\bs \eta} \cdot \M (\x_{1}) \v &  = \int_{\Omega_{1,h}(t)} v_{h}\cdot \eta_{h}, \\
%    {\bs \eta} \cdot \A (\x_{1}) \w_{1} & = \int_{\Omega_{1,h}(t)} \nabla w_{h} : \nabla \eta_{h},\\
%    \etaa \cdot \C (\x_{1}) \v & = \int_{\Omega_{1,h}(t)} \mathbb D (v_{h}) : \mathbb D (\eta_{h}).
%\end{align*}
By utilizing the matrix-vector form, the norms of the finite element functions over the domain $ \Omega_{f,h}^n $ can be expressed as quadratic forms:
\begin{equation}\label{norm_discrete_numerical}
\begin{aligned}
     \rho_f\| v_{h}^n \|_{L^{2}(\Omega_{f,h}^n)}^{2} &= \v^n \cdot \M_f (\x_{f}^n) \v^n =: \| \v^{n} \|_{\M_f (\x_{f}^n)}^{2},\\
     2 \mu_f \| \nabla v_{h}^n \|_{L^{2}(\Omega_{f,h}^n)}^{2} &= \v^n\cdot \A_f (\x_{f}^n)\v^n =: \| \v^{n} \|_{\A_f (\x_{f}^n)}^{2},\\
     2\mu_f\| \mathbb D ( v_{h}^n ) \|_{L^{2}(\Omega_{f,h}^n)}^{2}& = \v^{n} \cdot \A_{f}^{\rm D} (\x_{f}^n) \v^{n} = : \| \v^{n} \|_{\A_{f}^{\rm D} (\x_{f}^n)}^{2}, \\
     \rho_f\| v_{h}^n \|_{L^{2}(\Omega_{f,h}^n)}^{2} + 2 \mu_f \| \nabla v_{h}^n \|_{L^{2}(\Omega_{f,h}^n)}^{2} &= \v^n\cdot \K_f (\x_{f}^n)\v^n =: \| \v^{n} \|_{\K_f (\x_{f}^n)}^{2}.
\end{aligned}
\end{equation}
{\revblue{}\origblue{}Similarly, the solutions $ p_{h}^{n} $ and $ w_{h}^{n} $ within $
\Omega_{f,h}^{n} $ can also be represented as vectors $ \p^n $ and
$ \w_f^n $, respectively.}
{\revblue{}\origblue{}Let $\overline{\p}$ denote the nodal vector of
$\bar p_h(\cdot,0)\in Q_h^{k-1}(\Omega_{f,h}(0))$.\revblack{}}
In the same way, we can define the matrices $ \D_f (\x_{f}^n) $ and $ \B_f (\x_{f}^n,\w_f^n) $ and the vector $ \g_{f}^n $ such that
\begin{align*}
    \p^{n} \cdot \D_f (\x_{f}^n) \v^{n} & := \int_{\Omega_{f,h}^n}p_{h}^{n} \nabla \cdot v_{h}^{n}, \quad \text{for} \quad \forall \; p_{h}^n \in Q_h^{k-1}(\Omega_{f,h}^n),\; v_h^n \in S_h^k (\Omega_{f,h}^n),\\
    \etaa \cdot \B_f (\x_{f}^n, \w_f^{n}) \v^n & := \rho_f \int_{\Omega_{f,h}^n} (w_{h}^{n}\cdot \nabla v_{h}^{n}) \cdot \eta_{h},\quad  \text{for}\quad \forall \;w_h^{n}, v_h^n , \eta_h \in S_h^k (\Omega_{f,h}^n),\\
    \g_{f}^n|_{i} & = \rho_f \int_{\Omega_{f,h}^n} \phi_{f,i}[\x_f^n]\cdot g_{f}^n \quad \text{for} \quad 1 \le i \le d N_{f},
\end{align*}
where $ \etaa $ is the vector representation of $ \eta_{h} $.

In the domain $ \Omega_{s,h} $, similar definitions apply. Let $ \x_s $ denote the vector that collects all finite element nodes within $ \Omega_{s,h} $. Let $ \dot \u^n $ and $ \u^{n} $ represent the vector forms of the
functions $ \dot u_{h}^{n} $ and $ u_{h}^n $ in $ \Omega_{s,h}
$. We define $ \g_{s}^{n} $ as the vector that comprises the integrals
of $ \rho_s g_{s}^n $ and the basis functions of $
S_{h}^{k}(\Omega_{s,h}) $, mirroring the definition
of $ \g_{f}^n $. For any function $ \xi_{h} \in
S_{h}^{k}(\Omega_{s,h}) $, having a vector representation denoted
as $ \xii $, the matrices $ \M_s (\x_{s}) $, $ \A_s
(\x_{s}) $ and $\K_s (\x_s)$ are defined as follows:
\begin{align*}
    \revblue{}\xii \cdot \M_s (\x_{s}) \u^{n}\revblack{} & \revblue{}:=  \rho_s\int_{\Omega_{s,h}} u_{h}^{n}\cdot \xi_{h},\revblack{} \\
    \revblue{}\xii \cdot \A_s (\x_{s}) \u^{n}\revblack{} & \revblue{}:= 2 \mu_s\int_{\Omega_{s,h}}  \epsilon (u_{h}^{n}): \epsilon (\xi_{h}) +\lambda_s\int_{\Omega_{s,h}}  ({\origblue{}\widehat\nabla} \cdot u_{h}^{n})( {\origblue{}\widehat\nabla} \cdot \xi_{h}),\revblack{} \\
    \revblue{}\K_s (\x_{s})\revblack{}  & \revblue{}:= \M_s (\x_{s}) + \A_s (\x_{s}) .\revblack{}
\end{align*}
We define the difference operator $ \delta $ between two time levels $ n $ and $ n-1 $ such that:
\begin{equation}\label{def-diff}
    \begin{aligned}
    \delta \v^n := & \v^n - \v^{n-1}, \\
    \delta_\tau \v^n := & \frac{1}{\tau}(\v^n - \v^{n-1})
\end{aligned}
\end{equation}
By using the matrix-vector form, the fully-discrete scheme \eqref{fully_scheme} can be expressed as follows:
\begin{subequations}\label{matrix_vector_numerical_solution}
\begin{align}
     & \A_f (\x_{f}^{n-1}) \w_f^{n-1} = 0, \quad \w_f^{n-1}|_{\Gamma_{h}^{n-1}} = \v^{n-1}|_{\Gamma_{h}^{n-1}}, \quad \w_f^{n-1}|_{\partial \Omega_{f,h}^{n-1} \backslash \Gamma_{h}^{n-1}} = 0,\\[5pt]
     & \frac{\x_f^{n} - \x_f^{n-1} }{\tau} = \w_f^{n-1},& \label{matrix_vector_numerical_solution_b} \\[5pt]
     & \etaa \cdot \Big(\M_f (\x_{f}^{n}) \frac{\v^{n} - \v^{n-1}}{\tau} + \B_f (\x_{f}^{n},\v^{n-1} - \w_f^{n-1})\v^{n}\Big) \label{matrix_vector_numerical_solution_c}\\
     &\quad\, +  \etaa \cdot \A_{f}^{\rm D} (\x_{f}^{n}) \v^{n} - \etaa \cdot \D_f (\x_{f}^{n})^{\top} \p^{n} \notag\\
     &\quad\, + \xii \cdot \M_s (\x_{s}) \frac{\dot \u^{n} - \dot \u^{n-1}}{\tau} +  \xii \cdot \A_s (\x_{s})\u^{n} =  \etaa \cdot \g_{f}^{n} + \xii \cdot \g_{s}^{n} + \etaa \cdot \bs{\vartheta}_f , \notag\\[5pt]
     & \D_f (\x_{f}^n) \v^{n} = 0,\\[5pt]
     & \frac{\u^{n} - \u^{n-1}}{\tau} = \dot \u^{n},
    \end{align}
\end{subequations}
where $ \v^n $ and $ \dot\u^n $ are vectors that should agree on the interface $ \Gamma_h^n $ in the sense that $ (v_h^{n} \circ X_{f,h}^n)|_{\Gamma_{h}^{0}} = \dot u_h^n|_{\Gamma_{h}^0} $, $ \etaa $ and $ \xii $ are vectors that should agree on the interface $ \Gamma_{h}^{n} $ in the sense that $ (\eta_{h}\circ X_{f,h}^{n})|_{\Gamma_h^0} = \xi_{h}|_{\Gamma_h^0} $. The vector $ \va_f $ represents the vector form of $ \vartheta_f (\cdot) $, i.e., $ \etaa \cdot \va_f = \vartheta_f (\eta_{h} )$. Notably, the vector $ \va_f $  is independent of $ n $.

Similarly, we extend the definitions of matrices and vectors to the interpolated domain \revblue{}$ \Omega_{f,h}^{*,n} $\revblack{}. The objects denoted with a superscript $ * $ represent the interpolation of exact solutions. Specifically, the vectors $ \v^{*,n} $, $ \p^{*,n} $, $ \w_f^{*,n} $, $ \u^{*,n} $, $ \x_{f}^{*,n} $, $ \etaa^* $ collect the nodal values of the interpolated functions $ v_{h}^{*}(\cdot,t_{n}) $, $ p_h^{*}(\cdot,t_n) $, $ w_{h}^{*}(\cdot,t_n) $, $ u_{h}^{*}(\cdot,t_{n}) $, $ X_{f,h}^*(\cdot,t_n) $, and $ \eta_h^* $. Additionally, we define the following derivatives:
\[
\dot \x_{f}^{*,n} = \frac{\d}{\d t}\x_{f}^{*} (t_n), \quad \dot \u^{*,n} = \frac{\d}{\d t}\u^* (t_n) ,\quad \ddot \u^{*,n} = \frac{\d^2}{\d t^2}\u^* (t_n).
\]
{\revblue{}\origblue{}We define the temporal consistency errors by\revblack{}
\begin{align*}
    \revblue{}\FF_1^{n-1}\revblack{} &\revblue{}:= \frac{\x_f^{*,n}-\x_f^{*,n-1}}{\tau}-\w_f^{*,n-1},\revblack{}\\
    \revblue{}\FF_2^n\revblack{} &\revblue{}:= \frac{\u^{*,n}-\u^{*,n-1}}{\tau}-\dot\u^{*,n}.\revblack{}
\end{align*}
}
\revblue{}The momentum equations also have temporal residuals. Writing
$\dot\v^{*,n}=\frac{\d}{\d t}\v^*(t_n)$, define, for $n\ge1$,\revblack{}
\begin{align*}
\revblue{}\mathbf R_f^n\revblack{}
&\revblue{}=\M_f(\x_f^{*,n})(\delta_\tau\v^{*,n}-\dot\v^{*,n})\revblack{}\\
&\revblue{}\quad+\bigl[\B_f(\x_f^{*,n},\v^{*,n-1}-\w_f^{*,n-1})
-\B_f(\x_f^{*,n},\v^{*,n}-\w_f^{*,n})\bigr]\v^{*,n},\revblack{}\\
\revblue{}\mathbf R_s^n\revblack{}
&\revblue{}=\M_s(\x_s)(\delta_\tau\dot\u^{*,n}-\ddot\u^{*,n}).\revblack{}
\end{align*}
The weak formulation \eqref{weak-form-2} and \eqref{wint_wEE4} can \revblue{}then\revblack{} be rewritten in the following form:
\begin{subequations}\label{matrix_vector_interpolation}
    \begin{align}
    & \A_f (\x_{f}^{*,n-1}) \w_f^{*,n-1} = \bs{\mathcal E}_4^{n-1}, \quad \w_f^{*,n-1}|_{\Gamma_{h}^{*,n-1}}  = \v^{*,n-1}|_{\Gamma_{h}^{*,n-1}}, \quad \w_f^{*,n-1}|_{\partial \Omega_{f,h}^{*,n-1}\backslash \Gamma_{h}^{*,n-1}} = 0,
    \end{align}
    \begin{align}
    & \revblue{}\frac{\x_{f}^{*,n} - \x_{f}^{*,n-1}}{\tau} = \w_f^{*,n-1} + \bs{\mathcal{F}}_1^{n-1},\revblack{}\\
    & \revblue{}\etaa^* \cdot \Big (\M_f (\x_{f}^{*,n}) \frac{\v^{*,n} - \v^{*,n-1}}{\tau} + \B_f (\x_{f}^{*,n},\v^{*,n-1} - \w_f^{*,n-1})\v^{*,n} \Big ) +  \etaa^* \cdot \A_{f}^{\rm D} (\x_{f}^{*,n}) \v^{*,n}\revblack{}\\
    & \revblue{}- \etaa^* \cdot \D_f (\x_{f}^{*,n})^{\top}\p^{*,n} +  \xii \cdot \M_s (\x_{s}) \frac{\dot \u^{*,n} - \dot \u^{*,n-1}}{\tau} + \xii \cdot \A_s (\x_{s})\u^{*,n} \notag\revblack{}\\
    \revblue{}=\revblack{} & \revblue{}\etaa^{*} \cdot \g_{f}^{*,n} + \xii \cdot \g_{s}^{*,n} + \etaa^* \cdot \boldsymbol{\mathcal E}_{1}^n + \xii \cdot \boldsymbol{\mathcal E}_{2}^n \notag\revblack{}\\
    &\revblue{}+\etaa^*\cdot\mathbf R_f^n+\xii\cdot\mathbf R_s^n, \notag\revblack{}\\
          & \revblue{}\D_f (\x_{f}^{*,n}) \v^{*,n} =  \boldsymbol{\mathcal E}_3^n,\revblack{}\\
      & \revblue{}\frac{\u^{*,n} - \u^{*,n-1}}{\tau} = \dot \u^{*,n} + \FF_{2}^{n},\revblack{}
    \end{align}
\end{subequations}
where $ \v^{*,n} $ and $ \dot \u^{*,n} $ are vectors that should agree on the interface $ \Gamma_h^{*,n} $ in the sense that $ (v_h^{*,n}\circ X_{f,h}^{*,n})|_{\Gamma_h^0} = \dot u_h^{*,n}|_{\Gamma_h^0} $, $ \etaa^* $ and $ \xii $ are vectors that should agree on the interface $ \Gamma_{h}^{*,n} $ in the sense that $(\eta_{h}^*\circ X_{f,h}^{*,n})|_{\Gamma_h^0} = \xi_{h}|_{\Gamma_h^0} $. When nodal values are considered, we can choose $ \etaa = \etaa^{*} $.

The vectors $ \boldsymbol{\mathcal E}_{1}^n $, $ \boldsymbol{\mathcal E}_{2}^n $, $ \boldsymbol{\mathcal E}_{3}^n $, and $ \EE_4^{n-1} $ represent the vectorized forms of the defect terms $ \mathcal E_{1}(t_{n},\cdot) $, $ \mathcal E_{2}(t_{n},\cdot) $, $ \mathcal E_{3}(t_{n},\cdot) $, and $ \mathcal E_{4}(t_{n-1},\cdot) $ defined in \eqref{weak-form-2} and \eqref{wint_wEE4}. \revblue{}If $\eta_h$ denotes the finite element function on $\Omega_{f,h}^n$ with nodal vector $\etaa$, define\revblack{}
\begin{align}
    \revblue{}\| \EE_1^n \|_{*,-1} :=\revblack{} &\revblue{}\; \sup_{\substack{\etaa \neq 0\\ \eta_h\in\dot S_h^k(\Omega_{f,h}^n)}} \frac{\EE_1^n \cdot \etaa}{\| \etaa \|_{\M_f (\x_{f}^{n})} + \| \etaa \|_{\A_f (\x_{f}^{n})}}, \notag\revblack{}  \\
    \revblue{}\| \EE_1^n \|_{*,0} :=\revblack{} &\revblue{}\; \sup_{\substack{\etaa \neq 0\\ \eta_h\in\dot S_h^k(\Omega_{f,h}^n)}} \frac{\EE_1^n \cdot \etaa}{\| \etaa \|_{\M_f (\x_{f}^{n})} }. \notag\revblack{}
\end{align}
\revblue{}The remaining discrete $H^{-1}$ and $L^2$ norms use the test space of
the corresponding weak equation. Thus $\va_f$\revblack{} and \revblue{}$\mathbf R_f^n$
use $\dot S_h^k(\Omega_{f,h}^n)$, $\EE_4^n$ uses
$\mathring S_h^k(\Omega_{f,h}^n)$, $\EE_2^n$ and $\mathbf R_s^n$
use $S_h^k(\Omega_{s,h})$, and $\EE_3^n$ uses
$Q_h^{k-1}(\Omega_{f,h}^n)$. The denominators contain the
corresponding mass norm and, for an $H^{-1}$ norm, the corresponding
stiffness norm. The same convention applies to the discrete time
differences of these vectors and to the identified coefficient spaces
on the interpolated meshes.
Taylor's integral formula and the regularity assumptions give\revblack{}
\begin{align*}
\revblue{}\|\mathbf R_f^n\|_{*,0}+\|\mathbf R_s^n\|_{*,0}\revblack{}&\revblue{}\le C\tau,\revblack{}
&&\revblue{}n\ge1,\revblack{}\\
\revblue{}\|\delta_\tau\mathbf R_f^n\|_{*,0}
+\|\delta_\tau\mathbf R_s^n\|_{*,0}\revblack{}&\revblue{}\le C\tau,\revblack{}
&&\revblue{}n\ge2.\revblack{}
\end{align*}
\revblue{}These estimates first hold with the fluid mass norm on the
interpolated mesh. The norm equivalences proved in
Section~\ref{section:norm-equivalence} give the displayed bounds
with the numerical mass norm under the conditional assumptions.
For the second bound, differentiation of the integral remainder
uses at most the third ALE time derivative of $v$, the second of
$w$, and the fourth time derivative of $u$. Only first differences
of these residuals are used, and no value at time level zero is needed\revblack{}.
%The vectors $ \FF_{1}^{n-1}, \FF_{2}^{n} $ and $ \FF_{3}^{n} $ denote the consistency errors resulted from temporal discretizations. They satisfy the following relationships:
%\begin{align*}
%    & \etaa^{*} \cdot \boldsymbol{\mathcal E}_{1}^n = \mathcal E_{1}(t_n, \eta_{h}^{*}), \; \; \; \;\xii \cdot \boldsymbol{\mathcal E}_{2}^n = \mathcal E_{2}(t_n, \xi_{h}),\\
%    & \q^{*} \cdot \boldsymbol{\mathcal E}_{3}^n = \mathcal E_{3}(t_n, q_{h}^*),\; \; \; \; \bs{\chi}^* \cdot \EE_{4}^{n-1} = \mathcal E_{4}(t_{n-1},\chi_{h}^*),\\
%    & \FF_{1}^{n-1} = \frac{\x_{1}^{*,n}-\x_{1}^{*,n-1}}{\tau} - \dot \x_{1}^{*,n-1}, \; \; \; \; \FF_{2}^{n} = \M_f (\x_{1}^{*,n})\Big(\frac{\v^{*,n} - \v^{*,n-1}}{\tau} - \frac{\d}{\d t}\v^{*,n}\Big),\\
%    & \FF_{3}^{n} = \M_s (\x_2)\Big(\frac{\dot \u^{*,n} - \dot \u^{*,n-1}}{\tau} - \ddot \u^{*,n}\Big), \; \; \; \;\FF_{4}^{n} = \frac{\u^{*,n} - \u^{*,n-1}}{\tau} - \dot \u^{*,n},
%\end{align*}
%where $ q_{h}^* \in Q_{h}^{k-1}(\Omega_{1,h}^{*}(t)) $ and $ \chi_{h}^* \in \mathring S_{h}^{k} (\Omega_{1,h}^{*}(t)) $, $ \q^{*} $ and $ \bs{\chi}^* $ denote the vectors that collect the nodal values of $ q_{h}^* $ and $ \chi_{h}^* $, respectively.

Let $\mathcal{F}_1^{n-1} \in S_h^k(\Omega_{f,h}^0)$ denote the finite element function with nodal values $\FF_1^{n-1}$.
By Taylor's expansion, it is easy to derive that the consistency errors $ \FF_1^{n-1} $ and $\FF_2^n$ satisfy the following estimates:
\begin{align}\label{consistency_time_error}
    \| \mathcal{F}_1^{n-1} \|_{W^{1,\infty}(\Omega_{f,h}^0)} + \| \FF_{1}^{n-1} \|_{\K_f (\x_f^0)} + \| \delta_\tau\FF_{1}^{n-1} \|_{\K_f (\x_f^0)} + \| \FF_{2}^{n} \|_{\K_{s} (\x_s)} + \| \delta_\tau \FF_2^n \|_{\K_s (\x_s)} \le C \tau.
\end{align}
\revblue{}The bounds without a time difference hold for $1\le n\le[T/\tau]$,
and those involving $\delta_\tau$ hold for $2\le n\le[T/\tau]$.\revblack{}

{
    {\origblue{}Based on the estimates in \eqref{consistency_error_1_2} \revblue{}and \eqref{derivative-consistency_estimates}, together with the decomposition and estimate following\revblack{} \eqref{va_consistency_error_1}, the consistency errors are summarized in the following Proposition.}
\begin{prop}\label{lem_consistency_error}
    The defect terms $\EE_{1}^{n}, \EE_{2}^{n}, \EE_{3}^{n}, \EE_{4}^{n} $ and the initial correction term $ \va_f $ satisfy the following estimates:\
%    \begin{subequations}\label{ccnos_de}
    \begin{align}\revblue{}\label{ccnos_de}\revblack{}
        & \revblue{}\| \EE_1^n \|_{*,-1} + \| \EE_{2}^{n} \|_{*,-1} + \| \EE_3^n \|_{*,0} + \| \EE_{4}^{n} \|_{*,-1}+ \|\delta_\tau\EE_4^n\|_{*,-1}  + \| \va_f \|_{*,-1} \le C h^k ,\revblack{} \\[5pt]
        & \revblue{}\| \delta_\tau\EE_1^n \|_{*,-1} + \| \delta_\tau\EE_{2}^{n} \|_{*,-1} + \| \delta_\tau\EE_3^n \|_{*,0}  + \| \delta_\tau^2\EE_1^n \|_{*,-1} + \| \delta_\tau^2\EE_{2}^{n} \|_{*,-1} + \| \delta_\tau^2\EE_3^n \|_{*,0} \le C h^k . \notag\revblack{}
    \end{align}
\revblue{}The bounds for the defects themselves hold from $n=0$, the
first-difference bounds from $n=1$, and the second-difference bounds
from $n=2$, up to $n=[T/\tau]$.\revblack{}
%    \end{subequations}
\end{prop}
}
Since $\g_s^n = \g_s^{*,n}$ as they are both defined in the same domain $\Omega_{s,h}$, by subtracting \eqref{matrix_vector_interpolation} from \eqref{matrix_vector_numerical_solution}, we obtain the following equations describing the errors: $ \e_{\x_{f}}^n = \x_{f}^n - \x_{f}^{*,n} $, $ \e_{\w_f}^n = \w_f^n - \w_f^{*,n} $, $ \e_{\v}^n = \v^n - \v^{*,n}$, $ \e_{\p}^n = \p^n - \p^{*,n} $, $ \e_{\u}^n = \u^n - \u^{*,n} $, and $ \dot \e_\u^n = \dot \u^n - \dot \u^{*,n} $:

\begin{subequations}\label{error_matrix_vector}
    \begin{align}
    & \revblue{}\A_f (\x_{f}^{n-1}) \e_{\w_f}^{n-1} = - (\A_f (\x_{f}^{n-1}) - \A_f (\x_{f}^{*,n-1})) \w_f^{*,n-1} - \bs{\mathcal E}_4^{n-1},\revblack{}& \revblue{}\label{error_matrix_vector_a}\revblack{}\\
    &\revblue{}\mbox{with}\,\,\, \e_{\w_f}^{n-1}|_{\Gamma_{h}^{*,n-1}} = \e_{\v}^{n-1}|_{\Gamma_{h}^{*,n-1}}, \quad \e_{\w_f}^{n-1}|_{\partial \Omega_{f,h}^{*,n-1}{\origblue{}\backslash\Gamma_h^{*,n-1}}} = 0,\revblack{}&\revblue{}\notag\revblack{}\\[8pt]
    & \revblue{}\frac{\e_{\x_f}^n - \e_{\x_f}^{n-1}}{\tau} = \e_{\w_f}^{n-1} - \FF_1^{n-1},\revblack{}& \revblue{}\label{error_matrix_vector_b}\revblack{}\\[6pt]
    & \revblue{}\etaa \cdot \Big(\M_f (\x_{f}^n) \frac{\e_\v^n - \e_\v^{n-1}}{\tau} +   \A_{f}^{\rm D} (\x_{f}^n)\e_{\v}^n - \D_f (\x_{f}^n)^{\top} \e_{\p}^n\Big) \label{error_matrix_vector_c}\revblack{}\\
    &\revblue{}\quad\, +  \xii \cdot \Big(\M_s (\x_{s}) \frac{\dot\e_\u^n - \dot\e_\u^{n-1}}{\tau} + \A_s (\x_{s})\e_{\u}^n\Big)  \notag\revblack{}\\
        & \revblue{}=  - \etaa \cdot (\M_f (\x_{f}^n) - \M_f (\x_{f}^{*,n}))\frac{\v^{*,n} - \v^{*,n-1}}{\tau} \notag\revblack{}\\
        &\revblue{}\quad\, - \etaa \cdot \B_f (\x_{f}^n, \v^{n-1} - \w_f^{n-1}) \v^n   + \etaa \cdot \B_f (\x_{f}^{*,n}, \v^{*,n-1} - \w_f^{*,n-1})\v^{*,n} \notag\revblack{}\\
        &\revblue{}\quad\, -  \etaa \cdot (\A_{f}^{\rm D} (\x_{f}^n) - \A_{f}^{\rm D} (\x_{f}^{*,n}))\v^{*,n} \notag\revblack{} \\
        &\revblue{}\quad\, + \etaa \cdot (\D_f (\x_{f}^n)^{\top} - \D_f (\x_{f}^{*,n})^{\top})\p^{*,n}  + \etaa \cdot (\g_{f}^n - \g_{f}^{*,n})   \notag\revblack{}\\
        &\revblue{}\quad\, + \etaa \cdot (\va_f - \boldsymbol{\mathcal E}_{1}^n ) - \xii \cdot \boldsymbol{\mathcal E}_{2}^n \notag\revblack{}\\
        &\revblue{}\quad\, -\etaa\cdot\mathbf R_f^n-\xii\cdot\mathbf R_s^n, \notag\revblack{}\\[5pt]
      &\revblue{}\mbox{with}\,\,\, \e_{\v}^n|_{\Gamma_{h}^{n}} = \dot\e_{\u}^n|_{\Gamma_{h}^{0}},\notag\revblack{} \\[8pt]
    & \revblue{}\D_f (\x_{f}^n)\e_{\v}^n = - (\D_f (\x_{f}^n) - \D_f (\x_{f}^{*,n}))\v^{*,n} - \boldsymbol{\mathcal E}_{3}^n,\revblack{}& \revblue{}\label{error_matrix_vector_d}\revblack{}\\[8pt]
    & \revblue{}\frac{\e_\u^n - \e_\u^{n-1}}{\tau} = \dot \e_\u^n - \FF_2^n .\revblack{}& \revblue{}\label{error_matrix_vector_e}\revblack{}
    \end{align}
\end{subequations}

\subsection{Comparison of integrals over two different domains} \label{comparison_of_different_domain}

To prove the convergence of the numerical schemes, it is necessary to compare the integrals over two domains: $ \Omega_{f,h}^{*,n} $ and $ \Omega_{f,h}^n $, $ \Omega_{f,h}^{n-1} $ and $ \Omega_{f,h}^{n} $. In this subsection, we will establish a sequence of lemmas that are used to compare the norms of finite element functions with same nodal values over two different finite element domains by constructing a continuous deformation between them.  % The methods used in \cite{KLLP-2017} will be employed.

Let $\y,\z \in \mathbb{R}^{d N_f}$ be two nodal vectors which define the discrete finite element domains $ \Omega_{f,h}[\y] $ and $\Omega_{f,h}[\z]$, respectively. Let $\e = (e_j) := \y - \z \in \mathbb{R}^{d N_f}$. By means of a linear {\revblue{}\origblue{}homotopy\revblack{}}, the intermediate domain $\Omega_{f,h}^{\theta} := \Omega_{f,h}[\z + \theta \e] $ changes continuously from $\Omega_{f,h}[\z]$ to $\Omega_{f,h}[\y]$ when the parameter $\theta$ takes values in $[0,1]$. %For a vector $\v = (v_j) \in \mathbb{R}^{d N_1}$ we denote by $v_h^\theta \in  S_h^k (\Omega_{1,h}^\theta)$ the finite element function on $ \Omega_{1,h}^\theta$ defined by

%We establish a linear continuous deformation from $ \Omega_{1,h}^{*,n} $ to $ \Omega_{1,h}^n $. Using the basis functions of $ S_{h}^{k}(\Omega_{1,h}^0) $, we uniquely determine the domains $ \Omega_{1,h}^{*,n} $ and $ \Omega_{1,h}^n $ by vectors $ \x_{1}^{*,n} $ and $ \x_{1}^n $, respectively. The vector $ \x_1^{n,\theta} = (1-\theta)\x_{1}^{*,n} + \theta \x_{1}^n $ then defines an intermediate domain $ \Omega_{1,h}^{n,\theta} $ that changes continuously from $ \Omega_{1,h}^{*,n} $ to $ \Omega_{1,h}^n $ as the parameter $ \theta $ varies over the interval $ [0,1] $.

For a vector $ \v = (v_{1}, \cdots ,v_{dN_f})\in \mathbb R^{dN_{f}}$, we define the function $ v_{h}^{\theta} \in S_{h}^{k}(\Omega_{f,h}^{\theta}) $ as
\begin{align}\label{vec_FEM_function_corre}
    v_{h}^{\theta} := \sum_{i=1}^{dN_{f}} v_{i} \phi_{f,i}[\z + \theta \e].
\end{align}
\eqref{vec_FEM_function_corre} implies that there is a one to one
correspondence between $ \mathbb{R}^{d N_f} $ and $ S_h^k
(\Omega_{f,h}^{\theta}) $. Hence, we define the functions $
e_h^\theta $, $ \eta_h^\theta $, $ p_h^\theta $ defined \revblue{}in\revblack{} $
\Omega_{f,h}^\theta $ that correspond to the vectors $ \e $, $ \etaa
$, $ \p $.

 The following lemma is a direct
result of Lemma \ref{transport_theorem_f}.
\begin{lem}\cite[Lemma 5.1]{Edelmann-2022}\label{Lemma_difference_integral}
    In the aforementioned setup, let $ \partial_{\theta}^{\bullet} $ denote the material derivative with respect to the velocity field $ e_h^\theta $. Similar to the transport property \eqref{transport_property_interpolated}, we have $ \partial_{\theta}^{\bullet}v_{h}^{\theta} = 0 $. Subsequently, employing \eqref{commutation_material_gradient}, we obtain the following equalities:
    \begin{subequations}
    \begin{align}
        \revblue{}\etaa \cdot (\M_f (\y) - \M_f (\z)) \v =\revblack{} &\revblue{}\, \rho_f\int_{0}^{1}\int_{\Omega_{f,h}^{\theta}} \eta_{h}^{\theta} \cdot v_{h}^{\theta} \nabla \cdot e_{h}^{\theta}\d x \d \theta,\label{eq_dif_a}\revblack{}\\
        \revblue{}\etaa \cdot (\A_f (\y) - \A_f (\z)) \v =\revblack{} &\revblue{}\, 2 \mu_f\int_{0}^{1}\int_{\Omega_{f,h}^{\theta}} \Big[\nabla \eta_{h}^{\theta}(\nabla \cdot e_{h}^{\theta}I_{d} - \nabla e_{h}^{\theta} - (\nabla e_{h}^{\theta})^{\top})\Big]: \nabla v_{h}^{\theta}\d x \d \theta,\label{eq_dif_b}\revblack{}\\
        \revblue{}\etaa \cdot (\A_{f}^{\rm D} (\y) - \A_{f}^{\rm D} (\z)) \v =\revblack{} &\revblue{}\, 2 \mu_f \int_{0}^{1}\int_{\Omega_{f,h}^{\theta}}{\origblue{}\Bigl(} \mathbb D (\eta_{h}^{\theta}): \mathbb D (v_{h}^{\theta}) \nabla \cdot {\origblue{}e_h^\theta} - \mathbb D (\eta_{h}^{\theta}):\big(\nabla v_{h}^{\theta}\nabla e_{h}^{\theta}\big) \label{eq_dif_c}\revblack{}\\
                                   & \revblue{}- \big(\nabla \eta_{h}^{\theta} \nabla e_{h}^{\theta}\big): \mathbb D (v_{h}^{\theta}){\origblue{}\Bigr)} \d x \d \theta,\notag\revblack{} \\
        \revblue{}\etaa \cdot (\D_f (\y) - \D_f (\z))^{\top}\p =\revblack{} & \revblue{}\int_{0}^{1}\int_{\Omega_{f,h}^{\theta}}{\origblue{}\Bigl(} - p_{h}^{\theta}\nabla \eta_{h}^{\theta} : (\nabla e_{h}^{\theta})^{\top} + p_{h}^{\theta} \nabla \cdot \eta_{h}^{\theta} \nabla \cdot e_{h}^{\theta}{\origblue{}\Bigr)} \d x \d \theta.\label{eq_dif_d}\revblack{}
    \end{align}
    \end{subequations}
\end{lem}

Based on Lemma \ref{Lemma_difference_integral}, we can infer that when the $ W^{1,\infty} $ semi-norm of $ e_{h}^{\theta} $ is bounded, it enables a comparison of norms over the two distinct domains, namely $ \Omega_{f,h}[\y] $ and $ \Omega_{f,h}[\z] $. Furthermore, the application of Gr\"onwall's inequality allows us to establish the following lemma.
\begin{lem}\cite[Lemma 5.2]{Edelmann-2022}\label{norm_compare_different}
    If \revblue{}$ \| \nabla e_{h}^{\theta} \|_{L^{\infty}(\Omega_{f,h}^{\theta})} \le {\origblue{}\omega} $\revblack{} for $ 0 \le \theta \le 1 $, then the following inequalities hold for $ 0 \le \theta \le 1 $:
    \begin{subequations}
    \begin{align}
        \revblue{}\| \v \|_{\M_f (\z + \theta \e)} \le\revblack{} & \revblue{}C e^{C {\origblue{}\omega}} \| \v \|_{\M_f (\z)},\label{eq_M_a}\revblack{}\\
        \revblue{}\| \v \|_{\A_f (\z + \theta \e)} \le\revblack{} & \revblue{}C e^{C {\origblue{}\omega}} \| \v \|_{\A_f (\z)}.\label{eq_M_b}\revblack{}
    %\| \v \|_{\A_{f}^{\rm D} (\z + \theta \e)} \le & C_{\alpha,\varepsilon} \| \v \|_{\A_{f}^{\rm D} (\z)} + \varepsilon \| \v \|_{\A_f (\z)},\label{eq_M_c}
    \end{align}
    \end{subequations}
%    where $ \varepsilon $ is an arbitrary real number in $ (0,1) $, $ C_{\alpha, \varepsilon} $ is a constant that depends on $ \alpha $ and $ \varepsilon $.
\end{lem}

According to the following lemma, the condition in Lemma \ref{norm_compare_different} for $ \nabla e_{h}^\theta $ can be relaxed to $ \theta = 0 $.
\begin{lem}\cite[Lemma 5.3]{Edelmann-2022}\label{middle_domain_norm_initial}
    If \revblue{}$ \| \nabla e_{h}^{0} \|_{L^{\infty}({\origblue{}\Omega_{f,h}[\z]})} \le \frac{1}{2} $\revblack{}, then the finite element function $ v_{h}^{\theta} \in S_{h}^{k}( \Omega_{f,h}^{\theta}) $, with $ 0 \le \theta \le 1 $, satisfies the following estimate:
    \begin{align*}
        \revblue{}\| \nabla v_{h}^{\theta} \|_{L^{p}(\Omega_{f,h}^{\theta})} \le C_{p} \| \nabla v_{h}^{0} \|_{L^{p}({\origblue{}\Omega_{f,h}[\z]})} \quad \text{for} \quad 1 \le p \le \infty,\revblack{}
    \end{align*}
    where $ C_{p} $ is a constant that only depends on $ p $. {\revblue{}\origblue{}The superscript $0$ on $e_h^0$ and $v_h^0$ refers to the homotopy parameter $\theta=0$, whose domain is $\Omega_{f,h}[\z]$.\revblack{}}
\end{lem}

In combination with the above lemmas, the definition of the norms in \eqref{norm_discrete_numerical} implies the following conclusion under the condition in Lemma \ref{middle_domain_norm_initial}:
\begin{equation}\label{equivalent_norms}
\begin{aligned}
    & \text{the norms $ \| \cdot \|_{\M_f (\z + \theta \e)} $ are $ h $-uniformly equivalent for $ 0 \le \theta \le 1 $,}\\
    & \text{and so are the norms $ \| \cdot \|_{\A_f (\z + \theta \e)} $.}
\end{aligned}
\end{equation}
Then by using Korn's inequality (see \cite[Theorem 1.1-2]{ciarlet1997mathematical}), the estimate \eqref{estimate_map_mesh_exact}, Lemma \ref{norm_compare_different} and the equivalence \eqref{equivalent_norms}, the following norms are $ h $-uniformly equivalent when $ h $ is sufficiently small for $ 0 \le \theta \le 1 $ under the condition in Lemma \ref{middle_domain_norm_initial}.
    \begin{align}\label{Korn_equivalence}
        \| \cdot \|_{\M_f (\z + \theta \e)} + \| \cdot \|_{\A_f (\z + \theta \e)} \sim \| \cdot \|_{\M_f (\z + \theta \e)} + \| \cdot \|_{\A_{f}^{\rm D} (\z + \theta \e)}.
    \end{align}
%The definition $ \e_{\u} = \u - \u^{*} $ implies that $ \e_{\u} (0) = 0 $. Hence, we have
%\begin{align}\label{derivative_e_u}
%    \e_{\u} (t) = \int_{0}^{t} \dot \e_{\u}(s)\d s.
%\end{align}
%Taking $ \| \cdot \|_{\M (\x_{2})} $ on both sides of \eqref{derivative_e_u}, we can derive the following lemma.
%\begin{lem}
%    The following inequality holds for $ \e_{\u} = \u - \u^{*} $
%    \begin{align*}
%        \sup_{0 \le s \le t } \| \e_{\u} (s) \|_{\M (\x_2)} \le C \int_{0}^{t} \| \dot \e_{\u}(s) \|_{\M (\x_{2})}\d s.
%    \end{align*}
%\end{lem}
{
\subsection{Stability of the numerical scheme}

{\revblue{}\origblue{}After introducing\revblack{}} the technical tools in Section \ref{comparison_of_different_domain}, we are now ready to prove the stability property of the numerical scheme \eqref{matrix_vector_numerical_solution}. There are two technical issues to be addressed.

The first technical issue is the proof of the inf-sup condition for the finite element space $\dot S_{h}^{k}(\Omega_{f,h}^n)\times Q_{h}^{k-1}(\Omega_{f,h}^n)$ on the numerical domain $\Omega_{f,h}^n$, i.e.,
\begin{align}\label{inf_sup_condition}
    \kappa \| q_{h} \|_{L^{2}(\Omega_{f,h}^{n})} \le \sup_{0 \neq \eta_{h} \in \dot S_{h}^{k}(\Omega_{f,h}^{n})}\frac{(\nabla \cdot \eta_{h}, q_{h})_{\Omega_{f,h}^n}}{\| \eta_{h} \|_{H^{1}(\Omega_{f,h}^{n})}}
    \quad\forall\, q_{h} \in Q_{h}^{k-1}(\Omega_{f,h}^{n}).
\end{align}
{\revblue{}\origblue{}For homogeneous Dirichlet velocity on the whole boundary and mean-zero pressure, this\revblack{} inf-sup condition is known to hold for the Taylor--Hood finite element space on a flat triangulation of a fixed domain\revblue{}; for the pair $\dot S_h^k(\Omega_{f,h}^n)\times Q_h^{k-1}(\Omega_{f,h}^n)$ in \eqref{inf_sup_condition}, with zero velocity only on the outer boundary and without a mean-zero constraint, it is proved in Section~\ref{section:infsup}.\revblack{}} Here we need to prove that this estimate holds with curved triangulation on the numerical domains $\Omega_{f,h}^n$, $n=1,\dots,[T/\tau]$, for some positive constant $ \kappa $ independent of $ h $ and $ \tau$.

The second technical issue is how to derive $L^{\infty}(0,T;H^{1})$ stability for the coupled FSI problem. For the individual Navier-Stokes equations or the hyperbolic system, the $L^{\infty}(0,T;H^{1})$ stability estimate can be derived by choosing the test function as the time derivative of the solution. However, in the coupled system \eqref{weak-form}, this approach encounters difficulty when choosing the test function $\eta = \partial_t v$ to obtain $L^{\infty}(0,T;H^{1})$ stability of the fluid velocity $v$. The difficulty is that we are compelled to choose $\xi =
\partial_{tt}u$ due to the continuity condition
\eqref{FSPSI_model_i_a} across the interface, and this is not the
correct test function for the \revblue{}structural equations\revblack{}.
% which induces the term $(\epsilon (u), \epsilon (\partial_{tt}u))_{\Omega_2}$. Integration by parts necessitates estimating the $ H^{1} $ norm of $ \partial_t
% u $, which cannot be directly controlled via energy estimates.
To overcome this challenge, we can differentiate \eqref{weak-form} with respect to time and then select the test function $
(\eta, \xi) = (\partial_{t}v, \partial_{tt}u) $ in the newly
obtained equation.

A conditional stability estimate for the numerical scheme, assuming that the errors of the numerical solutions satisfy certain estimates (which will be proved later in the error estimates), is proved in the following Proposition.

\begin{prop}[Conditional stability estimates]\label{stab_thm}
Under the assumptions of Theorem \ref{main_theorem}, we further assume that the numerical solution determined by \eqref{fully_scheme} satisfies the following conditions for $1\le n \le m$ (with coefficient $1$ on the right-hand sides):
    \begin{align}\label{cdt_stab}
        &\|e_{x_f}^{*,n-1} \|_{W^{1,\infty}(\Omega_{f,h}^{*,n-1})}
        + \| e_{v}^{*,n - 1} \|_{W^{1,\infty}(\Omega_{f,h}^{*,n - 1})}
        + \| e_{w_f}^{*,n - 1} \|_{W^{1,\infty}(\Omega_{f,h}^{*,n - 1})} \le h^{-\frac{d}{4}} (\tau^{\frac{1}{2}} + h^{\frac{k}{2}}) .
    \end{align}
Then, under the conditions $\tau = o (h^{\frac{d}{2}})$ and $ h$ is sufficiently small (smaller than some constant), the following results hold:
\begin{enumerate}
\item The inf-sup condition \eqref{inf_sup_condition} holds for $1\le n\le m$, with a constant $\kappa$ independent of $h$, $\tau$, $n$ and $m$.

\item The numerical scheme \eqref{matrix_vector_numerical_solution} admits a unique numerical solution \revblue{}with components $\x_f^n$, $\w_f^n$, $\v^n$, $\p^n$, $\dot\u^n$, and $\u^n$\revblack{}.

\item The following stability estimate holds for $1\le n\le m$:
\begin{align}\revblue{}\label{cdt_stab_eng_est}\revblack{}
    &\revblue{}\| \e_{\x_f}^{n} \|_{\K_f (\x_f^n)}^2 + \| \e_{\w_f}^n \|_{\A_f (\x_f^n)}^2 + \| \e_{\v}^n \|_{\M_f (\x_f^n)}^2 + \| \e_{\v}^n \|_{\A_{f}^{\rm D} (\x_f^n)}^2 +  \| \e_\p^{n} \|_{\M_f (\x_f^n)}^2 + \| \e_{\u}^{n} \|_{\K_s (\x_s)}^2   \notag\revblack{} \\
    &\revblue{}\le C(\tau^2+h^{2k}).\revblack{}
\end{align}
\end{enumerate}
\end{prop}

The proof of Proposition~\ref{stab_thm} is deferred to Section \ref{Section:StabilityProof}. In the following subsection, we prove Theorem \ref{main_theorem} by utilizing the conditional stability estimate in Proposition~\ref{stab_thm}.

\subsection{Proof of Theorem \ref{main_theorem}}\label{section:proof-main}

{
\revblue{}\origblue{}We verify \eqref{cdt_stab} by induction on the time level. All constants below\revblack{} are independent of \revblue{}$h$, $\tau$, and the time level. For the Taylor--Hood elements considered here, $k\ge2$ and $d\in\{2,3\}$, so $k>d/2$.

At the initial time, the numerical and interpolated meshes coincide and $v_h^0=v_h^{*,0}$. Hence $e_{x_f}^{*,0}=e_v^{*,0}=0$. Since the interpolants of $w$ and $v$ agree on the interface, $e_{w_f}^{*,0}=w_h^0-w_h^{*,0}$ belongs to $\mathring S_h^k(\Omega_{f,h}^0)$. Subtracting \eqref{wint_wEE4} at $t=0$ from \eqref{fully_scheme_a} at $n=1$ and testing with $e_{w_f}^{*,0}$ gives\revblack{}
\[
\revblue{}\|\nabla e_{w_f}^{*,0}\|_{L^2(\Omega_{f,h}^0)}^2
=-\mathcal E_4(0,e_{w_f}^{*,0})
\le Ch^k\|e_{w_f}^{*,0}\|_{H^1(\Omega_{f,h}^0)}.\revblack{}
\]
\revblue{}Using the bound \eqref{consistency_error_4}, Poincar\'e's inequality and the inverse inequality yield\revblack{}
\[
\revblue{}\|e_{w_f}^{*,0}\|_{H^1(\Omega_{f,h}^0)}\le Ch^k,
\qquad
\|e_{w_f}^{*,0}\|_{W^{1,\infty}(\Omega_{f,h}^0)}\le Ch^{k-d/2}.\revblack{}
\]
\revblue{}Since $ \tau = o (h^{\frac{d}{2}}) $ and $ k \ge 2 $,\revblack{}
\[
\revblue{}\frac{Ch^{k-d/2}}{h^{-d/4}(\tau^{1/2}+h^{k/2})}
\le Ch^{k/2-d/4}\longrightarrow0,\revblack{}
\]
\revblue{}the following induction hypothesis holds for $m=1$ when $h$ is sufficiently small\revblack{}:
\begin{subequations}\label{induction_assumption}
\begin{align}
&\revblue{}\|e_{x_f}^{*,n-1}\|_{W^{1,\infty}(\Omega_{f,h}^{*,n-1})}
\le \frac12 h^{-d/4}(\tau^{1/2}+h^{k/2}),\label{induction_assumption_a}\revblack{}\\
&\revblue{}\|e_v^{*,n-1}\|_{W^{1,\infty}(\Omega_{f,h}^{*,n-1})}
+\|e_{w_f}^{*,n-1}\|_{W^{1,\infty}(\Omega_{f,h}^{*,n-1})}
\le \frac12 h^{-d/4}(\tau^{1/2}+h^{k/2}),\label{induction_assumption_b}\revblack{}
\end{align}
\end{subequations}
\revblue{}for $1\le n\le m$.

Suppose that \eqref{induction_assumption} holds for some $1\le m\le[T/\tau]-1$. Adding \eqref{induction_assumption_a} and \eqref{induction_assumption_b} gives \eqref{cdt_stab} for $1\le n\le m$. Thus Proposition~\ref{stab_thm}, the consistency estimates\revblack{} in Proposition~\ref{lem_consistency_error} and \eqref{consistency_time_error}, and the \revblue{}initial pressure estimate \eqref{error_estimate_initial_pressure} imply\revblack{}
\begin{align}\revblue{}\label{est_mm1}\revblack{}
&\revblue{}\sup_{1\le n\le m}\Big\{\|\e_\v^n\|_{\M_f(\x_f^n)}+\|\e_\v^n\|_{\A_f^{\rm D}(\x_f^n)}+\|\e_\p^n\|_{\M_f(\x_f^n)}+\|\e_{\w_f}^n\|_{\A_f(\x_f^n)}\Big\}\revblack{}\\
&\revblue{}\quad+\sup_{1\le n\le m}\Big\{\|\e_\u^n\|_{\K_s(\x_s)}+\|\e_{\x_f}^n\|_{\K_f(\x_f^n)}\Big\}\le C(\tau+h^k).\notag\revblack{}
\end{align}
\revblue{}Writing the mesh error equation \eqref{error_matrix_vector_b} in
terms of finite element functions in $\Omega_{f,h}^0$, and using
\eqref{bd-Xh}, \eqref{consistency_time_error}, and
\eqref{induction_assumption}, we obtain\revblack{}
\[
\revblue{}\|e_{x_f}^{*,m}\|_{W^{1,\infty}(\Omega_{f,h}^{*,m})}
\le C(1+\tau)h^{-d/4}(\tau^{1/2}+h^{k/2})+C\tau^2.\revblack{}
\]
\revblue{}Since $k>d/2$\revblack{} and \revblue{}$\tau=o(h^{d/2})$, we\revblack{} have
\[
\revblue{}h^{-d/4}(\tau^{1/2}+h^{k/2})
=\left(\frac{\tau}{h^{d/2}}\right)^{1/2}+h^{(2k-d)/4}\longrightarrow0.\revblack{}
\]
\revblue{}Thus the right-hand side tends to zero, and
Lemma~\ref{middle_domain_norm_initial} applies with $\y=\x_f^m$ and
$\z=\x_f^{*,m}$. The norm comparisons \eqref{equivalent_norms} and
\eqref{Korn_equivalence}, Poincar\'e's inequality, and the inverse
inequality in $\Omega_{f,h}^{*,m}$ now give\revblack{}
\begin{align*}
&\revblue{}\|e_{x_f}^{*,m}\|_{W^{1,\infty}(\Omega_{f,h}^{*,m})}
+\|e_v^{*,m}\|_{W^{1,\infty}(\Omega_{f,h}^{*,m})}
+\|e_{w_f}^{*,m}\|_{W^{1,\infty}(\Omega_{f,h}^{*,m})}\le Ch^{-d/2}(\tau+h^k).\revblack{}
\end{align*}
\revblue{}The ratio of this bound to the right-hand side of \eqref{cdt_stab} satisfies\revblack{}
\[
\revblue{}\frac{Ch^{-d/2}(\tau+h^k)}{h^{-d/4}(\tau^{1/2}+h^{k/2})}
\le Ch^{-d/4}(\tau^{1/2}+h^{k/2})\longrightarrow0\revblack{}
\]
\revblue{}under the conditions $\tau=o(h^{d/2})$ and $k>d/2$. Therefore, for sufficiently small $h$, the sum of the three norms is at most $\frac12 h^{-d/4}(\tau^{1/2}+h^{k/2})$. Thus \eqref{induction_assumption} holds with $m$ replaced by $m+1$, which completes the induction. The required smallness is uniform in $m$, since the constants above are independent of the time level. In particular, \eqref{cdt_stab} holds with coefficient $1$ at every time step.

Taking $m=[T/\tau]$ in \eqref{est_mm1}, we obtain\revblack{}
\begin{align}\revblue{}\label{fi_estimate_exvau}\revblack{}
&\revblue{}\sup_{1\le n\le[T/\tau]}\Big\{\|\e_\v^n\|_{\M_f(\x_f^n)}+\|\e_\v^n\|_{\A_f^{\rm D}(\x_f^n)}+\|\e_\p^n\|_{\M_f(\x_f^n)}+\|\e_{\w_f}^n\|_{\A_f(\x_f^n)}\Big\}\revblack{}\\*
&\revblue{}\quad+\sup_{1\le n\le[T/\tau]}\Big\{\|\e_\u^n\|_{\K_s(\x_s)}+\|\e_{\x_f}^n\|_{\K_f(\x_f^n)}\Big\}\le C(\tau+h^k).\notag\revblack{}
\end{align}
\revblue{}The nodal representations of the fluid velocity give\revblack{}
\[
\revblue{}v_h^n\circ X_{f,h}^n-v_h^{*,n}\circ X_{f,h}^{*,n}
=e_v^{*,n}\circ X_{f,h}^{*,n}.\revblack{}
\]
\revblue{}The mesh position, mesh velocity, and pressure errors satisfy analogous identities. Poincar\'e's inequality applied to $e_{w_f}^{*,n}-e_v^{*,n}$ controls the $L^2$ norm of the mesh velocity error. Using \eqref{bd-Xh} to pull the errors back to $\Omega_{f,h}^0$, together with \eqref{equivalent_norms} and \eqref{Korn_equivalence}, we obtain \eqref{main_result} from \eqref{fi_estimate_exvau}\revblack{}.\hfill\qed
}

\section{Proof of Proposition~\ref{stab_thm}}\label{section:proof-prop}
\label{Section:StabilityProof}

The proof of Proposition~\ref{stab_thm} is based on a series of energy estimates which are stated in the lemmas that follow. To prepare for these lemmas, we begin with the following auxiliary results and technical preliminaries.

\subsection{Equivalence of norms on the numerical domains}
\label{section:norm-equivalence}

Let $ \Omega_{f,h}^{n,\theta} $ denote the intermediate domain
generated by the vector $ \x_f^{*,n} + \theta \e_{\x_f}^n $ for $ 0
\le \theta \le 1 $, where the finite element functions $
\eta_{h}^{\theta} $, $ e_{x_{f}}^{n,\theta} $, $
e_{w_{f}}^{n,\theta} $, $ e_{v}^{n,\theta} $, $ v_h^{n,\theta} $, $
p_{h}^{n,\theta} $, $ \hat{v}_h^{n,\theta} $, $ \hat{w}_h^{n,\theta}
$, $ v_h^{*,n,\theta} $, $ w_h^{*,n,\theta} $ are defined with nodal
vectors $ \etaa $, $ \e_{\x_f}^{n} $, $ \e_{\w_f}^{n} $, $
\e_{\v}^{n} $, $ \v^n $, $ \p^{n} $, $ \v^{*,n} + \theta \e_\v^{n}
$, $ \w_f^{*,n} + \theta \e_{\w_f}^n $, $ \v^{*,n} $, $ \w_f^{*,n}
$, respectively, while the finite element functions $ e_{x_f}^{*,n}
$, $ e_v^{*,n} $, $ e_{w_f}^{*,n} $ are defined in $
\Omega_{f,h}^{*,n} $ with nodal vectors $ \e_{\x_f}^{n} $, $ \e_\v^n
$ and $ \e_{\w_f}^{n} $, respectively. {\revblue{}\origblue{}The superscript
$*$ on these error functions specifies the interpolated domain.
Their nodal error vectors are the same as those of the corresponding
functions in $\Omega_{f,h}^{n,\theta}$ and carry no additional
star.\revblack{}}

We define the pullback operator similar to \eqref{pull_back_ope} from $ C^0 (\Omega_{f,h}^{m,\theta}) $ to $ C^0 (\Omega_{f,h}^{n,\theta}) $, and denote this pullback operator again by $ P_h^{m,n} $ if there is no confusion arisen in the context.

From \eqref{error_matrix_vector_b} we have
\revblue{}$\e_{\x_f}^n = \e_{\x_f}^{n-1} + \tau (\e_{\w_f}^{n-1} {\origblue{}-\FF_1^{n-1}}) $\revblack{}.
Therefore, by denoting $e_{X_f,h}^n := X_{f,h}^{n} - X_{f,h}^{*,n} $ we have
$$
\revblue{}e_{X_f,h}^n
= e_{X_f,h}^{n-1} + \tau e_{w_f}^{*,n-1} \circ X_{f,h}^{*,n-1} {\origblue{}-\tau \mathcal{F}_1^{n-1}} .\revblack{}
$$
Hence, we have
$$
\revblue{}\| e_{X_f,h}^n \|_{W^{1,\infty}(\Omega_{f,h}^0)}
\le \| e_{X_f,h}^{n-1} \|_{W^{1,\infty}(\Omega_{f,h}^0)} + C\tau \|e_{w_f}^{*,n-1} \|_{W^{1,\infty}({\origblue{}\Omega_{f,h}^{*,n-1}})} + \tau \|\mathcal{F}_1^{n-1} \|_{W^{1,\infty}(\Omega_{f,h}^0)}.\revblack{}
$$
By summing up this result for $n=1,\cdots,m$ and using the condition \eqref{cdt_stab} together with the error \eqref{consistency_time_error}, we obtain
$$
\revblue{}\max_{1\le n\le m}\| e_{X_f,h}^n \|_{W^{1,\infty}(\Omega_{f,h}^0)}
\le C\tau \sum_{n=1}^m \|e_{w_f}^{*,n-1} \|_{W^{1,\infty}({\origblue{}\Omega_{f,h}^{*,n-1}})}
+ C\tau
\le Ch^{-\frac{d}{4}} (\tau^{\frac{1}{2}} + h^{\frac{k}{2}}).\revblack{}
$$
{\revblue{}\origblue{}The conditions $\tau=o(h^{d/2})$ and $k>d/2$\revblack{} in Proposition~\ref{stab_thm} \revblue{}ensure\revblack{} that $\| e_{X_f,h}^n \|_{W^{1,\infty}}$ is sufficiently small} and therefore $X_{f,h}^n$ is a small perturbation of $X_{f,h}^{*,n}$ in the $W^{1,\infty}$ norm. This ensures that $X_{f,h}^n:\Omega_{f,h}^0\rightarrow \Omega_{f,h}^{n}$ is invertible and satisfying the following estimates:
\begin{equation}\label{Xfh-W1infty}
\|X_{f,h}^n\|_{W^{1,\infty}(\Omega_{f,h}^0)}
+ \|(X_{f,h}^n)^{-1}\|_{W^{1,\infty}(\Omega_{f,h}^n)}
\le C
\quad\mbox{for}\,\,\, n=1,\cdots,m.
\end{equation}
%
% From \eqref{matrix_vector_numerical_solution_b} we have
% $ \x_f^\ell - \x_f^{\ell-1} = \tau \w_f^{\ell-1} $ as a nodal vector, or equivalently $X_h^{\ell}-X_h^{\ell-1}=\tau w_{f,h}^{\ell-1}\circ X_h^{\ell-1}$ as a finite element function on $\Omega_{f,h}^0$. Under the assumptions of Proposition~\ref{stab_thm}, the $ W^{1,\infty} $ boundedness of $e_{w_f}^{*,\ell - 1} $ and $ w_h^{*,\ell-1} $ ensures that $ \| w_{h}^{\ell-1} \|_{W^{1,\infty}(\Omega_{f,h}^{\ell-1})} $ is also bounded (via the triangle inequality). This shows that
% \begin{align*}
% \|X_h^{\ell}\|_{W^{1,\infty}(\Omega_{f,h}^0)}
% &\le \|X_h^{\ell-1}\|_{W^{1,\infty}(\Omega_{f,h}^0)}
% +\tau \|w_{f,h}^{\ell-1}\|_{W^{1,\infty}(\Omega_{f,h}^{\ell-1})}\|X_h^{\ell-1}\|_{W^{1,\infty}(\Omega_{f,h}^0)} \\
% &\le \|X_h^{\ell-1}\|_{W^{1,\infty}(\Omega_{f,h}^0)}
% + C\tau \|X_h^{\ell-1}\|_{W^{1,\infty}(\Omega_{f,h}^0)} .
% \end{align*}
% By applying the discrete Gr\"onwall's inequality, we then obtain that the following norms are equivalent for $ n \ge 0 $ with $ n \tau \le T $:
% \begin{align}
% \|e_{x_f}^{*,\ell}\|_{W^{1,\infty}(\Omega_{f,h}^{\ell-1})}
% &\le \|e_{x_f}^{*,\ell-1}\|_{W^{1,\infty}(\Omega_{f,h}^{\ell-1})} + \tau(\|e_{w_f}^{*,\ell-1}\|_{W^{1,\infty}(\Omega_{f,h}^{\ell-1})} + \|\mathcal{F}_1^{n-1}\|_{W^{1,\infty}(\Omega_{f,h}^{\ell-1})}) \notag\\
% &\le C
% \end{align}
This guarantees the following equivalence of norms for $n=1,\cdots,m$:
\begin{subequations}\label{equiv_n_0_MA}
    \begin{align}
    & \|\phi\|_{W^{1,p}(\Omega_{f,h}^{n})}
    \sim \|P_h^{n,0}\phi\|_{W^{1,p}(\Omega_{f,h}^0)}
    \quad \mbox{for $\phi\in W^{1,p}(\Omega_{f,h}^{n})$ and $1\le p\le\infty$} ,\\
    & \| {\bm\eta} \|_{\M_f (\x_f^n)}^{2}
    \sim \| {\bm\eta} \|_{\M_f (\x_f^0)}^{2}
    \,\,\,\mbox{and}\,\,\,
    \| {\bm\eta}\|_{\A_f (\x_f^n)}^{2} \sim \| {\bm\eta}\|_{\A_f (\x_f^0)}^{2}
    \quad\mbox{for a nodal vector ${\bm\eta}$}.
\end{align}
\end{subequations}

Moreover, by considering $ \y = \x_f^n $ and $ \z = \x_f^{n-1} $ in the context of Section \ref{comparison_of_different_domain}, Lemma~\ref{Lemma_difference_integral} and Lemma~\ref{norm_compare_different}, we obtain the following results for \revblue{}$ 1\le n \le m $\revblack{}:
\begin{subequations}\label{equiv_nminus1_n}
\begin{align}
    \Big| \| \cdot \|_{\M_f (\x_f^n)}^2 - \| \cdot \|_{\M_f (\x_f^{n-1})}^{2} \Big| \le &\, C \tau \| \cdot \|_{\M_f (\x_f^{n-1})}^{2}, \label{equiv_nminus1_n_a}\\
    \Big| \| \cdot \|_{\A_f (\x_f^n)}^2 - \| \cdot \|_{\A_f (\x_f^{n-1})}^{2} \Big| \le &\, C \tau \| \cdot \|_{\A_f (\x_f^{n-1})}^{2},\label{equiv_nminus1_n_b}\\
    \Big| \| \cdot \|_{\A_{f}^{\rm D} (\x_f^n)}^2 - \| \cdot \|_{\A_{f}^{\rm D} (\x_f^{n-1})}^{2} \Big| \le &\, C \tau\| \cdot \|_{\A_f (\x_{f}^{n-1})}^2 .\label{equiv_nminus1_n_c}
\end{align}
\end{subequations}
% By applying the discrete Gr\"onwall's inequality, we then obtain that the following norms are equivalent for $ n \ge 0 $ with $ n \tau \le T $,

Since $\|X_{f,h}^{*,n}\|_{W^{1,\infty}(\Omega_{f,h}^0)} $ and $\|(X_{f,h}^{*,n})^{-1}\|_{W^{1,\infty}(\Omega_{f,h}^{*,n})} $ are also bounded as shown in \eqref{bd-Xh}, it follows that \eqref{equiv_n_0_MA} is also valid when $\Omega_{f,h}^{n}$ and $ \x_f^{n} $ are replaced by $\Omega_{f,h}^{*,n}$ and $ \x_f^{*,n} $, respectively.

Moreover, under the assumptions of Proposition~\ref{stab_thm},
{\revblue{}\origblue{}with $P_h^{m,m-1}$ denoting the pullback between the
interpolated domains, we have\revblack{}
\begin{align*}
\revblue{}\|P_h^{m,m-1}e_{x_f}^{*,m}\|_{W^{1,\infty}(\Omega_{f,h}^{*,m-1})}\revblack{}
&\revblue{}\le \|e_{x_f}^{*,m-1}\|_{W^{1,\infty}(\Omega_{f,h}^{*,m-1})}
+\tau\|e_{w_f}^{*,m-1}\|_{W^{1,\infty}(\Omega_{f,h}^{*,m-1})}\revblack{}\\
&\revblue{}\quad+\tau\|\mathcal{F}_1^{m-1}\circ(X_{f,h}^{*,m-1})^{-1}\|_{W^{1,\infty}(\Omega_{f,h}^{*,m-1})}\revblack{}\\
&\revblue{}\le Ch^{-\frac{d}{4}} (\tau^{\frac{1}{2}} + h^{\frac{k}{2}}) + C\tau^2  \le Ch^{-\frac{d}{4}} (\tau^{\frac{1}{2}} + h^{\frac{k}{2}}),\revblack{}
\end{align*}
and therefore
\begin{align}\revblue{}\label{exm_w1inf}
\|e_{x_f}^{*,m}\|_{W^{1,\infty}(\Omega_{f,h}^{*,m})}
\sim \|P_h^{m,m-1}e_{x_f}^{*,m}\|_{W^{1,\infty}(\Omega_{f,h}^{*,m-1})}\revblack{}
&\revblue{}\le Ch^{-\frac{d}{4}} (\tau^{\frac{1}{2}} + h^{\frac{k}{2}}) .\revblack{}
\end{align}
} {\revblue{}\origblue{}For each $0\le n\le m$, we apply
Lemma~\ref{middle_domain_norm_initial} with $\z=\x_f^{*,n}$ and
$\y=\x_f^n$. Its starting domain is then
$\Omega_{f,h}[\z]=\Omega_{f,h}^{*,n}$, and its function $e_h^0$ is
$e_{x_f}^{n,0}=e_{x_f}^{*,n}$ in this domain. The condition
\eqref{cdt_stab} for $n<m$, together with \eqref{exm_w1inf} for
$n=m$, gives\revblack{}
\[
\revblue{}\|\nabla e_h^0\|_{L^\infty(\Omega_{f,h}[\z])}
=\|\nabla e_{x_f}^{*,n}\|_{L^\infty(\Omega_{f,h}^{*,n})}
\le Ch^{-d/4}(\tau^{1/2}+h^{k/2})\le\frac12\revblack{}
\]
\revblue{}for sufficiently small\revblack{} $h$\revblue{}, uniformly in $n$ and $m$.
Here $h^{-d/4}(\tau^{1/2}+h^{k/2})\to0$ follows from
$\tau=o(h^{d/2})$ and $k>d/2$. Thus\revblack{} Lemma~\ref{middle_domain_norm_initial}
\revblue{}and \eqref{equivalent_norms} give\revblack{}}
\begin{align}
    \text{the norms }\| \cdot \|_{W^{1,p}(\Omega_{f,h}^{n,\theta})}\text{ are equivalent for } 0 \le \theta \le 1 \text{ and } 1 \le p \le \infty.
\end{align}

\subsection{Proof of the inf-sup condition}\label{section:infsup}
\label{section:inf-sup}

{ \revblue{}\origblue{}We prove \eqref{inf_sup_condition} for the pair $\dot
S_h^k(\Omega_{f,h}^n)\times Q_h^{k-1}(\Omega_{f,h}^n)$, with zero
velocity on the outer boundary and no mean-zero constraint on the
pressure. The moving-mesh result in \cite[Theorem~3.3]{Martin2009}
concerns the two-dimensional $P_2$--$P_1$ pair with zero velocity on
the whole boundary and mean-zero pressure. For the boundary
conditions considered here, Avalos and Toundykov
\cite{avalos2016uniform} proved a uniform discrete\revblack{}
inf-sup condition \revblue{}for the two-dimensional $P_2$--$P_1$ pair in a
fixed polygonal domain. We give a short argument for $k\ge2$ in
dimensions $d=2,3$ on a flat mesh, and then transfer the estimate to
the computed isoparametric mesh. Here $k\ge2$ is required for the
uniform Taylor--Hood stability result used below.

Let $D$ be a connected polygonal or polyhedral fluid domain with
a closed inner boundary enclosing a region $B$, separated from the
outer boundary. Consider a shape-regular\revblack{}, quasi-uniform \revblue{}simplicial
mesh satisfying the hypotheses of
\cite[Theorems~8.8.1 and~8.8.2]{boffi2013mixed}, where the stability of the $P_k$--$P_{k-1}$ Taylor--Hood pairs with $k\ge2$ due to Brezzi and Falk ($d=2$) and to Boffi ($d=3$) is presented.
Let $L_0^2(D)=\{q\in L^2(D):\int_Dq=0\}$.
The standard Taylor--Hood estimate is\revblack{}
\[
\revblue{}\beta_0\|q_h^0\|_{L^2(D)}
\le\sup_{0\ne\eta_h\in\mathring S_h^k(D)}
\frac{(q_h^0,\nabla\cdot\eta_h)_D}{\|\eta_h\|_{H^1(D)}}
\quad\forall q_h^0\in Q_h^{k-1}(D)\cap L_0^2(D),\revblack{}
\]
with \revblue{}$\beta_0>0$ independent of $h$.
For $q_h=q_h^0+\overline q_h$, where $q_h^0$ has zero mean, set\revblack{}
\[
\revblue{}S(q_h)=\sup_{0\ne\eta_h\in\dot S_h^k(D)}
\frac{(q_h,\nabla\cdot\eta_h)_D}{\|\eta_h\|_{H^1(D)}}.\revblack{}
\]
\revblue{}Since $\mathring S_h^k(D)\subset\dot S_h^k(D)$ and
$\int_D\nabla\cdot\eta_h=0$ for every
$\eta_h\in\mathring S_h^k(D)$, we obtain\revblack{}
\[
\revblue{}\begin{aligned}
\beta_0\|q_h^0\|_{L^2(D)}
&\le\sup_{0\ne\eta_h\in\mathring S_h^k(D)}
\frac{(q_h^0,\nabla\cdot\eta_h)_D}{\|\eta_h\|_{H^1(D)}}=\sup_{0\ne\eta_h\in\mathring S_h^k(D)}
\frac{(q_h,\nabla\cdot\eta_h)_D}{\|\eta_h\|_{H^1(D)}}\le S(q_h).
\end{aligned}\revblack{}
\]
\revblue{}To control the constant part, choose a Lipschitz cutoff $\rho$
equal to one near the inner boundary and zero near the outer
boundary, and set $\chi_h=I_h^1(-\rho x)$, where
$I_h^1:C^0(\overline D)^d\to S_h^1(D)$ denotes piecewise linear
nodal interpolation.
This function belongs to $\dot S_h^k(D)$,
has an $H^1$ norm bounded independently of $h$, equals $-x$
on the inner boundary, and vanishes on the outer boundary. Hence\revblack{}
\[
\revblue{}\int_D\nabla\cdot\chi_h=d|B|>0,\qquad
d|B||\overline q_h|
\le\|\chi_h\|_{H^1(D)}
\bigl(S(q_h)+\sqrt d\,\|q_h^0\|_{L^2(D)}\bigr).\revblack{}
\]
\revblue{}Together with
$\|q_h\|_{L^2(D)}\le\|q_h^0\|_{L^2(D)}+|D|^{1/2}|\overline q_h|$,
this proves $\|q_h\|_{L^2(D)}\le C S(q_h)$.
The constant depends only on $\beta_0^{-1}$, an upper bound for
$\|\chi_h\|_{H^1(D)}$ and $|D|$, and a positive lower bound for $|B|$.

We now apply this argument to the flat meshes associated with the
interpolated domains and verify that these bounds are uniform. For
the immersed configuration specified in Section~\ref{section:model},
the smooth invertible flow on $[0,T]$ gives a uniform separation of
these boundaries and a positive lower bound for the enclosed
structural volume.

Let $\hat K$ be the flat reference simplex. For each possibly curved
initial element $K_0\in\mathscr K_f(0)$, let $F_{K_0}:\hat K\to K_0$
be its isoparametric map, and set\revblack{}
\[
\revblue{}F_K^{*,n}=X_{f,h}^{*,n}\circ F_{K_0},\qquad
F_K^n=X_{f,h}^n\circ F_{K_0},\qquad
\widetilde F_K^n=I_{\hat K}^1F_K^{*,n},\revblack{}
\]
\revblue{}where $I_{\hat K}^1:C^0(\overline{\hat K})\longrightarrow\mathbb
P^1(\hat K)$ denotes vertex interpolation. We denote the images of
$\hat K$ under $F_K^{*,n}$, $F_K^n$, and $\widetilde F_K^n$ by
$K^{*,n}$, $K^n$, and $\widetilde K^n$, respectively.
Figure~\ref{fig:infsup-maps} summarizes the element maps used in
this proof.\revblack{}
\begin{figure}[htbp]
\centering
\includegraphics[height=8cm]{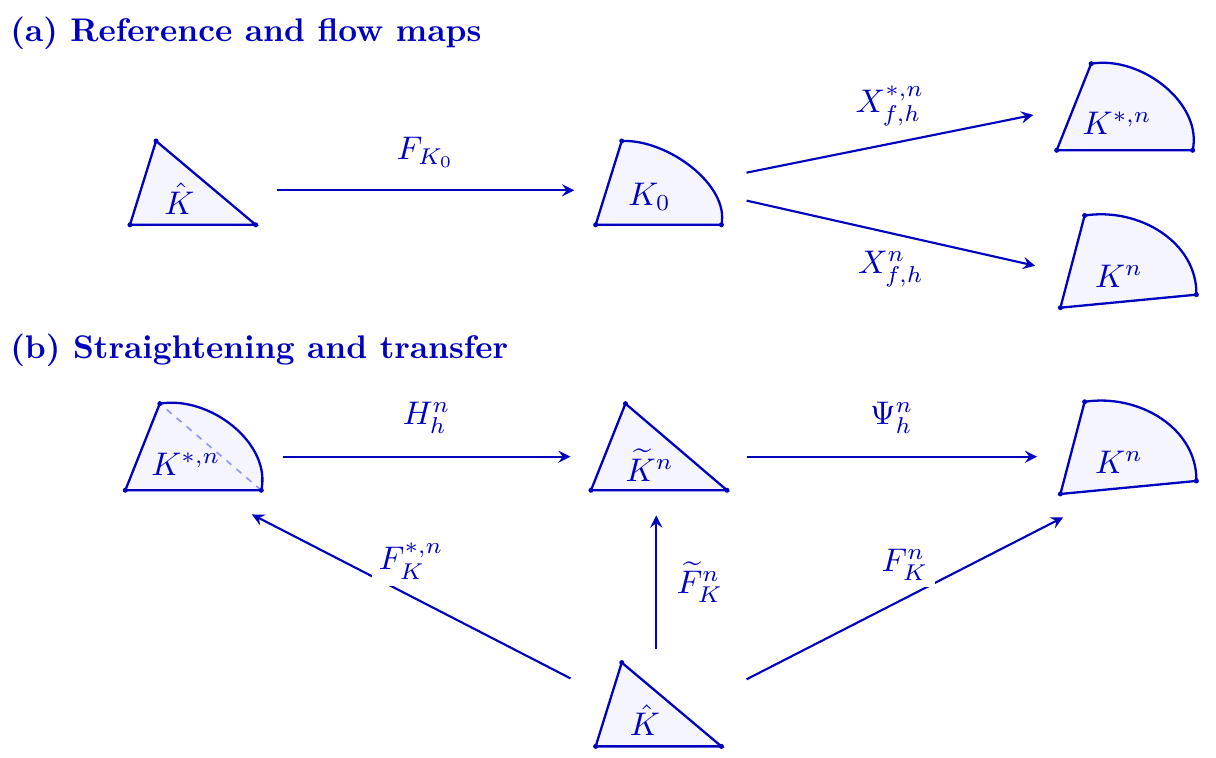}
 \origblue{}\caption{\revblue{}Two-panel diagram of element maps used in the
inf-sup proof. The reference triangle maps to an initial curved
element, which maps to interpolated and computed current elements.
The interpolated element is straightened while retaining its
vertices, then mapped to the computed element. Additional arrows map
the reference triangle directly to each of these three current
elements. The elements $\hat K$ and $\widetilde K^n$ are flat, while
$K_0$, $K^{*,n}$, and $K^n$ may be curved.\revblack{}}
\label{fig:infsup-maps}
%\par\smallskip
%{\small\justifying\noindent
%\textbf{Alt text:} Two-panel diagram of element maps. The reference triangle
%maps to an initial curved element, which maps to interpolated and computed
%current elements. The interpolated element is straightened while retaining
%its vertices, then mapped to the computed element. Additional arrows map
%the reference triangle directly to each of these three current elements.
%\par}
\end{figure}

\revblue{}We write $\nabla_{\hat x}$ for differentiation\revblack{} with \revblue{}respect to the
coordinates $\hat x$ on $\hat K$.
For the quasi-uniform initial isoparametric family constructed as in
\cite{lenoir1986optimal}, the reference maps satisfy\revblack{}
\[
\revblue{}\|\nabla_{\hat x}F_{K_0}\|_{L^\infty}\le Ch,\qquad
\|(\nabla_{\hat x}F_{K_0})^{-1}\|_{L^\infty}\le Ch^{-1},\qquad
\|\nabla_{\hat x}^2F_{K_0}\|_{L^\infty}\le Ch^2.\revblack{}
\]
\revblue{}By the chain rule and \eqref{bd-Xh}, these bounds give
$\|\nabla_{\hat x}^2F_K^{*,n}\|_{L^\infty(\hat K)}\le Ch^2$.
Since $\hat K$ is fixed,\revblack{} the \revblue{}$W^{1,\infty}$ error of linear
interpolation is bounded by this second-derivative seminorm. Hence\revblack{}
\[
\revblue{}\|\widetilde F_K^n-F_K^{*,n}\|_{W^{1,\infty}(\hat K)}\le Ch^2,
\qquad
\|(\nabla_{\hat x}F_K^{*,n})^{-1}\|_{L^\infty(\hat K)}\le Ch^{-1}.\revblack{}
\]
\revblue{}Define $H_h^n$ in the interpolated domain by
$H_h^n|_{K^{*,n}}=\widetilde F_K^n\circ(F_K^{*,n})^{-1}$. The
definitions agree on common faces. On each element,
$H_h^n-\mathrm{id}=(\widetilde
F_K^n-F_K^{*,n})\circ(F_K^{*,n})^{-1}$. Differentiation in the
physical coordinates introduces the inverse Jacobian, whose norm is
$O(h^{-1})$. Thus the preceding $O(h^2)$ interpolation error yields
$\|H_h^n-\mathrm{id}\|_{W^{1,\infty}(\Omega_{f,h}^{*,n})}\le Ch$.
The uniformly bi-Lipschitz lifts to the smooth exact domains imply
that any two points $x,y\in\Omega_{f,h}^{*,n}$ can be joined within
this domain by a path of length at most $C|x-y|$. Integrating the
gradient of $H_h^n-\mathrm{id}$ along such a path gives\revblack{}
\[
\revblue{}|(H_h^n-\mathrm{id})(x)-(H_h^n-\mathrm{id})(y)|\le Ch|x-y|.\revblack{}
\]
\revblue{}Thus $|H_h^n(x)-H_h^n(y)|\ge(1-Ch)|x-y|$, and $H_h^n$ is
bi-Lipschitz for small $h$.
Its image $\widetilde\Omega_{f,h}^{*,n}$ has a conforming flat mesh
$\widetilde{\mathscr K}_f^n$ with uniformly\revblack{} shape-regular and
\revblue{}quasi-uniform elements $\widetilde F_K^n(\hat K)$.
Writing
$\widetilde X_{f,h}^{*,n}=H_h^n\circ X_{f,h}^{*,n}\circ(H_h^0)^{-1}$,
we have\revblack{}
\begin{align}\revblue{}\label{W1inf-widetilde-Xfh}
\max_{t_n\in[0,T]}\Big(
\|\widetilde X_{f,h}^{*,n}\|_{W^{1,\infty}(\widetilde\Omega_{f,h}^{*,0})}
+\|(\widetilde X_{f,h}^{*,n})^{-1}\|_{W^{1,\infty}(\widetilde\Omega_{f,h}^{*,n})}
\Big)\le C.\revblack{}
\end{align}

\revblue{}We next verify that the continuous inf-sup constants are uniform.
Define\revblack{}
\begin{align}\revblue{}\label{def-ct}
c(t)=\inf_{0\ne q\in L_0^2(\Omega_f(t))}
\sup_{0\ne\eta\in H_0^1(\Omega_f(t))^d}
\frac{(q,\nabla\cdot\eta)_{\Omega_f(t)}}
{\|q\|_{L^2(\Omega_f(t))}\|\eta\|_{H^1(\Omega_f(t))}}.\revblack{}
\end{align}
\revblue{}For $J=\det(\widehat\nabla X_f(\cdot,t))$, where $\widehat\nabla$
acts on the initial fluid domain $\Omega_f(0)$, the function
$\widehat q=J(q\circ X_f(\cdot,t))$ has zero mean in $\Omega_f(0)$.
Choose $\widehat\eta\in H_0^1(\Omega_f(0))^d$ with
$\widehat\nabla\cdot\widehat\eta=\widehat q$\revblack{} and
\revblue{}$\|\widehat\eta\|_{H^1}\le C\|\widehat q\|_{L^2}$. Its Piola
transform, defined by $\eta\circ X_f=J^{-1}(\widehat\nabla
X_f)\widehat\eta$, satisfies $\nabla\cdot\eta=q$ and
$\|\eta\|_{H^1}\le C\|q\|_{L^2}$, with $C$ uniform in $t$ by the
smoothness assumptions on $X_f$ and its inverse. Thus $c(t)\ge
c_*>0$ on $[0,T]$.

The lift $\Lambda_h^n=\Phi_{f,h}^*(\cdot,t_n)\circ(H_h^n)^{-1}$ maps $\widetilde\Omega_{f,h}^{*,n}$
onto $\Omega_f(t_n)$ and satisfies
$\|\Lambda_h^n-\mathrm{id}\|_{W^{1,\infty}(\widetilde\Omega_{f,h}^{*,n})}\le Ch$.
If $q\in L_0^2(\widetilde\Omega_{f,h}^{*,n})$\revblack{} and \revblue{}$q^\ell=q\circ(\Lambda_h^n)^{-1}$, then
the mean $\overline{q^\ell}$ of $q^\ell$ satisfies\revblack{}
\[
\revblue{}|\overline{q^\ell}|\le Ch\|q\|_{L^2(\widetilde\Omega_{f,h}^{*,n})},\qquad
\|q^\ell-\overline{q^\ell}\|_{L^2(\Omega_f(t_n))}
\ge c\|q\|_{L^2(\widetilde\Omega_{f,h}^{*,n})}.\revblack{}
\]
\revblue{}Apply \eqref{def-ct} to $q^\ell-\overline{q^\ell}$ and pull the
velocity back by composition with $\Lambda_h^n$.
The zero boundary trace is preserved, and the change in the divergence
pairing is bounded by $Ch\|q\|_{L^2}\|\eta\|_{H^1}$.
Absorbing this perturbation proves a uniform continuous\revblack{} inf-sup
\revblue{}bound on $\widetilde\Omega_{f,h}^{*,n}$.

To obtain a uniform discrete inf-sup bound from the continuous
bound above, we verify the mesh hypotheses of the Taylor--Hood
stability results.
In three dimensions, the interior-vertex hypothesis of
\cite[Theorem~8.8.2]{boffi2013mixed} holds for sufficiently small $h$:
if all four vertices of a tetrahedron lay on the boundary, they would
lie in one uniformly smooth boundary chart. Their distances from the
tangent plane at one vertex would be $O(h_K^2)$; hence the plane
through three of them is tilted by an angle $O(h_K)$ with respect to
the tangent plane, the fourth vertex is at distance $O(h_K^2)$ from
that plane, and the tetrahedron would have volume $O(h_K^4)$,
contradicting the shape-regularity bound $|K|\ge ch_K^3$.
In two dimensions, the mesh contains at least three triangles for
small $h$, as required by \cite[Theorem~8.8.1]{boffi2013mixed}, and
the same argument shows that no triangle has all three vertices on
the boundary for sufficiently small $h$ (its area would be $O(h_K^3)$),
so every triangle has an interior vertex, which is the hypothesis
used in some versions of the two-dimensional stability proof. Boundary vertices lie on the exact boundary,
and the inner and outer boundaries remain uniformly separated.
Thus the discrete inf-sup\revblack{} constant \revblue{}$\beta_0$ in the preceding
flat-mesh argument can be chosen independently of $h$ and $n$:
the constants in
\cite[Section~8.5 and Theorems~8.8.1--8.8.2]{boffi2013mixed}
depend on the fixed degree, the uniform mesh regularity bounds,
and the continuous inf-sup bound just established.

Let $B_h^n$ be the region enclosed by
$\widetilde\Gamma_h^{*,n}=H_h^n(\Gamma_h^{*,n})$.
The uniform separation from the outer boundary allows the cutoffs
$\rho_h^n$ in the preceding construction to have uniformly bounded
Lipschitz norms. Therefore
$\chi_h^n=I_h^1(-\rho_h^n x)$ satisfies
$\|\chi_h^n\|_{H^1(\widetilde\Omega_{f,h}^{*,n})}\le C$.
The geometric bounds above give $|\widetilde\Omega_{f,h}^{*,n}|\le C$ and
$|B_h^n|\ge v_*>0$ uniformly.
Applying the flat-mesh argument with $D=\widetilde\Omega_{f,h}^{*,n}$ yields\revblack{}
\begin{align}\revblue{}\label{inf-sup-flat-constrained}
\kappa_0\|\widetilde q_h\|_{L^2(\widetilde\Omega_{f,h}^{*,n})}
\le\sup_{0\ne\widetilde\eta_h\in\dot S_h^k(\widetilde\Omega_{f,h}^{*,n})}
\frac{(\nabla\cdot\widetilde\eta_h,\widetilde q_h)_{\widetilde\Omega_{f,h}^{*,n}}}
{\|\widetilde\eta_h\|_{H^1(\widetilde\Omega_{f,h}^{*,n})}}
\quad\forall\widetilde q_h\in Q_h^{k-1}(\widetilde\Omega_{f,h}^{*,n}),\revblack{}
\end{align}
\revblue{}with $\kappa_0>0$ independent of $h$, $\tau$, and $n$\revblack{}.

Next, we relate the inf-sup condition \revblue{}on the\revblack{} flat mesh to \revblue{}that on
the computed isoparametric mesh\revblack{} via the geometric map
\begin{align}\revblue{}\label{def-Psi-compatible}
\Psi_h^n=X_{f,h}^n\circ(X_{f,h}^{*,n})^{-1}\circ(H_h^n)^{-1},
\qquad
\Psi_h^n|_{\widetilde K^n}=F_K^n\circ(\widetilde F_K^n)^{-1}.\revblack{}
\end{align}
\revblue{}The invertibility of $X_{f,h}^{*,n}$ follows from \eqref{bd-Xh},
that of $X_{f,h}^n$ was established in
Section~\ref{section:norm-equivalence}, and that of $H_h^n$ was
proved above. Hence $\Psi_h^n$ is a bijection from $\widetilde\Omega_{f,h}^{*,n}$ onto
$\Omega_{f,h}^n$, mapping corresponding interface and outer boundary
faces onto each other. Moreover,\revblack{}
\[
\revblue{}(\eta_h\circ\Psi_h^n)\circ\widetilde F_K^n
=\eta_h\circ F_K^n\in\mathbb P^k(\hat K)^d,
\qquad
(q_h\circ\Psi_h^n)\circ\widetilde F_K^n
=q_h\circ F_K^n\in\mathbb P^{k-1}(\hat K).\revblack{}
\]
\revblue{}These identities, also applied in the reverse direction, show that
composition with $\Psi_h^n$ gives bijections between the two
constrained velocity spaces and between the two pressure spaces.
In particular, the outer boundary condition is preserved.

Under \eqref{cdt_stab}, the mesh-error bound in
Section~\ref{section:norm-equivalence} and the bounds for $H_h^n$
and the interpolated flow map imply\revblack{}
\begin{align}\revblue{}\label{est_Psi_id}
\|\Psi_h^n-\mathrm{id}\|_{W^{1,\infty}(\widetilde\Omega_{f,h}^{*,n})}\revblack{}
&\revblue{}\le C\|(X_{f,h}^n-X_{f,h}^{*,n})\circ(X_{f,h}^{*,n})^{-1}
\|_{W^{1,\infty}(\Omega_{f,h}^{*,n})}+Ch\notag\revblack{}\\
&\revblue{}\le C\bigl[h+h^{-d/4}(\tau^{1/2}+h^{k/2})\bigr].\revblack{}
\end{align}
For \revblue{}$\widetilde\eta_h=\eta_h\circ\Psi_h^n$ and
$\widetilde q_h=q_h\circ\Psi_h^n$, we therefore have\revblack{}
\begin{align}\revblue{}\label{norm-equivl-flat}
\|\widetilde\eta_h\|_{H^1(\widetilde\Omega_{f,h}^{*,n})}\sim
\|\eta_h\|_{H^1(\Omega_{f,h}^n)},\qquad
\|\widetilde q_h\|_{L^2(\widetilde\Omega_{f,h}^{*,n})}\sim
\|q_h\|_{L^2(\Omega_{f,h}^n)}.\revblack{}
\end{align}
\revblue{}Changing variables yields\revblack{}
\begin{align}\revblue{}\label{est_ff}
(\nabla\cdot\eta_h,q_h)_{\Omega_{f,h}^n}
=\bigl(\nabla\widetilde\eta_h^\top:(\nabla\Psi_h^n)^{-1},
\widetilde q_h|\det\nabla\Psi_h^n|\bigr)_{\widetilde\Omega_{f,h}^{*,n}}.\revblack{}
\end{align}
\revblue{}It follows from \eqref{est_Psi_id} that\revblack{}
\begin{align}\revblue{}\label{est_bab}\revblack{}
&\revblue{}\big|(\nabla\cdot\eta_h,q_h)_{\Omega_{f,h}^n}
-(\nabla\cdot\widetilde\eta_h,\widetilde q_h)_{\widetilde\Omega_{f,h}^{*,n}}\big|\le C\bigl[h+h^{-d/4}(\tau^{1/2}+h^{k/2})\bigr]
\|\eta_h\|_{H^1(\Omega_{f,h}^n)}\|q_h\|_{L^2(\Omega_{f,h}^n)}.\revblack{}
\end{align}
\revblue{}Using the bijection of the constrained spaces and
\eqref{inf-sup-flat-constrained}--\eqref{est_bab}, we obtain\revblack{}
\begin{align*}
&\revblue{}\sup_{0\ne\eta_h\in\dot S_h^k(\Omega_{f,h}^n)}
\frac{(\nabla\cdot\eta_h,q_h)_{\Omega_{f,h}^n}}
{\|\eta_h\|_{H^1(\Omega_{f,h}^n)}}\ge\bigl[c\kappa_0-C\bigl(h+h^{-d/4}(\tau^{1/2}+h^{k/2})\bigr)\bigr]
\|q_h\|_{L^2(\Omega_{f,h}^n)}.\revblack{}
\end{align*}
\revblue{}Here $c>0$ comes from the uniform norm equivalences in
\eqref{norm-equivl-flat}. Since $k>d/2$ and $\tau=o(h^{d/2})$, the perturbation tends to zero
as $h\to0$. This proves \eqref{inf_sup_condition}\revblack{} for $1\le n\le m$
with a constant independent of $h$, $\tau$, $n$\revblue{},\revblack{} and $m$.
}

{
\revblue{}\origblue{}We next prove the unique solvability asserted in
Proposition~\ref{stab_thm}. At a fixed time step, the discrete harmonic
Dirichlet problem uniquely determines $\w_f^{n-1}$ from the known
velocity $\v^{n-1}$. Equation
\eqref{matrix_vector_numerical_solution_b} then uniquely determines
$\x_f^n$. It remains to consider the linear coupled
velocity--pressure--structure system on this fixed mesh.

Let $(V_h,\Pi_h,\dot U_h,U_h)$ be the difference of two solutions
obtained from the same data at time level $n$. Their coefficient
vectors satisfy $\mathbf U=\tau\dot{\mathbf U}$ and
$\D_f(\x_f^n)\mathbf V=0$, while $V_h$ and $\dot U_h$ have matching
interface traces. Set\revblack{}
\[
\revblue{}a_h^{n-1}=P_h^{n-1,n}(v_h^{n-1}-w_h^{n-1}).\revblack{}
\]
\revblue{}Testing the homogeneous difference equation with
$(\eta_h,\xi_h,q_h)=(V_h,\dot U_h,\Pi_h)$ cancels the pressure terms and
gives\revblack{}
\begin{align*}
&\revblue{}\frac{\rho_f}{\tau}\|V_h\|_{L^2(\Omega_{f,h}^n)}^2
+2\mu_f\|\mathbb D(V_h)\|_{L^2(\Omega_{f,h}^n)}^2
+\frac{\rho_s}{\tau}\|\dot U_h\|_{L^2(\Omega_{s,h})}^2\revblack{}\\
&\revblue{}\quad+\tau\Bigl(2\mu_s\|\epsilon(\dot U_h)\|_{L^2(\Omega_{s,h})}^2
+\lambda_s\|\widehat\nabla\cdot\dot U_h\|_{L^2(\Omega_{s,h})}^2\Bigr)
=-\rho_f\int_{\Omega_{f,h}^n}
(a_h^{n-1}\cdot\nabla V_h)\cdot V_h.\revblack{}
\end{align*}
\revblue{}The conditional assumptions, the bounds for the exact interpolants,
and the norm equivalences imply
$\|a_h^{n-1}\|_{L^\infty(\Omega_{f,h}^n)}\le C$. Korn's and Young's
inequalities therefore give\revblack{}
\[
\revblue{}\left|\rho_f\int_{\Omega_{f,h}^n}
(a_h^{n-1}\cdot\nabla V_h)\cdot V_h\right|
\le
\mu_f\|\mathbb D(V_h)\|_{L^2(\Omega_{f,h}^n)}^2
+C\|V_h\|_{L^2(\Omega_{f,h}^n)}^2.\revblack{}
\]
\revblue{}For sufficiently small $\tau$, as ensured by the hypotheses of the
proposition when $h$ is sufficiently small, these two relations imply
$V_h=\dot U_h=0$, and hence $U_h=0$. The remaining homogeneous
momentum equation gives\revblack{}
\[
\revblue{}(\Pi_h,\nabla\cdot\eta_h)_{\Omega_{f,h}^n}=0
\qquad\forall\eta_h\in\dot S_h^k(\Omega_{f,h}^n).\revblack{}
\]
\revblue{}Indeed, every such fluid trace has a structural finite element
extension on the matching interface, so the compatible coupled test
space imposes no further restriction on $\eta_h$. The inf-sup
condition \eqref{inf_sup_condition} gives $\Pi_h=0$. Thus the
homogeneous finite-dimensional system has only the zero solution, and
the square linear system has a unique solution.\revblack{}
}

\subsection{Stability estimates for \eqref{error_matrix_vector_b}}

In this subsection, we establish the stability estimates for $ \e_{\x_f}^n $ based on the equation \eqref{error_matrix_vector_b}. These are presented in the following lemma.

\begin{lem}\label{lem_est_ex_MA}
    Under the assumptions of Proposition~\ref{stab_thm}, the solution $ \e_{\x_f}^n $ of \eqref{error_matrix_vector_b} satisfies the following estimate:
    \begin{align}
     \| \e_{\x_f}^{n} \|_{\M_f (\x_{f}^{n})}^{2} + \frac{1}{2} \sum_{\ell = 1}^n \| \delta\e_{\x_f}^\ell  \|_{\M_f (\x_f^\ell)}^{2}
    &\le C \tau \sum_{\ell = 0}^{n-1} \big( \| \e_{\w_f}^{\ell} \|_{\M_f (\x_f^{\ell})}^2 +  \| \FF_1^{\ell} \|_{\M_f (\x_f^0)}^{2} \big), \label{est_exn_M_gron}\\
    \| \e_{\x_f}^n \|_{\A_f (\x_f^n)}^{2} + \frac{1}{2}\sum_{\ell = 1}^n \| \delta\e_{\x_f}^\ell  \|_{\A_f (\x_f^\ell)}^{2}
    &\le C \tau \sum_{\ell = 0}^{n-1} \big( \| \e_{\w_f}^{\ell} \|_{\A_f (\x_f^{\ell})}^2 + \| \FF_1^{\ell} \|_{\A_f (\x_f^0)}^{2}\big).\label{est_exn_A}
    \end{align}
\end{lem}
\begin{proof}
The following result can be obtained by multiplying equation \eqref{error_matrix_vector_b} with $ \mathbf{e}_{\mathbf{x}_f}^n \cdot \mathbf{M}_f(\mathbf{x}_f^n) $:
    \begin{align*}
        \frac{1}{2 \tau}\big((\e_{\x_f}^n + \e_{\x_f}^{n-1}) + (\e_{\x_f}^n - \e_{\x_f}^{n-1})\big)\cdot \M_f (\x_f^n) (\e_{\x_f}^n - \e_{\x_f}^{n-1})  = \e_{\x_{f}}^n \cdot \M_f (\x_{f}^n) ( \e_{\w_f}^{n-1} - \FF_1^{n-1}).
    \end{align*}
Then, by applying the Cauchy--Schwarz inequality to the right-hand side above, we immediately obtain
    \begin{align}\label{eng_1_est}
        &\frac{1}{2\tau}\big(\| \e_{\x_f}^n \|_{\M_f (\x_f^n)}^{2} - \| \e_{\x_f}^{n-1} \|_{\M_f (\x_f^n)}^{2} + \| \delta \e_{\x_f}^n \|_{\M_f (\x_f^n)}^{2} \big) \notag\\
        &\le \| \e_{\x_f}^n \|_{\M_f (\x_f^n)} \big(\| \e_{\w_f}^{n-1} \|_{\M_f (\x_f^n)} + \| \FF_1^{n-1} \|_{\M_f (\x_f^n)}\big).
    \end{align}
We now estimate the term $ \| \mathbf{e}_{\mathbf{x}_f}^{n-1} \|_{\mathbf{M}_f(\mathbf{x}_f^n)}^2 $ using the norm equivalence estimate \eqref{equiv_nminus1_n_a}, which yields
    \begin{align}\label{est_exn-1}
        \| \e_{\x_f}^{n-1} \|_{\M_f (\x_f^n)}^{2} \le (1 + C \tau) \| \e_{\x_f}^{n-1} \|_{\M_f (\x_f^{n-1})}^{2}.
    \end{align}
    Substituting \eqref{est_exn-1} into \eqref{eng_1_est}, we obtain
    \begin{align}
    & \revblue{}\frac{1}{2\tau}\big(\| \e_{\x_f}^n \|_{\M_f (\x_f^n)}^{2} - \| \e_{\x_f}^{n-1} \|_{\M_f (\x_f^{n-1})}^{2} + \| \delta \e_{\x_f}^n \|_{\M_f (\x_f^n)}^{2} \big)\revblack{}\\
    &\revblue{}\le  C\big({\origblue{}\| \e_{\x_f}^{n-1} \|_{\M_f (\x_f^{n-1})}^2} + \| \e_{\x_f}^{n} \|_{\M_f (\x_{f}^{n})}^{2} +\| \e_{\w_f}^{n-1} \|_{\M_f (\x_f^n)}^2 +  \| \FF_1^{n-1} \|_{\M_f (\x_f^n)}^2\big).\notag\revblack{}
    \end{align}
    Similar to \eqref{est_exn-1}, the term $  \| \e_{\w_f}^{n-1} \|_{\M_f (\x_f^n)}^2 $ can be bounded by $ \| \e_{\w_f}^{n-1} \|_{\M_f (\x_f^{n-1})}^2 $. The term $ \| \FF_1^{n-1} \|_{\M_f (\x_f^n)}^2 $ can be bounded by $ \| \FF_1^{n-1} \|_{\M_f (\x_f^{0})}^2 $ by using the equivalence \eqref{equiv_n_0_MA}. Then we get the following estimate.
\begin{align}
    & \frac{1}{2\tau}\big(\| \e_{\x_f}^n \|_{\M_f (\x_f^n)}^{2} - \| \e_{\x_f}^{n-1} \|_{\M_f (\x_f^{n-1})}^{2} + \| \delta\e_{\x_f}^n  \|_{\M_f (\x_f^n)}^{2}\big) \label{est_exn_M}\\
    &\le  C\big(\| \e_{\x_f}^n \|_{\M_f (\x_f^n)}^{2} + \| \e_{\x_f}^{n-1} \|_{\M_f (\x_f^{n-1})}^{2} + \| \e_{\w_f}^{n-1} \|_{\M_f (\x_f^{n-1})}^2 + \| \FF_1^{n-1} \|_{\M_f (\x_f^0)}^{2}\big). \notag
\end{align}
{\revblue{}\origblue{}Multiplying \eqref{est_exn_M} by $\tau$ and summing over the time levels $1,\ldots,n$, with $\e_{\x_f}^0=0$, gives\revblack{}}
\begin{align}\revblue{}\label{est_exn_M_sum}\revblack{}
    &\revblue{}\frac{1}{2} \| \e_{\x_f}^{n} \|_{\M_f (\x_{f}^{n})}^{2} + \frac{1}{2} \sum_{\ell = 1}^n \| \delta\e_{\x_f}^\ell  \|_{\M_f (\x_f^\ell)}^{2}\revblack{} \\
    &\revblue{}\le C \tau \sum_{\ell  = 1}^n \| \e_{\x_f}^\ell \|_{\M_f (\x_f^\ell)}^{2} +C \tau \sum_{\ell = 0}^{n-1} \big( \| \e_{\w_f}^{\ell} \|_{\M_f (\x_f^{\ell})}^2 + \| \FF_1^{\ell} \|_{\M_f (\x_f^0)}^{2} \big). \notag\revblack{}
\end{align}
{\revblue{}\origblue{}The factor $1/(2\tau)$ in \eqref{eng_1_est}--\eqref{est_exn_M} also multiplies the squared increment, so the increment sum in \eqref{est_exn_M_sum} has coefficient $1/2$.
For $C\tau\le1/4$, where $C$ is the constant in \eqref{est_exn_M_sum}, we absorb the term with $\ell=n$ on the right.
Dropping the nonnegative increment sum and applying the discrete\revblack{} Gr\"onwall \revblue{}inequality bounds $\|\e_{\x_f}^n\|_{\M_f(\x_f^n)}^2$ by the right-hand side of \eqref{est_exn_M_gron}.
Substituting this bound at each time level back into \eqref{est_exn_M_sum}, and using $n\tau\le T$, controls the increment sum and proves \eqref{est_exn_M_gron}.\revblack{}}

The estimate \eqref{est_exn_A} follows analogously by multiplying the error equation \eqref{error_matrix_vector_b} by $ \mathbf{e}_{\mathbf{x}_f}^n \cdot \mathbf{A}_f(\mathbf{x}_f^n) $ and repeating the same energy argument with the stiffness matrix $ \mathbf{A}_f $ instead of the mass matrix $ \mathbf{M}_f $. {\revblue{}\origblue{}Here the changes of the stiffness norms are controlled by \eqref{equiv_nminus1_n_b} and \eqref{equiv_n_0_MA}.\revblack{}}
\end{proof}

\subsection{Stability estimates for \eqref{error_matrix_vector_a}}

In this subsection, we derive an estimate of $ \mathbf{e}_{\mathbf{w}_f}^n $ based on equation \eqref{error_matrix_vector_a}, as stated in the following lemma.

\begin{lem}\label{lem_ew_MA}
    Under the assumptions of Proposition~\ref{stab_thm}, the solution $ \mathbf{e}_{\mathbf{w}_f}^n $ of \eqref{error_matrix_vector_a} satisfies the following estimate:
    \begin{align}\label{est_ew_A_lem}
        \| \e_{\w_f}^{n-1} \|_{\K_f (\x_{f}^{n-1})}^{2} \le  C  \big(\| \e_{\v}^{n-1} \|_{\K_f (\x_{f}^{n-1})}^2  + \| \e_{\x_{f}}^{n-1} \|_{\A_{f}(\x_{f}^{n-1})}^2 + \| \EE_4^{n-1} \|_{*,-1}^2 \big).
    \end{align}
\end{lem}
\begin{proof}
    Since $ \mathbf{e}_{\mathbf{w}_f}^{n-1} - \mathbf{e}_{\mathbf{v}}^{n-1} $ vanishes on $ \partial \Omega_{f,h}^{*,n-1} $, we can use $ \mathbf{e}_{\mathbf{w}_f}^{n-1} - \mathbf{e}_{\mathbf{v}}^{n-1} $ as a test function in equation \eqref{error_matrix_vector_a}, yielding
    \begin{align} \label{est_ewf_A}
        \| \e_{\w_f}^{n-1} \|_{\A_f (\x_{f}^{n-1})}^{2} = &\; \e_{\v}^{n-1}\cdot\A_f (\x_{f}^{n-1})\e_{\w_f}^{n-1}  - (\e_{\w_f}^{n-1} - \e_{\v}^{n-1})\cdot \bs{\mathcal E}_4^{n-1} \\
 &\; - (\e_{\w_f}^{n-1}- \e_{\v}^{n-1}) \cdot (\A_f (\x_{f}^{n-1}) - \A_f (\x_{f}^{*,n-1})) \w_f^{*,n-1} \notag \\
        \le &\; \| \e_{\v}^{n-1} \|_{\A_f (\x_{f}^{n-1})} \| \e_{\w_f}^{n-1} \|_{\A_f (\x_{f}^{n-1})} + \| \e_{\w_f}^{n-1} - \e_{\v}^{n-1} \|_{\K_f (\x_{f}^{n-1})}  \| \EE_4^{n-1} \|_{*,-1}  \notag \\
            &\; - (\e_{\w_f}^{n-1}- \e_{\v}^{n-1}) \cdot (\A_f (\x_{f}^{n-1}) - \A_f (\x_{f}^{*,n-1})) \w_f^{*,n-1}. \notag
    \end{align}
    By using Lemma~\ref{Lemma_difference_integral}, we have
    \begin{align}
        & \revblue{}(\e_{\w_f}^{n-1}- \e_{\v}^{n-1}) \cdot (\A_f (\x_{f}^{n-1}) - \A_f (\x_{f}^{*,n-1})) \w_f^{*,n-1}\revblack{} \\
        \revblue{}=\revblack{} &  \revblue{}2\mu_f\int_{0}^{1}\int_{\Omega_{f,h}^{n-1,\theta}} \Big[\nabla (e_{w_f}^{n-1,\theta} - e_{v}^{n-1,\theta})(\nabla \cdot e_{x_f}^{n-1,\theta}I_{d} - \nabla e_{x_f}^{n-1,\theta} - (\nabla e_{x_f}^{n-1,\theta})^{\top})\Big]: \nabla w_{h}^{*,n-1,\theta}\d x \d \theta \notag\revblack{} \\
        \revblue{}\le\revblack{} & \revblue{}C \int_{0}^1 \big(\| \nabla e_{w_f}^{n-1,\theta} \|_{L^{2}(\Omega_{f,h}^{n-1,\theta})} + \| \nabla e_{v}^{n-1,\theta} \|_{L^{2} (\Omega_{f,h}^{n-1,\theta})}\big)\cdot \notag\revblack{}\\
        &\revblue{}\quad\| \nabla e_{x_f}^{n-1,\theta} \|_{L^{2} (\Omega_{f,h}^{n-1,\theta})} \| \nabla w_{h}^{*,n-1,\theta} \|_{L^{\infty}(\Omega_{f,h}^{n-1,\theta})} \d \theta. \notag\revblack{}
    \end{align}
    {\revblue{}\origblue{}Applying\revblack{} Lemma~\ref{middle_domain_norm_initial} \revblue{}with $\z=\x_f^{*,n-1}$ and $\y=\x_f^{n-1}$, as justified in Section~\ref{section:norm-equivalence}, we obtain\revblack{}}
    \begin{align}\label{est_ewev_Adif}
        &\; (\e_{\w_f}^{n-1}- \e_{\v}^{n-1}) \cdot (\A_f (\x_{f}^{n-1}) - \A_f (\x_{f}^{*,n-1})) \w_f^{*,n-1} \\
        \le &\; C \big(\| \e_{\w_f}^{n-1} \|_{\A_f (\x_f^{n-1})} + \| \e_{\v}^{n-1} \|_{\A_f (\x_f^{n-1})}\big) \| \e_{\x_{f}}^{n-1} \|_{\A_{f}(\x_{f}^{n-1})}\| \nabla w_h^{*,n-1} \|_{L^{\infty}(\Omega_{f,h}^{*,n-1})} .\notag
    \end{align}
    Since the mesh velocity $ w \in W^{1,\infty} $, substituting \eqref{est_ewev_Adif} into \eqref{est_ewf_A} yields
    \begin{align}
        \| \e_{\w_f}^{n-1} \|_{\A_f (\x_{f}^{n-1})}^{2} \le &\; \| \e_{\v}^{n-1} \|_{\A_f (\x_{f}^{n-1})} \| \e_{\w_f}^{n-1} \|_{\A_f (\x_{f}^{n-1})} + \| \e_{\w_f}^{n-1} - \e_{\v}^{n-1} \|_{\K_f (\x_{f}^{n-1})}  \| \EE_4^{n-1} \|_{*,-1}\\
                                                            &\;+ C \big(\| \e_{\w_f}^{n-1} \|_{\A_f (\x_f^{n-1})} + \| \e_{\v}^{n-1} \|_{\A_f (\x_f^{n-1})}\big) \| \e_{\x_{f}}^{n-1} \|_{\A_{f}(\x_{f}^{n-1})}. \notag
    \end{align}
    Applying \revblue{}Young\revblack{}'s inequality, the term $ \| \mathbf{e}_{\mathbf{w}_f}^{n-1} \|_{\mathbf{A}_f(\mathbf{x}_f^{n-1})} $ on the right-hand side can be absorbed by the corresponding term on the left-hand side, yielding
    \begin{align}\label{est_ew_A_mid}
        \| \e_{\w_f}^{n-1} \|_{\A_f (\x_{f}^{n-1})}^{2} \le &\; C  \big(\| \e_{\v}^{n-1} \|_{\A_f (\x_{f}^{n-1})}^2 + \| \e_{\x_{f}}^{n-1} \|_{\A_{f}(\x_{f}^{n-1})}^2 + \| \EE_4^{n-1} \|_{*,-1}^2 \big) \\
        &\;+ \big(\| \e_{\w_f}^{n-1} \|_{\M_f (\x_{f}^{n-1})} + \| \e_{\v}^{n-1} \|_{\M_f (\x_{f}^{n-1})} \big)   \| \EE_4^{n-1} \|_{*,-1} .\notag
    \end{align}
    To estimate $ \| \mathbf{e}_{\mathbf{w}_f}^{n-1} \|_{\mathbf{M}_f(\mathbf{x}_f^{n-1})} $, we apply the Poincar\'e inequality to obtain
    \begin{align}
        \| \e_{\w_f}^{n-1} - \e_{\v}^{n-1} \|_{\M_f (\x_{f}^{n-1})} \le C \| \e_{\w_f}^{n-1} - \e_{\v}^{n-1} \|_{\A_f (\x_{f}^{n-1})},
    \end{align}
    which implies that
    \begin{align}\label{est_ew_M_A}
        \| \e_{\w_f}^{n-1} \|_{\M_f (\x_{f}^{n-1})} \le \| \e_{\v}^{n-1} \|_{\M_f (\x_{f}^{n-1})} + C \big(\| \e_{\w_f}^{n-1} \|_{\A_f (\x_{f}^{n-1})} + \| \e_{\v}^{n-1} \|_{\A_f (\x_{f}^{n-1})}\big).
    \end{align}
    Substituting \eqref{est_ew_M_A} into \eqref{est_ew_A_mid} and absorbing the term $ \| \mathbf{e}_{\mathbf{w}_f}^{n-1} \|_{\mathbf{A}_f(\mathbf{x}_f^{n-1})} $ from the right-hand side into the corresponding term on the left-hand side, we obtain the desired estimate \eqref{est_ew_A_lem}.
\end{proof}

\subsection{Stability estimates for \eqref{error_matrix_vector_c}}
\label{section:momentum-energy}

\revblue{}We first record the bounds for the temporal momentum residuals
from Section~5.1 that will be used in the energy arguments below.
For arbitrary nodal test vectors $\etaa^\ell$ and $\xii^\ell$,
the mass dual norms and Young's inequality give\revblack{}
\begin{align*}
\revblue{}\tau\sum_{\ell=1}^n
\bigl|\etaa^\ell\cdot\mathbf R_f^\ell+\xii^\ell\cdot\mathbf R_s^\ell\bigr|\revblack{}
&\revblue{}\le C\tau\sum_{\ell=1}^n
\bigl(\|\etaa^\ell\|_{\M_f(\x_f^\ell)}^2
+\|\xii^\ell\|_{\M_s(\x_s)}^2\bigr)+C\tau^2,\revblack{}\\
\revblue{}\tau\sum_{\ell=2}^n
\bigl|\etaa^\ell\cdot\delta_\tau\mathbf R_f^\ell
+\xii^\ell\cdot\delta_\tau\mathbf R_s^\ell\bigr|\revblack{}
&\revblue{}\le C\tau\sum_{\ell=2}^n
\bigl(\|\etaa^\ell\|_{\M_f(\x_f^\ell)}^2
+\|\xii^\ell\|_{\M_s(\x_s)}^2\bigr)+C\tau^2.\revblack{}
\end{align*}
\revblue{}The first bound is used with $(\etaa^\ell,\xii^\ell)
=(\e_\v^\ell,\dot\e_\u^\ell)$ for the basic energy estimate,
and with $(\delta_\tau\e_\v^\ell,\delta_\tau\dot\e_\u^\ell)$
for the increment test. The second bound is used with the latter
pair after differencing the equations. Thus these contributions
are controlled by $C\tau^2$ and the mass-error sums retained in the
combined Gr\"onwall argument. The terms $\mathcal I_j$,
$\widehat{\mathcal I}_j$, and $\widetilde{\mathcal I}_j$ below
refer to the spatial terms, with the temporal residuals kept separate.

The estimate\revblack{} of $ \mathbf{e}_{\mathbf{w}_f}^{n} $ in \eqref{est_ew_A_lem} depends on those for $ \mathbf{e}_{\mathbf{x}_f}^{n} $ and $ \mathbf{e}_{\mathbf{v}}^{n} $. The former is already established in Lemma~\ref{lem_est_ex_MA}, while the latter, together with the estimate for $ \mathbf{e}_{\mathbf{u}}^{n} $, is derived in the following lemma.

\begin{lem}
    Under the assumptions of Proposition~\ref{stab_thm}, the solution $ (\e_{\v}^{n} , \e_{\u}^{n} )$ of \eqref{error_matrix_vector_c} satisfies the following estimate:
\begin{align}\revblue{}\label{eng_evM_evC}\revblack{}
    &\revblue{}\| \e_{\v}^{n} \|_{\M_f (\x_{f}^{n})}^2 + \| \dot\e_{\u}^{n} \|_{\M_s (\x_{s})}^{2} + \| \e_{\u}^{n} \|_{\A_s (\x_{s})}^2
       + {\origblue{}\tau \sum_{\ell = 1}^n \| \e_{\v}^{\ell} \|_{\A_{f}^{\rm D} (\x_{f}^{\ell})}^{2}}\revblack{} \\
    & \revblue{}\le C \tau \sum_{\ell = 1}^n\big( \| \e_{\v}^{\ell} \|_{\M_f (\x_{f}^{\ell})}^2 + \| \e_{\x_f}^{\ell} \|_{\K_f (\x_{f}^{\ell})}^2 + \| \dot\e_{\u}^{\ell} \|_{\M_{s} (\x_{s})}^2 + \| \e_{\u}^{\ell} \|_{\A_s (\x_s)}^{2} \big)  \notag\revblack{} \\
    &\revblue{}\quad\, + C \tau \sum_{\ell = 1}^{n-1}\| \e_{\w_f}^{\ell} \|_{\M_f (\x_{f}^{\ell})}^2
    + C \tau \sum_{\ell = 1}^n \big( \| \e_{\p}^{\ell} \|_{\M_f (\x_{f}^{\ell})}^2 + \| \dot\e_{\u}^{\ell} \|_{\A_{s} (\x_{s})}^2 \big) \notag\revblack{}\\
    &\revblue{}\quad\, + C \tau \sum_{\ell = 1}^{n} \big( \| \FF_2^\ell \|_{\A_s (\x_s)}^{2}   + \| \EE_{1}^{\ell} \|_{*,-1}^2 + \| \EE_2^\ell \|_{*,-1}^2 + \| \EE_3^\ell \|_{*,0}^2  \big) + C\| \va_{f} \|_{*,-1}^2+C(\tau^2 + \tau h^{2k}).\notag\revblack{}
    \end{align}
    %where $ \varepsilon > 0 $ is a small real number.

\end{lem}
\begin{proof}
We choose $ \etaa = \e_{\v}^n $ and $ \xii = \dot\e_{\u}^n $ in \eqref{error_matrix_vector_c}, and obtain that
\begin{align}\revblue{}\label{eng_40c_ev}\revblack{}
    &\revblue{}\hspace{-10pt} \frac{1}{2\tau}\big(\| \e_{\v}^{n} \|_{\M_f (\x_{f}^{n})}^{2} - \| \e_{\v}^{n-1} \|_{\M_f (\x_{f}^{n})}^{2} \big) + \| \e_{\v}^{n} \|_{\A_{f}^{\rm D} (\x_{f}^{n})}^{2}\revblack{} \\
    &\revblue{}+ \frac{1}{2\tau} \big(\| \dot \e_{\u}^{n} \|_{\M_s (\x_s)}^{2} - \| \dot \e_{\u}^{n-1} \|_{\M_s (\x_s)}^{2}\big) + \dot\e_{\u}^{n} \cdot \A_s (\x_{s})\e_{\u}^n \notag\revblack{} \\
    \revblue{}\le\revblack{} & \revblue{}- \e_{\v}^n \cdot (\M_f (\x_{f}^n) - \M_f (\x_{f}^{*,n}))\frac{\v^{*,n} - \v^{*,n-1}}{\tau} \notag\revblack{} \\
        &\revblue{}-  \e_{\v}^{n} \cdot \B_f (\x_{f}^n, \v^{n-1} - \w_f^{n-1}) \v^n  \notag + \e_{\v}^{n} \cdot \B_f (\x_{f}^{*,n}, \v^{*,n-1} - \w_f^{*,n-1})\v^{*,n} \notag\revblack{} \\
        &\revblue{}-  \e_{\v}^{n} \cdot (\A_{f}^{\rm D} (\x_{f}^n) - \A_{f}^{\rm D} (\x_{f}^{*,n}))\v^{*,n} \notag\revblack{} \\
        & \revblue{}+ \e_{\v}^{n} \cdot (\D_f (\x_{f}^n)^{\top} - \D_f (\x_{f}^{*,n})^{\top})\p^{*,n} \notag\revblack{} \\
        &\revblue{}+ \e_{\v}^{n} \cdot (\g_{f}^n - \g_{f}^{*,n}) \notag\revblack{} \\
        & \revblue{}+ \e_{\v}^{n} \cdot (\va_f - \boldsymbol{\mathcal E}_{1}^n )  - \dot\e_{\u}^{n} \cdot  \boldsymbol{\mathcal E}_{2}^n \notag\revblack{} \\
        & \revblue{}+ \e_{\v}^{n} \cdot \D_f (\x_{f}^n)^{\top} \e_{\p}^n
        -\e_\v^n\cdot\mathbf R_f^n-\dot\e_\u^n\cdot\mathbf R_s^n \notag\revblack{}\\
    \revblue{}=\revblack{}&\revblue{}\hspace{-3pt}: \sum_{j=1}^7 \mathcal{I}_j
    -\e_\v^n\cdot\mathbf R_f^n-\dot\e_\u^n\cdot\mathbf R_s^n, \notag\revblack{}
\end{align}
where the terms $\| \e_{\v}^{n-1} \|_{\M_f (\x_{f}^{n})}^{2}$ on the left-hand side of \eqref{eng_40c_ev} can be converted to $\| \e_{\v}^{n-1} \|_{\M_f (\x_{f}^{n-1})}^{2}$ by using result analogous to \eqref{est_exn-1}, and the term $\dot\e_{\u}^{n} \cdot\A_{s} (\x_{s})\e_{\u}^{n}$ on the left-hand side of \eqref{eng_40c_ev} can be estimated by using the expression of $\dot\e_{\u}^{n} $ in \eqref{error_matrix_vector_e}, i.e.,
\begin{align}\label{est_ev_M_ev}
    \dot\e_{\u}^{n} \cdot\A_{s} (\x_{s})\e_{\u}^{n}
        & = \Big(\frac{\e_{\u}^{n} - \e_{\u}^{n-1}}{\tau} + \FF_2^{n}\Big) \cdot\A_{s} (\x_{s})\e_{\u}^{n} \\
        & \ge \frac{1}{2\tau} \| \e_{\u}^{n} \|_{\A_s (\x_s)}^{2} - \frac{1}{2\tau}\| \e_{\u}^{n - 1} \|_{\A_s (\x_s)}^{2} - \| \FF_2^{n} \|_{\A_{s} (\x_{s})}  \| \e_{\u}^{n} \|_{\A_{s} (\x_{s})}\notag .
\end{align}
Therefore, \eqref{eng_40c_ev} can be rewritten as
    \begin{align}\revblue{}\label{eng_40c_ev2}\revblack{}
    &\revblue{}\hspace{-10pt} \frac{1}{2\tau}\big(\| \e_{\v}^{n} \|_{\M_f (\x_{f}^{n})}^{2} - \| \e_{\v}^{n-1} \|_{\M_f (\x_{f}^{n-1})}^{2} \big) + \| \e_{\v}^{n} \|_{\A_{f}^{\rm D} (\x_{f}^{n})}^{2}\revblack{} \\
    &\revblue{}+ \frac{1}{2\tau} \big(\| \dot \e_{\u}^{n} \|_{\M_s (\x_s)}^{2} - \| \dot \e_{\u}^{n-1} \|_{\M_s (\x_s)}^{2}\big) + \frac{1}{2\tau} \big( \| \e_{\u}^{n} \|_{\A_s (\x_s)}^{2} - \| \e_{\u}^{n - 1} \|_{\A_s (\x_s)}^{2} \big) \notag\revblack{} \\
    \revblue{}\le\revblack{} &\revblue{}\, C\| \e_{\v}^{n-1} \|_{\M_f (\x_{f}^{n-1})}^{2}
    + C\| \FF_2^{n} \|_{\A_{s} (\x_{s})}  \| \e_{\u}^{n} \|_{\A_{s} (\x_{s})} + \sum_{j=1}^7\mathcal{I}_j\notag\revblack{}\\
    &\revblue{}-\e_\v^n\cdot\mathbf R_f^n-\dot\e_\u^n\cdot\mathbf R_s^n. \notag\revblack{}
    \end{align}

{
\revblue{}\origblue{}To estimate $\mathcal I_1,\ldots,\mathcal I_5$, we first establish bounds for the corresponding expressions with the test vector $\e_\v^n$ replaced by an arbitrary nodal test vector $\etaa$. These bounds will also be used in the subsequent proofs. Let $\eta_h^\theta$ be the finite element function on $\Omega_{f,h}^{n,\theta}$ with nodal vector $\etaa$. All constants below are independent of $\etaa$, $h$, $\tau$, and the time level.

For the mass-matrix difference,\revblack{} Lemma~\ref{Lemma_difference_integral} \revblue{}and the norm equivalences in Section~\ref{section:norm-equivalence} give\revblack{}
\begin{align}\revblue{}\label{est_ev_M_difv}\revblack{}
    &\revblue{}\left|\etaa\cdot\big(\M_f(\x_f^n)-\M_f(\x_f^{*,n})\big)\delta_\tau\v^{*,n}\right| \notag\revblack{}\\
    &\revblue{}=\rho_f\left|\int_0^1\int_{\Omega_{f,h}^{n,\theta}}
    \eta_h^\theta\cdot\frac{v_h^{*,n,\theta}-P_h^{n-1,n}v_h^{*,n-1,\theta}}{\tau}
    \nabla\cdot e_{x_f}^{n,\theta}\,\d x\,\d\theta\right| \notag\revblack{}\\
    &\revblue{}\le C\|\etaa\|_{\M_f(\x_f^n)}\|\e_{\x_f}^n\|_{\A_f(\x_f^n)},\revblack{}
\end{align}
where we have used
\[
\revblue{}\left\|\frac{v_h^{*,n}-P_h^{n-1,n}v_h^{*,n-1}}{\tau}\right\|_{L^\infty(\Omega_{f,h}^{*,n})}
\le \max_{t\in[t_{n-1},t_n]}
\|\partial_{t,*}^{\bullet}v_h^*(t)\|_{L^\infty(\Omega_{f,h}^*(t))}\le C.\revblack{}
\]
\revblue{}For the convection terms, we use the decomposition\revblack{}
\[
\revblue{}\begin{aligned}
    &\B_f(\x_f^n,\v^{n-1}-\w_f^{n-1})\v^n
      -\B_f(\x_f^{*,n},\v^{*,n-1}-\w_f^{*,n-1})\v^{*,n}\\
    &=\B_f(\x_f^n,\v^{n-1}-\w_f^{n-1})\e_\v^n\\
    &\quad+\B_f(\x_f^n,\e_\v^{n-1}-\e_{\w_f}^{n-1})\v^{*,n}\\
    &\quad+\big(\B_f(\x_f^n,\v^{*,n-1}-\w_f^{*,n-1})
      -\B_f(\x_f^{*,n},\v^{*,n-1}-\w_f^{*,n-1})\big)\v^{*,n}.
\end{aligned}\revblack{}
\]
\revblue{}Here, the nodal vectors at time $t_{n-1}$ are represented on the current domain by the pullback $P_h^{n-1,n}$. After testing with $\etaa$, the first term is bounded using the $L^\infty$ bound for $P_h^{n-1,n}(v_h^{n-1}-w_h^{n-1})$, which follows from \eqref{cdt_stab} and\revblack{} the \revblue{}boundedness of the interpolated velocity and mesh velocity. The second term uses the $L^\infty$ bound for $\nabla v_h^{*,n,\theta}$. For the last term, we apply Lemma~\ref{transport_theorem_f} and \eqref{commutation_material_gradient} along $\Omega_{f,h}^{n,\theta}$ with the nodal vectors $\etaa$, $\v^{*,n}$, and $\v^{*,n-1}-\w_f^{*,n-1}$ fixed. The resulting integrand is bounded by $C|\eta_h^\theta||\nabla e_{x_f}^{n,\theta}|$. The norm equivalences therefore yield\revblack{}
\begin{align}\revblue{}\label{est_ev_B_difv}\revblack{}
    &\revblue{}\left|\etaa\cdot\big(\B_f(\x_f^n,\v^{n-1}-\w_f^{n-1})\v^n
      -\B_f(\x_f^{*,n},\v^{*,n-1}-\w_f^{*,n-1})\v^{*,n}\big)\right| \notag\revblack{}\\
    &\revblue{}\le C\|\etaa\|_{\M_f(\x_f^n)}
    \big(\|\e_{\x_f}^n\|_{\A_f(\x_f^n)}
      +\|\e_\v^{n-1}\|_{\M_f(\x_f^{n-1})}
      +\|\e_{\w_f}^{n-1}\|_{\M_f(\x_f^{n-1})}
      +\|\e_\v^n\|_{\A_f(\x_f^n)}\big).\revblack{}
\end{align}
\revblue{}Applying \eqref{eq_dif_c} and \eqref{eq_dif_d},\revblack{} and \revblue{}using the uniform $L^\infty$ bounds for $\nabla v_h^{*,n,\theta}$ and $p_h^{*,n,\theta}$, we also obtain\revblack{}
\begin{align}
    \revblue{}\left|\etaa\cdot\big(\A_f^{\rm D}(\x_f^n)-\A_f^{\rm D}(\x_f^{*,n})\big)\v^{*,n}\right|\revblack{}
    &\revblue{}\le C\|\etaa\|_{\A_f(\x_f^n)}\|\e_{\x_f}^n\|_{\A_f(\x_f^n)},\label{est_ev_A_difv}\revblack{}\\
    \revblue{}\left|\etaa\cdot\big(\D_f(\x_f^n)^\top-\D_f(\x_f^{*,n})^\top\big)\p^{*,n}\right|\revblack{}
    &\revblue{}\le C\|\etaa\|_{\A_f(\x_f^n)}\|\e_{\x_f}^n\|_{\A_f(\x_f^n)}.\label{est_ev_D_difp}\revblack{}
\end{align}
\revblue{}Finally, the transport formula and the boundedness of $g_f$ and $\nabla g_f$ give\revblack{}
\begin{align}\revblue{}\label{est_f_ev}
    \left|\etaa\cdot(\g_f^n-\g_f^{*,n})\right|\revblack{}
    &\revblue{}=\rho_f\left|\int_0^1\int_{\Omega_{f,h}^{n,\theta}}\eta_h^\theta\cdot
    \big((e_{x_f}^{n,\theta}\cdot\nabla)g_f+g_f\nabla\cdot e_{x_f}^{n,\theta}\big)\,\d x\,\d\theta\right| \notag\revblack{}\\
    &\revblue{}\le C\|\etaa\|_{\M_f(\x_f^n)}\|\e_{\x_f}^n\|_{\K_f(\x_f^n)}.\revblack{}
\end{align}
\revblue{}Taking $\etaa=\e_\v^n$ in \eqref{est_ev_M_difv}--\eqref{est_f_ev} gives the bounds for $\mathcal I_1,\ldots,\mathcal I_5$.\revblack{}
}
The defect term $\mathcal{I}_6$ can be estimated directly as follows:
\begin{align}\label{est_defe_t}
    \mathcal{I}_6
        & = \e_{\v}^{n} \cdot (\va_f - \boldsymbol{\mathcal E}_{1}^n ) -\dot\e_{\u}^{n} \cdot \boldsymbol{\mathcal E}_{2}^n  \\
        & \le C \big(\| \e_{\v}^{n} \|_{\M_f (\x_{f}^{n})} + \| \e_{\v}^{n} \|_{\A_f (\x_{f}^{n})}\big) \big(\| \va_{f} \|_{*,-1} + \| \EE_{1}^{n} \|_{*,-1}\big) \notag \\
        &\quad\, + C \big(\| \dot\e_{\u}^{n} \|_{\M_s (\x_s)} + \| \dot\e_{\u}^{n} \|_{\A_s (\x_s)}\big) \| \EE_2^n \|_{*,-1}. \notag
%       &\;= \Big(\frac{\e_{\u}^{n} - \e_{\u}^{n-1}}{\tau} + \FF_4^{n}\Big) \cdot (\va_s - \EE_2^n - \FF_{3}^{n}) \\
%       =&\; \frac{1}{\tau}\delta (\e_{\u}^{n}\cdot\va_s) - \frac{1}{\tau}\Big(\e_{\u}^{n} \cdot \EE_2^n - \e_{\u}^{n-1}\cdot\EE_2^{n-1} - \e_{\u}^{n-1} \delta \EE_2^n \Big) - \frac{1}{\tau} \Big(\e_{\u}^{n} \cdot \FF_2^n - \e_{\u}^{n-1}\cdot\FF_2^{n-1} - \e_{\u}^{n-1} \delta \FF_2^n\Big) \notag \\
%       &\;+ \FF_4^n \cdot (\va_s - \EE_2^n - \FF_3^n) \notag  \\
%       \le &\; \frac{1}{\tau}\delta (\e_{\u}^{n}\cdot\va_s) - \frac{1}{\tau}\Big(\e_{\u}^{n} \cdot \EE_2^n - \e_{\u}^{n-1}\cdot\EE_2^{n-1} - \e_{\u}^{n-1} \delta \EE_2^n \Big) - \frac{1}{\tau} \Big(\e_{\u}^{n} \cdot \FF_2^n - \e_{\u}^{n-1}\cdot\FF_2^{n-1} - \e_{\u}^{n-1} \delta \FF_2^n\Big) \notag \\
%       &\; + \Big(\| \FF_4^n \|_{\M_s (\x_s)} + \| \FF_4^n \|_{\A_s (\x_s)}\Big)\Big(\| \EE_2^n \|_{*,-1} + \| \va_s \|_{*,-1}\Big) + \| \FF_4^n \|_{\M_s (\x_{s})}\| \FF_3^n \|_{*,0}. \notag
\end{align}
The term $\mathcal{I}_7$ can be estimated by testing \eqref{error_matrix_vector_d} with $ \e_{\p}^{n} $, i.e.,
\begin{align}\revblue{}\label{est_ep_ev}
    \mathcal{I}_7\revblack{}
        & \revblue{}=  \e_{\v}^{n}\cdot \D_{f}(\x_{f}^{n})^{\top} \e_{\p}^{n}\revblack{} \\
        & \revblue{}=- \e_{\p}^{n} \cdot \Big(\D_f (\x_{f}^{n}) - \D_f (\x_{f}^{*,n})\Big)\v^{*,n} - \e_{\p}^{n} \cdot \EE_3^n \notag\revblack{} \\
        & \revblue{}=- \int_{0}^1 \int_{\Omega_{f,h}^{n,\theta}}{\origblue{}\Bigl(}e_{p}^{n,\theta}\nabla \cdot v_h^{*,n,\theta} \nabla \cdot e_{x_f}^{n,\theta} - e_{p}^{n,\theta} \nabla v_{h}^{*,n,\theta}: (\nabla e_{x_f}^{n,\theta})^{\top}{\origblue{}\Bigr)} \d x \d \theta - \e_{\p}^{n} \cdot \EE_3^n\notag\revblack{} \\
        & \revblue{}\le C \| \e_{\p}^{n} \|_{\M_f (\x_{f}^{n})}\| \e_{\x_f}^{n} \|_{{\origblue{}\A_f} (\x_{f}^{n})} + \| \e_{\p}^{n} \|_{\M_f (\x_{f}^{n})} \| \EE_3^n \|_{*,0}. \notag\revblack{}
\end{align}
Then, substituting the estimates \eqref{est_ev_M_difv}--\eqref{est_ep_ev} into \eqref{eng_40c_ev2}, we attain
    \begin{align}\revblue{}\label{est_eveu_1}\revblack{}
        &\revblue{}\frac{1}{2\tau} \big(\| \e_{\v}^{n} \|_{\M_f (\x_{f}^{n})}^2 - \| \e_{\v}^{n-1} \|_{\M_f (\x_{f}^{n-1})}^2\big) + \| \e_{\v}^{n} \|_{\A_{f}^{\rm D} (\x_{f}^{n})}^{2}\revblack{} \\
        &\revblue{}\quad\, + \frac{1}{2\tau} \big(\| \dot\e_{\u}^{n} \|_{\M_s (\x_{s})}^2 - \| \dot\e_{\u}^{n-1} \|_{\M_s (\x_{s})}^2\big)
        + \frac{1}{2\tau} \big(\| \e_{\u}^{n} \|_{\A_s (\x_{s})}^2 - \| \e_{\u}^{n-1} \|_{\A_s (\x_{s})}^2\big)\notag\revblack{} \\
        &\revblue{}\le C\varepsilon^{-1} \big( \| \e_{\v}^{n} \|_{\M_f (\x_{f}^{n})}^2 + \| \e_{\x_f}^{n} \|_{\K_f (\x_{f}^{n})}^2 + \| \va_{f} \|_{*,-1}^2 + \| \EE_{1}^{n} \|_{*,-1}^2 \big) \notag\revblack{}\\
        & \revblue{}\quad\,+ C\big( \| \e_{\v}^{n-1} \|_{\M_f (\x_{f}^{n-1})}^2   + \| \dot\e_{\u}^{n} \|_{\M_s (\x_s)}^2 + \| \e_{\w_f}^{n-1} \|_{\M_f (\x_{f}^{n-1})}^2 + \| \e_{\p}^{n} \|_{\M_f (\x_{f}^{n})}^2 + \| \dot\e_{\u}^{n} \|_{\A_s (\x_s)}^2\big) \notag\revblack{}\\
        &\revblue{}\quad\,
        + \varepsilon  \| \e_{\v}^{n} \|_{\A_f (\x_{f}^{n})}^2
        % &\quad\, + C \big(\| \e_{\v}^{n} \|_{\M_f (\x_{f}^{n})}+\| \e_{\v}^{n} \|_{\A_f (\x_{f}^{n})}\big)\| \e_{\x_f}^{n} \|_{\A_f (\x_{f}^{n})}  \notag \\
         + C  \big( \| \FF_2^{n} \|_{\A_{s} (\x_{s})}^2  + \| \EE_2^n \|_{*,-1} ^2 + \| \EE_3^n \|_{*,0}^2 + \|\e_\u^n\|_{\A_s (\x_s)}^2 \big)+C\tau^2 \notag ,\revblack{}
        %
        % &\quad\, + C \| \e_{\v}^{n} \|_{\M_f (\x_{f}^{n})} \| \e_{\w_f}^{n-1} \|_{\M_f (\x_{f}^{n-1})} \notag \\
        % &\quad\, + \Big(\| \e_{\v}^{n} \|_{\M_f (\x_{f}^{n})} + \| \e_{\v}^{n} \|_{\A_f (\x_{f}^{n})}\Big) \Big(\| \va_{f} \|_{*,-1} + \| \EE_{1}^{n} \|_{*,-1}\Big)  + \| \FF_2^{n} \|_{\A_{s} (\x_{s})}  \| \e_{\u}^{n} \|_{\A_{s} (\x_{s})}\notag \\  %+ \| \FF_4^{n} \|_{\A_{s} (\x_{s})}  \| \e_{\u}^{n} \|_{\A_{s} (\x_{s})} \notag
%       &\; + \Big(\| \FF_4^n \|_{\M_s (\x_s)} + \| \FF_4^n \|_{\A_s (\x_s)}\Big)\Big(\| \EE_2^n \|_{*,-1} + \| \va_s \|_{*,-1}\Big) + \| \FF_4^n \|_{\M_s (\x_{s})}\| \FF_3^n \|_{*,0}. \notag
        % &\quad\, + C \Big(\| \dot\e_{\u}^{n} \|_{\M_s (\x_s)} + \| \dot\e_{\u}^{n} \|_{\A_s (\x_s)}\Big) \| \EE_2^n \|_{*,-1} . \notag
    \end{align}
where \revblue{}$\varepsilon>0$ is arbitrarily small.\revblack{} Korn's inequality \eqref{Korn_equivalence} \revblue{}gives\revblack{}
$$
\revblue{}\| \mathbf{e}_{\mathbf{v}}^{n} \|_{\mathbf{A}_f(\mathbf{x}_f^{n})}
\le C\bigl(\| \mathbf{e}_{\mathbf{v}}^{n} \|_{\mathbf{M}_f(\mathbf{x}_f^{n})} + \| \mathbf{e}_{\mathbf{v}}^{n} \|_{\mathbf{A}_f^D(\mathbf{x}_f^{n})}\bigr),\revblack{}
$$
\revblue{}By choosing $\varepsilon$ sufficiently small, the term $\varepsilon\| \mathbf{e}_{\mathbf{v}}^{n} \|_{\mathbf{A}_f(\mathbf{x}_f^{n})} ^2$\revblack{} on the right-hand side of \eqref{est_eveu_1} can be absorbed by the left-hand side. Then, summing up \eqref{est_eveu_1} for $ \ell=1,\cdots,n $, and using $\| \e_{\w_f}^0 \|_{\M_f (\x_{f}^0)}^2 \leq Ch^{2k}$, we obtain the desired result \eqref{eng_evM_evC}.
\end{proof}

\subsection{Estimate of the pressure error}\label{section:pressure-error}

On the right-hand side of \eqref{eng_evM_evC}, the term $ \| \mathbf{e}_{\mathbf{p}}^{\ell} \|_{\mathbf{M}_{f}(\mathbf{x}_{f}^{\ell})} $ and $\| \dot\e_{\u}^{\ell} \|_{\A_{s} (\x_{s})}^2$ need to be further estimated. In the following lemma, we bound $ \| \mathbf{e}_{\mathbf{p}}^{\ell} \|_{\mathbf{M}_{f}(\mathbf{x}_{f}^{\ell})} $ using the inf-sup condition \eqref{inf_sup_condition}.
\begin{lem}\label{est_ep_lem}
    Under the assumptions of Proposition \ref{stab_thm}, the following estimate holds:
    \begin{align}\revblue{}\label{est_ep_infsup}
        \| \e_{\p}^{n} \|_{\M_f (\x_{f}^{n})} \le\revblack{} &\revblue{}\; \frac{C}{\tau} \| \delta\e_{\v}^{n}\|_{\M_f (\x_{f}^{n})}  + \frac{C}{\tau}\| \delta\dot\e_\u^n \|_{\M_s (\x_s)}+ C\big(\| \e_{\v}^{n} \|_{\A_f (\x_{f}^{n})} + \| \e_{\u}^{n} \|_{\A_s (\x_s)}\big)\revblack{} \\
        &\revblue{}\; + C \big(\| \e_{\x_f}^{n} \|_{\K_f (\x_{f}^{n})} + \| \e_{\v}^{n-1} \|_{\M_f (\x_{f}^{n-1})} + \| \e_{\w_f}^{n-1} \|_{\M_f (\x_{f}^{n-1})}\big) \notag\revblack{} \\
        &\revblue{}\; + C\big(\| \va_{f} \|_{*,-1} + \| \EE_{1}^{n} \|_{*,-1} + \| \EE_{2}^{n} \|_{*,-1} \big)+C\tau. \notag\revblack{}
    \end{align}
\end{lem}
\begin{proof}
{\revblue{}\origblue{}For any $\eta_h\in\dot S_h^k(\Omega_{f,h}^n)$, we first
construct a test function for the structural equation with the
required interface trace. Set $\eta_h^0=\eta_h\circ X_{f,h}^n\in
S_h^k(\Omega_{f,h}^0)$. The initial fluid and structural meshes have
the same isoparametric trace space on $\Gamma_h^0$. Let
$E:H^1(\Omega_f(0))^d\to H^1(\Omega(0))^d$ be a bounded Sobolev
extension operator on the fixed exact domains, and define\revblack{}
\[
\revblue{}z=\left.\bigl[E\bigl(\eta_h^0\circ(\Phi_h^0)^{-1}\bigr)\bigr]
\circ\Phi_h^0\right|_{\Omega_{s,h}}.\revblack{}
\]
\revblue{}The uniform bi-Lipschitz bounds for $\Phi_h^0$ give
$z|_{\Gamma_h^0}=\eta_h^0|_{\Gamma_h^0}$ and
$\|z\|_{H^1(\Omega_{s,h})}\le C\|\eta_h^0\|_{H^1(\Omega_{f,h}^0)}$.
We use the Scott--Zhang averaging projection
$\Pi_{s,h}:H^1(\Omega_{s,h})^d\to S_h^k(\Omega_{s,h})$,
choosing an interface face for each interface node.
On the isoparametric mesh, its nodal coefficients are defined by
dual averages after pullback to the corresponding reference face
or element. This reproduces the discrete interface trace.
Reference-element scaling, the trace inequality, and constant
reproduction give uniform $H^1$ stability on the shape-regular initial
mesh, as in \cite{scott1990finite}.
Thus $\xi_h=\Pi_{s,h}z$ satisfies\revblack{}
\[
\revblue{}\xi_h|_{\Gamma_h^0}=(\eta_h\circ X_{f,h}^n)|_{\Gamma_h^0},
\qquad
\|\xi_h\|_{H^1(\Omega_{s,h})}
\le C\|\eta_h^0\|_{H^1(\Omega_{f,h}^0)}
\le C\|\eta_h\|_{H^1(\Omega_{f,h}^n)}.\revblack{}
\]
\revblue{}The last inequality follows from \eqref{Xfh-W1infty}--\eqref{equiv_n_0_MA},
so $C$ is independent of $h$, $\tau$, and $1\le n\le m$.
We take $\xii$ to be the nodal vector of this $\xi_h$.

We isolate $\etaa\cdot\D_f(\x_f^n)^{\top}\e_\p^n$ in \eqref{error_matrix_vector_c} and estimate all the remaining terms. The geometric and convection contributions are bounded by\revblack{} \eqref{est_ev_M_difv}--\eqref{est_f_ev}, \revblue{}which hold for an arbitrary nodal test vector $\etaa$. The remaining terms involving the mass and stiffness matrices are bounded by the Cauchy--Schwarz inequality, and\revblack{} the \revblue{}defect terms by the discrete dual norms. Using\revblack{} $\delta \e_\v^n = \e_\v^n-\e_\v^{n-1}$ and $\delta \dot\e_\u^n = \dot\e_\u^n - \dot\e_\u^{n-1}$, \revblue{}together with the above bound for $\xi_h$,\revblack{} we obtain the following \revblue{}combined estimate from \eqref{error_matrix_vector_c}:\revblack{}}
    \begin{align}\revblue{}\label{pressure_test_function_bound}
        \frac{\etaa \cdot \D_f (\x_{f}^{n})^{\top}\e_{\p}^{n}}{\| \eta_h \|_{H^{1}(\Omega_{f,h}^n)}}\revblack{}
        &\revblue{}\le  \frac{C}{\tau} \| \delta\e_{\v}^{n} \|_{\M_f (\x_{f}^{n})}  + \frac{C}{\tau}\| \delta\dot\e_\u^n \|_{\M_s (\x_s)} \notag\revblack{}\\
        &\revblue{}\quad\, + C\big(\| \e_{\v}^{n} \|_{\A_f (\x_{f}^{n})} + \| \e_{\u}^{n} \|_{\A_s (\x_s)}\big) \notag\revblack{} \\
        &\revblue{}\quad\,  + C \big(\| \e_{\x_f}^{n} \|_{\K_f (\x_{f}^{n})}  + \| \e_{\v}^{n-1} \|_{\M_f (\x_{f}^{n-1})} + \| \e_{\w_f}^{n-1} \|_{\M_f (\x_{f}^{n-1})}\big)\revblack{}  \\
        &\revblue{}\quad\,  + C\big(\| \va_{f} \|_{*,-1} + \| \EE_{1}^{n} \|_{*,-1} + \| \EE_{2}^{n} \|_{*,-1} \big)+C\tau. \notag\revblack{}
    \end{align}
    By taking supremum over $ \eta_h $ and applying the inf-sup condition \eqref{inf_sup_condition}, we obtain the desired estimate \eqref{est_ep_infsup}.
\end{proof}

To obtain a useful estimate for $ \mathbf{e}_{\mathbf{p}}^{n} $, as stated in Lemma~\ref{est_ep_lem}, we still need bounds for $ \| \delta\mathbf{e}_{\mathbf{v}}^{n} \|_{\mathbf{M}_f(\mathbf{x}_{f}^{n})} $ and $ \| \delta\dot{\mathbf{e}}_{\mathbf{u}}^n \|_{\mathbf{M}_s(\mathbf{x}_s)} $. These can be derived by exploiting the $ L^{\infty}(0,T; H^1) $ stability estimate for $ \mathbf{e}_{\mathbf{v}}^n $, as shown in the following arguments.
\begin{lem}\label{lem_est_delev_MevC}
    Under the assumptions of Proposition~\ref{stab_thm}, we have the following estimate for $ \e_{\v}^{n} $:
    \begin{align}\revblue{}\label{eng_est_delevM}\revblack{}
        &\revblue{}\; \frac{1}{2\tau}\sum_{\ell = 1}^n\| \delta\e_\v^\ell \|_{\M_f (\x_{f}^\ell)}^{2}  +\frac{1}{2} \| \e_{\v}^{n} \|_{\A_{f}^{\rm D} (\x_{f}^n)}^{2}
        + \frac{1}{\tau}\sum_{\ell = 1}^n\|\delta \dot\e_\u^\ell \|_{\M_s (\x_{s})}^{2}\revblack{}    \\
        \revblue{}\le\revblack{} &\revblue{}\; C \sum_{\ell = 1}^{n-1}\tau \| \e_{\v}^{\ell} \|_{\A_{f}^{\rm D} (\x_{f}^{\ell})}^{2}  + C \tau \sum_{\ell = 1}^n \big( \| \dot\e_{\u}^{\ell} \|_{\K_s (\x_s)}^2 + \| \FF_2^\ell \|_{\A_s (\x_s)}^2+ \| \e_{\w_f}^{\ell-1} \|_{{\origblue{}\A_f} (\x_{f}^{\ell-1})}^2\big) \notag\revblack{}  \\
            &\revblue{}\; + C \tau\sum_{\ell = 1}^n\big(\| \e_{\x_f}^{\ell} \|_{\K_f (\x_{f}^{\ell})}^2 + \| \e_{\v}^{\ell} \|_{\M_f (\x_{f}^{\ell})}^2 + \| \e_{\w_f}^{\ell-1} \|_{\M_f (\x_{f}^{\ell-1})}^2 + \| \delta_\tau \EE_3^\ell \|_{*,0}^2\big) \notag\revblack{} \\
            &\revblue{}\; + C\tau\sum_{\ell = 1}^n \big(\| \delta_\tau\e_{\v}^{\ell} \|_{\A_f (\x_{f}^{\ell})}^2 + \| \va_{f} \|_{*,-1}^2 + \| \EE_{1}^{\ell} \|_{*,-1}^2 + \| \e_{\p}^{\ell} \|_{\M_f ({\origblue{}\x_f}^\ell)}^2 + \| \delta_\tau \EE_2^\ell \|_{*,-1}^{2}\big)  \notag\revblack{} \\
            &\revblue{}\; + C\big(\| \dot\e_{\u}^{n} \|_{\M_s (\x_s)}^{2} + \| \dot\e_{\u}^{n} \|_{\A_s (\x_s)}^{2}+ \| \e_{\u}^{n} \|_{\A_s (\x_s)}^{2} + \| \EE_2^n \|_{*,-1}^{2} \big)  \notag\revblack{}\\
            &\revblue{}\; +C\tau\sum_{\ell=1}^n\bigl(\|\delta_\tau\e_\v^\ell\|_{\M_f(\x_f^\ell)}^2
            +\|\delta_\tau\dot\e_\u^\ell\|_{\M_s(\x_s)}^2\bigr)\notag\revblack{}\\
            &\revblue{}\; {\origblue{}+C\tau^2}. \notag\revblack{}
\end{align}
\end{lem}
\begin{proof}
    By testing \eqref{error_matrix_vector_c} with $ \etaa = \delta\e_{\v}^{n}:= \e_{\v}^{n} - \e_{\v}^{n-1} $ and $ \xii =\delta \dot\e_{\u}^{n}:= \dot\e_{\u}^{n} - \dot\e_{\u}^{n-1} $, we obtain
\begin{align}\revblue{}\label{eng_deev_ddedoteu}\revblack{}
    &\revblue{}\hspace{-10pt} \frac{1}{\tau}\| \delta\e_\v^n \|_{\M_f (\x_{f}^n)}^{2}  + \delta\e_\v^n \cdot \A_{f}^{\rm D} (\x_{f}^n)\e_{\v}^n  +  \frac{1}{\tau}\|\delta \dot\e_\u^n \|_{\M_s (\x_{s})}^{2} +\delta \dot\e_{\u}^{n} \cdot \A_s (\x_{s})\e_{\u}^n\revblack{} \\
        \revblue{}=\revblack{} & \revblue{}- \delta \e_{\v}^{n} \cdot (\M_f (\x_{f}^n) - \M_f (\x_{f}^{*,n}))\frac{\v^{*,n} - \v^{*,n-1}}{\tau} \notag\revblack{}\\
        & \revblue{}-  \delta\e_{\v}^{n} \cdot \B_f (\x_{f}^n, \v^{n-1}   - \w_f^{n-1}) \v^n
          + \delta\e_{\v}^{n} \cdot \B_f (\x_{f}^{*,n}, \v^{*,n-1} - \w_f^{*,n-1})\v^{*,n} \notag\revblack{}\\
        & \revblue{}-  \delta\e_{\v}^{n} \cdot (\A_{f}^{\rm D} (\x_{f}^n) - \A_{f}^{\rm D} (\x_{f}^{*,n}))\v^{*,n} \notag\revblack{} \\
        & \revblue{}+ \delta\e_{\v}^{n} \cdot (
        \D_f (\x_{f}^n)^{\top} - \D_f (\x_{f}^{*,n})^{\top})\p^{*,n} \notag\revblack{}\\
        & \revblue{}+ \delta\e_{\v}^{n} \cdot (\g_{f}^n - \g_{f}^{*,n})   \notag\revblack{}\\
        & \revblue{}+ \delta\e_{\v}^{n} \cdot (\va_f - \boldsymbol{\mathcal E}_{1}^n ) - \delta \dot\e_{\u}^{n} \cdot \boldsymbol{\mathcal E}_{2}^n  \notag\revblack{} \\
        & \revblue{}+ \delta\e_\v^n \cdot \D_f (\x_{f}^n)^{\top} \e_{\p}^n
        -\delta\e_\v^n\cdot\mathbf R_f^n-\delta\dot\e_\u^n\cdot\mathbf R_s^n \notag\revblack{}\\
      \revblue{}=\revblack{} &\revblue{}\hspace{-3pt}: \sum_{j=1}^7 \widehat{\mathcal{I}}_j
      -\delta\e_\v^n\cdot\mathbf R_f^n-\delta\dot\e_\u^n\cdot\mathbf R_s^n.\notag\revblack{}
\end{align}
The two terms $\delta\e_\v^n \cdot \A_{f}^{\rm D} (\x_{f}^n)\e_{\v}^n$ and $\delta \dot\e_{\u}^{n} \cdot \A_s (\x_{s})\e_{\u}^n$ {\revblue{}\origblue{}on the\revblack{}} left-hand side of \eqref{eng_deev_ddedoteu} can be estimated as follows:
\begin{align}\label{est_deevn_C}
    \delta\e_\v^n \cdot \A_{f}^{\rm D} (\x_{f}^n)\e_{\v}^n
        = &\; \| \e_{\v}^{n} \|_{\A_{f}^{\rm D} (\x_{f}^n)}^{2} - \e_{\v}^{n-1}\cdot\A_{f}^{\rm D} (\x_{f}^{n})\e_{\v}^{n} \notag\\
      \ge &\; \frac{1}{2} \| \e_{\v}^{n} \|_{\A_{f}^{\rm D} (\x_{f}^n)}^{2} - \frac{1}{2}\| \e_{\v}^{n-1} \|_{\A_{f}^{\rm D} (\x_{f}^n)}^{2} \\
        \ge &\; \frac{1}{2} \| \e_{\v}^{n} \|_{\A_{f}^{\rm D} (\x_{f}^n)}^{2} - \frac{1}{2}\| \e_{\v}^{n-1} \|_{\A_{f}^{\rm D} (\x_{f}^{n-1})}^{2} - C \tau  \| \e_{\v}^{n-1} \|_{\A_f (\x_{f}^{n-1})}^2 \notag\\
        &\hspace{165pt} \mbox{(here \eqref{equiv_nminus1_n_c} is used)} \notag\\
    \delta \dot\e_{\u}^{n} \cdot \A_s (\x_{s})\e_{\u}^n
        = &\; \dot\e_{\u}^{n}\cdot \A_s (\x_s)\e_{\u}^{n} - \dot\e_{\u}^{n-1}\cdot \A_s (\x_s)\e_{\u}^{n-1} \notag\\
          &\; + \dot\e_{\u}^{n-1}\cdot \A_s (\x_s)\e_{\u}^{n-1} - \dot\e_{\u}^{n-1}\cdot \A_s (\x_s)\e_{\u}^{n} \\
        = &\;\dot\e_{\u}^{n}\cdot \A_s (\x_s)\e_{\u}^{n} - \dot\e_{\u}^{n-1}\cdot \A_s (\x_s)\e_{\u}^{n-1} \notag\\
        &\; - \tau\dot\e_{\u}^{n-1}\cdot\A_s (\x_s) (\dot\e_{\u}^{n} - \FF_2^n) \hspace{30pt}\mbox{(here \eqref{error_matrix_vector_e} is used)}\notag \\
        \ge &\;\dot\e_{\u}^{n}\cdot \A_s (\x_s)\e_{\u}^{n} - \dot\e_{\u}^{n-1}\cdot \A_s (\x_s)\e_{\u}^{n-1} \notag\\
        &\; - \tau \| \dot\e_{\u}^{n-1} \|_{\A_s (\x_s)} \big(\| \dot\e_{\u}^{n} \|_{\A_s (\x_s)} + \| \FF_2^n \|_{\A_s (\x_s)}\big) . \notag
    \end{align}
    {\revblue{}\origblue{}The bounds for $\widehat{\mathcal I}_1,\ldots,\widehat{\mathcal I}_5$ follow directly from\revblack{} \eqref{est_ev_M_difv}--\revblue{}\eqref{est_f_ev} with $\etaa=\delta\e_\v^n$. In particular, \eqref{est_ev_M_difv} and Young's inequality give, for any $\varepsilon>0$,\revblack{}
\begin{align*}
\revblue{}|\widehat{\mathcal I}_1|\revblack{}
&\revblue{}\le C\|\delta\e_\v^n\|_{\M_f(\x_f^n)}\|\e_{\x_f}^n\|_{\A_f(\x_f^n)}\revblack{}\\
&\revblue{}\le \frac{\varepsilon}{\tau}\|\delta\e_\v^n\|_{\M_f(\x_f^n)}^2
   +C_\varepsilon\tau\|\e_{\x_f}^n\|_{\A_f(\x_f^n)}^2.\revblack{}
\end{align*}
\revblue{}For fixed sufficiently small $\varepsilon$, the first term is
absorbed by the mass term on the left-hand side of
\eqref{eng_deev_ddedoteu}. Summation leaves the contribution
$C_\varepsilon\tau\sum_{\ell=1}^n\|\e_{\x_f}^\ell\|_{\A_f(\x_f^\ell)}^2$
in \eqref{eng_est_delevM}. For the defect term, expanding the
structural contribution gives\revblack{}}
\begin{align*}
        \revblue{}\widehat{\mathcal{I}}_6\revblack{}
        &\revblue{}\le \| \delta\e_{\v}^{n} \|_{\K_f (\x_{f}^{n})} \big(\| \va_{f} \|_{*,-1} + \| \EE_{1}^{n} \|_{*,-1}\big) - \big(\dot\e_{\u}^{n} \cdot \EE_2^n - \dot\e_{\u}^{n-1}\cdot\EE_2^{n-1} - \dot\e_{\u}^{n-1} \cdot \delta \EE_2^n \big) .\revblack{}%\label{est_dedoteu_taE}
    \end{align*}
In order to estimate $\widehat{\mathcal{I}}_7$, we consider the difference between step $ n $ and step $ n-1 $ in equation \eqref{error_matrix_vector_d}, i.e.,
\begin{align}\label{eq_dif_ev_D}
    \D_f (\x_{f}^{n}) (\delta\e_{\v}^{n}) = &\; - \big(\D_f (\x_{f}^{n}) - \D_f (\x_{f}^{n-1})\big)\e_{\v}^{n-1}  - \delta\EE_3^n\\
        &\; - (\D_{f}(\x_{f}^{n}) - \D_{f}(\x_{f}^{*,n}))\v^{*,n} + (\D_f (\x_{f}^{n-1}) - \D_f (\x_{f}^{*,n-1}))\v^{*,n-1} \notag
\end{align}
By testing \eqref{eq_dif_ev_D} with $ \e_{\p}^{n} $, we obtain
\begin{align}\label{delevD_ep}
        \delta\e_{\v}^{n} \cdot\D_f (\x_{f}^{n})^{\top}\e_{\p}^{n} = &\; - \e_{\p}^{n}\cdot \big(\D_f (\x_{f}^{n}) - \D_f (\x_{f}^{n-1})\big)\e_{\v}^{n-1}  - \e_{\p}^{n}\cdot\delta\EE_3^n \notag \\
        &\; -\e_{\p}^{n}\cdot (\D_{f}(\x_{f}^{n}) - \D_{f}(\x_{f}^{*,n}))\delta\v^{*,n} \\
        &\; -\e_{\p}^{n}\cdot (\D_{f}(\x_{f}^{n}) - \D_{f}(\x_{f}^{*,n}))\v^{*,n-1}  +\e_{\p}^{n}\cdot (\D_f (\x_{f}^{n-1}) - \D_f (\x_{f}^{*,n-1}))\v^{*,n-1} \notag
\end{align}
    We define a continuous deformation from the intermediate domain $ \Omega_{f,h}^{n-1,\theta} $ to $ \Omega_{f,h}^{n,\theta} $ by introducing the family of domains $ \Omega_{f,h}^{n-1,\theta,\alpha} $, parameterized by $ \alpha \in [0,1] $, and determined by the nodal positions
\revblue{}$
  \mathbf{x}_f^{*,n-1} + \theta \mathbf{e}_{\mathbf{x}_f}^{n-1} + \alpha \tau ( \mathbf{w}_f^{*,n-1} + \theta \mathbf{e}_{\mathbf{w}_f}^{n-1} {\origblue{}+(1-\theta)\FF_1^{n-1}} ).
$\revblack{}
Let $ e_p^{n,\theta,\alpha} $, $ v_h^{*,n-1,\theta,\alpha} $, $ w_h^{*,n-1,\theta,\alpha} $, $ e_{x_f}^{n-1,\theta,\alpha} $, $ e_{w_f}^{n-1,\theta,\alpha} $ denote the finite element functions defined on $ \Omega_{f,h}^{n-1,\theta,\alpha} $ with nodal vectors $ \mathbf{e}_{\mathbf{p}}^n $, $ \mathbf{v}^{*,n-1} $, $ \mathbf{w}_f^{*,n-1} $, $ \e_{\x_f}^{n-1} $, $ \e_{\w_f}^{n-1} $, respectively. Then we have %{\color{red}(add more details on the derivation of this formula, in order to let the referee see how to derive this easily without deriving this by himself/herself)}
\begin{align}\label{epD4}
    &\; \e_{\p}^{n} \cdot \Big((\D_f (\x_f^n) - \D_f (\x_f^{*,n})) - (\D_f (\x_f^{n-1}) - \D_f (\x_f^{*,n-1}))\Big) \v^{*,n-1} \\
    = &\; \int_{0}^{1}\int_{0}^{1} \frac{\d }{\d \alpha} \frac{\d }{\d \theta} \int_{\Omega_{f,h}^{n-1,\theta,\alpha}} e_p^{n,\theta,\alpha} \nabla \cdot v_h^{*,n-1,\theta,\alpha}\d x\d \theta \d \alpha .\notag
\end{align}
{\revblue{}\origblue{}The deformation velocities $e_\theta^{n-1,\theta,\alpha}$ and $e_\alpha^{n-1,\theta,\alpha}$ have nodal vectors\revblack{}
\[
\revblue{}\e_{\x_f}^{n-1}+\alpha\tau(\e_{\w_f}^{n-1}-\FF_1^{n-1}),
\qquad
\tau\bigl(\w_f^{*,n-1}+\theta\e_{\w_f}^{n-1}+(1-\theta)\FF_1^{n-1}\bigr),\revblack{}
\]
\revblue{}respectively. By \eqref{error_matrix_vector_b}, this deformation reaches the actual intermediate domain $\Omega_{f,h}^{n,\theta}$ at $\alpha=1$.}

{
\revblue{}\origblue{}For fixed $\alpha$, let $\partial_\theta^\bullet$ denote the material derivative associated with $e_\theta^{n-1,\theta,\alpha}$. The nodal vectors $\e_\p^n$\revblack{} and \revblue{}$\v^{*,n-1}$ are independent of $\theta$. By the transport property of the finite element basis functions, their finite element representations therefore satisfy\revblack{}
\[
\revblue{}\partial_\theta^\bullet e_p^{n,\theta,\alpha}=0,
\qquad
\partial_\theta^\bullet v_h^{*,n-1,\theta,\alpha}=0.\revblack{}
\]
\revblue{}Taking the trace of the commutation identity \eqref{commutation_material_gradient} gives\revblack{}
\[
\revblue{}\partial_\theta^\bullet\big(\nabla\cdot v_h^{*,n-1,\theta,\alpha}\big)
=-\nabla v_h^{*,n-1,\theta,\alpha}:
\big(\nabla e_\theta^{n-1,\theta,\alpha}\big)^\top.\revblack{}
\]
\revblue{}Applying the transport formula in Lemma~\ref{transport_theorem_f} to the product $e_p^{n,\theta,\alpha}\nabla\cdot v_h^{*,n-1,\theta,\alpha}$ now yields\revblack{}
}
\begin{align}\revblue{}\label{dev_ta_bevp}\revblack{}
    &\revblue{}\;\frac{\d}{\d \theta} \int_{\Omega_{f,h}^{n-1,\theta,\alpha}} e_p^{n,\theta,\alpha} \nabla \cdot v_h^{*,n-1,\theta,\alpha}\d x\revblack{} \\
    \revblue{}=\revblack{} &\revblue{}\; \int_{\Omega_{f,h}^{n-1,\theta,\alpha}}{\origblue{}\Bigl(} e_p^{n,\theta,\alpha} \nabla \cdot v_h^{*,n-1,\theta,\alpha}\nabla \cdot e_{\theta}^{n-1,\theta,\alpha} - e_{p}^{n,\theta,\alpha} \nabla v_h^{*,n-1,\theta,\alpha}: (\nabla e_{\theta}^{n-1,\theta,\alpha})^{\top}{\origblue{}\Bigr)}\d x. \notag\revblack{}
\end{align}
{\revblue{}\origblue{}The nodal vector of $\partial_\alpha^\bullet e_\theta^{n-1,\theta,\alpha}$ is $\tau(\e_{\w_f}^{n-1}-\FF_1^{n-1})$. Differentiating\revblack{} \eqref{dev_ta_bevp} with respect to \revblue{}$\alpha$, we obtain\revblack{}}
\begin{align}\revblue{}\label{est_ep_DDDD}\revblack{}
    &\revblue{}\;\frac{\d }{\d \alpha} \frac{\d }{\d \theta} \int_{\Omega_{f,h}^{n-1,\theta,\alpha}} e_p^{n,\theta,\alpha} \nabla \cdot v_h^{*,n-1,\theta,\alpha}\d x\revblack{} \\
    \revblue{}=\revblack{} &\revblue{}\; - \int_{\Omega_{f,h}^{n-1,\theta,\alpha}} e_{p}^{n,\theta,\alpha} \nabla v_h^{*,n-1,\theta,\alpha}: (\nabla e_{\alpha}^{n-1,\theta,\alpha})^{\top} \nabla \cdot e_{\theta}^{n-1,\theta,\alpha} \d x \notag\revblack{} \\
      &\revblue{}\; + \int_{\Omega_{f,h}^{n-1,\theta,\alpha}}e_{p}^{n,\theta,\alpha} \nabla \cdot v_h^{*,n-1,\theta,\alpha} \big({\origblue{}\nabla\cdot(\partial_\alpha^\bullet e_\theta^{n-1,\theta,\alpha})} - \nabla e_{\theta}^{n-1,\theta,\alpha}: ({\origblue{}\nabla} e_{\alpha}^{n-1,\theta,\alpha})^{\top} \big) \d x \notag\revblack{} \\
      &\revblue{}\; + \int_{\Omega_{f,h}^{n-1,\theta,\alpha}}e_p^{n,\theta,\alpha} \nabla \cdot v_h^{*,n-1,\theta,\alpha}\nabla \cdot e_{\theta}^{n-1,\theta,\alpha} \nabla \cdot e_{\alpha}^{n-1,\theta,\alpha}\d x \notag\revblack{} \\
      &\revblue{}\; + \int_{\Omega_{f,h}^{n-1,\theta,\alpha}} e_{p}^{n,\theta,\alpha} (\nabla v_{h}^{*,n-1,\theta,\alpha} \nabla e_{\alpha}^{n-1,\theta,\alpha}):(\nabla e_{\theta}^{n-1,\theta,\alpha})^{\top} \d x \notag\revblack{} \\
      &\revblue{}\; - \int_{\Omega_{f,h}^{n-1,\theta,\alpha}} e_{p}^{n,\theta,\alpha} \nabla v_{h}^{*,n-1,\theta,\alpha}: ({\origblue{}\nabla(\partial_\alpha^\bullet e_\theta^{n-1,\theta,\alpha})} - \nabla e_{\theta}^{n-1,\theta,\alpha} \nabla e_{\alpha}^{n-1,\theta,\alpha})^{\top} \d x  \notag\revblack{}\\
            &\revblue{}\; {\origblue{}-\int_{\Omega_{f,h}^{n-1,\theta,\alpha}}e_p^{n,\theta,\alpha}\bigl(\nabla v_h^{*,n-1,\theta,\alpha}:(\nabla e_\theta^{n-1,\theta,\alpha})^\top\bigr)\nabla\cdot e_\alpha^{n-1,\theta,\alpha}\,\d x}. \notag\revblack{}
\end{align}
Thus, by analogy with \eqref{est_ev_D_difp}--\eqref{est_ep_ev} and substituting \eqref{est_ep_DDDD} and \eqref{epD4} into \eqref{delevD_ep}, we obtain
\begin{align}\revblue{}\label{div_delevn}
     {\origblue{}\bigl|}\delta\e_{\v}^{n} \cdot\D_f (\x_{f}^{n})^{\top}\e_{\p}^{n}{\origblue{}\bigr|}\revblack{}
     & \revblue{}\le C \tau \| \e_{\p}^{n} \|_{\M_f (\x_f^n)}\big( \| \e_{\v}^{n-1} \|_{\A_f (\x_{f}^{n-1})} + \tau^{-1}\| \delta \EE_3^n \|_{*,0} \big) \notag\revblack{}\\
  &\revblue{}\quad\, +  C \tau \| \e_{\p}^{n} \|_{\M_f (\x_f^n)}\big( \| \e_{\x_f}^{n} \|_{\A_f (\x_{f}^{n})} + \| \e_{\x_f}^{n-1} \|_{\A_f (\x_{f}^{n-1})} + \| \e_{\w_f}^{n-1} \|_{\A_f (\x_{f}^{n-1})} \big) \notag\revblack{}\\
            &\revblue{}\; {\origblue{}+C\tau\|\e_\p^n\|_{\M_f(\x_f^n)}\|\FF_1^{n-1}\|_{\K_f(\x_f^{n-1})}}.\revblack{}
\end{align}
{\revblue{}\origblue{}Using \eqref{est_ev_M_difv}\revblack{}--\revblue{}\eqref{est_f_ev} with $\etaa=\delta\e_\v^n$, together with the above estimates for the remaining terms, in\revblack{} \eqref{eng_deev_ddedoteu}, we obtain}
    \begin{align}\revblue{}\label{est_delevn_C}\revblack{}
        &\revblue{}\hspace{-10pt} \frac{1}{\tau}\| \delta\e_\v^n \|_{\M_f (\x_{f}^n)}^{2}  +\frac{1}{2} \| \e_{\v}^{n} \|_{\A_{f}^{\rm D} (\x_{f}^n)}^{2} - \frac{1}{2}\| \e_{\v}^{n-1} \|_{\A_{f}^{\rm D} (\x_{f}^{n-1})}^{2} \notag\revblack{}\\
        &\revblue{}\; + \frac{1}{\tau}\|\delta \dot\e_\u^n \|_{\M_s (\x_{s})}^{2} + \dot\e_{\u}^{n}\cdot \A_s (\x_s)\e_{\u}^{n} - \dot\e_{\u}^{n-1}\cdot \A_s (\x_s)\e_{\u}^{n-1}\revblack{}  \\
        \revblue{}\le\revblack{}
        &\revblue{}\; C \tau \| \e_{\v}^{n-1} \|_{\A_f (\x_{f}^{n-1})}^2
        + C \tau \| \dot\e_{\u}^{n-1} \|_{\A_s (\x_s)} \big(\| \dot\e_{\u}^{n} \|_{\A_s (\x_s)} + \| \FF_2^n \|_{\A_s (\x_s)}\big) \notag\revblack{}  \\
        &\revblue{}\; + C \| \delta\e_{\v}^{n} \|_{\M_f (\x_{f}^{n})}\big(\| \e_{\x_f}^{n} \|_{\K_f (\x_{f}^{n})}  + \| \e_{\v}^{n-1} \|_{\M_f (\x_{f}^{n-1})} \big) \notag\revblack{}\\
        &\revblue{}\; + C \| \delta\e_{\v}^{n} \|_{\M_f (\x_{f}^{n})}\big(\| \e_{\w_f}^{n-1} \|_{\M_f (\x_{f}^{n-1})}+\| \e_{\v}^{n} \|_{\A_f (\x_{f}^{n})}\big) \notag\revblack{} \\
        &\revblue{}\; + \| \delta\e_{\v}^{n} \|_{\K_f (\x_{f}^{n})} \big(\| \e_{\x_f}^{n} \|_{\A_f (\x_{f}^{n})} + \| \va_{f} \|_{*,-1} + \| \EE_{1}^{n} \|_{*,-1}\big)  \notag\revblack{} \\
        &\revblue{}\;  - \big(\dot\e_{\u}^{n} \cdot \EE_2^n - \dot\e_{\u}^{n-1}\cdot\EE_2^{n-1} - \dot\e_{\u}^{n-1} \cdot \delta \EE_2^n \big)  \notag\revblack{} \\
        &\revblue{}\; + C \tau \| \e_{\p}^{n} \|_{\M_f ({\origblue{}\x_f}^n)}\big( \| \e_{\v}^{n-1} \|_{{\origblue{}\A_f} (\x_{f}^{n-1})}  + \tau^{-1} \| \delta \EE_3^n \|_{*,0} \big) \notag\revblack{}\\
        &\revblue{}\; + C \tau \| \e_{\p}^{n} \|_{\M_f ({\origblue{}\x_f}^n)}\big(  \| \e_{\x_f}^{n} \|_{{\origblue{}\A_f} (\x_{f}^{n})} + \| \e_{\x_f}^{n-1} \|_{{\origblue{}\A_f} (\x_{f}^{n-1})} + \| \e_{\w_f}^{n-1} \|_{{\origblue{}\A_f} (\x_{f}^{n-1})} \big) \notag\revblack{}\\
            &\revblue{}\; {\origblue{}+C\tau\|\e_\p^n\|_{\M_f(\x_f^n)}\|\FF_1^{n-1}\|_{\K_f(\x_f^{n-1})}}
            -\delta\e_\v^n\cdot\mathbf R_f^n-\delta\dot\e_\u^n\cdot\mathbf R_s^n. \notag\revblack{}
\end{align}
    Applying Young's inequality, the term $ \| \delta\mathbf{e}_{\mathbf{v}}^{n} \|_{\mathbf{M}_f(\mathbf{x}_{f}^{n})} $ can be absorbed by the left-hand side.
Then, summing up the result for $\ell=1,\cdots,n$, we obtain
    \begin{align}
        & \revblue{}\frac{1}{2\tau}\sum_{\ell = 1}^n\| \delta\e_\v^\ell \|_{\M_f (\x_{f}^\ell)}^{2}  +\frac{1}{2} \| \e_{\v}^{n} \|_{\A_{f}^{\rm D} (\x_{f}^n)}^{2} + \frac{1}{\tau}\sum_{\ell = 1}^n\|\delta \dot\e_\u^\ell \|_{\M_s (\x_{s})}^{2} + \dot\e_{\u}^{n}\cdot \A_s (\x_s)\e_{\u}^{n}\revblack{}   \\
        \revblue{}\le\revblack{} &\revblue{}\; C \tau\sum_{\ell = 1}^{n-1}\| \e_{\v}^{\ell} \|_{\A_{f}^{\rm D} (\x_{f}^{\ell})}^{2} + C \tau \sum_{\ell = 1}^n \big(\| \dot\e_{\u}^{\ell} \|_{\A_s (\x_s)}^2 + \| \FF_2^\ell \|_{\A_s (\x_s)}^2 +  \| \delta_\tau \EE_3^\ell \|_{*,0}^2 + \| \e_{\w_f}^{\ell-1} \|_{{\origblue{}\A_f} (\x_{f}^{\ell-1})}^2\big) \notag\revblack{}  \\
            &\revblue{}\; + C \tau\sum_{\ell = 1}^n\Big(\| \e_{\x_f}^{\ell} \|_{\K_f (\x_{f}^{\ell})}^2 + \| \e_{\v}^{\ell} \|_{\M_f (\x_{f}^{\ell})}^2 + \| \e_{\w_f}^{\ell-1} \|_{\M_f (\x_{f}^{\ell-1})}^2 + \| \e_{\p}^{\ell} \|_{\M_f ({\origblue{}\x_f}^\ell)}^2\Big) \notag\revblack{} \\
            &\revblue{}\; + C\tau\sum_{\ell = 1}^n \Big(\| \delta_\tau\e_{\v}^{\ell} \|_{\A_f (\x_{f}^{\ell})}^2 +  \| \va_{f} \|_{*,-1}^2 + \| \EE_{1}^{\ell} \|_{*,-1}^2 \Big)  - \dot\e_{\u}^{n} \cdot \EE_2^n + \sum_{ \ell = 1}^n \dot\e_{\u}^{\ell-1}\cdot \delta \EE_2^\ell    \notag\revblack{}\\
            &\revblue{}\; -\sum_{\ell=1}^n\bigl(\delta\e_\v^\ell\cdot\mathbf R_f^\ell
            +\delta\dot\e_\u^\ell\cdot\mathbf R_s^\ell\bigr)\notag\revblack{}\\
            &\revblue{}\; {\origblue{}+C\tau^2}. \notag\revblack{}
\end{align}
    {\revblue{}\origblue{}Here the additional term is bounded by $C\tau\sum_{\ell=1}^n\|\e_\p^\ell\|_{\M_f(\x_f^\ell)}^2+C\tau^2$, using \eqref{consistency_time_error}.\revblack{}}
\revblue{}The temporal residual sum is bounded by the first common estimate
in Section~\ref{section:momentum-energy} with the discrete derivative test pair.
Then Young\revblack{}'s inequality \revblue{}gives\revblack{} \eqref{eng_est_delevM}.
\end{proof}

The estimate {\revblue{}\origblue{}\eqref{eng_est_delevM}\revblack{}} depends on $ \| \dot{\mathbf{e}}_{\mathbf{u}}^{n} \|_{\mathbf{A}_s(\mathbf{x}_s)} $, which can be bounded by taking an additional time difference of equation \eqref{error_matrix_vector_c} and choosing test functions $ \etaa = \delta \e_{\v}^{n} $ and $ \xii = \delta \dot \e_{\u}^{n} $, as shown in the following lemma.
\begin{lem}\label{lem_est_delev_M}
    {\origblue{}Under the assumptions of Proposition~\ref{stab_thm}, \revblue{}for each $0<\varepsilon\le1$\revblack{} the following estimate \revblue{}holds with a constant $C_\varepsilon$ independent of $h$, $\tau$, $n$ and $m$:\revblack{}}
\begin{align}\revblue{}\label{eng_1tu_delevn_lem}\revblack{}
    &\revblue{}\; {\frac{1}{4\tau^2}} \| \delta\e_{\v}^{n} \|_{\M_f (\x_{f}^{n})}^{2} + {\frac{1}{8\tau}}\sum_{\ell = 2}^n \| \delta\e_{\v}^{\ell} \|_{\A_{f}^{\rm D} (\x_{f}^{\ell})}^{2} + {\frac{1}{4\tau^2}}\| \delta \dot\e_{\u}^{n} \|_{\M_s (\x_s)}^{2} + \frac{1}{4}\| \dot\e_{\u}^{n} \|_{\A_s (\x_s)}^{2}\revblack{}\\
    \revblue{}\le\revblack{} &\revblue{}\; {\origblue{}C_\varepsilon}\big(\| \delta_\tau\e_{\v}^{1} \|_{\M_f (\x_{f}^{1})}^{2} + \| \delta_\tau \dot\e_{\u}^{1} \|_{\M_s (\x_s)}^{2}\big)  + {\origblue{}C_\varepsilon} \big( \| \FF_2^n \|_{\K_s (\x_s)}^{2}+  \| \FF_2^1 \|_{\K_s (\x_s)}^{2}\big) + \| \dot\e_{\u}^{1} \|_{\A_s (\x_s)}^{2}  \notag\revblack{} \\
     &\revblue{}\; + {\origblue{}\frac{C_\varepsilon}{\tau}}\| \delta \e_{\v}^{1} \|_{\A_{f}^{\rm D} (\x_f^{1})}^2 + {\origblue{}C_\varepsilon}\tau\sum_{\ell = 1}^n \big(\| \delta_\tau\e_{\v}^{\ell} \|_{\M_f (\x_{f}^{\ell})}^{2}+\| \e_{\v}^{\ell} \|_{{\K_f (\x_{f}^{\ell})}}^2  \big) + {\origblue{}\frac{\varepsilon}{\tau}}\sum_{\ell = 2}^n\| \delta\e_{\w_f}^{\ell-1} \|_{\K_f (\x_{f}^{\ell-1})}^2  \notag\revblack{} \\
        &\revblue{}\; + {\origblue{}C_\varepsilon} \tau \sum_{\ell = 2}^n \big( \| \e_{\p}^{\ell-1} \|_{\M_f (\x_f^{\ell-1})}^2 + \| \e_{\v}^{\ell-2} \|_{\M_f (\x_{f}^{\ell-2})}^2+ \| \dot\e_{\u}^{\ell-1} \|_{\A_s (\x_s)}^2 \big) \notag\revblack{} \\
            &\revblue{}\; + {\origblue{}C_\varepsilon} \tau \sum_{\ell = 0}^n  \| \e_{\x_f}^{\ell} \|_{{\K_f (\x_{f}^{\ell})}}^2 + {\origblue{}C_\varepsilon} \tau \sum_{\ell = 0}^{n-1} \| \e_{\w_f}^{\ell} \|_{\A_f (\x_f^{\ell})}^2 + {\origblue{}C_\varepsilon} \tau \sum_{\ell = 0}^{n-1} \| \FF_1^{\ell} \|_{\K_f (\x_f^{\ell})}^2  \notag\revblack{} \\
            &\revblue{}\; + {\origblue{}C_\varepsilon}\tau\sum_{\ell = 2}^n \big( \| \delta_\tau \FF_2^\ell \|_{\K_s (\x_s)}^2 +   \| \delta_\tau \FF_1^{\ell-1} \|_{\K_f (\x_f^{\ell-1})}^2 +  \| \delta_\tau^2 \EE_3^\ell \|_{*,0}^2\big)  \notag\revblack{}\\
            &\revblue{}\; {+C_\varepsilon(\tau^2+h^{2k})+C_\varepsilon\tau\sum_{\ell=1}^n\bigl(\|\delta_\tau\dot\e_\u^\ell\|_{\M_s(\x_s)}^2+\|\dot\e_\u^\ell\|_{\A_s(\x_s)}^2\bigr)}. \notag\revblack{}
\end{align}
\end{lem}
\begin{proof}
    By taking the difference of the equation \eqref{error_matrix_vector_c} between steps $ n $ and $ n-1 $, and choosing $ \etaa = \delta \e_{\v}^{n} $ and $ \xii = \delta \dot \e_{\u}^{n} $, we get
    \begin{align}\revblue{}\label{ide_eng_dif_delev}\revblack{}
        &\revblue{}\frac{1}{\tau} \| \delta\e_{\v}^{n} \|_{\M_f (\x_{f}^{n})}^{2} - \frac{1}{\tau} \delta\e_{\v}^{n} \cdot \M_f (\x_f^{n-1})(\delta \e_{\v}^{n-1}) + \delta\e_{\v}^{n} \cdot \big(\A_{f}^{\rm D} (\x_f^n) \e_{\v}^{n} - \A_{f}^{\rm D} (\x_f^{n-1}) \e_{\v}^{n-1}\big)\revblack{}\\
        & \revblue{}- \delta\e_{\v}^{n} \cdot \big(\D_f (\x_f^n)^{\top} \e_{\p}^{n} - \D_f (\x_f^{n-1})^{\top} \e_{\p}^{n-1}\big) + \frac{1}{\tau}\delta \dot\e_{\u}^{n} \cdot \M_s (\x_{s})(\delta^2 \dot\e_{\u}^{n}) + \delta \dot\e_{\u}^{n} \cdot \A_s (\x_s) (\delta\e_{\u}^{n})\notag\revblack{} \\
        \revblue{}=\revblack{} & \revblue{}-\frac{1}{\tau} \delta\e_{\v}^{n} \cdot \big((\M_f (\x_{f}^{n}) - \M_f (\x_f^{*,n}))\cdot (\delta \v^{*,n}) - (\M_f (\x_{f}^{n-1}) - \M_f (\x_f^{*,n-1}))\cdot (\delta \v^{*,n-1}) \big)\notag\revblack{} \\
          & \revblue{}-  \delta\e_{\v}^{n} \cdot \big(\B_f (\x_f^{n}, \v^{n-1}-\w_f^{n-1})\v^n - \B_f (\x_f^{n-1}, \v^{n-2}-\w_f^{n-2})\v^{n-1} \big) \notag\revblack{} \\
          & \revblue{}+ \delta\e_{\v}^{n} \cdot \big(\B_f (\x_f^{*,n}, \v^{*,n-1}-\w_f^{*,n-1})\v^{*,n} - \B_f (\x_f^{*,n-1}, \v^{*,n-2}-\w_f^{*,n-2})\v^{*,n-1} \big) \notag\revblack{} \\
          & \revblue{}- \delta\e_{\v}^{n} \cdot \big((\A_{f}^{\rm D} (\x_f^n) - \A_{f}^{\rm D} (\x_f^{*,n}))\v^{*,n} -(\A_{f}^{\rm D} (\x_f^{n-1}) - \A_{f}^{\rm D} (\x_f^{*,n-1}))\v^{*,n-1} \big) \notag\revblack{} \\
          & \revblue{}+ \delta\e_{\v}^{n} \cdot \big((\D_f (\x_f^n) - \D_f (\x_f^{*,n}))^{\top} \p^{*,n} -(\D_f (\x_f^{n-1}) - \D_f (\x_f^{*,n-1}))^{\top} \p^{*,n-1} \big)   \notag\revblack{} \\
          & \revblue{}+ \delta\e_{\v}^{n} \cdot \big((\delta \g_f^n) - (\delta \g_f^{*,n})\big) \notag\revblack{} \\
          & \revblue{}- \delta\e_{\v}^{n} \cdot \delta \EE_1^n  - \delta \dot\e_{\u}^{n} \cdot \delta\EE_2^n\notag\revblack{}\\
          &\revblue{}-\delta\e_\v^n\cdot\delta\mathbf R_f^n-\delta\dot\e_\u^n\cdot\delta\mathbf R_s^n \notag\revblack{} \\
          \revblue{}=\revblack{} & \revblue{}\sum_{j = 1}^7 \widetilde{\mathcal{I}}_j
          -\delta\e_\v^n\cdot\delta\mathbf R_f^n-\delta\dot\e_\u^n\cdot\delta\mathbf R_s^n.\notag\revblack{}
    \end{align}
    Similar to the estimates \eqref{est_ev_M_ev}--\eqref{est_ep_ev}, for the terms on the left-hand side of \eqref{ide_eng_dif_delev}, we have
    \begin{align}
        \revblue{}\delta\e_{\v}^{n} \cdot \M_f (\x_f^{n-1})(\delta \e_{\v}^{n-1})
        \le\revblack{} &\revblue{}\; \| \delta\e_{\v}^{n} \|_{\M_f (\x_{f}^{n-1})}
        \| \delta\e_{\v}^{n-1} \|_{\M_f (\x_{f}^{n-1})} \notag\revblack{}\\
        \revblue{}\le\revblack{} &\revblue{}\; (1+C\tau)^{1/2}\| \delta\e_{\v}^{n} \|_{\M_f (\x_{f}^{n})}
        \| \delta\e_{\v}^{n-1} \|_{\M_f (\x_{f}^{n-1})} \notag\revblack{}\\
        \revblue{}\le\revblack{} &\revblue{}\; \frac{1+C\tau}{2} \| \delta\e_{\v}^{n} \|_{\M_f (\x_{f}^{n})}^2
        + \frac{1}{2}\| \delta\e_{\v}^{n-1} \|_{\M_f (\x_{f}^{n-1})}^2 ,\label{est_delev_Mde}\revblack{}\\
        \revblue{}\delta\e_{\v}^{n} \cdot \big(\A_{f}^{\rm D} (\x_f^n) \e_{\v}^{n} - \A_{f}^{\rm D} (\x_f^{n-1}) \e_{\v}^{n-1}\big) =\revblack{} & \revblue{}\| \delta\e_{\v}^{n} \|_{\A_{f}^{\rm D} (\x_{f}^{n})}^{2} + \delta\e_{\v}^{n}\cdot \big(\A_{f}^{\rm D} (\x_{f}^{n}) - \A_{f}^{\rm D} (\x_{f}^{n-1})\big)\e_{\v}^{n-1}\revblack{} \\
        \revblue{}\ge\revblack{} & \revblue{}\| \delta\e_{\v}^{n} \|_{\A_{f}^{\rm D} (\x_{f}^{n})}^{2} - C \tau \| \delta\e_{\v}^{n} \|_{\A_f (\x_{f}^{n})}\| \e_{\v}^{n-1} \|_{\A_f (\x_{f}^{n-1})}, \notag\revblack{} \\
        \revblue{}\delta \dot\e_{\u}^{n} \cdot \M_s (\x_{s})(\delta^2 \dot\e_{\u}^{n}) \ge\revblack{} & \revblue{}\frac{1}{2}\| \delta \dot\e_{\u}^{n} \|_{\M_s (\x_s)}^{2} - \frac{1}{2}\| \delta \dot\e_{\u}^{n-1} \|_{\M_s (\x_s)}^{2} ,\revblack{}
    \end{align}
    \begin{align}
          &\revblue{}\;\delta \dot\e_{\u}^{n} \cdot \A_s (\x_s) (\delta\e_{\u}^{n})\revblack{} \\
          \revblue{}=\revblack{} &\revblue{}\; \tau \delta \dot\e_{\u}^{n} \cdot \A_s (\x_s) (\dot\e_{\u}^{n} - \FF_2^n) \notag\revblack{} \\
        \revblue{}\ge\revblack{} &\revblue{}\; \frac{\tau}{2} \| \dot\e_{\u}^{n} \|_{\A_s (\x_s)}^{2} - \frac{\tau}{2}\| \dot\e_{\u}^{n-1} \|_{\A_s (\x_s)}^{2} \notag\revblack{} \\
        &\revblue{}\;- \tau \big(\dot\e_{\u}^{n}\cdot\A_s (\x_s) \FF_2^n - \dot\e_{\u}^{n-1}\cdot\A_s (\x_s) \FF_2^{n-1}\big) + \tau \dot\e_{\u}^{n-1}\cdot\A_s (\x_s) \delta\FF_2^n \notag\revblack{} \\
        \revblue{}\ge\revblack{} &\revblue{}\; \frac{\tau}{2} \| \dot\e_{\u}^{n} \|_{\A_s (\x_s)}^{2} - \frac{\tau}{2}\| \dot\e_{\u}^{n-1} \|_{\A_s (\x_s)}^{2} \notag\revblack{} \\
        &\revblue{}\;- \tau \big(\dot\e_{\u}^{n}\cdot\A_s (\x_s) \FF_2^n - \dot\e_{\u}^{n-1}\cdot\A_s (\x_s) \FF_2^{n-1}\big) - \tau \| \dot\e_{\u}^{n-1} \|_{\A_s (\x_s)} \| \delta \FF_2^n \|_{\K_s(\x_s)}. \notag\revblack{}
    \end{align}
{
\revblue{}\origblue{}We detail the estimate of $\widetilde{\mathcal I}_1$\revblack{} on the right-hand side of \eqref{ide_eng_dif_delev}\revblue{}. For fixed $n\ge2$, consider the domains $\Omega_{f,h}^{\theta,\alpha}$ with nodal positions\revblack{}
\[
\revblue{}(1-\alpha)(\x_f^{*,n-1}+\theta\e_{\x_f}^{n-1})
+\alpha(\x_f^{*,n}+\theta\e_{\x_f}^n),
\qquad 0\le\theta,\alpha\le1.\revblack{}
\]
\revblue{}The deformation velocities $e_\theta$ and $e_\alpha$ have nodal vectors\revblack{}
\[
\revblue{}\e_{\x_f}^{n-1}+\alpha\delta\e_{\x_f}^n,
\qquad
\tau\bigl(\w_f^{*,n-1}+\theta\e_{\w_f}^{n-1}
+(1-\theta)\FF_1^{n-1}\bigr),\revblack{}
\]
\revblue{}respectively. All finite element functions in this calculation are represented on $\Omega_{f,h}^{\theta,\alpha}$. The nodal vector of $\partial_\alpha^\bullet e_\theta$ is
$\delta\e_{\x_f}^n=\tau(\e_{\w_f}^{n-1}-\FF_1^{n-1})$ by \eqref{error_matrix_vector_b}.
Let $\eta_h$ and $z_h$ have nodal vectors $\delta\e_\v^n$ and
$(1-\alpha)\delta_\tau\v^{*,n-1}+\alpha\delta_\tau\v^{*,n}$, respectively.
The nodal transport property gives
$\partial_\alpha^\bullet\eta_h=\partial_\theta^\bullet\eta_h
=\partial_\theta^\bullet z_h=0$, whereas $\partial_\alpha^\bullet z_h$ has nodal vector $\tau\delta_\tau^2\v^{*,n}$.
Applying the transport formula first in $\theta$ and then in $\alpha$, together with \eqref{commutation_material_gradient}, gives\revblack{}
\begin{align*}
\revblue{}\widetilde{\mathcal I}_1
=\revblack{}{}&\revblue{}-\rho_f\int_0^1\int_0^1\int_{\Omega_{f,h}^{\theta,\alpha}}
\eta_h\cdot\Bigl[(\partial_\alpha^\bullet z_h)\nabla\cdot e_\theta\revblack{}\\
&\revblue{}\qquad+z_h\bigl(\nabla\cdot(\partial_\alpha^\bullet e_\theta)
-\nabla e_\theta:(\nabla e_\alpha)^\top
+(\nabla\cdot e_\theta)(\nabla\cdot e_\alpha)\bigr)\Bigr]
\,\d x\,\d\theta\,\d\alpha.\revblack{}
\end{align*}
\revblue{}The smoothness of the interpolated solution, \eqref{cdt_stab}, \eqref{consistency_time_error}, and the norm equivalences in Section~\ref{section:norm-equivalence} imply, uniformly in $\theta$ and $\alpha$\revblack{},
\begin{align*}
\revblue{}\|\eta_h\|_{L^2}\revblack{}&\revblue{}\le C\|\delta\e_\v^n\|_{\M_f(\x_f^n)},
\qquad \|z_h\|_{L^\infty}\le C,\revblack{}\\
\revblue{}\|\partial_\alpha^\bullet z_h\|_{L^\infty}
+\|\nabla e_\alpha\|_{L^\infty}\revblack{}&\revblue{}\le C\tau,\revblack{}\\
\revblue{}\|\nabla e_\theta\|_{L^2}
+\tau^{-1}\|\nabla\partial_\alpha^\bullet e_\theta\|_{L^2}\revblack{}
&\revblue{}\le C\bigl(\|\e_{\x_f}^n\|_{\A_f(\x_f^n)}
+\|\e_{\w_f}^{n-1}\|_{\A_f(\x_f^{n-1})}
+\|\FF_1^{n-1}\|_{\K_f(\x_f^{n-1})}\bigr).\revblack{}
\end{align*}
\revblue{}For the last bound, we used
$\e_{\x_f}^{n-1}+\alpha\delta\e_{\x_f}^n
=\e_{\x_f}^n-(1-\alpha)\tau(\e_{\w_f}^{n-1}-\FF_1^{n-1})$.
H\"older's inequality in the preceding integral yields the first estimate below. The remaining terms satisfy the subsequent bounds. For $\widetilde{\mathcal I}_2+\widetilde{\mathcal I}_3$, the difference of the convection terms is split into the part with the increment $\delta\e_\v^n$ in the convected velocity (bounded by $\|\delta\e_\v^n\|_{\M_f(\x_f^n)}\|\delta\e_\v^n\|_{\A_f(\x_f^n)}$ times the $L^\infty$ bound of the advecting velocity), the parts with the increments $\delta\e_\v^{n-1}$ and $\delta\e_{\w_f}^{n-1}$ of the advecting-velocity error, which are paired in the mass norm with $\nabla v_h^{*,n}$ in $L^\infty$ or with $\nabla e_v^{n-1}$ in $L^\infty$ (using the conditional bound \eqref{cdt_stab}), and the parts arising from the change of the domain and of the exact interpolants between $t_{n-1}$ and $t_n$, which carry a factor $\tau$ and are estimated as in \eqref{est_ev_B_difv}.\revblack{}
}
    \begin{align}
         {\revblue{}\origblue{}|\widetilde{\mathcal{I}}_1|\revblack{}} \revblue{}\le\revblack{} &\revblue{}\; C \tau \| \delta\e_{\v}^{n} \|_{\M_f (\x_{f}^{n})} \big( \| \e_{\x_f}^{n} \|_{\A_f (\x_{f}^{n})} + \| \e_{\w_f}^{n-1} \|_{\A_f (\x_{f}^{n-1})} + \| \FF_1^{n-1} \|_{\K_f (\x_{f}^{n-1})}\big),\revblack{}\\
            \revblue{}\widetilde{\mathcal{I}}_2 + \widetilde{\mathcal{I}}_3 \le\revblack{} &\revblue{}\; C \tau\| \delta\e_{\v}^{n} \|_{\M_f (\x_{f}^{n})} \big(\| \e_{\v}^{n-2} \|_{\M_f (\x_{f}^{n-2})} + \| \e_{\v}^{n-1} \|_{\A_f (\x_{f}^{n-1})} + \| \e_{\v}^{n} \|_{\A_f (\x_{f}^{n})}\revblack{} \\
             &\revblue{}\;\quad \quad \quad\quad\quad\quad\quad\quad\quad+ \| \e_{\x_f}^{n-1} \|_{\A_f (\x_{f}^{n-1})} + \| \e_{\w_f}^{n-1} \|_{\A_f (\x_{f}^{n-1})}{\origblue{}+\|\FF_1^{n-1}\|_{\K_f(\x_f^{n-1})}}\big)  \notag\revblack{} \\
            &\revblue{}\; + C \| \delta\e_{\v}^{n} \|_{\M_f (\x_{f}^{n})} \big(\| \delta\e_{\v}^{n-1} \|_{\M_f (\x_{f}^{n-1})} + \| \delta\e_{\v}^{n} \|_{\M_f (\x_{f}^{n})}+ \| \delta\e_{\v}^{n} \|_{\A_f (\x_{f}^{n})} \notag\revblack{} \\
            &\revblue{}\;\quad \quad \quad\quad\quad\quad\quad\quad\quad+ \| \delta\e_{\w_f}^{n-1} \|_{\M_f (\x_{f}^{n-1})}\big), \notag\revblack{} \\
            \revblue{}\widetilde{\mathcal{I}}_4
        \le\revblack{} &\revblue{}\; C \tau \| \delta\e_{\v}^{n} \|_{\A_f (\x_{f}^{n})} \big(\| \e_{\x_f}^{n-1} \|_{\A_f (\x_{f}^{n-1})} + \| \e_{\x_f}^{n} \|_{\A_f (\x_{f}^{n})} \notag\revblack{}\\
             &\revblue{}\qquad\quad + \| \e_{\w_f}^{n-1} \|_{\A_f (\x_{f}^{n-1})}{\origblue{}+\|\FF_1^{n-1}\|_{\K_f(\x_f^{n-1})}}\big), \label{est_delev_C_v}\revblack{} \\
              \revblue{}\widetilde{\mathcal{I}}_5
        \le\revblack{} &\revblue{}\; C \tau \| \delta\e_{\v}^{n} \|_{\A_f (\x_{f}^{n})} \big(\| \e_{\x_f}^{n-1} \|_{\A_f (\x_{f}^{n-1})} + \| \e_{\x_f}^{n} \|_{\A_f (\x_{f}^{n})} \notag\revblack{}\\
             &\revblue{}\qquad\quad + \| \e_{\w_f}^{n-1} \|_{\A_f (\x_{f}^{n-1})}{\origblue{}+\|\FF_1^{n-1}\|_{\K_f(\x_f^{n-1})}}\big), \label{eng_delev_difDp}\revblack{} \\
            \revblue{}\widetilde{\mathcal{I}}_6 \le\revblack{} &\revblue{}\; C \tau \| \delta\e_{\v}^{n} \|_{\M_f (\x_{f}^{n})}{\origblue{}\bigl(}\| \e_{\x_f}^{n} \|_{\A_f (\x_{f}^{n})}{\origblue{}+\|\e_{\w_f}^{n-1}\|_{\A_f(\x_f^{n-1})}+\|\FF_1^{n-1}\|_{\K_f(\x_f^{n-1})}\bigr)}, \label{est_delev_delf}\revblack{} \\
            \revblue{}\widetilde{\mathcal{I}}_7 \le\revblack{} &\revblue{}\; {C}\| \delta\e_{\v}^{n} \|_{\K_f (\x_{f}^{n})} \| \delta\EE_1^n \|_{*,-1} + {C}\| \delta\dot\e_{\u}^{n} \|_{{\K_s (\x_s)}} \| \delta\EE_2^n \|_{*,-1} .\revblack{}
    \end{align}
To estimate $ (\delta \e_{\v}^{n})\cdot \big(\D_f (\x_f^n)^{\top} \e_{\p}^{n} - \D_f (\x_f^{n-1})^{\top} \e_{\p}^{n-1}\big) $ while avoiding the norm of $ \delta \e_{\p}^{n} $, we use the following equality:
\begin{align}\label{deevp_est_ep}
    &\;(\delta \e_{\v}^{n})\cdot \big(\D_f (\x_f^n)^{\top} \e_{\p}^{n} -  \D_f (\x_f^{n-1})^{\top} \e_{\p}^{n-1}\big) \\
    = &\; \big((\delta \e_{\v}^{n})\cdot\D_f (\x_f^n)^{\top}\e_{\p}^{n} - (\delta \e_{\v}^{n-1})\cdot\D_f (\x_f^{n-1})^{\top}\e_{\p}^{n-1}\big) \notag\\
    & - \big((\delta \e_{\v}^{n})\cdot\D_f (\x_f^n)^{\top} - (\delta \e_{\v}^{n-1})\cdot\D_f (\x_f^{n-1})^{\top}\big)\e_{\p}^{n-1} \notag\\
    &\;+ (\delta \e_{\v}^{n})\cdot (\D_f (\x_f^n)^{\top} - \D_f (\x_f^{n-1})^{\top})\e_{\p}^{n-1}. \notag
\end{align}
Taking the difference of \eqref{eq_dif_ev_D} between time levels $ n $ and $ n-1 $, and testing the resulting equation with $ \mathbf{e}_{\mathbf{p}}^{n-1} $, we obtain:
\begin{align}\revblue{}\label{est_del_Devp}\revblack{}
    &\revblue{}\; -\big((\delta \e_{\v}^{n})\cdot \D_f (\x_f^n)^{\top} - (\delta \e_{\v}^{n-1})\cdot \D_f (\x_f^{n-1})^{\top}\big) \e_{\p}^{n-1}\revblack{} \\
    \revblue{}=\revblack{} &\revblue{}\; \e_{\v}^{n-1} \big( \D_f (\x_f^n) - 2\D_f (\x_f^{n-1}) + \D_f (\x_f^{n-2})\big)^{\top}\e_{\p}^{n-1} \notag\revblack{}\\
    &\revblue{}\;+ (\delta \e_{\v}^{n-1})\big( \D_f (\x_f^{n-1}) - \D_f (\x_f^{n-2})\big)^{\top} \e_{\p}^{n-1}   \notag\revblack{} \\
      &\revblue{}\; +(\delta \v^{*,n} ) \big((\D_f (\x_f^n) - \D_f (\x_f^{*,n})) - (\D_f (\x_f^{n-1}) - \D_f (\x_f^{*,n-1}))\big)^{\top} \e_{\p}^{n-1} \notag\revblack{} \\
      &\revblue{}\; + (\delta^2 \v^{*,n}) \big(\D_f (\x_f^{n-1}) - \D_f (\x_f^{*,n-1})\big)^{\top}\e_{\p}^{n-1} + (\delta^2 \EE_3^n)\cdot \e_{\p}^{n-1}\notag\revblack{} \\
      &\revblue{}\;  + \v^{*,n-1} \Big((\D_f (\x_f^n) - 2 \D_f (\x_f^{n-1}) + \D_f (\x_f^{n-2})) \notag\revblack{}\\
      &\revblue{}\quad\quad\quad\quad\quad- (\D_f (\x_f^{*,n}) - 2 \D_f (\x_f^{*,n-1}) + \D_f (\x_f^{*,n-2}))\Big)^{\top}\e_{\p}^{n-1} \notag\revblack{} \\
      & \revblue{}+ (\delta \v^{*,n-1})\big((\D_f (\x_f^{n-1}) - \D_f (\x_f^{*,n-1})) - (\D_f (\x_f^{n-2}) - \D_f (\x_f^{*,n-2}))\big)^{\top} \e_{\p}^{n-1} \notag\revblack{} \\
    \revblue{}\le\revblack{} & \revblue{}C \tau \| \e_{\p}^{n-1} \|_{\M_f (\x_f^{n-1})} \big( \| \delta \e_{\w_f}^{n-1} \|_{\A_f (\x_f^{n-1})} + \| \delta \e_{\v}^{n-1} \|_{\A_f (\x_f^{n-1})} + \tau \| \e_{\v}^{n-1} \|_{\A_f (\x_f^{n-1})}\big) \notag\revblack{} \\
        &\revblue{}\; + C\tau \| \e_{\p}^{n-1} \|_{\M_f (\x_f^{n-1})} \big( \| \delta \FF_1^{n-1} \|_{\K_f (\x_{f}^{n-1})} + \frac{1}{\tau} \| \delta^2 \EE_3^n \|_{*,0}  \big) \notag\revblack{} \\
        & \revblue{}+ C \tau^2\| \e_{\p}^{n-1} \|_{\M_f (\x_f^{n-1})}\big(  \| \e_{\x_f}^{n-2} \|_{\A_f (\x_f^{n-2})}+\| \e_{\x_f}^{n-1} \|_{\A_f (\x_f^{n-1})}+  \| \e_{\w_f}^{n-1} \|_{\A_f (\x_f^{n-1})}  \big) \notag\revblack{} \\
        & \revblue{}+ C \tau^2\| \e_{\p}^{n-1} \|_{\M_f (\x_f^{n-1})}\big(\| \e_{\w_f}^{n-2} \|_{\A_f (\x_f^{n-2})} + \| \FF_1^{n-2} \|_{\K_f (\x_{f}^{n-2})} +\| \FF_{1}^{n-1} \|_{\K_f (\x_{f}^{n-1})} \big). \notag\revblack{}
\end{align}
{\revblue{}\origblue{}In \eqref{est_del_Devp}, the second difference of the nodal positions is $\x_f^n-2\x_f^{n-1}+\x_f^{n-2}=\tau\delta\w_f^{n-1}=\tau(\delta\w_f^{*,n-1}+\delta\e_{\w_f}^{n-1})$, whose $W^{1,\infty}$ size is $O(\tau^2)+\tau\|\nabla\delta e_{w_f}^{n-1}\|_{L^\infty}$ and whose $H^1$ size is $O(\tau^2)+\tau\|\delta\e_{\w_f}^{n-1}\|_{\A_f(\x_f^{n-1})}$. The first term on the right-hand side is therefore bounded by pairing $\e_\p^{n-1}$ in the mass norm with $\nabla e_v^{n-1}$ in $L^\infty$, using the conditional bound \eqref{cdt_stab}, and with $\delta\e_{\w_f}^{n-1}$ in the stiffness norm. The terms containing $\delta\v^{*,n}$, $\delta^2\v^{*,n}$ and $\delta\v^{*,n-1}$ use $\|\delta v_h^{*,n}\|_{W^{1,\infty}}\le C\tau$ and $\|\delta^2v_h^{*,n}\|_{W^{1,\infty}}\le C\tau^2$, and the remaining terms are estimated with Lemma~\ref{Lemma_difference_integral} as in \eqref{est_ev_B_difv}.\revblack{}}
Substituting the estimates \eqref{est_delev_Mde}--\eqref{est_delev_delf} and \eqref{est_del_Devp} into \eqref{ide_eng_dif_delev}, we obtain that
\begin{align}\revblue{}\label{est_deev_M_deevC}\revblack{}
    &\revblue{}\; \frac{1}{2\tau} \| \delta\e_{\v}^{n} \|_{\M_f (\x_{f}^{n})}^{2} - \frac{1}{2\tau}\| \delta\e_{\v}^{n-1} \|_{\M_f (\x_{f}^{n-1})}^{2} + \| \delta\e_{\v}^{n} \|_{\A_{f}^{\rm D} (\x_{f}^{n})}^{2}\revblack{} \\
    &\revblue{}\; + \frac{1}{2\tau}\| \delta \dot\e_{\u}^{n} \|_{\M_s (\x_s)}^{2} - \frac{1}{2\tau}\| \delta \dot\e_{\u}^{n-1} \|_{\M_s (\x_s)}^{2} + \frac{\tau}{2} \| \dot\e_{\u}^{n} \|_{\A_s (\x_s)}^{2} - \frac{\tau}{2}\| \dot\e_{\u}^{n-1} \|_{\A_s (\x_s)}^{2} \notag\revblack{}\\
    &\revblue{}\;- \tau \big(\dot\e_{\u}^{n}\cdot\A_s (\x_s) \FF_2^n - \dot\e_{\u}^{n-1}\cdot\A_s (\x_s) \FF_2^{n-1}\big) \notag\revblack{} \\
    \revblue{}\le\revblack{} &\revblue{}\; C \| \delta\e_{\v}^{n} \|_{\M_f (\x_{f}^{n})}^{2} + \tau \| \dot\e_{\u}^{n-1} \|_{\A_s (\x_s)} \| \delta \FF_2^n \|_{\K_s (\x_s)}   + C \tau \| \delta\e_{\v}^{n} \|_{\A_f (\x_{f}^{n})}\| \e_{\v}^{n-1} \|_{\A_f (\x_{f}^{n-1})}\notag\revblack{} \\
        &\revblue{}\; + C \tau \| \delta\e_{\v}^{n} \|_{\M_f (\x_{f}^{n})} \big( \| \e_{\x_f}^{n} \|_{\A_f (\x_{f}^{n})} + \| \e_{\w_f}^{n-1} \|_{\A_f (\x_{f}^{n-1})} + \| \FF_1^{n-1} \|_{\K_f (\x_{f}^{n-1})} \big) \notag\revblack{} \\
        &\revblue{}\; + C \tau\| \delta\e_{\v}^{n} \|_{\M_f (\x_{f}^{n})} \big(\| \e_{\v}^{n-2} \|_{\M_f (\x_{f}^{n-2})} + \| \e_{\v}^{n-1} \|_{\A_f (\x_{f}^{n-1})} + \| \e_{\v}^{n} \|_{\A_f (\x_{f}^{n})} + \| \e_{\x_f}^{n-1} \|_{\A_f (\x_{f}^{n-1})}\big)  \notag\revblack{} \\
            &\revblue{}\; + C \| \delta\e_{\v}^{n} \|_{\M_f (\x_{f}^{n})} \big(\| \delta\e_{\v}^{n-1} \|_{\M_f (\x_{f}^{n-1})} + \| \delta\e_{\v}^{n} \|_{\K_f (\x_{f}^{n})} + \| \delta\e_{\w_f}^{n-1} \|_{\M_f (\x_{f}^{n-1})}\big) \notag\revblack{} \\
            &\revblue{}\; + C \tau \| \delta\e_{\v}^{n} \|_{\A_f (\x_{f}^{n})} \big(\| \e_{\x_f}^{n-1} \|_{\A_f (\x_{f}^{n-1})} + \| \e_{\x_f}^{n} \|_{\A_f (\x_{f}^{n})} + \| \e_{\w_f}^{n-1} \|_{\A_f (\x_{f}^{n-1})}{\origblue{}+\|\FF_1^{n-1}\|_{\K_f(\x_f^{n-1})}}\big) \notag\revblack{} \\
            &\revblue{}\; + C \tau \| \e_{\p}^{n-1} \|_{\M_f (\x_f^{n-1})} \big( \| \delta \e_{\w_f}^{n-1} \|_{\A_f (\x_f^{n-1})} + \| \delta \e_{\v}^{n-1} \|_{\A_f (\x_f^{n-1})} +  \| \delta \FF_1^{n-1} \|_{\K_f (\x_{f}^{n-1})} \big) \notag\revblack{} \\
        & \revblue{}+ C \tau^2\| \e_{\p}^{n-1} \|_{\M_f (\x_f^{n-1})}\big( \| \e_{\w_f}^{n-2} \|_{\A_f (\x_f^{n-2})} + \| \e_{\x_f}^{n-2} \|_{\A_f (\x_f^{n-2})}+\| \e_{\x_f}^{n-1} \|_{\A_f (\x_f^{n-1})} \big) \notag\revblack{} \\
        & \revblue{}+ C \tau^2\| \e_{\p}^{n-1} \|_{\M_f (\x_f^{n-1})}\big(\| \e_{\w_f}^{n-1} \|_{\A_f (\x_f^{n-1})}  + \| \e_{\v}^{n-1} \|_{\A_f (\x_f^{n-1})} + \| \FF_1^{n-2} \|_{\K_f (\x_{f}^{n-2})} \big) \notag\revblack{} \\
        & \revblue{}+ C \tau^2\| \e_{\p}^{n-1} \|_{\M_f (\x_f^{n-1})} \| \FF_1^{n-1} \|_{\K_f (\x_{f}^{n-1})} +  C  \| \e_{\p}^{n-1} \|_{\M_f (\x_f^{n-1})} \| \delta^2 \EE_3^n \|_{*,0} \notag\revblack{}\\
            &\revblue{}\; {-\delta\e_\v^n\cdot\delta\EE_1^n-\delta\dot\e_\u^n\cdot\delta\EE_2^n}\notag\revblack{}\\
            &\revblue{}\;-\delta\e_\v^n\cdot\delta\mathbf R_f^n-\delta\dot\e_\u^n\cdot\delta\mathbf R_s^n \notag\revblack{}\\
            &\revblue{}\; {+\delta\e_\v^n\cdot\D_f(\x_f^n)^\top\e_\p^n-\delta\e_\v^{n-1}\cdot\D_f(\x_f^{n-1})^\top\e_\p^{n-1}} \notag\revblack{}\\
            &\revblue{}\; {+\delta\e_\v^n\cdot\bigl(\D_f(\x_f^n)-\D_f(\x_f^{n-1})\bigr)^\top\e_\p^{n-1}}. \notag\revblack{}
\end{align}
By using the equivalence \eqref{Korn_equivalence}, we have
\begin{align}\label{est_delev_nA}
    \| \delta\e_{\v}^{n} \|_{\A_f (\x_{f}^{n})} \le \| \delta\e_{\v}^{n} \|_{\M_f (\x_{f}^{n})} + \| \delta\e_{\v}^{n} \|_{\A_f (\x_{f}^{n})} \le C \big(\| \delta\e_{\v}^{n} \|_{\M_f (\x_{f}^{n})} + \| \delta\e_{\v}^{n} \|_{\A_{f}^{\rm D} (\x_{f}^{n})}\big).
\end{align}
{\revblue{}\origblue{}We retain a free parameter in the two products involving $\delta\e_{\w_f}^{n-1}$. After division by $\tau$, Young's inequality gives\revblack{}
\begin{align*}
\revblue{}\frac{C}{\tau}\|\delta\e_\v^n\|_{\M_f(\x_f^n)}
 \|\delta\e_{\w_f}^{n-1}\|_{\M_f(\x_f^{n-1})}\revblack{}
&\revblue{}\le\frac{\varepsilon}{2\tau}
 \|\delta\e_{\w_f}^{n-1}\|_{\M_f(\x_f^{n-1})}^2
 +\frac{C_\varepsilon}{\tau}\|\delta\e_\v^n\|_{\M_f(\x_f^n)}^2,\revblack{}\\
\revblue{}C\|\e_\p^{n-1}\|_{\M_f(\x_f^{n-1})}
 \|\delta\e_{\w_f}^{n-1}\|_{\A_f(\x_f^{n-1})}\revblack{}
&\revblue{}\le\frac{\varepsilon}{2\tau}
 \|\delta\e_{\w_f}^{n-1}\|_{\A_f(\x_f^{n-1})}^2
 +C_\varepsilon\tau\|\e_\p^{n-1}\|_{\M_f(\x_f^{n-1})}^2.\revblack{}
\end{align*}
\revblue{}Thus these contributions are bounded by $\varepsilon\tau^{-1}\|\delta\e_{\w_f}^{n-1}\|_{\K_f(\x_f^{n-1})}^2$ and the displayed terms with coefficient $C_\varepsilon$. The constants $C_\varepsilon$ may increase as $\varepsilon$ decreases, but remain independent of $h$, $\tau$, $n$, $m$ and the weight $\alpha$ used below.}
{\revblue{}The last term in \eqref{deevp_est_ep} satisfies, for any ${\origblue{}\varrho}>0$,\revblack{}
\begin{align*}
&\revblue{}\frac1\tau\bigl|\delta\e_\v^n\cdot\bigl(\D_f(\x_f^n)-\D_f(\x_f^{n-1})\bigr)^\top\e_\p^{n-1}\bigr|\revblack{}\\
&\revblue{}\qquad\le\frac{{\origblue{}\varrho}}{\tau}\|\delta\e_\v^n\|_{\A_f^{\rm D}(\x_f^n)}^2
+\frac{C_{\origblue{}\varrho}}{\tau}\|\delta\e_\v^n\|_{\M_f(\x_f^n)}^2
+C_{\origblue{}\varrho}\tau\|\e_\p^{n-1}\|_{\M_f(\x_f^{n-1})}^2.\revblack{}
\end{align*}
\revblue{}Its first term is included in the absorption below by fixing ${\origblue{}\varrho}$ sufficiently small.}
{\revblue{}For the fluid defect, the dual norm, \eqref{Korn_equivalence}, and Young's inequality give, for any ${\origblue{}\varrho}>0$,\revblack{}
\begin{align*}
\revblue{}\bigl|\delta\e_\v^n\cdot\delta_\tau\EE_1^n\bigr|\revblack{}
&\revblue{}\le\frac{{\origblue{}\varrho}}{\tau}\|\delta\e_\v^n\|_{\A_f^{\rm D}(\x_f^n)}^2
+\frac{C_{\origblue{}\varrho}}{\tau}\|\delta\e_\v^n\|_{\M_f(\x_f^n)}^2
+C_{\origblue{}\varrho}\tau\|\delta_\tau\EE_1^n\|_{*,-1}^2.\revblack{}
\end{align*}
\revblue{}We fix ${\origblue{}\varrho}$ sufficiently small so that this contribution is included in the absorption below, and retain the structural defect until after summation.\revblack{}}
Substituting \eqref{est_delev_nA} into \eqref{est_deev_M_deevC}, the term $ \| \delta\mathbf{e}_{\mathbf{v}}^{n} \|_{\mathbf{A}_f^D(\mathbf{x}_{f}^{n})} $ can be absorbed by the left-hand side of \eqref{est_deev_M_deevC} using Young's inequality, leading to
\begin{align}
    &\revblue{}\; \frac{1}{2\tau^2} \| \delta\e_{\v}^{n} \|_{\M_f (\x_{f}^{n})}^{2} - \frac{1}{2\tau^2}\| \delta\e_{\v}^{n-1} \|_{\M_f (\x_{f}^{n-1})}^{2} + \frac{1}{2\tau}\| \delta\e_{\v}^{n} \|_{\A_{f}^{\rm D} (\x_{f}^{n})}^{2}\revblack{}\\
    &\revblue{}\; + \frac{1}{2\tau^2}\| \delta \dot\e_{\u}^{n} \|_{\M_s (\x_s)}^{2} - \frac{1}{2\tau^2}\| \delta \dot\e_{\u}^{n-1} \|_{\M_s (\x_s)}^{2}  + \frac{1}{2} \| \dot\e_{\u}^{n} \|_{\A_s (\x_s)}^{2} - \frac{1}{2}\| \dot\e_{\u}^{n-1} \|_{\A_s (\x_s)}^{2} \notag\revblack{}\\
    &\revblue{}\;- \big(\dot\e_{\u}^{n}\cdot\A_s (\x_s) \FF_2^n - \dot\e_{\u}^{n-1}\cdot\A_s (\x_s) \FF_2^{n-1}\big) \notag\revblack{} \\
    \revblue{}\le\revblack{} &\revblue{}\;\frac{1}{4\tau}\| \delta \e_{\v}^{n-1} \|_{\A_{f}^{\rm D} (\x_f^{n-1})}^2 + \frac{{\origblue{}C_\varepsilon}}{\tau}\big( \| \delta\e_{\v}^{n-1} \|_{\M_f (\x_{f}^{n-1})}^{2} + \| \delta\e_{\v}^{n} \|_{\M_f (\x_{f}^{n})}^{2} \big) + {\origblue{}\frac{\varepsilon}{\tau}}\| \delta\e_{\w_f}^{n-1} \|_{\K_f (\x_{f}^{n-1})}^2 \notag\revblack{} \\
        &\revblue{}\; + {\origblue{}C_\varepsilon} \tau \big( \| \e_{\p}^{n-1} \|_{\M_f (\x_f^{n-1})}^2 + \| \e_{\v}^{n-2} \|_{\M_f (\x_{f}^{n-2})}^2 + \| \e_{\v}^{n-1} \|_{\A_f (\x_{f}^{n-1})}{\origblue{}^2} + \| \e_{\v}^{n} \|_{\A_f (\x_{f}^{n})}^2 \big) \notag\revblack{} \\
            &\revblue{}\; + {\origblue{}C_\varepsilon} \tau \big(\| \e_{\x_f}^{n-2} \|_{\A_f (\x_f^{n-2})}^2 + \| \e_{\x_f}^{n-1} \|_{\A_f (\x_{f}^{n-1})}^2 + \| \e_{\x_f}^{n} \|_{\A_f (\x_{f}^{n})}^2 + \| \e_{\w_f}^{n-2} \|_{\A_f (\x_f^{n-2})}^2 \big) \notag\revblack{}\\
            &\revblue{}\; + {\origblue{}C_\varepsilon} \tau\big( \| \dot\e_{\u}^{n-1} \|_{\A_s (\x_s)}^2  + \| \e_{\w_f}^{n-1} \|_{\A_f (\x_{f}^{n-1})}^2\big) \notag\revblack{} \\
            &\revblue{}\; + {\origblue{}C_\varepsilon}\tau \big( \| \delta_\tau \FF_2^n \|_{\K_s (\x_{s})}^2 +  \| \delta_\tau \FF_1^{n-1} \|_{\K_f (\x_{f}^{n-1})}^2 + \| \delta_\tau^2 \EE_3^n \|_{*,0}^2\big) \notag\revblack{} \\
            &\revblue{}\; + {\origblue{}C_\varepsilon} \tau\big( \| \FF_1^{n-2} \|_{\K_f (\x_{f}^{n-2})}^2 + \| \FF_{1}^{n-1} \|_{\K_f (\x_{f}^{n-1})}^2\big) \notag\revblack{}\\
            &\revblue{}\; {+C_\varepsilon\tau\|\delta_\tau\EE_1^n\|_{*,-1}^2-\delta\dot\e_\u^n\cdot\delta_\tau\EE_2^n}\notag\revblack{}\\
            &\revblue{}\;-\delta\e_\v^n\cdot\delta_\tau\mathbf R_f^n-\delta\dot\e_\u^n\cdot\delta_\tau\mathbf R_s^n \notag\revblack{}\\
            &\revblue{}\; {+\frac1\tau\bigl(\delta\e_\v^n\cdot\D_f(\x_f^n)^\top\e_\p^n-\delta\e_\v^{n-1}\cdot\D_f(\x_f^{n-1})^\top\e_\p^{n-1}\bigr)}. \notag\revblack{}
\end{align}
Summing the inequality over $ n \ge 2 $, and absorbing the term $ \frac{1}{4\tau} \| \delta \mathbf{e}_{\mathbf{v}}^{n-1} \|_{\mathbf{A}_f^D(\mathbf{x}_{f}^{n-1})}^{2} $ from the right-hand side into the corresponding left-hand side term, we obtain
\begin{align}\revblue{}\label{eng_1tu_delevn}\revblack{}
    &\revblue{}\; \frac{1}{2\tau^2} \| \delta\e_{\v}^{n} \|_{\M_f (\x_{f}^{n})}^{2} + \frac{1}{4\tau}\sum_{\ell = 2}^n \| \delta\e_{\v}^{\ell} \|_{\A_{f}^{\rm D} (\x_{f}^{\ell})}^{2} + \frac{1}{2\tau^2}\| \delta \dot\e_{\u}^{n} \|_{\M_s (\x_s)}^{2} + \frac{1}{2}\| \dot\e_{\u}^{n} \|_{\A_s (\x_s)}^{2}\revblack{}\\
    \revblue{}\le\revblack{} &\revblue{}\; \frac{1}{2\tau^2}\big(\| \delta\e_{\v}^{1} \|_{\M_f (\x_{f}^{1})}^{2} + \| \delta \dot\e_{\u}^{1} \|_{\M_s (\x_s)}^{2} \big)+ \frac{1}{2}\| \dot\e_{\u}^{1} \|_{\A_s (\x_s)}^{2} +  \big(\dot\e_{\u}^{n}\cdot\A_s (\x_s) \FF_2^n - \dot\e_{\u}^{1}\cdot\A_s (\x_s) \FF_2^{1}\big) \notag\revblack{} \\
     &\revblue{}\; + \frac{1}{4\tau}\| \delta \e_{\v}^{1} \|_{\A_{f}^{\rm D} (\x_f^{1})}^2 + \frac{{\origblue{}C_\varepsilon}}{\tau} \sum_{\ell = 1}^n \| \delta\e_{\v}^{\ell} \|_{\M_f (\x_{f}^{\ell})}^{2} + {\origblue{}\frac{\varepsilon}{\tau}}\sum_{\ell = 2}^n  \| \delta\e_{\w_f}^{\ell-1} \|_{\K_f (\x_{f}^{\ell-1})}^2  \notag\revblack{} \\
        &\revblue{}\; +{\origblue{}C_\varepsilon} \tau \sum_{\ell = 1}^n \| \e_{\v}^{\ell} \|_{\A_f (\x_{f}^{\ell})}^2  + {\origblue{}C_\varepsilon} \tau \sum_{\ell = 2}^n \big( \| \e_{\p}^{\ell-1} \|_{\M_f (\x_f^{\ell-1})}^2 + \| \e_{\v}^{\ell-2} \|_{\M_f (\x_{f}^{\ell-2})}^2 + \| \dot\e_{\u}^{\ell-1} \|_{\A_s (\x_s)}^2 \big) \notag\revblack{} \\
            &\revblue{}\; +{\origblue{}C_\varepsilon} \tau \sum_{\ell = 0}^n  \| \e_{\x_f}^{\ell} \|_{\A_f (\x_{f}^{\ell})}^2 + {\origblue{}C_\varepsilon} \tau \sum_{\ell = 0}^{n-1} \| \e_{\w_f}^{\ell} \|_{\A_f (\x_f^{\ell})}^2 + {\origblue{}C_\varepsilon} \tau \sum_{\ell = 0}^{n-1}  \| \FF_1^{\ell} \|_{\K_f (\x_{f}^{\ell})}^2  \notag\revblack{} \\
            &\revblue{}\; + {\origblue{}C_\varepsilon} \tau \sum_{\ell = 2}^n \big(  \| \delta_\tau \FF_2^\ell \|_{\K_s (\x_{s})}^2 +  \| \delta_\tau \FF_1^{\ell-1} \|_{\K_f (\x_{f}^{\ell-1})}^2 + \| \delta_\tau^2 \EE_3^\ell \|_{*,0}^2 \big) \notag\revblack{}\\
            &\revblue{}\; {+C_\varepsilon\tau\sum_{\ell=2}^n\|\delta_\tau\EE_1^\ell\|_{*,-1}^2-\sum_{\ell=2}^n\delta\dot\e_\u^\ell\cdot\delta_\tau\EE_2^\ell} \notag\revblack{}\\
            &\revblue{}\; -\tau\sum_{\ell=2}^n\bigl(\delta_\tau\e_\v^\ell\cdot\delta_\tau\mathbf R_f^\ell
            +\delta_\tau\dot\e_\u^\ell\cdot\delta_\tau\mathbf R_s^\ell\bigr)\notag\revblack{}\\
            &\revblue{}\; {+\frac1\tau\bigl(\delta\e_\v^n\cdot\D_f(\x_f^n)^\top\e_\p^n-\delta\e_\v^1\cdot\D_f(\x_f^1)^\top\e_\p^1\bigr)}. \notag\revblack{}
\end{align}
{\revblue{}We estimate the pressure endpoints using \eqref{div_delevn}, \eqref{est_ep_infsup}, \eqref{est_ew_A_lem}, and the consistency bounds \eqref{consistency_time_error}--\eqref{ccnos_de}. For any ${\origblue{}\varrho}>0$, these give\revblack{}
\begin{align*}
&\revblue{}\frac1\tau\bigl|\delta\e_\v^j\cdot\D_f(\x_f^j)^\top\e_\p^j\bigr|\revblack{}\\
&\revblue{}\quad\le{\origblue{}\varrho}\bigl(\|\delta_\tau\e_\v^j\|_{\M_f(\x_f^j)}^2
+\|\delta_\tau\dot\e_\u^j\|_{\M_s(\x_s)}^2\bigr)\revblack{}\\
&\revblue{}\qquad+C_{\origblue{}\varrho}\bigl(\|\e_\v^j\|_{\K_f(\x_f^j)}^2
+\|\e_\v^{j-1}\|_{\K_f(\x_f^{j-1})}^2
+\|\e_{\x_f}^j\|_{\K_f(\x_f^j)}^2
+\|\e_{\x_f}^{j-1}\|_{\K_f(\x_f^{j-1})}^2\bigr)\revblack{}\\
&\revblue{}\qquad+C_{\origblue{}\varrho}\bigl(\|\e_\u^j\|_{\A_s(\x_s)}^2+\tau^2+h^{2k}\bigr).\revblack{}
\end{align*}
\revblue{}To control the fluid velocity endpoints, we use the fixed reference matrix $\K_f(\x_f^0)$:\revblack{}
\begin{align*}
\revblue{}\|\e_\v^j\|_{\K_f(\x_f^0)}^2-\|\e_\v^1\|_{\K_f(\x_f^0)}^2
=\sum_{\ell=2}^j\delta\e_\v^\ell\cdot\K_f(\x_f^0)
(\e_\v^\ell+\e_\v^{\ell-1}).\revblack{}
\end{align*}
\revblue{}Young's inequality, the uniform norm equivalences, and \eqref{Korn_equivalence} imply, for every $\zeta>0$ and $1\le j\le n$,\revblack{}
\begin{align*}
\revblue{}\|\e_\v^j\|_{\K_f(\x_f^j)}^2\le\revblack{}{}&
\revblue{}C\|\e_\v^1\|_{\K_f(\x_f^1)}^2
+\frac{\zeta}{\tau}\sum_{\ell=2}^n
\|\delta\e_\v^\ell\|_{\A_f^{\rm D}(\x_f^\ell)}^2\revblack{}\\
&\revblue{}+C_\zeta\tau\sum_{\ell=1}^n
\bigl(\|\e_\v^\ell\|_{\K_f(\x_f^\ell)}^2
+\|\delta_\tau\e_\v^\ell\|_{\M_f(\x_f^\ell)}^2\bigr).\revblack{}
\end{align*}
\revblue{}The mass increment arising from \eqref{Korn_equivalence} is included in the last sum. The position errors have zero initial values, so \eqref{error_matrix_vector_b}, \eqref{error_matrix_vector_e}, and \eqref{est_ew_A_lem} also give\revblack{}
\begin{align*}
\revblue{}\|\e_{\x_f}^j\|_{\K_f(\x_f^j)}^2+\|\e_\u^j\|_{\A_s(\x_s)}^2
\le\revblack{}{}&\revblue{}C\tau\sum_{\ell=1}^j
\bigl(\|\e_\v^\ell\|_{\K_f(\x_f^\ell)}^2
+\|\e_{\x_f}^\ell\|_{\K_f(\x_f^\ell)}^2
+\|\dot\e_\u^\ell\|_{\A_s(\x_s)}^2\bigr)\revblack{}\\
&\revblue{}+C(\tau^2+h^{2k}).\revblack{}
\end{align*}
\revblue{}For $j=1$, the initial error values and \eqref{est_ew_A_lem} give
$\|\e_{\w_f}^0\|_{\K_f(\x_f^0)}\le Ch^k$; hence the first pressure bound contains only first-step errors and consistency terms. Since $\e_\v^1=\delta\e_\v^1$ and $\tau\le1$, \eqref{Korn_equivalence} yields\revblack{}
\[
\revblue{}\|\e_\v^1\|_{\K_f(\x_f^1)}^2
\le C\|\delta_\tau\e_\v^1\|_{\M_f(\x_f^1)}^2
+\frac C\tau\|\delta\e_\v^1\|_{\A_f^{\rm D}(\x_f^1)}^2.\revblack{}
\]
\revblue{}Combining these estimates, and choosing $\zeta$ after ${\origblue{}\varrho}$, we obtain, for any ${\origblue{}\varrho},\gamma>0$,\revblack{}
\begin{align*}
&\revblue{}\frac1\tau\bigl(\bigl|\delta\e_\v^n\cdot\D_f(\x_f^n)^\top\e_\p^n\bigr|
+\bigl|\delta\e_\v^1\cdot\D_f(\x_f^1)^\top\e_\p^1\bigr|\bigr)\revblack{}\\
&\revblue{}\quad\le{\origblue{}\varrho}\bigl(\|\delta_\tau\e_\v^n\|_{\M_f(\x_f^n)}^2
+\|\delta_\tau\dot\e_\u^n\|_{\M_s(\x_s)}^2\bigr)
+\frac{\gamma}{\tau}\sum_{\ell=2}^n
\|\delta\e_\v^\ell\|_{\A_f^{\rm D}(\x_f^\ell)}^2\revblack{}\\
&\revblue{}\qquad+C_{{\origblue{}\varrho},\gamma}\bigl(\|\delta_\tau\e_\v^1\|_{\M_f(\x_f^1)}^2
+\|\delta_\tau\dot\e_\u^1\|_{\M_s(\x_s)}^2
+\tau^{-1}\|\delta\e_\v^1\|_{\A_f^{\rm D}(\x_f^1)}^2
+\tau^2+h^{2k}\bigr)\revblack{}\\
&\revblue{}\qquad+C_{{\origblue{}\varrho},\gamma}\tau\sum_{\ell=1}^n
\bigl(\|\delta_\tau\e_\v^\ell\|_{\M_f(\x_f^\ell)}^2
+\|\e_\v^\ell\|_{\K_f(\x_f^\ell)}^2
+\|\e_{\x_f}^\ell\|_{\K_f(\x_f^\ell)}^2
+\|\dot\e_\u^\ell\|_{\A_s(\x_s)}^2\bigr).\revblack{}
\end{align*}
\revblue{}All constants are independent of $h$, $\tau$, $n$ and $m$. We fix ${\origblue{}\varrho}=1/8$ and $\gamma=1/16$ and absorb the corresponding terms in \eqref{eng_1tu_delevn}.}
{\revblue{}For the structural defect, summation by parts gives\revblack{}
\begin{align*}
\revblue{}-\sum_{\ell=2}^n\delta\dot\e_\u^\ell\cdot\delta_\tau\EE_2^\ell
=\revblack{}{}&\revblue{}-\dot\e_\u^n\cdot\delta_\tau\EE_2^n
+\dot\e_\u^1\cdot\delta_\tau\EE_2^1
+\tau\sum_{\ell=2}^n\dot\e_\u^{\ell-1}\cdot\delta_\tau^2\EE_2^\ell.\revblack{}
\end{align*}
\revblue{}Since $\dot\e_\u^0=0$, we have\revblack{}
\[
\revblue{}\|\dot\e_\u^j\|_{\M_s(\x_s)}^2
\le T\tau\sum_{\ell=1}^j\|\delta_\tau\dot\e_\u^\ell\|_{\M_s(\x_s)}^2,
\qquad 1\le j\le n.\revblack{}
\]
\revblue{}Using this bound for the mass part of the $\K_s(\x_s)$ norm, Young's inequality, and \eqref{ccnos_de}, we obtain\revblack{}
\begin{align*}
\revblue{}-\sum_{\ell=2}^n\delta\dot\e_\u^\ell\cdot\delta_\tau\EE_2^\ell
\le\revblack{}{}&\revblue{}\frac18\|\dot\e_\u^n\|_{\A_s(\x_s)}^2
+\frac18\|\dot\e_\u^1\|_{\A_s(\x_s)}^2
+C\tau\sum_{\ell=2}^n\|\dot\e_\u^{\ell-1}\|_{\A_s(\x_s)}^2\revblack{}\\
&\revblue{}+C\tau\sum_{\ell=1}^n\|\delta_\tau\dot\e_\u^\ell\|_{\M_s(\x_s)}^2+Ch^{2k}.\revblack{}
\end{align*}
\revblue{}The fluid defect sum is bounded by $C_\varepsilon h^{2k}$ using \eqref{ccnos_de}.\revblack{}}
\revblue{}The temporal residuals in \eqref{eng_1tu_delevn} are controlled by
the second common estimate in Section~\ref{section:momentum-energy}. This
adds $C\tau^2$ and the two discrete-derivative mass sums already
present in \eqref{eng_1tu_delevn_lem}.\revblack{}
By using the Young's inequality, the term $ \dot\e_{\u}^{n} \cdot \A_s (\x_s)\FF_2^{n} $ can be estimated as follows:
\begin{align}\revblue{}\label{est_tueundot}
    \dot\e_{\u}^{n} \cdot \A_s (\x_s)\FF_2^{n} \le {\frac{1}{8}} \| \dot\e_{\u}^{n} \|_{\A_s (\x_s)}^{2} + C \| \FF_2^n \|_{\M_s (\x_s)}^{2}+ C \| \FF_2^n \|_{\A_s (\x_s)}^{2}.\revblack{}
\end{align}
{\revblue{}The same Young estimate applies at time level $1$. The two terminal contributions together use $\frac14\|\dot\e_\u^n\|_{\A_s(\x_s)}^2$, while the initial contributions are bounded by the terms displayed in \eqref{eng_1tu_delevn_lem}. Together with the pressure endpoint estimate, these bounds give \eqref{eng_1tu_delevn_lem}, with the acceleration and fluid stiffness coefficients reduced as displayed.\revblack{}}
\end{proof}

With the preparatory estimates established in Lemmas~\ref{lem_est_ex_MA}--\ref{lem_est_delev_M}, we are now ready to prove Proposition~\ref{stab_thm}, which is presented in the next subsection.

\subsection{Proof of Proposition \ref{stab_thm}}\label{proof_thm_46}
% The pressure endpoint terms are retained and estimated in Lemma 6.6.
% The remaining first-step details are subject to the full-proof audit.
% Initial velocity discretization is outside the scope of this revision.

{\revblue{}\origblue{}Throughout this subsection, $\alpha$ denotes a fixed positive weight (not the deformation parameter of Section~\ref{section:pressure-error}) and $\varepsilon$ the fixed parameter of Lemma~\ref{lem_est_delev_M}.\revblack{}} After establishing the inf-sup condition \eqref{inf_sup_condition}, we then prove the stability estimate. By summing \eqref{est_exn_M_gron}, \eqref{est_exn_A}, \eqref{eng_evM_evC}, \eqref{eng_1tu_delevn_lem}, and the estimate \eqref{eng_est_delevM} multiplied by a small positive constant $ \alpha $ (to be chosen later), {\revblue{}\origblue{}and reducing for convenience some of the coefficients on the left-hand sides of \eqref{eng_evM_evC}, \eqref{eng_est_delevM} and \eqref{eng_1tu_delevn_lem} (which weakens these inequalities only),\revblack{}} \revblue{}we obtain\revblack{}
\begin{align}\revblue{}\label{eng_est_thmpf}\revblack{}
        &\revblue{}\; \frac{1}{2}\| \e_{\v}^{n} \|_{\M_f (\x_{f}^{n})}^2 + {\origblue{}\frac{\tau}{2} \sum_{\ell = 1}^n \| \e_{\v}^{\ell} \|_{\A_{f}^{\rm D} (\x_{f}^{\ell})}^{2}} + \frac{1}{2}\| \dot\e_{\u}^{n} \|_{\M_s (\x_{s})}^{2} + \frac{1}{4} \| \e_{\u}^{n} \|_{\A_s (\x_{s})}^2  + \frac{\alpha}{2\tau}\sum_{\ell = 1}^n\| \delta\e_\v^\ell \|_{\M_f (\x_{f}^\ell)}^{2}\revblack{} \\
        &\revblue{}\;+\frac{\alpha}{2} \| \e_{\v}^{n} \|_{\A_{f}^{\rm D} (\x_{f}^n)}^{2}  + \frac{\alpha}{\tau}\sum_{\ell = 1}^n\|\delta \dot\e_\u^\ell \|_{\M_s (\x_{s})}^{2} + {\frac{1}{4\tau^2}} \| \delta\e_{\v}^{n} \|_{\M_f (\x_{f}^{n})}^{2} + {\frac{1}{8\tau}}\sum_{\ell = 2}^n \| \delta\e_{\v}^{\ell} \|_{\A_{f}^{\rm D} (\x_{f}^{\ell})}^{2} \notag\revblack{} \\
        &\revblue{}\;+ {\frac{1}{4\tau^2}}\| \delta \dot\e_{\u}^{n} \|_{\M_s (\x_s)}^{2} + \frac{1}{4}\| \dot\e_{\u}^{n} \|_{\A_s (\x_s)}^{2}  + \| \e_{\x_f}^{n} \|_{\K_f (\x_{f}^{n})}^{2} + \frac{1}{2} \sum_{\ell = 1}^n \| \delta\e_{\x_f}^{\ell} \|_{\K_f (\x_{f}^{{\origblue{}\ell}})}^{2}  \notag\revblack{} \\
    \revblue{}\le\revblack{} &\revblue{}\; {\origblue{}\frac{C_\varepsilon}{\tau^2}}\| \delta\e_{\v}^{1} \|_{\M_f (\x_{f}^{1})}^{2} + {\origblue{}\frac{C_\varepsilon}{\tau^2}}\| \delta \dot\e_{\u}^{1} \|_{\M_s (\x_s)}^{2} + \| \dot\e_{\u}^{1} \|_{\A_s (\x_s)}^{2} + {\origblue{}C_\varepsilon} \| \FF_2^1 \|_{\K_s (\x_{s})}^{2}\notag\revblack{} \\
     &\revblue{}\; + {\origblue{}\frac{C_\varepsilon}{\tau}}\| \delta \e_{\v}^{1} \|_{\A_{f}^{\rm D} (\x_f^{1})}^2 + \frac{{\origblue{}C_\varepsilon}}{\tau}\sum_{\ell = 1}^n \| \delta\e_{\v}^{\ell} \|_{\M_f (\x_{f}^{\ell})}^{2} + {\origblue{}\frac{\varepsilon}{\tau}}\sum_{\ell = 2}^n \| \delta\e_{\w_f}^{\ell-1} \|_{\K_f (\x_{f}^{\ell-1})}^2  \notag\revblack{} \\
            &\revblue{}\; + {\origblue{}C_\varepsilon}\tau \sum_{\ell = 2}^n \big( \| \delta_\tau \FF_2^\ell \|_{\K_s (\x_s)}^2 +  \| \delta_\tau \FF_1^{\ell-1} \|_{\K_f (\x_{f}^{\ell - 1})}^2 + \| \delta_\tau^2 \EE_3^\ell \|_{*,0}^2\big)   \notag\revblack{} \\
         &\revblue{}\; + {\origblue{}C_\varepsilon}\tau \sum_{\ell = 1}^{n} \| \e_{\p}^{\ell} \|_{\M_f (\x_{f}^{\ell})}^{2}  + {\origblue{}C_\varepsilon} \tau \sum_{\ell = 1}^n \big(\| \dot\e_{\u}^{\ell} \|_{\K_s (\x_s)}^2 + \| \e_{\w_f}^{\ell-1} \|_{{\origblue{}\A_f} (\x_{f}^{\ell-1})}^2 + \| \e_{\w_f}^{\ell} \|_{\M_f (\x_{f}^{\ell})}^2 \big) \notag\revblack{}  \\
            &\revblue{}\; + \frac{\alpha {\origblue{}C_\varepsilon}}{\tau} \sum_{\ell = 1}^n\| \delta\e_{\v}^{\ell} \|_{\A_{f}^{\rm D} (\x_{f}^{\ell})}^2 + {\origblue{}C_\varepsilon}\tau\sum_{\ell = 1}^n \| \EE_{1}^{\ell} \|_{*,-1}^2 + \alpha {\origblue{}C_\varepsilon}\big(\| \dot\e_{\u}^{n} \|_{\K_s (\x_s)}^{2} + \| \e_{\u}^{n} \|_{\A_s (\x_s)}^{2} \big) \notag\revblack{} \\
         &\revblue{}\; + {\origblue{}C_\varepsilon}\tau \sum_{\ell = 1}^n\big(\| \e_{\v}^{\ell} \|_{\A_{f}^{\rm D} (\x_{f}^{\ell})}^2 + \| \e_{\v}^{\ell} \|_{\M_f (\x_{f}^{\ell})}^2+ \| \e_{\x_f}^{\ell} \|_{\K_f (\x_{f}^{\ell})}^2 + \| \e_{\u}^{\ell} \|_{\A_{s} (\x_{s})}^2\big)  \notag\revblack{} \\
            &\revblue{}\; + {\origblue{}C_\varepsilon}\tau \sum_{\ell = 1}^n \big( \| \FF_2^{\ell} \|_{\A_{s} (\x_{s})}^2 + \| \va_{f} \|_{*,-1}^2 + \| \EE_{1}^{\ell} \|_{*,-1}^2 + \| \delta_\tau \EE_3^\ell \|_{*,0}^2  \big) + {\origblue{}C_\varepsilon} \| \EE_2^n \|_{*,-1}^{2}  \notag\revblack{} \\
            &\revblue{}\; + {\origblue{}C_\varepsilon} \tau \sum_{\ell = 1}^n \big(\| \EE_2^\ell \|_{*,-1}^2 + \| \delta_\tau \EE_2^\ell \|_{*,-1}^{2}\big) + {\origblue{}C_\varepsilon}  \| \FF_2^n \|_{\K_s (\x_s)}^{2} + {\origblue{}C_\varepsilon} \tau \sum_{\ell = 0}^{n-1} \| \FF_1^{\ell} \|_{\K_f (\x_{f}^{\ell})}^2  \notag\revblack{}\\
            &\revblue{}\; {+C_\varepsilon(\tau^2+h^{2k})+C_\varepsilon\tau\sum_{\ell=1}^n\|\delta_\tau\dot\e_\u^\ell\|_{\M_s(\x_s)}^2}. \notag\revblack{}
\end{align}
To estimate $ \|\delta \e_{\w_f}^{n-1} \|_{\A_f (\x_f^{n-1})} $ and \revblue{}$ \|\delta \e_{\w_f}^{n-1} \|_{\M_f ({\origblue{}\x_f}^{n-1})} $\revblack{}, we take the difference of \eqref{error_matrix_vector_a} between the time steps $ n $ and $ n-1 $, and obtain
\begin{align}\label{eng_del_ew}
    \A_f (\x_f^{n-1}) (\delta \e_{\w_f}^{n-1}) = & - (\A_f (\x_f^{n-1}) - \A_f (\x_f^{n-2}))\e_{\w_f}^{n-2} - (\A_f (\x_f^{n-2}) - \A_f (\x_f^{*,n-2})) (\delta \w_f^{*,n-1}) \\
     - \Big((\A_f (\x_f^{n-1}) &- \A_f (\x_f^{*,n-1})) - (\A_f (\x_f^{n-2}) - \A_f (\x_f^{*,n-2}))\Big) \w_f^{*,n-1 } - \delta \EE_4^{n-1}. \notag
\end{align}
Similar to the proof of Lemma~\ref{lem_ew_MA}, we have
\begin{align}\revblue{}\label{eng_del_ew1A}
    \| \delta \e_{\w_f}^{n-1} \|_{\K_f (\x_f^{n-1})}^{2} \le\revblack{} &\revblue{}\; {\origblue{}L} \big(\| \delta \e_{\v}^{n-1} \|_{\M_f (\x_f^{n-1})}^{2} + \| \delta \e_{\v}^{n-1} \|_{\A_{f}^{\rm D} (\x_f^{n-1})}^{2} + \| \delta \EE_4^{n-1} \|_{*,-1}^{2}\big)\revblack{}\\
    &\revblue{}+ {\origblue{}L}\tau^2 \big(\|\e_{\x_f}^{n-1}\|_{\A_f(\x_f^{n-1})}^2 + \|\e_{\x_f}^{n-2}\|_{\A_f(\x_f^{n-2})}^2\big)\notag\revblack{}\\
    &\revblue{}+ {\origblue{}L}\tau^2\big(\|\e_\v^{n-2}\|_{\M_f(\x_f^{n-2})}^2 +\|\e_\v^{n-2}\|_{\A_f^{\rm D}(\x_f^{n-2})}^2\big)\notag\revblack{}\\
    &{\revblue{}\origblue{}+L\tau^2\big(\|\FF_1^{n-2}\|_{\K_f(\x_f^{n-2})}^2+\|\EE_4^{n-2}\|_{*,-1}^2\big).\revblack{}}\revblue{}\notag\revblack{}
\end{align}
{\revblue{}\origblue{}The constant $L$ is independent of $\varepsilon$, $h$, $\tau$, $n$ and $m$. The last two terms follow from $\delta\e_{\x_f}^{n-1}=\tau(\e_{\w_f}^{n-2}-\FF_1^{n-2})$ and \eqref{est_ew_A_lem}. When summing this estimate, the defect values at time level zero are bounded using $\FF_1^0=\FF_1^1-\tau\delta_\tau\FF_1^1$ and $\EE_4^0=\EE_4^1-\tau\delta_\tau\EE_4^1$, together with the uniform norm equivalences.\revblack{}}
Since $ \delta\e_{\u}^{n} = \tau (\dot\e_{\u}^{n} - \FF_{2}^{n}) $, by substituting \eqref{eng_del_ew1A}, \eqref{est_ew_A_lem} and \eqref{est_ep_infsup} into \eqref{eng_est_thmpf}, we have
\begin{align}\revblue{}\label{eng_all_est}\revblack{}
        &\revblue{}\; \frac{1}{2}\| \e_{\v}^{n} \|_{\M_f (\x_{f}^{n})}^2 + {\origblue{}\frac{\tau}{2} \sum_{\ell = 1}^n \| \e_{\v}^{\ell} \|_{\A_{f}^{\rm D} (\x_{f}^{\ell})}^{2}} + \frac{1}{2}\| \dot\e_{\u}^{n} \|_{\M_s (\x_{s})}^{2} + \frac{1}{4} \| \e_{\u}^{n} \|_{\A_s (\x_{s})}^2  + \frac{\alpha}{2\tau}\sum_{\ell = 1}^n\| \delta\e_\v^\ell \|_{\M_f (\x_{f}^\ell)}^{2}\revblack{} \\
        &\revblue{}\;+\frac{\alpha}{2} \| \e_{\v}^{n} \|_{\A_{f}^{\rm D} (\x_{f}^n)}^{2}  + \frac{\alpha}{\tau}\sum_{\ell = 1}^n\|\delta \dot\e_\u^\ell \|_{\M_s (\x_{s})}^{2} + {\frac{1}{4\tau^2}} \| \delta\e_{\v}^{n} \|_{\M_f (\x_{f}^{n})}^{2} + {\frac{1}{8\tau}}\sum_{\ell = 2}^n \| \delta\e_{\v}^{\ell} \|_{\A_{f}^{\rm D} (\x_{f}^{\ell})}^{2} \notag\revblack{}\\
        &\revblue{}\;+ {\frac{1}{4\tau^2}}\| \delta \dot\e_{\u}^{n} \|_{\M_s (\x_s)}^{2} + \frac{1}{4}\| \dot\e_{\u}^{n} \|_{\A_s (\x_s)}^{2}  + \| \e_{\x_f}^{n} \|_{\K_f (\x_{f}^{n})}^{2} + \frac{1}{2} \sum_{\ell = 1}^n \| \delta\e_{\x_f}^{\ell} \|_{\K_f (\x_{f}^{{\origblue{}\ell}})}^{2}  \notag\revblack{} \\
    \revblue{}\le\revblack{} &\revblue{}\; {\origblue{}\frac{C_\varepsilon}{\tau^2}}\| \delta\e_{\v}^{1} \|_{\M_f (\x_{f}^{1})}^{2} + {\origblue{}\frac{C_\varepsilon}{\tau^2}}\| \delta \dot\e_{\u}^{1} \|_{\M_s (\x_s)}^{2} + \| \dot\e_{\u}^{1} \|_{\A_s (\x_s)}^{2} + {\origblue{}C_\varepsilon} \| \FF_2^n \|_{\K_s (\x_s)}^{2} + {\origblue{}\frac{C_\varepsilon}{\tau}}\| \delta \e_{\v}^{1} \|_{\A_{f}^{\rm D} (\x_f^{1})}^2 \notag\revblack{} \\
         &\revblue{}\; + {\origblue{}C_\varepsilon}\tau \sum_{\ell = 1}^n\big(\| \e_{\v}^{\ell} \|_{\A_{f}^{\rm D} (\x_{f}^{\ell})}^2 + \| \e_{\v}^{\ell} \|_{\M_f (\x_{f}^{\ell})}^2+ \| \e_{\x_f}^{\ell} \|_{\K_f (\x_{f}^{\ell})}^2 + \| \e_{\u}^{\ell} \|_{\A_{s} (\x_{s})}^2\big)  \notag\revblack{} \\
        &\revblue{}\; + {\origblue{}C_\varepsilon} \tau\sum_{\ell = 1}^n \big(\| \delta_\tau\e_{\v}^{\ell} \|_{\M_f (\x_{f}^{\ell})}^{2} + {\origblue{}\|\delta_\tau\dot\e_\u^\ell\|_{\M_s(\x_s)}^2} + \| \dot\e_{\u}^{\ell} \|_{\K_s (\x_s)}^2 \big) \notag\revblack{} \\
        &\revblue{}\; + \frac{\alpha {\origblue{}C_\varepsilon}}{\tau} \sum_{\ell = 1}^n\| \delta\e_{\v}^{\ell} \|_{\A_{f}^{\rm D} (\x_{f}^{\ell})}^2 + {\origblue{}\frac{\varepsilon L}{\tau}\sum_{\ell=1}^{n-1}\|\delta\e_\v^\ell\|_{\A_f^{\rm D}(\x_f^\ell)}^2} \notag\revblack{} \\
            &\revblue{}\; + {\origblue{}C_\varepsilon} \tau \sum_{\ell = 2}^n \big(  \| \delta_\tau \FF_2^\ell \|_{\K_s (\x_s)}^2  + \| \delta_\tau \FF_1^{\ell-1} \|_{\K_f (\x_{f}^{\ell - 1})}^2 \big) \notag\revblack{} \\
            &\revblue{}\; + {\origblue{}C_\varepsilon} \tau \sum_{\ell = 2}^n \| \delta_\tau^2 \EE_3^\ell \|_{*,0}^2
            + {\origblue{}C_\varepsilon} \tau \sum_{\ell = 0}^{n-1} \| \FF_1^{\ell} \|_{\K_f (\x_{f}^{\ell})}^2 \notag\revblack{} \\
            &\revblue{}\; + {\origblue{}C_\varepsilon} \tau \sum_{\ell = 1}^n \| \va_f \|_{*,-1}^2 \notag\revblack{} \\
            &\revblue{}\;  + \alpha {\origblue{}C_\varepsilon}\big(\| \dot\e_{\u}^{n} \|_{\K_s (\x_s)}^{2} + \| \e_{\u}^{n} \|_{\A_s (\x_s)}^{2} \big) + {\origblue{}C_\varepsilon} \| \EE_2^n \|_{*,-1}^{2} \notag\revblack{} \\
            &\revblue{}\; + {\origblue{}C_\varepsilon}\tau \sum_{\ell = 1}^n \big( \| \FF_2^{\ell} \|_{\A_{s} (\x_{s})}^2  + \| \EE_{1}^{\ell} \|_{*,-1}^2 + \| \delta_\tau \EE_3^\ell \|_{*,0}^2+ \| \delta_\tau \EE_4^{\ell} \|_{*,-1}^{2} + \| \EE_4^{\ell} \|_{*,-1}^{2}\big) \notag\revblack{} \\
            &\revblue{}\; + {\origblue{}C_\varepsilon} \tau\sum_{\ell = 1}^n\big(\| \EE_{1}^{\ell} \|_{*,-1}^2 +  \| \delta_\tau \EE_2^\ell \|_{*,-1}^{2} + \| \EE_2^\ell \|_{*,-1}^2 \big) + {\origblue{}C_\varepsilon}  \| \FF_2^1 \|_{\K_s (\x_s)}^{2} \notag\revblack{}\\
            &\revblue{}\; {+C_\varepsilon(\tau^2+h^{2k})}. \notag\revblack{}
\end{align}
{\revblue{}\origblue{}First fix $0<\varepsilon\le1$ such that $\varepsilon L\le1/32$. With this $\varepsilon$ fixed, choose $0<\alpha\le1$ such that $\alpha C_\varepsilon\le1/32$, where $C_\varepsilon$ is chosen in advance to bound the constants in \eqref{eng_all_est} and in the initial and consistency estimates below. For $\ell\ge2$, the two stiffness-increment sums on the right have total coefficient at most $1/(16\tau)$ and\revblack{} are absorbed by the \revblue{}coefficient $1/(8\tau)$ on the left. The terms with $\ell=1$ are included in the initial contribution.
For the structural displacement endpoint, \eqref{error_matrix_vector_e} and $\e_\u^0=0$ give\revblack{}
\[
\revblue{}\|\e_\u^n\|_{\A_s(\x_s)}^2
\le 2T\tau\sum_{\ell=1}^n
\bigl(\|\dot\e_\u^\ell\|_{\A_s(\x_s)}^2
+\|\FF_2^\ell\|_{\A_s(\x_s)}^2\bigr).\revblack{}
\]
\revblue{}Thus its contribution is included in the corresponding sums. Since $\K_s=\M_s+\A_s$, the remaining structural velocity endpoint is bounded by\revblack{}
\[
\revblue{}\alpha C_\varepsilon\|\dot\e_\u^n\|_{\K_s(\x_s)}^2
\le\frac1{32}\bigl(\|\dot\e_\u^n\|_{\M_s(\x_s)}^2
+\|\dot\e_\u^n\|_{\A_s(\x_s)}^2\bigr).\revblack{}
\]
\revblue{}It is absorbed while retaining the coefficients displayed in \eqref{est_delev_all}. The structural acceleration sum resulting from \eqref{est_ep_infsup} is retained below. Both $\varepsilon$ and $\alpha$ are fixed independently of $h$, $\tau$, $n$ and $m$.\revblack{}}
Then, we obtain
\begin{align}\revblue{}\label{est_delev_all}\revblack{}
        &\revblue{}\; \frac{1}{2}\| \e_{\v}^{n} \|_{\M_f (\x_{f}^{n})}^2 + {\origblue{}\frac{\tau}{2} \sum_{\ell = 1}^n \| \e_{\v}^{\ell} \|_{\A_{f}^{\rm D} (\x_{f}^{\ell})}^{2}} + \frac{1}{8}\| \dot\e_{\u}^{n} \|_{\M_s (\x_{s})}^{2} + \frac{1}{4} \| \e_{\u}^{n} \|_{\A_s (\x_{s})}^2  + \frac{\alpha}{2\tau}\sum_{\ell = 1}^n\| \delta\e_\v^\ell \|_{\M_f (\x_{f}^\ell)}^{2}\revblack{}\\
        &\revblue{}\;+\frac{\alpha}{2} \| \e_{\v}^{n} \|_{\A_{f}^{\rm D} (\x_{f}^n)}^{2}   + \frac{\alpha}{\tau}\sum_{\ell = 1}^n\|\delta \dot\e_\u^\ell \|_{\M_s (\x_{s})}^{2} + {\frac{1}{4\tau^2}} \| \delta\e_{\v}^{n} \|_{\M_f (\x_{f}^{n})}^{2} + {\frac{1}{16\tau}}\sum_{\ell = 2}^n \| \delta\e_{\v}^{\ell} \|_{\A_{f}^{\rm D} (\x_{f}^{\ell})}^{2}\notag\revblack{}\\
        &\revblue{}\;+ {\frac{1}{4\tau^2}}\| \delta \dot\e_{\u}^{n} \|_{\M_s (\x_s)}^{2} + \frac{1}{8}\| \dot\e_{\u}^{n} \|_{\A_s (\x_s)}^{2}  + \| \e_{\x_f}^{n} \|_{\K_f (\x_{f}^{n})}^{2} + \frac{1}{2} \sum_{\ell = 1}^n \| \delta\e_{\x_f}^{\ell} \|_{\K_f (\x_{f}^{{\origblue{}\ell}})}^{2}  \notag\revblack{} \\
    \revblue{}\le\revblack{} &\revblue{}\; {\origblue{}\frac{C_\varepsilon}{\tau^2}}\| \delta\e_{\v}^{1} \|_{\M_f (\x_{f}^{1})}^{2} + {\origblue{}\frac{C_\varepsilon}{\tau^2}}\| \delta \dot\e_{\u}^{1} \|_{\M_s (\x_s)}^{2} + \| \dot\e_{\u}^{1} \|_{\A_s (\x_s)}^{2} + {\origblue{}C_\varepsilon} \| \FF_2^1 \|_{\K_s (\x_s)}^{2} + {\origblue{}\frac{C_\varepsilon}{\tau}}\| \delta \e_{\v}^{1} \|_{\A_{f}^{\rm D} (\x_f^{1})}^2 \notag\revblack{} \\
         &\revblue{}\; + {\origblue{}C_\varepsilon}\tau \sum_{\ell = 1}^n\big(\| \e_{\v}^{\ell} \|_{\A_{f}^{\rm D} (\x_{f}^{\ell})}^2 + \| \e_{\v}^{\ell} \|_{\M_f (\x_{f}^{\ell})}^2+ \| \e_{\x_f}^{\ell} \|_{\K_f (\x_{f}^{\ell})}^2  + \| \e_{\u}^{\ell} \|_{\A_{s} (\x_{s})}^2\big)  \notag\revblack{} \\
        &\revblue{}\; + {\origblue{}C_\varepsilon} \tau\sum_{\ell = 1}^n \big( \| \delta_\tau\e_{\v}^{\ell} \|_{\M_f (\x_{f}^{\ell})}^{2} + {\origblue{}\|\delta_\tau\dot\e_\u^\ell\|_{\M_s(\x_s)}^2} + \| \dot\e_{\u}^{\ell} \|_{\K_s (\x_s)}^2 \big)+ {\origblue{}C_\varepsilon} \| \EE_2^n \|_{*,-1}^{2}   \notag\revblack{} \\
            &\revblue{}\; + {\origblue{}C_\varepsilon} \tau \sum_{\ell = 2}^n \big(  \| \delta_\tau \FF_1^{\ell-1} \|_{\K_f (\x_{f}^{\ell - 1})}^2 + \| \delta_\tau \FF_2^\ell \|_{\K_s (\x_s)}^2 + \| \delta_\tau^2 \EE_3^\ell \|_{*,0}^2 \big) \notag\revblack{} \\
            &\revblue{}\; + {\origblue{}C_\varepsilon} \tau \sum_{\ell = 1}^n \| \va_f \|_{*,-1}^2 \notag\revblack{} \\
            &\revblue{}\; + {\origblue{}C_\varepsilon}\tau \sum_{\ell = 1}^n \big( \| \FF_2^{\ell} \|_{\A_{s} (\x_{s})}^2  + \| \EE_{1}^{\ell} \|_{*,-1}^2 +  \| \delta_\tau\EE_3^\ell \|_{*,0}^2+\| \delta_\tau \EE_4^{\ell} \|_{*,-1}^{2} + \| \EE_4^{\ell} \|_{*,-1}^{2}\big) \notag\revblack{} \\
            &\revblue{}\; + {\origblue{}C_\varepsilon} \tau\sum_{\ell = 1}^n\big(\| \EE_{1}^{\ell} \|_{*,-1}^2 +  \| \delta_\tau \EE_2^\ell \|_{*,-1}^{2} + \| \EE_2^\ell \|_{*,-1}^2 \big) + {\origblue{}C_\varepsilon}\| \FF_2^n \|_{\K_s (\x_s)}^{2} + {\origblue{}C_\varepsilon} \tau \sum_{\ell = 0}^{n-1} \| \FF_1^{\ell} \|_{\K_f (\x_{f}^{\ell})}^2  \notag\revblack{}\\
            &\revblue{}\; {+C_\varepsilon(\tau^2+h^{2k})}. \notag\revblack{}
\end{align}
{\revblue{}\origblue{}Let $Y_n$ denote the entire left-hand side of \eqref{est_delev_all}. Each squared error norm occurring in the time sums on the right is represented in $Y_\ell$, with weight at least $\min\{\alpha/2,1/8\}$, where we use $\K_s=\M_s+\A_s$. Hence their sum is bounded by $\max\{2/\alpha,8\}Y_\ell$.

The terms with $\ell=1$ are bounded by the initial contribution and $C_\varepsilon(\tau^2+h^{2k})$, using the zero initial errors, \eqref{error_matrix_vector_b}, \eqref{error_matrix_vector_e}, \eqref{est_ew_A_lem}, and \eqref{consistency_time_error}--\eqref{ccnos_de}. The same consistency estimates give\revblack{}
\[
\revblue{}\|\EE_2^n\|_{*,-1}^2+\|\FF_2^n\|_{\K_s(\x_s)}^2
\le C(\tau^2+h^{2k}).\revblack{}
\]
\revblue{}Let $R_n$ be the sum of the initial and consistency contributions on the right of \eqref{est_delev_all}, after these bounds. It consists of fixed initial terms and nonnegative time sums, and is therefore nondecreasing in $n$. Then \eqref{est_delev_all} gives\revblack{}
\[
\revblue{}Y_n\le R_n+C_{\varepsilon,\alpha}\tau\sum_{\ell=2}^nY_\ell,
\qquad C_{\varepsilon,\alpha}=C_\varepsilon\max\{2/\alpha,8\},
\qquad 2\le n\le m.\revblack{}
\]
\revblue{}For $\tau C_{\varepsilon,\alpha}\le1/2$, the term with $\ell=n$ is absorbed, giving\revblack{}
\[
\revblue{}Y_n\le2R_n+2C_{\varepsilon,\alpha}\tau\sum_{\ell=2}^{n-1}Y_\ell
\le2\exp(2C_{\varepsilon,\alpha}T)R_n\revblack{}
\]
\revblue{}by the discrete\revblack{} Gr\"onwall \revblue{}inequality. Since $\alpha\le1$, the exponential factor is bounded by $\exp(16C_\varepsilon T/\alpha)$. The parameters $\varepsilon$ and $\alpha$ are fixed by absorption before restricting $\tau$. Thus this factor and the resulting constant $C$ are independent of $h$, $\tau$, $n$ and $m$. Restoring the nonnegative endpoint consistency terms gives the following estimate:\revblack{}}
\begin{align}\revblue{}\label{est_all_final_ev1}\revblack{}
        &\revblue{}\; \frac{1}{2}\| \e_{\v}^{n} \|_{\M_f (\x_{f}^{n})}^2 + {\origblue{}\frac{\tau}{2} \sum_{\ell = 1}^n \| \e_{\v}^{\ell} \|_{\A_{f}^{\rm D} (\x_{f}^{\ell})}^{2}} + \frac{1}{8}\| \dot\e_{\u}^{n} \|_{\M_s (\x_{s})}^{2} + \frac{1}{4} \| \e_{\u}^{n} \|_{\A_s (\x_{s})}^2  + \frac{\alpha}{2\tau}\sum_{\ell = 1}^n\| \delta\e_\v^\ell \|_{\M_f (\x_{f}^\ell)}^{2}\revblack{}  \\
        &\revblue{}\;+\frac{\alpha}{2} \| \e_{\v}^{n} \|_{\A_{f}^{\rm D} (\x_{f}^n)}^{2}  + \frac{\alpha}{\tau}\sum_{\ell = 1}^n\|\delta \dot\e_\u^\ell \|_{\M_s (\x_{s})}^{2} + {\frac{1}{4\tau^2}} \| \delta\e_{\v}^{n} \|_{\M_f (\x_{f}^{n})}^{2} + {\frac{1}{16\tau}}\sum_{\ell = 2}^n \| \delta\e_{\v}^{\ell} \|_{\A_{f}^{\rm D} (\x_{f}^{\ell})}^{2} \notag\revblack{}\\
        &\revblue{}\;+ {\frac{1}{4\tau^2}}\| \delta \dot\e_{\u}^{n} \|_{\M_s (\x_s)}^{2} + \frac{1}{8}\| \dot\e_{\u}^{n} \|_{\A_s (\x_s)}^{2}  + \| \e_{\x_f}^{n} \|_{\K_f (\x_{f}^{n})}^{2} + \frac{1}{2} \sum_{\ell = 1}^n \| \delta\e_{\x_f}^{\ell} \|_{\K_f (\x_{f}^{{\origblue{}\ell}})}^{2} \notag\revblack{} \\
    \revblue{}\le\revblack{} &\revblue{}\; C\big( \frac{1}{\tau^2}\| \delta\e_{\v}^{1} \|_{\M_f (\x_{f}^{1})}^{2} + \frac{1}{\tau^2}\| \delta \dot\e_{\u}^{1} \|_{\M_s (\x_s)}^{2} + \| \dot\e_{\u}^{1} \|_{\A_s (\x_s)}^{2} + \| \FF_2^1 \|_{\K_s (\x_s)}^{2} + \frac{1}{\tau}\| \delta \e_{\v}^{1} \|_{\A_{f}^{\rm D} (\x_f^{1})}^2 \big)\notag\revblack{} \\
            &\revblue{}\; + \frac{C}{\tau} \sum_{\ell = 2}^n \big( \| \delta \FF_2^\ell \|_{\K_s (\x_s)}^2 + \| \delta \FF_1^{\ell-1} \|_{\K_f (\x_{f}^{\ell - 1})}^2  \big) \notag\revblack{} \\
            &\revblue{}\; + C \tau \sum_{\ell = 2}^n \| \delta_\tau^2 \EE_3^\ell \|_{*,0}^2
            + C \tau \sum_{\ell = 0}^{n-1} \| \FF_1^{\ell} \|_{\K_f (\x_{f}^{\ell})}^2 \notag\revblack{} \\
            &\revblue{}\; + C \tau \sum_{\ell = 1}^n \| \va_f \|_{*,-1}^2 \notag\revblack{} \\
            &\revblue{}\; + C\tau \sum_{\ell = 1}^n \big( \| \FF_2^{\ell} \|_{\A_{s} (\x_{s})}^2  + \| \EE_{1}^{\ell} \|_{*,-1}^2 + \| \delta_\tau \EE_3^\ell \|_{*,0}^2+ \| \delta_\tau \EE_4^{\ell} \|_{*,-1}^{2} + \| \EE_4^{\ell} \|_{*,-1}^{2}\big) \notag\revblack{} \\
            &\revblue{}\; + C \tau\sum_{\ell = 1}^n\big(\| \EE_{1}^{\ell} \|_{*,-1}^2 + \| \delta_\tau \EE_2^\ell \|_{*,-1}^{2} + \| \EE_2^\ell \|_{*,-1}^2 \big) + C \| \EE_2^n \|_{*,-1}^{2} + C \| \FF_2^n \|_{\K_s (\x_{s})}^{2}  \notag\revblack{}\\
            &\revblue{}\; {+C(\tau^2+h^{2k})}. \notag\revblack{}
\end{align}
{\revblue{}\origblue{}The initial contribution in \eqref{est_all_final_ev1} requires both mass and stiffness norms: the squared $L^2$ norms of the discrete time derivatives $\delta_\tau\e_\v^1$ and $\delta_\tau\dot\e_\u^1$, together with $\tau^{-1}\|\delta\e_\v^1\|_{\A_f^{\rm D}(\x_f^1)}^2$ and $\|\dot\e_\u^1\|_{\A_s(\x_s)}^2$. Together with the mass norms, the stiffness terms give the required $H^1$ control. The initialization of the structural velocity gives $\dot\u^0=\dot\u^{*,0}$ and hence $\dot\e_\u^0=0$. Thus \eqref{def-diff} yields $\delta\dot\e_\u^1=\dot\e_\u^1-\dot\e_\u^0=\dot\e_\u^1$\revblack{}}, so it suffices to estimate $ \delta\mathbf{e}_{\mathbf{v}}^{1} $ and $ \delta\dot{\mathbf{e}}_{\mathbf{u}}^{1} $. By setting $ n = 1 $ in \eqref{eng_deev_ddedoteu} and applying the same argument as in Lemma~\ref{lem_est_delev_MevC}, we obtain
\begin{align}\revblue{}\label{eng_delev1_M}\revblack{}
& \revblue{}\frac{1}{\tau}\| \delta\e_\v^1 \|_{\M_f (\x_{f}^1)}^{2}  + \delta\e_\v^1 \cdot\big( \A_{f}^{\rm D} (\x_{f}^1)\e_{\v}^1 - \D_f (\x_{f}^1)^{\top} \e_{\p}^1\big) +  \frac{1}{\tau}\|\delta \dot\e_\u^1 \|_{\M_s (\x_{s})}^{2} +\delta \dot\e_{\u}^{1} \cdot \A_s (\x_{s})\e_{\u}^1\revblack{} \\
        \revblue{}=\revblack{} & \revblue{}- \delta \e_{\v}^{1} \cdot (\M_f (\x_{f}^1) - \M_f (\x_{f}^{*,1}))\frac{\v^{*,1} - \v^{*,0}}{\tau} -  \delta\e_{\v}^{1} \cdot \B_f (\x_{f}^1, \v^{0} - \w_f^{0}) \v^1  \notag\revblack{} \\
          &\revblue{}+ \delta\e_{\v}^{1} \cdot \B_f (\x_{f}^{*,1}, \v^{*,0} - \w_f^{*,0})\v^{*,1} -  \delta\e_{\v}^{1} \cdot (\A_{f}^{\rm D} (\x_{f}^1) - \A_{f}^{\rm D} (\x_{f}^{*,1}))\v^{*,1} \notag\revblack{} \\
          & \revblue{}+ \delta\e_{\v}^{1} \cdot (\D_f (\x_{f}^1)^{\top} - \D_f (\x_{f}^{*,1})^{\top})\p^{*,1}  + \delta\e_{\v}^{1} \cdot (\g_{f}^1 - \g_{f}^{*,1})   \notag\revblack{}\\
      & \revblue{}+ \delta\e_{\v}^{1} \cdot (\va_f - \boldsymbol{\mathcal E}_{1}^1 ) - \delta \dot\e_{\u}^{1} \cdot  \boldsymbol{\mathcal E}_{2}^1
      -\delta\e_\v^1\cdot\mathbf R_f^1-\delta\dot\e_\u^1\cdot\mathbf R_s^1 \notag\revblack{} \\
        \revblue{}\le\revblack{} &\revblue{}\; C \| \delta\e_{\v}^{1} \|_{\M_f (\x_{f}^{1})}\big( \| \e_{\x_f}^{1} \|_{\K_f (\x_{f}^{1})} + \| \e_{\v}^{1} \|_{\A_f (\x_{f}^{1})}+\|\e_{\w_f}^0\|_{\M_f(\x_f^0)}\big) \notag\revblack{}\\
        &\revblue{}\; -\delta\e_{\v}^{1} \cdot (\A_{f}^{\rm D} (\x_{f}^1) - \A_{f}^{\rm D} (\x_{f}^{*,1}))\v^{*,1} \notag\revblack{} \\
            &\revblue{}\; +\delta\e_{\v}^{1} \cdot (\D_f (\x_{f}^1)^{\top} - \D_f (\x_{f}^{*,1})^{\top})\p^{*,1} + \delta \e_{\v}^{1} \cdot (\va_f - \EE_1^0) - \delta \dot\e_{\u}^{1} \cdot  \EE_2^0 \notag\revblack{}  \\
            &\revblue{}\; - \delta \e_{\v}^{1} \cdot \delta \EE_1^1 - \delta \dot\e_{\u}^{1} \cdot \delta \EE_{2}^{1}
            +C\tau\bigl(\|\delta\e_\v^1\|_{\M_f(\x_f^1)}+\|\delta\dot\e_\u^1\|_{\M_s(\x_s)}\bigr).\notag\revblack{}
\end{align}
Since \revblue{}$\e_\v^0=\e_\u^0=\dot\e_\u^0=0$, the kinematic
error equation \eqref{error_matrix_vector_e} gives
$\e_\u^1=\tau(\delta\dot\e_\u^1-\FF_2^1)$. Hence\revblack{}
\begin{align}
  &\revblue{}\;  \delta\e_\v^1 \cdot \A_{f}^{\rm D} (\x_{f}^1)\e_{\v}^1 = \| \delta \e_{\v}^{1} \|_{\A_{f}^{\rm D} (\x_{f}^{1})}^{2}, \label{est_delev_Cev}\revblack{} \\
&\revblue{}\;\delta\dot\e_\u^1\cdot\A_s(\x_s)\e_\u^1
=\tau\|\delta\dot\e_\u^1\|_{\A_s(\x_s)}^2
-\tau\delta\dot\e_\u^1\cdot\A_s(\x_s)\FF_2^1.\label{est_initial_structure}\revblack{}
\end{align}
\revblue{}The initial compatibility condition in Section~\ref{section:fully-discrete}
implies $\EE_3^0=0$. The initial mesh-velocity estimate from
Section~\ref{section:proof-main} and \eqref{error_matrix_vector_b} give\revblack{}
\[
\revblue{}\|\e_{\w_f}^0\|_{\K_f(\x_f^0)}\le Ch^k,
\qquad
\|\e_{\x_f}^1\|_{\K_f(\x_f^1)}
\le C\tau(\tau+h^k).\revblack{}
\]
Since \revblue{}$\|\delta\EE_3^1\|_{*,0}\le C\tau h^k$, the
divergence equation \eqref{error_matrix_vector_d} yields\revblack{}
\begin{align}\revblue{}\label{est_initial_pressure_pairing}
\left|\delta\e_\v^1\cdot\D_f(\x_f^1)^\top\q\right|
\le C\tau(\tau+h^k)\|\q\|_{\M_f(\x_f^1)}
\qquad\text{for every pressure vector }\q.\revblack{}
\end{align}
\revblue{}Since\revblack{} $ \x_{f}^{0} = \x_{f}^{*,0} $, by taking $ n = 1 $ in \eqref{est_delev_C_v} and \eqref{eng_delev_difDp}, we have
\begin{align}
&\revblue{}\;-  \delta\e_{\v}^{1} \cdot (\A_{f}^{\rm D} (\x_{f}^1) - \A_{f}^{\rm D} (\x_{f}^{*,1}))\v^{*,1}\revblack{}\\
\revblue{}=\revblack{}&\revblue{}\;  - \delta\e_{\v}^{1} \cdot \Big((\A_{f}^{\rm D} (\x_f^1) - \A_{f}^{\rm D} (\x_f^{*,1}))\v^{*,1} -(\A_{f}^{\rm D} (\x_f^{0}) - \A_{f}^{\rm D} (\x_f^{*,0}))\v^{*,0} \Big) \notag\revblack{} \\
        \revblue{}\le\revblack{} &\revblue{}\; C \tau \| \delta\e_{\v}^{1} \|_{\A_f (\x_{f}^{1})} \big(\| \e_{\x_f}^{1} \|_{\A_f (\x_{f}^{1})} + \| \e_{\w_f}^{0} \|_{\A_f (\x_{f}^{0})}{\origblue{}+\|\FF_1^0\|_{\K_f(\x_f^0)}}\big), \notag\revblack{} \\
            &\revblue{}\;\delta\e_{\v}^{1} \cdot (\D_f (\x_{f}^1)^{\top} - \D_f (\x_{f}^{*,1})^{\top})\p^{*,1} \label{est_delev_Dp}\revblack{}\\
            \revblue{}=\revblack{} &\revblue{}\; \delta\e_{\v}^{1} \cdot \Big((\D_f (\x_f^1) - \D_f (\x_f^{*,1}))^{\top} \p^{*,1} -(\D_f (\x_f^{0}) - \D_f (\x_f^{*,0}))^{\top} \p^{*,0} \Big) \notag\revblack{}\\
        \revblue{}\le\revblack{} &\revblue{}\; C \tau \| \delta\e_{\v}^{1} \|_{\A_f (\x_{f}^{1})} \big(\| \e_{\x_f}^{1} \|_{\A_f (\x_{f}^{1})} + \| \e_{\w_f}^{0} \|_{\A_f (\x_{f}^{0})}{\origblue{}+\|\FF_1^0\|_{\K_f(\x_f^0)}}\big). \notag\revblack{}
\end{align}
{\revblue{}\origblue{}The correction cancels the terms containing derivatives of the velocity test function in the initial residual, apart from the pressure difference retained in \eqref{eta_correction_xii_estimatel2}. The remaining residual pairs with the mass norm, so that Young's inequality gives\revblack{}
\[
\revblue{}Ch^k\|\delta\e_\v^1\|_{\M_f(\x_f^1)}
\le\frac{1}{4\tau}\|\delta\e_\v^1\|_{\M_f(\x_f^1)}^2+C\tau h^{2k}.\revblack{}
\]
\revblue{}After division of the first-step estimate by $\tau$, this
contributes $Ch^{2k}$ to the initial terms in
\eqref{est_all_final_ev1}. Using only the discrete $H^{-1}$
consistency bound and an inverse inequality would instead give
$Ch^{2k-2}$, losing one spatial order. This is why the improved
initial $L^2$ residual bound is needed for the $H^1$ error estimate.
The structural residual already has such a bound because
$u(\cdot,0)=0$.\revblack{} By \eqref{eta_correction_xii_estimatel2} and
\eqref{est_E20}, we have}
\begin{align}\label{est_delev1_thafe1}
    &\;\delta \e_{\v}^{1} \cdot (\va_f - \EE_1^0) - \delta \dot\e_{\u}^{1} \cdot \EE_2^0 \\
    \le &\; C h^k \big(\| \delta\e_{\v}^{1} \|_{\M_f (\x_{f}^{1})} + \| \delta \dot\e_{\u}^{1} \|_{\M_s (\x_{s})}\big)  - \delta \e_{\v}^{1} \cdot \D_f (\x_{f}^{0})^{\top} (\overline{\p} - \p^{*,0}). \notag
\end{align}
\revblue{}For the initial pressure difference, we use
$\D_f(\x_f^0)=\D_f(\x_f^1)+(\D_f(\x_f^0)-\D_f(\x_f^1))$.
The adjacent-domain matrix estimate and
\eqref{est_initial_pressure_pairing} give the absolute-value bound\revblack{}
\begin{align}
    &\revblue{}\left|\delta\e_\v^1\cdot\D_f(\x_f^0)^\top
    (\overline\p-\p^{*,0})\right|\label{154}\revblack{}\\
    &\revblue{}\quad\le C\tau\|\overline\p-\p^{*,0}\|_{\M_f(\x_f^0)}
    \bigl(\|\delta\e_\v^1\|_{\A_f(\x_f^1)}+\tau+h^k\bigr).\notag\revblack{}
\end{align}

Substituting \eqref{est_delev_Cev}--\eqref{154} into
\eqref{eng_delev1_M}, \revblue{}and using the dual $H^{-1}$ norms for the
spatial residual increments, yields\revblack{}
\begin{align}\revblue{}\label{eng_e1delev}\revblack{}
&\revblue{}\frac1\tau\|\delta\e_\v^1\|_{\M_f(\x_f^1)}^2
+\|\delta\e_\v^1\|_{\A_f^{\rm D}(\x_f^1)}^2
+\frac1\tau\|\delta\dot\e_\u^1\|_{\M_s(\x_s)}^2
+\tau\|\delta\dot\e_\u^1\|_{\A_s(\x_s)}^2\revblack{}\\
&\revblue{}\le C\|\delta\e_\v^1\|_{\M_f(\x_f^1)}\|\delta\e_\v^1\|_{\A_f(\x_f^1)}
+C(\tau+h^k)\bigl(\|\delta\e_\v^1\|_{\M_f(\x_f^1)}
+\|\delta\dot\e_\u^1\|_{\M_s(\x_s)}\bigr)\notag\revblack{}\\
&\revblue{}\quad+C\tau(\tau+h^k)\bigl(\|\e_\p^1\|_{\M_f(\x_f^1)}
+\|\delta\e_\v^1\|_{\A_f(\x_f^1)}\bigr)\notag\revblack{}\\
&\revblue{}\quad+C\|\delta\e_\v^1\|_{\K_f(\x_f^1)}\|\delta\EE_1^1\|_{*,-1}
+C\|\delta\dot\e_\u^1\|_{\K_s(\x_s)}\|\delta\EE_2^1\|_{*,-1}\notag\revblack{}\\
&\revblue{}\quad+\tau\|\delta\dot\e_\u^1\|_{\A_s(\x_s)}\|\FF_2^1\|_{\A_s(\x_s)}
+C\tau\|\overline\p-\p^{*,0}\|_{\M_f(\x_f^0)}
\bigl(\|\delta\e_\v^1\|_{\A_f(\x_f^1)}+\tau+h^k\bigr).\notag\revblack{}
\end{align}
\revblue{}By \eqref{est_ep_infsup} and
$\e_\u^1=\tau(\delta\dot\e_\u^1-\FF_2^1)$\revblack{},
\[
\revblue{}\begin{aligned}
\|\e_\p^1\|_{\M_f(\x_f^1)}
&\le\frac C\tau\bigl(\|\delta\e_\v^1\|_{\M_f(\x_f^1)}
+\|\delta\dot\e_\u^1\|_{\M_s(\x_s)}\bigr)
+C\|\delta\e_\v^1\|_{\A_f(\x_f^1)}\\
&\quad+C\tau\|\delta\dot\e_\u^1\|_{\A_s(\x_s)}+C(\tau+h^k).
\end{aligned}\revblack{}
\]
\revblue{}We substitute this bound into \eqref{eng_e1delev} and use
\eqref{Korn_equivalence}. For any fixed $\varepsilon>0$, the two
spatial residual increments satisfy\revblack{}
\[
\revblue{}\begin{aligned}
C\|\delta\e_\v^1\|_{\K_f(\x_f^1)}\|\delta\EE_1^1\|_{*,-1}
&\le\varepsilon\left(\tau^{-1}\|\delta\e_\v^1\|_{\M_f(\x_f^1)}^2
+\|\delta\e_\v^1\|_{\A_f^{\rm D}(\x_f^1)}^2\right)
+C_\varepsilon\|\delta\EE_1^1\|_{*,-1}^2,\\
C\|\delta\dot\e_\u^1\|_{\K_s(\x_s)}\|\delta\EE_2^1\|_{*,-1}
&\le\varepsilon\left(\tau^{-1}\|\delta\dot\e_\u^1\|_{\M_s(\x_s)}^2
+\tau\|\delta\dot\e_\u^1\|_{\A_s(\x_s)}^2\right)
+\frac{C_\varepsilon}{\tau}\|\delta\EE_2^1\|_{*,-1}^2.
\end{aligned}\revblack{}
\]
\revblue{}By \eqref{consistency_time_error}--\eqref{ccnos_de},
$\|\delta\EE_i^1\|_{*,-1}\le C\tau h^k$ for $i=1,2$ and
$\|\FF_2^1\|_{\A_s(\x_s)}\le C\tau$. Also,
$\|\overline\p-\p^{*,0}\|_{\M_f(\x_f^0)}\le Ch^k$ by
\eqref{error_estimate_initial_pressure} and interpolation.
Young's inequality bounds all remaining terms in
\eqref{eng_e1delev} by an arbitrarily small multiple of its left-hand
side and $C_\varepsilon\tau(\tau^2+h^{2k})$, except for a term
$C_\varepsilon\|\delta\e_\v^1\|_{\M_f(\x_f^1)}^2$.
Choosing $\varepsilon$ first and then $\tau$ sufficiently small
absorbs these terms and gives\revblack{}
\begin{align}\revblue{}\label{est_delev1_evudot}\revblack{}
&\revblue{}\frac1{2\tau}\|\delta\e_\v^1\|_{\M_f(\x_f^1)}^2
+\frac12\|\delta\e_\v^1\|_{\A_f^{\rm D}(\x_f^1)}^2
+\frac1{2\tau}\|\delta\dot\e_\u^1\|_{\M_s(\x_s)}^2
+\frac\tau2\|\delta\dot\e_\u^1\|_{\A_s(\x_s)}^2\notag\revblack{}\\
&\revblue{}\qquad\le C\tau(\tau^2+h^{2k}).\revblack{}
\end{align}
\revblue{}Dividing \eqref{est_delev1_evudot} by $\tau$ controls all four
initial error terms in \eqref{est_all_final_ev1}. Applying
\eqref{consistency_time_error}--\eqref{ccnos_de} to the remaining
endpoint defects and time sums gives\revblack{}
\begin{align}
        &\revblue{}\; \frac{1}{2}\| \e_{\v}^{n} \|_{\M_f (\x_{f}^{n})}^2 + {\origblue{}\frac{\tau}{2} \sum_{\ell = 1}^n \| \e_{\v}^{\ell} \|_{\A_{f}^{\rm D} (\x_{f}^{\ell})}^{2}} + \frac{1}{8}\| \dot\e_{\u}^{n} \|_{\M_s (\x_{s})}^{2} + \frac{1}{4} \| \e_{\u}^{n} \|_{\A_s (\x_{s})}^2  + \frac{\alpha}{2\tau}\sum_{\ell = 1}^n\| \delta\e_\v^\ell \|_{\M_f (\x_{f}^\ell)}^{2}\revblack{} \\
        &\revblue{}\;+\frac{\alpha}{2} \| \e_{\v}^{n} \|_{\A_{f}^{\rm D} (\x_{f}^n)}^{2}  + \frac{\alpha}{\tau}\sum_{\ell = 1}^n\|\delta \dot\e_\u^\ell \|_{\M_s (\x_{s})}^{2} + {\frac{1}{4\tau^2}} \| \delta\e_{\v}^{n} \|_{\M_f (\x_{f}^{n})}^{2} + {\frac{1}{16\tau}}\sum_{\ell = 2}^n \| \delta\e_{\v}^{\ell} \|_{\A_{f}^{\rm D} (\x_{f}^{\ell})}^{2} \notag\revblack{}\\
        &\revblue{}\;+ {\frac{1}{4\tau^2}}\| \delta \dot\e_{\u}^{n} \|_{\M_s (\x_s)}^{2} + \frac{1}{8}\| \dot\e_{\u}^{n} \|_{\A_s (\x_s)}^{2}+ \| \e_{\x_f}^{n} \|_{\K_f (\x_{f}^{n})}^{2} + \frac{1}{2} \sum_{\ell = 1}^n \| \delta\e_{\x_f}^{\ell} \|_{\K_f (\x_{f}^{{\origblue{}\ell}})}^{2}  \notag\revblack{} \\
            \revblue{}\le\revblack{} &\revblue{}\; C(\tau^2+h^{2k}).\notag\revblack{}
\end{align}
We can estimate $ \| \e_{\u}^{n} \|_{\M_s (\x_s)} $ as follows by using \eqref{error_matrix_vector_e}:
\begin{align}
    \revblue{}\| \e_{\u}^{n} \|_{\M_s (\x_s)} \le \sum_{\ell = 1}^n \| \delta \e_{\u}^{\ell} \|_{\M_s(\x_s)} \le \tau \sum_{\ell = 1}^n \big(\| \dot\e_{\u}^{\ell} \|_{\M_s (\x_s)} + \| \FF_2^\ell \|_{\M_s (\x_s)}\big).\revblack{}
\end{align}
The \revblue{}last bound and \eqref{consistency_time_error} control the
structural displacement in the mass norm. Applying
\eqref{est_ew_A_lem} and \eqref{est_ep_infsup} gives the mesh-velocity
and pressure bounds, respectively. Together these estimates prove
\eqref{cdt_stab_eng_est}.\revblack{}\qed
}

\section{Numerical Experiments}
In this section, we provide a numerical example to substantiate the
theoretical results presented in this article, thereby to
demonstrate the convergence of the proposed method. The numerical
experiments are conducted using the finite element software package
NGSolve, available at
\href{https://ngsolve.org/}{https://ngsolve.org/}.

We choose the initial fluid domain to be \revblue{}$ \Omega_{f}(0) =  \{(x,y):
x^2 + y^2 \le 1, 4x^2 + 36 y^2 \ge 1\}  $\revblack{}. The domain of \revblue{}structure
is $ \Omega_{s} = \{4 x^{2} + 36 y^{2} \le 1\} $\revblack{}. The source terms
are chosen as $ g_f = 0 $ and \revblue{}$ g_s (x,y,t) = (0,\,10 \sin{t}
\sin{x})^{\top} $\revblack{}. The initial conditions are chosen as $ v_0 = 0 $,
$ w_0 = 0 $. We further choose the parameters as follows: $ \rho_f =
1, \mu_{f} = 0.1, \rho_s = 1, \mu_s = 0.1, \lambda_s = 1 $.

\begin{figure}[htp]
    \centering
    \subfigure[Errors from temporal discretization]{\includegraphics[trim = .1cm .1cm .1cm .1cm, clip=true,width=0.48\textwidth,height=0.32\textwidth]{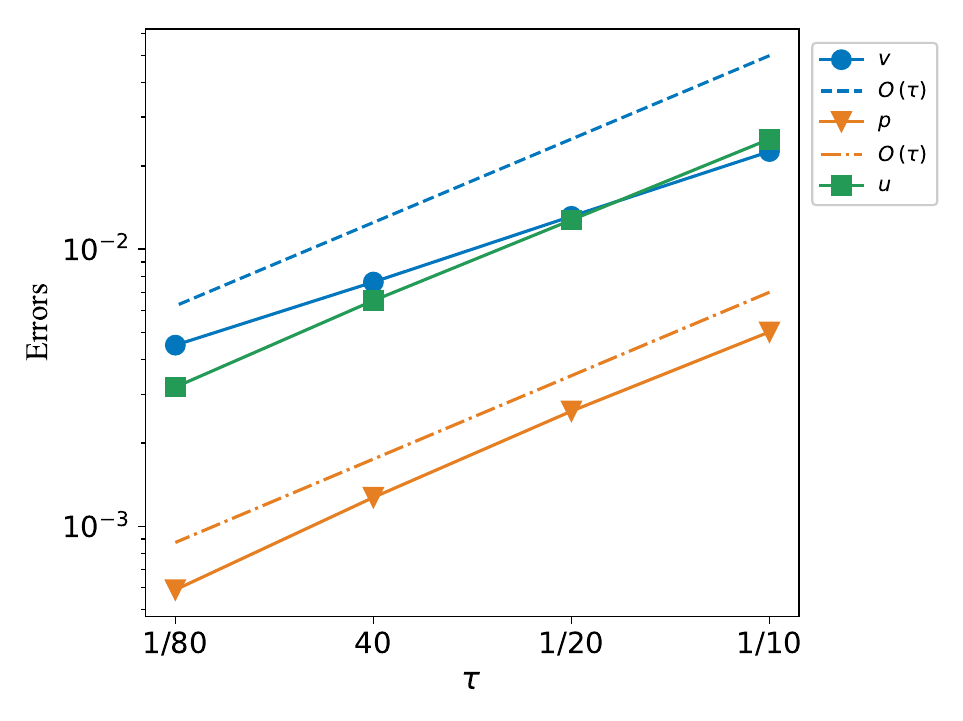}}
    \subfigure[$H^1$ error of $ v $ from spatial discretization]{\includegraphics[trim = .1cm .1cm .1cm .1cm, clip=true,width=0.48\textwidth,height=0.32\textwidth]{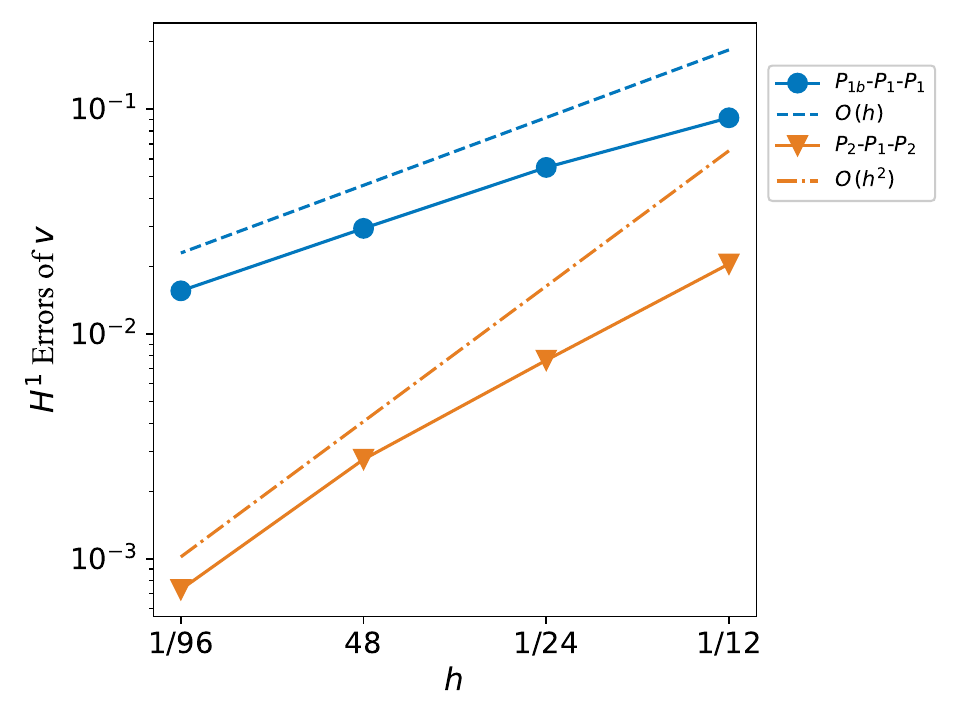}}
    \subfigure[$L^2$ error of $p$ from spatial discretization]{\includegraphics[trim = .1cm .1cm .1cm .1cm, clip=true,width=0.48\textwidth,height=0.32\textwidth]{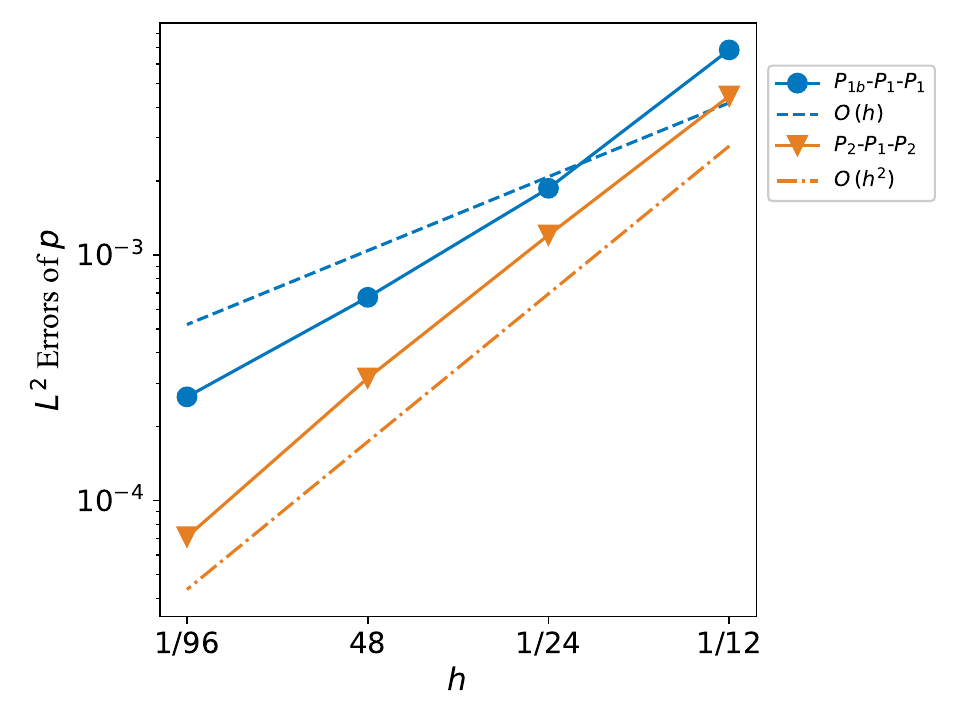}}
    \subfigure[$H^1$ error of $u$ from spatial discretization]{\includegraphics[trim = .1cm .1cm .1cm .1cm, clip=true,width=0.48\textwidth,height=0.32\textwidth]{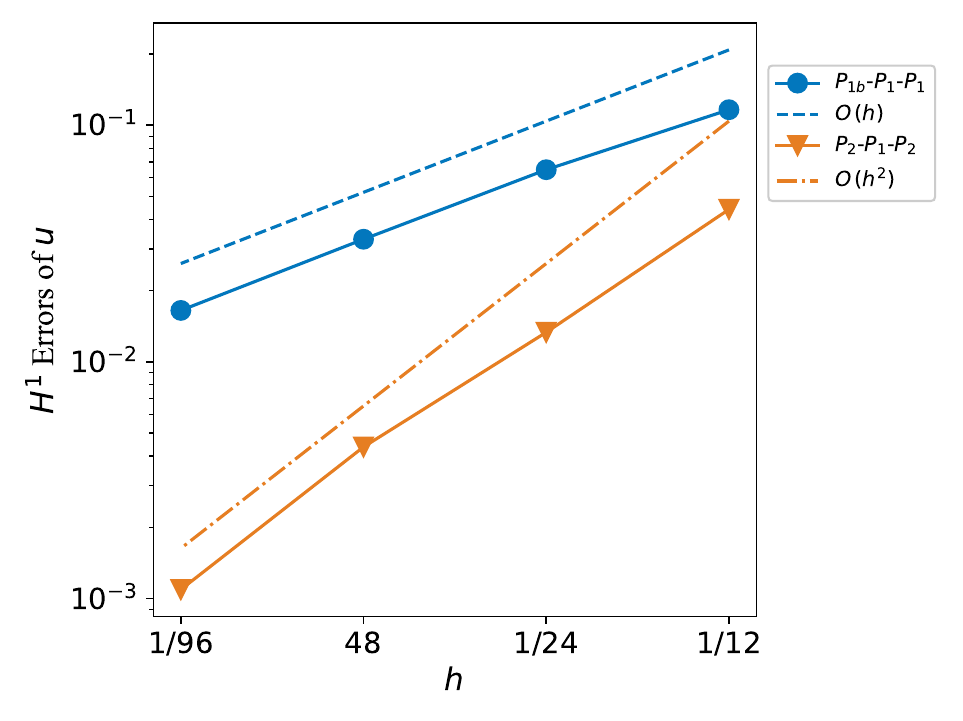}}
\caption{{\origblue{}Errors of the numerical solutions \revblue{}in
log--log plots\revblack{} at time $T=1$\revblue{}.
%Four log--log plots show numerical errors at $T=1$.
(a): $H^1$ errors of $v$ and $u$ and $L^2$ error of $p$, showing approximately first-order convergence under simultaneous
time-step and mesh refinement; (b)--(d): velocity and displacement
errors in the $H^1$ norm and pressure errors in the $L^2$ norm,
where the $P_{1b}$--$P_1$--$P_1$ and $P_2$--$P_1$--$P_2$ mixed}
{\revblue{}\origblue{}elements exhibit approximately first- and second-order
spatial convergence, respectively.\revblack{}}}\label{figure4}
%\par\smallskip
%{\small\justifying\noindent
%\textbf{Alt text:} Four log--log plots show numerical errors at $T=1$.
%Panel (a) shows approximately first-order convergence under simultaneous
%time-step and mesh refinement. Panels (b)--(d) show velocity and displacement
%errors in the $H^1$ norm and pressure errors in the $L^2$ norm. The
%$P_{1b}$--$P_1$--$P_1$ and $P_2$--$P_1$--$P_2$ schemes exhibit approximately
%first- and second-order spatial convergence, respectively.
%\par}
\end{figure}

To assess convergence properties of the developed numerical scheme,
we conduct a convergence test at $T = 1$ using the $P_2$--$P_1$--$
P_2$ element. The mesh size $ h $ and temporal step size $ \tau $
satisfy $ \tau = O (h^2) $. Approximation errors of  numerical
solutions are depicted in Figure \ref{figure4} (a) for time step
sizes: $\tau = 1 /10, 1/20, 1/40, 1/80$ with mesh sizes: $h= 1 /12 ,
1 / 17, 1/24 , 1 / 34 $. We take the numerical solutions computed by
using $ \tau = 1/ 320 , h = 1/68 $ as the reference solution. The
observed errors \revblue{}show approximately\revblack{} first-order convergence \revblue{}under
simultaneous time-step and mesh refinement, in agreement with the
caption of Figure~\ref{figure4}(a)\revblack{}.

In addition to investigating the convergence in time, we also
conduct a convergence test at time $ T = 1 $ to assess the spatial
discretization. The mixed elements $ P_{1b} $--$ P_1 $--$ P_1 $ and
$ P_2$--$P_{1}$--$P_2 $ are employed, respectively.
{\revblue{}\origblue{}The $P_{1b}$--$P_1$--$P_1$ results are included for
comparison. This case is not covered by Theorem~\ref{main_theorem},
which concerns the $P_k$--$P_{k-1}$--$P_k$ elements with $k\ge2$.\revblack{}}
The mesh size $
h $ and temporal step size $ \tau $ satisfy $ \tau = O (h) $ and $
\tau = O (h^2) $, respectively. Numerical solutions for $ v, p, u $
are evaluated, and the corresponding errors are presented in Figure
\ref{figure4} (b)--(d) across various mesh sizes $ h = 1/ 12, 1/24,
1/48, 1/96 $. For $ P_{1b} $--$ P_1 $--$ P_1 $ element, we choose $
\tau =  1/24, 1 / 48 , 1 / 96, 1 / 192 $. Here we take the numerical
solutions computed by using $\tau = 1/ 384, h = 1 / 192 $ as the
reference solution. The numerical findings reveal that the $ H^{1} $
error of the velocity $ v $ and the displacement $ u $, along with
the $ L^{2} $ error of the pressure $ p $ exhibit first order
convergence in space. For $ P_{2} $--$ P_1 $--$ P_2 $ element, we
choose $ \tau = 1 / 12, 1/48, 1 / 192 , 1 / 768 $, where we take the
numerical solutions computed by using $\tau = 1/ 3072,  h = 1 / 192
$ as the reference solution. The numerical findings reveal that the
$ H^{1} $ error of the velocity $ v $ and the displacement $ u $,
along with the $ L^{2} $ error of the pressure $ p $ exhibit second
order convergence in space. This observation aligns with the
theoretical result established in Theorem~\ref{main_theorem}.
{\revblue{}\origblue{}In two dimensions, the choice $\tau=O(h^2)$ for the
$P_2$--$P_1$--$P_2$ method satisfies the theorem's condition
$\tau=o(h^{d/2})$. The $P_{1b}$--$P_1$--$P_1$ experiment uses
$\tau=O(h)$ and illustrates convergence outside the scope of the
present\revblack{} analysis.}

%We employ the method \eqref{weak_form_modified} for spatial discretization, combining explicit Euler method for the equation \eqref{ALE-Xh} and implicit Euler method for the remaining equations in temporal discretization. The convergence in space is tested at time $ T = 0.1 $, utilizing sufficiently small time step sizes to ensure negligible errors from the temporal discretization. Numerical solutions for $ v, p, u $ are evaluated, and the corresponding errors are presented in Figure \ref{figure4} (a)--(c) across various mesh sizes $ h = 1/4, 1/8, 1/16, 1/32$. The Taylor--Hood element $ P_k-P_{k-1} $ of degree $ k = 2,3 $ is employed in the fluid region, while in the solid region, the degree matches that of the velocity $ v $.

%The numerical findings reveal that the $ H^{1} $ error of the velocity $ v $ and the displacement $ u $, along with the $ L^{2} $ error of the pressure $ p $ exhibit $ k $-th order convergence in space. This observation aligns with the theoretical result established in Theorem \ref{main_theorem}, specifically for the cases where $ k = 2,3 $.

\begin{figure}[htp]
    \centering
    \includegraphics[width=\textwidth]{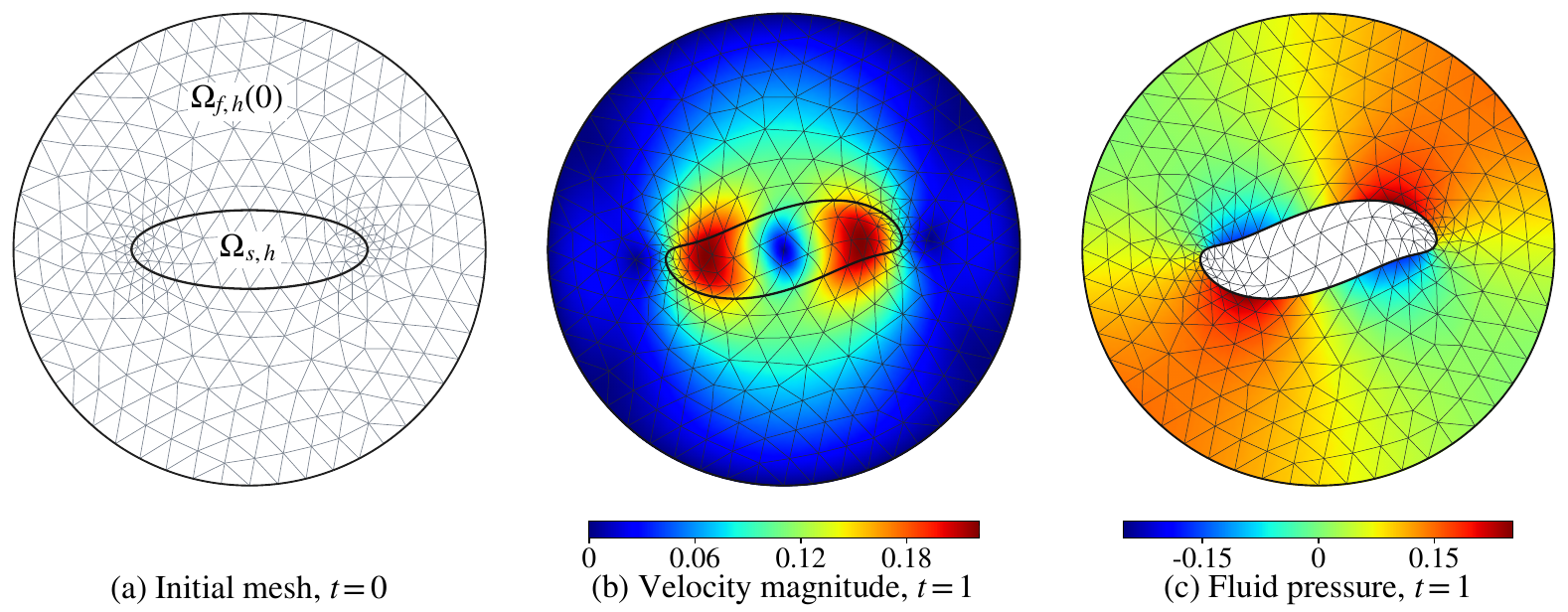}
\caption{{\revblue{}\origblue{}Initial mesh at $t=0$ and numerical velocity magnitude and fluid
pressure at $t=1$, with the fluid--structure interface marked by a
black curve. %Three panels show the initial mesh at $t=0$ and the
%velocity magnitude and fluid pressure at $t=1$.
(a): the initial mesh, where the initial structural subdomain is a
horizontal ellipse that is then deformed and tilted over time
within the circular outer boundary; (b): the velocity magnitude\revblack{} of
\revblue{}$|v_h|$ in\revblack{} the \revblue{}fluid\revblack{} and \revblue{}$|\dot u_h|$ in the structure on the deformed\revblack{} mesh \revblue{}at $t=1$;
(c): the fluid pressure inside the} {\revblue{}\origblue{}fluid subdomain only on the same deformed
mesh at $t=1$.\revblack{}}} \label{figure5}
%\par\smallskip
%{\small\justifying\noindent \textbf{Alt text:} Three
%panels show the initial mesh at $t=0$ and the velocity magnitude and
%fluid pressure at $t=1$. The initially horizontal elliptical
%structure deforms and tilts within the circular outer boundary.
%Velocity magnitude is largest near the ends of the structure and
%decreases toward the outer wall. Positive and negative pressure
%regions occur around the interface. Pressure is not displayed inside
%the structure.
%\par}
\end{figure}

{\revblue{}\origblue{}Figure \ref{figure5} shows the initial mesh at $t=0$
and the velocity magnitude and fluid pressure at $t=1$, computed
with $h=1/8$, $\tau=1/50$, and the $P_2$\revblack{}--\revblue{}$P_1$--$P_2$ elements on a
quadratic mesh. We can observe that the velocity magnitude is
largest near the ends of the structure and decreases toward the
outer wall. In addition, positive and negative pressure regions are
distributed around the interface in a symmetric pattern.\revblack{} %Pressure is not displayed inside the structure.
}

\section{Conclusions}
%{\color{red} Qiqi: please write this part first, Buyang and Pengtao
%will modify it later in the iteration process, and use it to refine
%``Abstract'' and ``Introduction'' as well. }

In this paper, we  establish optimal convergence rates of
fluid velocity, structural displacement and ALE mesh motion in
$L^{\infty}(0,T;H^{1}) $ norm, as well as of fluid pressure in $
L^{\infty}(0,T;L^{2}) $ norm, for an ALE-based interface tracking,
monolithic mixed FEM for a dynamic fluid-structure interaction
problem with solution-driven moving interfaces, where we
develop a fully discrete scheme by means of the \revblue{}semi-implicit\revblack{} Euler
scheme and {\revblue{}\origblue{}the initial correction term\revblack{}} within the frames of
Eulerian-Lagrangian description and monolithic ALE-FEM.
%In our error analysis, we have compared norms between different domains by employing the techniques developed in \cite{Gong-Li-Rao, Elliott-Ranner-2021, KLL-2019, KLLP-2017} with new challenge in the FSI problem caused by the coupling bewteen parabolic and hyperbolic systems along with continuity conditions on the interfaces, which render the standard energy
%estimates for individual systems insufficient in estimating $L^{\infty}(0,T;H^{1})$-norm errors.
%To address this, we have applied an additional time differentiation to the coupled system and derive energy estimates of the new system. Subsequently, we have combined these energy estimates and have introduced initial correction terms to derive the final error estimates.
%Our theoretical findings are supported by numerical experiments in both two and three dimensions.
%
Without adding the initial correction term, the convergence of fully discrete ALE interface tracking FEMs with the semi-implicit Euler
scheme can still be proved for the fluid velocity and structural
displacement with suboptimal-order convergence in the
$L^\infty(0,T;H^1)$ norm in the framework of this paper.
% the same way as we do in the current paper.
%However, the proof of optimal-order convergence of ALE-FEMs with high-order temporal discretizations or the energy-decay property is still nontrivial.
The proof of optimal-order convergence in the $L^{\infty}(0,T;L^{2})
$ norm still remains an open and challenging problem.
%Additionally, exploring energy decay and developing high-order temporal discretization schemes within the ALE-based framework are intriguing and nontrivial. They all are worthy of further research in the future.

\vspace{-5pt}
\section*{Acknowledgments}
The work of B. Li and Q. Rao was supported in part by \revblue{}the National Natural Science Foundation of China (NSFC project no. 12525111) and\revblack{} a fellowship award from the Research Grants Council of the Hong Kong Special Administrative Region, China (\revblue{}project no\revblack{}. PolyU/RFS2324-5S03). The work of P. Sun was supported in part by a grant from
the Simons Foundation (MPS-TSM-00706640). \vspace{-5pt}

\bibliographystyle{plain}%plainnat
\bibliography{FSI}

\begin{thebibliography}{10}

\bibitem{avalos2016uniform}
G.~Avalos and D.~Toundykov.
\newblock A uniform discrete inf-sup inequality for finite element
  hydro-elastic models.
\newblock {\em Evol. Equ. Control Theory}, 5(4):515--531, 2016.

\bibitem{barrett2017numerical}
J.~W. Barrett, K.~Deckelnick, and V.~Styles.
\newblock Numerical analysis for a system coupling curve evolution to reaction
  diffusion on the curve.
\newblock {\em SIAM J. Numer. Anal.}, 55(2):1080--1100, 2017.

\bibitem{boffi2013mixed}
D.~Boffi, F.~Brezzi, and M.~Fortin.
\newblock {\em Mixed finite element methods and applications}, volume~44.
\newblock Springer, 2013.

\bibitem{Chakrabarti2005}
S.~K. Chakrabarti, editor.
\newblock {\em Numerical Models in Fluid Structure Interaction, Advances in
  Fluid Mechanics}, volume~42.
\newblock WIT Press, 2005.

\bibitem{ciarlet1997mathematical}
P.~G. Ciarlet.
\newblock {\em Mathematical Elasticity, Volume {II}: Theory of Plates},
  volume~27 of {\em Studies in Mathematics and its Applications}.
\newblock North-Holland, Amsterdam, 1997.

\bibitem{Dowell2001}
E.~H. Dowell and K.~C. Hall.
\newblock Modeling of fluid-structure interaction.
\newblock {\em Annu. Rev. Fluid Mech.}, 33:445--490, 2001.

\bibitem{dziuk1994convergence}
G.~Dziuk.
\newblock Convergence of a semi-discrete scheme for the curve shortening flow.
\newblock {\em Math. Models Methods Appl. Sci.}, 4(04):589--606, 1994.

\bibitem{Edelmann-2022}
D.~Edelmann.
\newblock Finite element analysis for a diffusion equation on a harmonically
  evolving domain.
\newblock {\em IMA J. Numer. Anal.}, 42:1866--1901, 2022.

\bibitem{m2017approximations}
C.~M. Elliott and H.~Fritz.
\newblock On approximations of the curve shortening flow and of the mean
  curvature flow based on the {DeTurck} trick.
\newblock {\em IMA J. Numer. Anal.}, 37(2):543--603, 2017.

\bibitem{elliott2022numerical}
C.~M. Elliott, H.~Garcke, and B.~Kov{\'a}cs.
\newblock Numerical analysis for the interaction of mean curvature flow and
  diffusion on closed surfaces.
\newblock {\em Numer. Math.}, 151(4):873--925, 2022.

\bibitem{Elliott-Ranner-2021}
C.~M. Elliott and T.~Ranner.
\newblock A unified theory for continuous in time evolving finite element space
  approximations to partial differential equations in evolving domains.
\newblock {\em IMA J. Numer. Anal.}, 41:1696--1845, 2021.

\bibitem{Formaggia1999}
L.~Formaggia and F.~Nobile.
\newblock {{A stability analysis for the arbitrary Lagrangian Eulerian
  formulation with finite elements}}.
\newblock {\em East-West J. Numer. Math.}, 7:105--131, 1999.

\bibitem{Gastaldi2001}
L.~Gastaldi.
\newblock {{A priori error estimates for the arbitrary Lagrangian Eulerian
  formulation with finite elements}}.
\newblock {\em East-West J. Numer. Math.}, 9:123--156, 2001.

\bibitem{gawlik2015unified}
E.~S. Gawlik and A.~J. Lew.
\newblock Unified analysis of finite element methods for problems with moving
  boundaries.
\newblock {\em SIAM J. Numer. Anal.}, 53(6):2822--2846, 2015.

\bibitem{Gong-Li-Rao}
W.~Gong, B.~Li, and Q.~Rao.
\newblock Convergent evolving finite element approximations of boundary
  evolution under shape gradient flow.
\newblock {\em IMA J. Numer. Anal.}, 44(5):2667--2697, 2024.

\bibitem{Hirth.C;Amsden.A;Cook.J1974a}
C.~W. Hirt, A.~A. Amsden, and J.~L. Cook.
\newblock An arbitrary {L}agrangian--{E}ulerian computing method for all flow
  speeds.
\newblock {\em J. Comput. Phys.}, 14(3):227 -- 253, 1974.

\bibitem{hu2022evolving}
J.~Hu and B.~Li.
\newblock Evolving finite element methods with an artificial tangential
  velocity for mean curvature flow and {Willmore} flow.
\newblock {\em Numer. Math.}, 152(1):127--181, 2022.

\bibitem{Huerta.A;Liu.W1988a}
A.~Huerta and W.K. Liu.
\newblock Viscous flow structure interaction.
\newblock {\em J. Pressure Vessel Technol.}, 110(1):15 -- 21, 1988.

\bibitem{Hughes.T;Liu.W;Zimmermann.T1981a}
T.J. Hughes, W.K. Liu, and T.~Zimmermann.
\newblock {Lagrangian-Eulerian} finite element formulation for incompressible
  viscous flows.
\newblock {\em Comput. Methods Appl. Mech. Eng.}, 29(3):329 -- 349, 1981.

\bibitem{KLL-2019}
B.~Kov\'acs, B.~Li, and C.~Lubich.
\newblock A convergent evolving finite element algorithm for mean curvature
  flow of closed surfaces.
\newblock {\em Numer. Math.}, 143:797--853, 2019.

\bibitem{kovacs2021convergent}
B.~Kov{\'a}cs, B.~Li, and C.~Lubich.
\newblock A convergent evolving finite element algorithm for {Willmore} flow of
  closed surfaces.
\newblock {\em Numer. Math.}, 149(3):595--643, 2021.

\bibitem{KLLP-2017}
B.~Kov\'acs, B.~Li, C.~Lubich, and C.~A.~Power Guerra.
\newblock Convergence of finite elements on an evolving surface driven by
  diffusion on the surface.
\newblock {\em Numer. Math.}, 137:643--689, 2017.

\bibitem{LeeXu2016}
H.~Lee and S.~Xu.
\newblock {{Finite element error estimation for quasi-Newtonian fluid-structure
  interaction problems}}.
\newblock {\em Appl. Math. Comput.}, 274:93--105, 2016.

\bibitem{LeeXu2016a}
H.~Lee and S.~Xu.
\newblock {{Fully discrete error estimation for a quasi-Newtonian
  fluid-structure interaction problem}}.
\newblock {\em Comput. Math. Appl.}, 71:2373--2388, 2016.

\bibitem{legendre2008convergence}
G.~Legendre and T.~Takahashi.
\newblock Convergence of a {L}agrange-{G}alerkin method for a fluid-rigid body
  system in {ALE} formulation.
\newblock {\em ESAIM: Math. Model. Numer. Anal.}, 42(4):609--644, 2008.

\bibitem{lenoir1986optimal}
M.~Lenoir.
\newblock Optimal isoparametric finite elements and error estimates for domains
  involving curved boundaries.
\newblock {\em SIAM J. Numer. Anal.}, 23(3):562--580, 1986.

\bibitem{limaqiu2024}
B.~Li, S.~Ma, and W.~Qiu.
\newblock Optimal convergence of the arbitrary {L}agrangian--{E}ulerian
  interface tracking method for two-phase {N}avier--{S}tokes flow without
  surface tension.
\newblock {\em IMA J. Numer. Anal.}, 46(1):51--89, 2026.

\bibitem{Li-Xia-Yang-2023}
B.~Li, Y.~Xia, and Z.~Yang.
\newblock Optimal convergence of arbitrary {L}agrangian--{E}ulerian
  iso-parametric finite element methods for parabolic equations in an evolving
  domain.
\newblock {\em IMA J. Numer. Anal.}, 43:501--534, 2023.

\bibitem{Li;Borja;Regueiro2004}
Ch. Li, R.~I. Borja, and R.~A. Regueiro.
\newblock {Dynamics of porous media at finite strain}.
\newblock {\em Comput. Methods Appl. Mech. Eng.}, 193:3837--3870, 2004.

\bibitem{Martin2009}
J.~S. Mart\'in, L.~Smaranda, and T.~Takahashi.
\newblock {{Convergence of a finite element/ALE method for the Stokes equations
  in a domain depending on time}}.
\newblock {\em J. Comput. and Appl. Math.}, 230:521--545, 2009.

\bibitem{Nitikitpaiboon.C;Bathe.K1993a}
C.~Nitikitpaiboon and K.J. Bathe.
\newblock An arbitrary {Lagrangian-Eulerian} velocity potential formulation for
  fluid-structure interaction.
\newblock {\em Comput. Struct.}, 47(4):871 -- 891, 1993.

\bibitem{pozzi2023convergence}
P.~Pozzi and B.~Stinner.
\newblock Convergence of a scheme for an elastic flow with tangential mesh
  movement.
\newblock {\em ESAIM: Math. Model. Numer. Anal.}, 57(2):445--466, 2023.

\bibitem{rao2023convergence}
Q.~Rao, J.~Wang, and Y.~Xie.
\newblock Convergence of arbitrary {L}agrangian--{E}ulerian second-order
  projection method for the {S}tokes equations on an evolving domain.
\newblock {\em arXiv preprint arXiv:2310.08218}, 2023.

\bibitem{richter2010finite}
T.~Richter and T.~Wick.
\newblock {Finite elements for fluid--structure interaction in ALE and fully
  Eulerian coordinates}.
\newblock {\em Comput. Methods Appl. Mech. Engrg.}, 199(41):2633--2642, 2010.

\bibitem{scott1990finite}
L.~R. Scott and S.~Zhang.
\newblock Finite element interpolation of nonsmooth functions satisfying
  boundary conditions.
\newblock {\em Math. Comp.}, 54(190):483--493, 1990.

\bibitem{Seo2013}
J.~H. Seo, V.~Vedula, T.~Abraham, and R.~Mittal.
\newblock {Multiphysics computational models for cardiac flow and virtual
  cardiography}.
\newblock {\em Int. J. Numer. Meth. Biomed. Engng.}, 29:850--869, 2013.

\bibitem{2010a}
M.~Souli and D.J. Benson, editors.
\newblock {\em Arbitrary {L}agrangian {E}ulerian and Fluid-Structure
  Interaction: Numerical Simulation}.
\newblock John Wiley \& Sons, 2010.

\bibitem{Takizawa2011b}
K.~Takizawa, B.~Henicke, T.E. Tezduyar, M.C. Hsu, and Y.~Bazilevs.
\newblock {Stabilized space-time computation of wind-turbine rotor
  aerodynamics}.
\newblock {\em Comput. Mech.}, 48:333--344, 2011.

\bibitem{Turek.S;Hron.J2006a}
S.~Turek and J.~Hron.
\newblock {\em Proposal for numerical benchmarking of fluid-structure
  interaction between an elastic object and laminar incompressible flow}.
\newblock Springer, 2006.

\bibitem{Turek.S;Hron.J2010a}
S.~Turek, J.~Hron, M.~M\'{a}dl\'{i}k, M.~Razzaq, H.~Wobker, and J.~F. Acker.
\newblock Numerical simulation and benchmarking of a monolithic multigrid
  solver for fluid-structure interaction problems with application to
  hemodynamics.
\newblock In Hans-Joachim Bungartz, Miriam Mehl, and Michael Sch\"{a}fer,
  editors, {\em Fluid Structure Interaction II}, volume~73 of {\em Lecture
  Notes in Computational Science and Engineering}, pages 193 -- 220. Springer
  Berlin Heidelberg, Berlin, Heidelberg, 2010.

\bibitem{Loon2005}
R.~van Loon.
\newblock {\em A 3D method for modelling the fluid-structure interaction of
  heart valves}.
\newblock {Ph.D.} thesis, Technische Universiteit Eindhoven, Eindhoven, 2005.

\bibitem{Wang;Sun2016}
K.~Yang, P.~Sun, L.~Wang, J.~Xu, and L.~Zhang.
\newblock Modeling and simulation for fluid-rotating structure interaction.
\newblock {\em Comput. Methods Appl. Mech. Engrg.}, 311:788--814, 2016.

\bibitem{ye2021convergence}
C.~Ye and J.~Cui.
\newblock Convergence of {D}ziuk's fully discrete linearly implicit scheme for
  curve shortening flow.
\newblock {\em SIAM J. Numer. Anal.}, 59(6):2823--2842, 2021.

\end{thebibliography}

\end{document}